\documentclass[11pt,letterpaper]{article}
\usepackage{textcomp}
\DeclareFontFamily{TS1}{cmr}{}
\DeclareFontShape{TS1}{cmr}{m}{n}{<->ssub*lmr/m/n}{}
\usepackage{amsmath,amssymb,amsthm,mathtools,microtype,indentfirst}
\usepackage[hmargin=0.92in,vmargin=0.84in]{geometry}
\usepackage{enumitem,booktabs,needspace,tikz,multicol}
\usetikzlibrary{arrows.meta,positioning,calc,fit,shapes.geometric}
\colorlet{linkBlue}{blue}
\usepackage[colorlinks=true,allcolors=linkBlue,linktoc=all,bookmarksnumbered=true]{hyperref}
\hypersetup{pdftitle={A proof of the Burris-Schelp Conjecture},pdfauthor={Yuping Gao, Wen He and Songling Shan}}
\newtheoremstyle{paperplain}
  {6pt plus 2pt minus 2pt}{6pt plus 2pt minus 2pt}
  {\itshape}{}{\bfseries}{.}{.5em}{}
\theoremstyle{paperplain}
\newtheorem{theorem}{Theorem}[section]
\newtheorem{lemma}[theorem]{Lemma}

\newtheorem{corollary}[theorem]{Corollary}
\newtheorem{localclaim}{Claim}[section]

\AddToHook{env/localclaim/before}{\Needspace{7\baselineskip}}

\AddToHook{env/subclaim/before}{\Needspace{7\baselineskip}}
\newtheorem{conjecture}[theorem]{Conjecture}
\theoremstyle{definition}
\newtheorem{definition}[theorem]{Definition}
\newtheorem{setting}[theorem]{Setting}
\theoremstyle{remark}

\newtheorem{numremark}[theorem]{Remark}
\setlist[enumerate]{beginpenalty=10000}
\setlist[enumerate,1]{label=(\arabic*),topsep=4pt,itemsep=2pt,parsep=0pt,partopsep=0pt}
\AtBeginDocument{%
  \setlength{\abovedisplayskip}{6pt plus 2pt minus 2pt}%
  \setlength{\belowdisplayskip}{6pt plus 2pt minus 2pt}%
  \setlength{\abovedisplayshortskip}{2pt plus 1pt}%
  \setlength{\belowdisplayshortskip}{4pt plus 1pt minus 1pt}%
}
\numberwithin{equation}{section}
\allowdisplaybreaks[2]
\title{A proof of the Burris--Schelp Conjecture}
\author{Yuping Gao\thanks{School of Mathematics and Statistics, Lanzhou University, Lanzhou 730000, China.
Email: \href{mailto:gaoyp@lzu.edu.cn}{\texttt{gaoyp@lzu.edu.cn}}.}\quad
Wen He\thanks{School of Mathematics and Statistics, Lanzhou University, Lanzhou 730000, China.
Email: \href{mailto:whe21@lzu.edu.cn}{\texttt{whe21@lzu.edu.cn}}.}\quad
Songling Shan\thanks{Department of Mathematics and Statistics, Auburn University, Auburn, AL 36849, USA.
Email: \href{mailto:szs0398@auburn.edu}{\texttt{szs0398@auburn.edu}}.
Supported in part by NSF grant DMS-2451895.}}
\date{December 30, 2026}
\definecolor{ofInk}{RGB}{35,39,43}
\definecolor{ofRed}{RGB}{177,48,58}
\definecolor{ofBlue}{RGB}{43,91,151}
\definecolor{ofRegionFill}{RGB}{244,247,250}
\definecolor{ofRegionBorder}{RGB}{151,165,179}
\definecolor{defColor}{RGB}{185,25,70}
\tikzset{
  of diagram/.style={x=1cm,y=1cm,font=\small,
    line cap=round,line join=round,
    every node/.style={text=ofInk,inner sep=2pt,outer sep=0pt}},
  of vertex/.style={circle,draw=none,fill=ofInk,
    inner sep=0pt,minimum size=3.6pt,outer sep=0pt,label distance=2pt},
  of open vertex/.style={circle,draw=ofInk,fill=white,line width=.6pt,
    inner sep=0pt,minimum size=4pt,outer sep=0pt,label distance=2pt},
  of mark/.style={star,star points=5,star point ratio=2.3,draw=none,fill=ofRed,
    inner sep=0pt,minimum size=8pt,outer sep=0pt},
  of edge/.style={draw=ofInk,line width=.8pt},
  of red/.style={of edge,draw=ofRed,line width=.95pt},
  of blue/.style={of edge,draw=ofBlue,line width=.95pt,
    dash pattern=on 3pt off 2pt},
  of region/.style={draw=ofRegionBorder,fill=ofRegionFill,
    line width=.55pt,rounded corners=3pt},
  of set/.style={draw=ofRegionBorder,fill=white,line width=.55pt,
    rounded corners=2pt,minimum width=.85cm,minimum height=.48cm},
  of panel/.style={font=\small,inner sep=0pt},
  of arrow/.style={of edge,line width=.65pt,
    -{Stealth[length=4.5pt,width=4pt]}}
}
\newcommand{\defn}[1]{\textcolor{defColor}{\textbf{#1}}}
\newcommand{\defq}[1]{{\color{defColor}\boldsymbol{#1}}}

\makeatletter
\renewcommand{\@maketitle}{%
  \begin{center}
    {\LARGE\@title\par}\vspace{.65em}
    {\normalsize\@author\par}\vspace{.5em}
    {\normalsize\@date\par}
  \end{center}\vspace{.3em}}
\makeatother

\begin{document}
\maketitle

\begin{abstract}
An edge-$k$-coloring of a simple graph $G$ assigns one of $k$ colors to each edge so that adjacent edges receive different colors.
It is \emph{vertex-distinguishing} if any two distinct vertices have different sets of colors on their incident edges.
Such a coloring exists for some $k$ if and only if $G$ has at most one isolated vertex and no isolated edge, and the least such $k$ is the \emph{vertex-distinguishing chromatic index} $\chi'_{vd}(G)$.
Let $k(G)$ be the least integer $k\ge0$ such that, for every integer $d\ge0$, the number of vertices of degree $d$ in $G$ is at most $\binom kd$.
Then $\chi'_{vd}(G)\ge k(G)$, and Burris and Schelp conjectured in 1997 that $\chi'_{vd}(G)\le k(G)+1$.
We prove this conjecture.
In the proof, we choose a rooted spanning tree of each component and first distinguish all vertices except the roots, one at a time.
We then distinguish the roots one at a time.
In the main step, we uncolor an edge incident with a root, change the colors of some other edges, and color the uncolored edge again so that its two endvertices are distinguished from each other and from all vertices considered before.
\end{abstract}


\begingroup\footnotesize
\pdfbookmark[1]{Contents}{papercontents}
\setlength{\columnsep}{1.5em}
\raggedcolumns
\begin{multicols}{2}[\section*{\normalsize Contents}]
\makeatletter
\renewcommand{\l@section}[2]{\addvspace{.35em}\@dottedtocline{1}{0em}{1.6em}{#1}{#2}}
\@starttoc{toc}
\makeatother
\end{multicols}
\endgroup
\clearpage

\section{Introduction}\label{sec:intro}

All graphs in this paper are finite, and they are simple unless we call them multigraphs.
Multigraphs may have parallel edges but have no loops.
Let $G$ be a graph with vertex set $V(G)$, edge set $E(G)$, minimum degree $\defq{\delta(G)}$, and maximum degree $\defq{\Delta(G)}$, and let $k\ge0$ be an integer.
An \defn{edge-$k$-coloring} of $G$ is an assignment of colors from $\{1,\ldots,k\}$ to the edges of $G$ such that no two adjacent edges receive the same color.
The least integer $k$ for which $G$ has an edge-$k$-coloring is the \defn{chromatic index} of $G$, denoted by $\defq{\chi'(G)}$.
By Vizing's theorem~\cite{V1964}, $\Delta(G)\le\chi'(G)\le\Delta(G)+1$.

We study edge colorings in which every vertex can be recognized from the colors on its edges.
Let $\varphi$ be an edge-$k$-coloring of $G$.
For $v\in V(G)$, the set $\defq{\varphi(v)}=\{\varphi(e):e\in E(G)\text{ is incident with }v\}$ is the \defn{color-set} of $v$ under $\varphi$.
For $Z\subseteq V(G)$, we say that $\varphi$ is \defn{vertex-distinguishing on $Z$}, or \defn{vd on $Z$} for short, if $\varphi(u)\ne\varphi(v)$ for any two distinct vertices $u,v\in Z$.
If $\varphi$ is vd on $V(G)$, then $\varphi$ is a \defn{vertex-distinguishing edge-$k$-coloring}, or a \defn{$k$-vdec} for short.
If $G$ has two isolated vertices or an isolated edge, then two vertices have the same color-set in every edge coloring, so $G$ has no $k$-vdec.
Otherwise, any assignment of distinct colors to the edges of $G$ is a $k$-vdec with $k=|E(G)|$.
We therefore call a graph with at most one isolated vertex and no isolated edge a \defn{vdec graph}.
The least integer $k$ for which a vdec graph $G$ has a $k$-vdec is the \defn{vertex-distinguishing chromatic index} of $G$, denoted by $\defq{\chi'_{vd}(G)}$.

Let $G$ be a vdec graph. For each integer $d\ge0$, let $\defq{n_d(G)}$ be the number of vertices of degree $d$ in $G$, and let $\defq{k(G)}$ be the least integer $k\ge0$ such that
\[
 \binom kd\ge n_d(G)\qquad\text{for every integer }d\ge0.
\]
In a $k$-vdec of $G$, the $n_d(G)$ vertices of degree $d$ receive distinct $d$-subsets of $\{1,\ldots,k\}$ as color-sets.
Thus $k(G)\le\chi'_{vd}(G)$.
In 1997, Burris and Schelp conjectured that $\chi'_{vd}(G)$ exceeds this natural lower bound by at most one.

\Needspace{6\baselineskip}
\begin{conjecture}[Burris and Schelp~\cite{BS1997}]\label{conj:vdec}
Let $G$ be a vdec graph. Then $k(G)\le\chi'_{vd}(G)\le k(G)+1$.
\end{conjecture}

Burris and Schelp also conjectured the weaker bound $\chi'_{vd}(G)\le|V(G)|+1$ for every vdec graph $G$.
This bound was proved by Bazgan, Harkat-Benhamdine, Li, and Wo\'zniak~\cite{BHLW1999}.
We mention some of the known partial results on Conjecture~\ref{conj:vdec}.
Balister, Bollob\'as, and Schelp~\cite{BBS2002} verified the conjecture for all vdec graphs whose components are all paths and for all vdec graphs whose components are all cycles.
Balister, Riordan, and Schelp~\cite{BRS2003} verified the conjecture by computer for all vdec graphs with at most $11$ vertices. They also proved it for all $d$-regular graphs $G$ with $d\ge3$ that have $d-2$ pairwise disjoint perfect matchings and whose components have at most $3(k(G)-1)/(4(d-1))$ vertices.
Balister, Kostochka, Li, and Schelp~\cite{BKLS2004} verified the conjecture for all graphs $G$ with $\Delta(G)\ge\sqrt{2|V(G)|}+4$ and $\delta(G)\ge5$.
Gao, Shan, Wang, and Zhou~\cite{GSWZ2025} proved that $\chi'_{vd}(G)\le\lfloor5.5k(G)+6.5\rfloor$ for every vdec graph $G$, and that $\chi'_{vd}(G)\le k(G)+3$ if $G$ is $d$-regular and $d\ge\log_2|V(G)|\ge8$.
He~\cite{He2026} verified the conjecture for connected regular bipartite graphs and proved that $\chi'_{vd}(G)\le2k(G)$ for every connected vdec graph $G$.
The next two results concern regular graphs of large order.
For every real number $\varepsilon$ with $0<\varepsilon<1$, Gao, Shan, and Wang~\cite{GSW2026} proved that there is an integer $n_0$ such that $\chi'_{vd}(G)=d+2$ for every $d$-regular graph $G$ of even order $n\ge n_0$ with $d\ge(1+\varepsilon)n/2$.
Since $k(G)\ge d+1$, the conjecture holds for these graphs.
For every fixed integer $d\ge2$, Czerwi\'nski~\cite{C2026} proved that $\chi'_{vd}(G)\le(1+o(1))(d!\,n)^{1/d}$ for $d$-regular graphs $G$ of order $n$ as $n\to\infty$.
Since $k(G)=(1+o(1))(d!\,n)^{1/d}$ for these graphs, this is an asymptotic form of the conjecture.

In this paper, we prove Conjecture~\ref{conj:vdec}.

\Needspace{5\baselineskip}
\begin{theorem}\label{thm:main}
Every vdec graph $G$ satisfies $k(G)\le\chi'_{vd}(G)\le k(G)+1$.
\end{theorem}

The first step towards Theorem~\ref{thm:main} is to find an edge coloring with $k(G)+1$ colors that distinguishes all vertices except possibly one prescribed vertex in each component.
No exception is needed in a component that has a vertex of degree at most one.

\Needspace{5\baselineskip}
\begin{theorem}\label{thm:root}
Let $G$ be a vdec graph, and let $R\subseteq V(G)$ consist of one vertex from each component of $G$ whose minimum degree is at least two.
Then $G$ has an edge-$(k(G)+1)$-coloring that is vd on $V(G)\setminus R$.
In particular, if every component of $G$ has a vertex of degree at most one, then $G$ has a $(k(G)+1)$-vdec.
\end{theorem}

To prove Theorem~\ref{thm:root}, we distinguish the vertices one at a time in an order given by rooted spanning trees of the components.
We then deduce Theorem~\ref{thm:main} by distinguishing the vertices of $R$ one at a time.

\subsection{Notation}\label{subsec:notation}

Let $G$ be a multigraph.
We write $\defq{d_G(v)}$ for the degree of a vertex $v$, that is, the number of edges incident with $v$, and $\defq{N_G(v)}$ for the set of its neighbors. As for graphs, $\delta(G)$ and $\Delta(G)$ are the minimum and the maximum degree of $G$. Edge-$k$-colorings, color-sets, and the chromatic index are also defined for multigraphs in the same way as for graphs.
Let $\defq{e(G)}=|E(G)|$.
For $Z\subseteq V(G)$, let $\defq{G[Z]}$ be the submultigraph of $G$ induced by $Z$, and for $x\in V(G)$, let $\defq{G-x}=G[V(G)\setminus\{x\}]$. For $e\in E(G)$, let $\defq{G-e}$ be the multigraph obtained from $G$ by deleting $e$.

For a set $S$ and an element $\gamma$, let $\defq{S+\gamma}=S\cup\{\gamma\}$ and $\defq{S-\gamma}=S\setminus\{\gamma\}$.
If $S$ and $T$ are disjoint sets, then $\defq{S+T}$ is their union. We read these expressions from left to right, so $S-\gamma+T$ means $(S-\gamma)+T$.
We write $\defq{S\oplus T}=(S\setminus T)\cup(T\setminus S)$ for the symmetric difference of any two sets $S$ and $T$, and $\defq{[S]^j}$ for the family of all $j$-subsets of a finite set $S$, so $|[S]^j|=\binom{|S|}j$.
As usual, $\binom kd=0$ if $d>k$.
For a family $\mathcal{A}$ of sets and an element $\gamma$, the \defn{degree} of $\gamma$ in $\mathcal{A}$ is $\defq{\deg_{\mathcal{A}}(\gamma)}=|\{S\in\mathcal{A}:\gamma\in S\}|$.
Counting the pairs $(\gamma,S)$ with $S\in\mathcal{A}$ and $\gamma\in S$ in two ways gives $\sum_\gamma\deg_{\mathcal{A}}(\gamma)=\sum_{S\in\mathcal{A}}|S|$, where $\gamma$ runs over all elements.
We write $\defq{\mathbf{1}[\,\cdot\,]}$ for the number that is $1$ if the statement in the brackets is true and $0$ otherwise, and $\defq{\mathbf{1}_\mathcal{A}}$ for the indicator function of $\mathcal{A}$, that is, $\mathbf{1}_\mathcal{A}(S)=\mathbf{1}[S\in\mathcal{A}]$.

\subsection{Organization of the remainder of the paper}

\begin{figure}[!htbp]
\centering
\begin{tikzpicture}[of diagram]
\tikzset{of step/.style={of set,align=center,inner sep=4pt}}
\node[of step] (T) at (0,4.0) {Theorem~\ref{thm:main}:\\ all vertices are distinguished};
\node[of step] (R) at (0,2.1) {Theorem~\ref{thm:root}:\\ all vertices except possibly one\\ in each component are distinguished};
\node[of step] (A) at (-5.3,0) {Lemma~\ref{lem:equal} (Section~\ref{sec:equal}):\\ both endvertices of $xy$,\\ which have equal degrees};
\node[of step] (O) at (0,0) {Lemma~\ref{lem:one} (Section~\ref{sec:one}):\\ one endvertex of $xy$};
\node[of step] (B) at (5.3,0) {Lemma~\ref{lem:unequal} (Section~\ref{sec:unequal}):\\ both endvertices of $xy$,\\ which have different degrees};
\node[of region,align=center,text width=14.6cm,inner sep=5pt] (P) at (0,-2.0) {Preliminaries (Section~\ref{sec:prelim}): Kempe changes, the graph of unused pairs,\\ averages over random colorings, a spectral inequality, balanced degrees};
\draw[of arrow] (P.north -| A) -- (A.south);
\draw[of arrow] (P.north) -- (O.south);
\draw[of arrow] (P.north -| B) -- (B.south);
\draw[of arrow] (O.north) -- (R.south);
\draw[of arrow] (R.north) -- (T.south);
\draw[of arrow] (A.north) |- (T.west);
\draw[of arrow] (B.north) |- (T.east);
\draw[of arrow] (O.east) -- (B.west);
\end{tikzpicture}
\caption{The structure of the proof. In each lemma, we change some colors and then color an uncolored edge $xy$ such that the endvertices of $xy$ named in the box are distinguished. An arrow from one box to another means that the first is used in the proof of the second. Lemma~\ref{lem:complete} on complete graphs, which is also used in the proof of Theorem~\ref{thm:main}, is not shown.}
\label{fig:structure}
\end{figure}
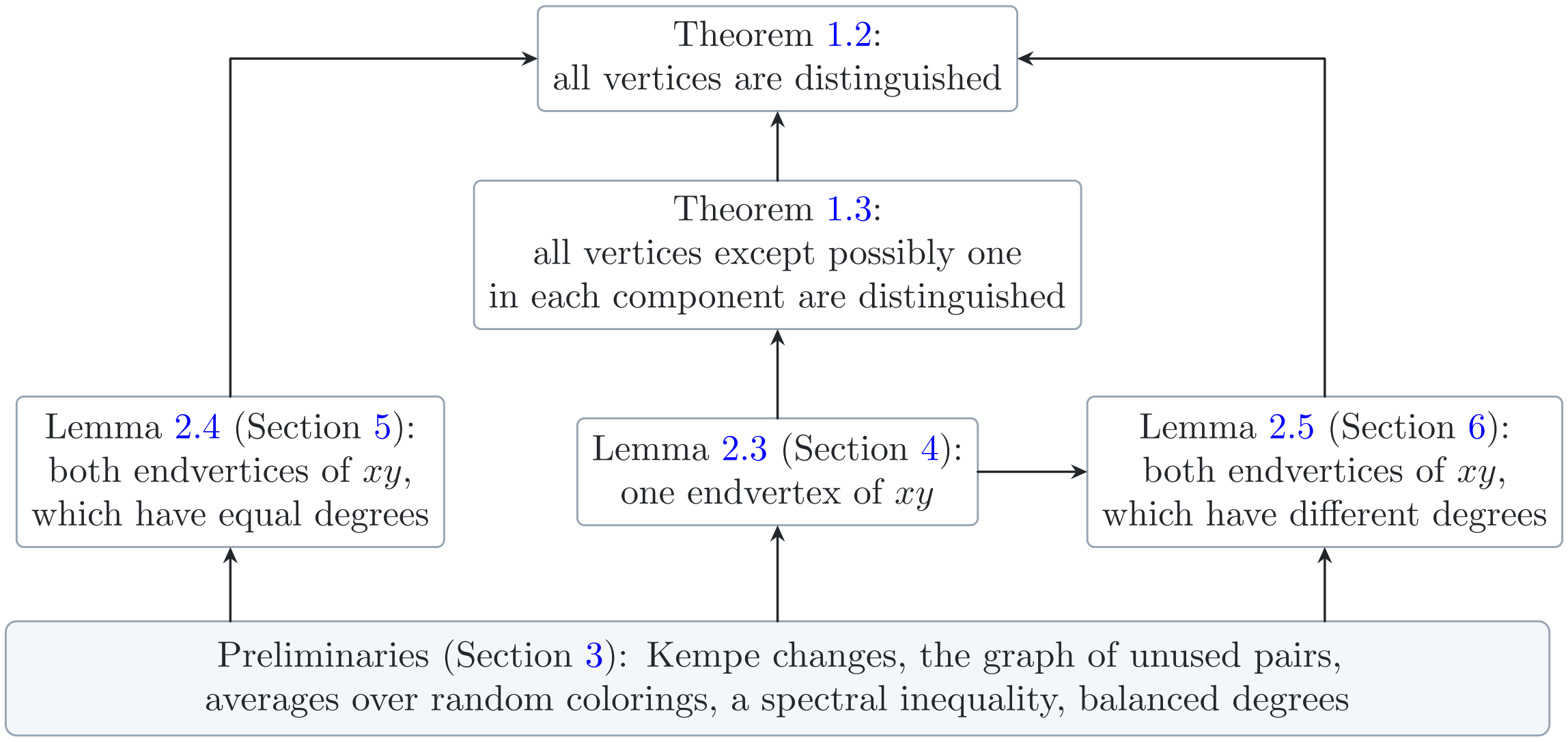

In Section~\ref{sec:proof}, we deduce Theorems~\ref{thm:main} and~\ref{thm:root} from three lemmas, namely Lemmas~\ref{lem:one}, \ref{lem:equal}, and~\ref{lem:unequal}, each of which gives a color for an uncolored edge such that one or both of its endvertices are distinguished.
Section~\ref{sec:prelim} contains the preliminaries for the proofs of the three lemmas. There we describe how to change colors such that the vertices that are already distinguished remain distinguished.
We also bound the number of unused sets, that is, of sets of colors that are not the color-set of any vertex that is already distinguished.
We prove Lemma~\ref{lem:one} in Section~\ref{sec:one}, Lemma~\ref{lem:equal} in Section~\ref{sec:equal}, and Lemma~\ref{lem:unequal} in Section~\ref{sec:unequal}.
These proofs are independent of each other, except that Lemma~\ref{lem:one} is applied in the proof of Lemma~\ref{lem:unequal}.
The proof of Lemma~\ref{lem:one} shows the method in its simplest form. Since it needs only Subsections~\ref{subsec:aux}, \ref{subsec:pairs}, and~\ref{subsec:avg}, the reader may wish to read it before the other parts of Section~\ref{sec:prelim}.
Figure~\ref{fig:structure} shows how the results depend on each other.

\section[Proofs of Theorems~\ref*{thm:main} and~\ref*{thm:root}]{Proofs of Theorems~\ref{thm:main} and~\ref{thm:root}}\label{sec:proof}

In this section, we state three lemmas on extending a partial edge coloring by one edge and deduce Theorems~\ref{thm:main} and~\ref{thm:root} from them.
The lemmas are proved in Sections~\ref{sec:one}--\ref{sec:unequal}, after the preliminaries in Section~\ref{sec:prelim}.

\subsection{Three lemmas on extending a partial edge coloring}\label{subsec:three}

In the proof of Theorem~\ref{thm:root}, we distinguish the vertices of $G$ one at a time.
We require that the vertices already considered remain distinguished, although their color-sets may change.
Vertices of different degrees have color-sets of different sizes in every edge coloring, so we only need to compare vertices of the same degree.
To distinguish the next vertex $y$, we uncolor an edge $xy$, change the colors of some other edges, and then color $xy$ again.
The following definition allows us to compare color-sets while $xy$ is uncolored.
We state the definition for multigraphs because we will identify vertices of $G$ in some of the proofs.

\begin{definition}\label{def:admissible}
Let $G$ be a multigraph, let $xy\in E(G)$, and let $Q$ be a set of $q$ colors.
We consider edge colorings $\varphi$ of $G-xy$ with colors from $Q$, that is, \defn{partial edge colorings} of $G$ in which only the edge $xy$ is uncolored.
For $z\in V(G)$, let
\[
 \defq{\varphi(z)}=\{\varphi(e):e\in E(G-xy)\text{ is incident with }z\}.
\]
As in Section~\ref{sec:intro}, we call $\varphi(z)$ the \defn{color-set} of $z$, and we say that $\varphi$ is vd on a set $Z\subseteq V(G)$ if any two distinct vertices of $Z$ have different color-sets.
We say that $z$ is \defn{incident with} a color $\gamma$ if $\gamma\in\varphi(z)$, and that $\gamma$ is \defn{missing} at $z$ otherwise.

We consider a family of pairwise disjoint subsets of $V(G)\setminus\{x,y\}$ such that all vertices in the same subset have the same degree in $G$.
We call these subsets \defn{protected classes}.
For a protected class $V$, let $\defq{d_V}$ be the degree of its vertices in $G$. We also call $d_V$ the \defn{degree} of $V$. The letter $V$ without an argument always denotes a protected class, whereas $V(G)$ is the vertex set of $G$.
The vertices in the protected classes are \defn{protected}, and the remaining vertices are \defn{free}. In particular, $x$ and $y$ are free.
We do not assume that $G$ is connected, and there may be free vertices other than $x$ and $y$.
We say that $\varphi$ is \defn{admissible} if it is vd on each protected class.

For an admissible coloring $\varphi$ and a protected class $V$, let
\[
 \defq{\mathcal{R}_V(\varphi)}=\{\varphi(z):z\in V\},
\]
and let $\defq{\overline{\mathcal{R}}_V(\varphi)}$ be the complement of $\mathcal{R}_V(\varphi)$ in the family of all $d_V$-subsets of $Q$.
A set $S\in\mathcal{R}_V(\varphi)$ is \defn{represented} in $V$ by the unique vertex $z\in V$ with $\varphi(z)=S$.
A set $S\in\overline{\mathcal{R}}_V(\varphi)$ is \defn{unused} in $V$.
\end{definition}

Since an admissible coloring $\varphi$ is vd on $V$, we have $|\mathcal{R}_V(\varphi)|=|V|$ and $|\overline{\mathcal{R}}_V(\varphi)|=\binom q{d_V}-|V|$.
We omit $\varphi$ from the notation when the coloring is clear.
Distinct classes may have the same degree, and a class may be empty, in which case its degree is specified separately.
Both situations occur when we keep some colors fixed in Subsection~\ref{subsec:fix}.

The next three lemmas have the following common setting.

\begin{setting}\label{set:ext}
Let $G$, $xy$, $Q$, and the protected classes be as in Definition~\ref{def:admissible}.
For an admissible coloring $\varphi$, let
\[
 \defq{X}=\varphi(x),\qquad \defq{Y}=\varphi(y),\qquad \defq{B}=Q\setminus(X\cup Y).
\]
We call $\varphi$ a \defn{configuration} if $B\ne\emptyset$, and we suppose that there is a configuration.
\end{setting}

Thus $B$ is the set of colors missing at both $x$ and $y$, and these are the colors that we can give to $xy$.
Before coloring $xy$, we may change the colors of the other edges, provided that the resulting coloring is admissible.
Accordingly, $X$, $Y$, $B$, and the families of unused sets always refer to the coloring under consideration.
The sizes $|X|=d_G(x)-1$ and $|Y|=d_G(y)-1$ do not depend on the coloring.

The first lemma concerns only the endvertex $y$.
It gives a color for $xy$ such that the color-set of $y$ differs from the color-sets of all vertices in a given protected class.

\begin{lemma}\label{lem:one}
In Setting~\ref{set:ext}, let $d_G(y)=j$, where $2\le j\le q-1$.
Suppose that $|X|\le q-2$ and that $V$ is a protected class of degree $j$ with $|V|\le\binom{q-1}j-1$.
Then there are a configuration and a color $\gamma\in B$ such that $Y+\gamma\notin\mathcal{R}_V$.
\end{lemma}

In the proof of Theorem~\ref{thm:root}, we apply Lemma~\ref{lem:one} with $q=k(G)+1$.
The bound on $|V|$ then holds because $G$ has at most $\binom{k(G)}j$ vertices of degree $j$ and one of them is $y$, which does not belong to $V$.
We also apply the lemma in the proof of Lemma~\ref{lem:unequal}.

Since $\binom{q-1}j=\bigl(1-\frac jq\bigr)\binom qj$, the bound on $|V|$ means that more than a proportion $j/q$ of all $j$-subsets of $Q$ are unused in $V$.
On the other hand, suppose that, in every configuration, all sets $Y+\gamma$ with $\gamma\in B$ are represented in $V$.
We will show in Section~\ref{sec:one} that, on average, the unused sets would then be too rare among the sets that contain all but one of the colors of $Y$.

We call a configuration together with a color $\gamma\in B$ such that $Y+\gamma\notin\mathcal{R}_V$ an \defn{extension at $y$}.
Given an extension at $y$, we color $xy$ with $\gamma$ and obtain a coloring that is vd on $V+y$.
For example, let $Q=\{1,2,3,4\}$, $X=\{2\}$, and $Y=\{1\}$, and let $V$ consist of two vertices with the color-sets $\{1,2\}$ and $\{1,3\}$.
Then $B=\{3,4\}$. The set $Y+3$ is represented in $V$ and the set $Y+4$ is unused in $V$, so this configuration together with the color $4$ is an extension at $y$.

The next two lemmas are used in the proof of Theorem~\ref{thm:main}, where $x$ is a vertex of the set $R$ in Theorem~\ref{thm:root} and both endvertices of $xy$ must be distinguished.
They give a single color $\gamma$ for $xy$ that is suitable for both endvertices, first when $x$ and $y$ have the same degree and then when their degrees are different.

\begin{lemma}\label{lem:equal}
In Setting~\ref{set:ext}, let $d_G(x)=d_G(y)=d$, where $2\le d\le q-3$.
Suppose that $X\ne Y$ for some configuration and that $V$ is a protected class of degree $d$ with $|V|\le\binom{q-1}d-2$.
Then there are a configuration with $X\ne Y$ and a color $\gamma\in B$ such that $X+\gamma\notin\mathcal{R}_V$ and $Y+\gamma\notin\mathcal{R}_V$.
\end{lemma}

\begin{lemma}\label{lem:unequal}
In Setting~\ref{set:ext}, let $d_G(x)=d$ and $d_G(y)=\ell$, where $2\le \ell<d\le q-2$.
Suppose that $V_x$ and $V_y$ are protected classes of degrees $d$ and $\ell$, respectively, with
\[
 |V_x|\le\binom{q-1}d-1\quad\text{and}\quad
 |V_y|\le\binom{q-1}\ell-1.
\]
Then there are a configuration and a color $\gamma\in B$ such that $X+\gamma\notin\mathcal{R}_{V_x}$ and $Y+\gamma\notin\mathcal{R}_{V_y}$.
\end{lemma}

Let $V_x$ and $V_y$ be protected classes of degrees $d_G(x)$ and $d_G(y)$, respectively, where $V_x=V_y$ is allowed.
We call a configuration together with a color $\gamma\in B$ such that $X+\gamma\notin\mathcal{R}_{V_x}$ and $Y+\gamma\notin\mathcal{R}_{V_y}$ a \defn{simultaneous extension} for $V_x$ and $V_y$.
Thus Lemmas~\ref{lem:equal} and~\ref{lem:unequal} give simultaneous extensions, where $V_x=V_y=V$ and $X\ne Y$ in Lemma~\ref{lem:equal}.
As in Lemma~\ref{lem:one}, the bounds on the sizes of $V$, $V_x$, and $V_y$ mean that many sets are unused in these classes.
On the other hand, if there were no such simultaneous extension, then for every configuration (with $X\ne Y$ in Lemma~\ref{lem:equal}) and every $\gamma\in B$, the set $X+\gamma$ would be represented in $V_x$ or the set $Y+\gamma$ would be represented in $V_y$. We will show that too many sets would then be represented.

\subsection{Distinguishing all vertices except the prescribed vertices}\label{subsec:root}

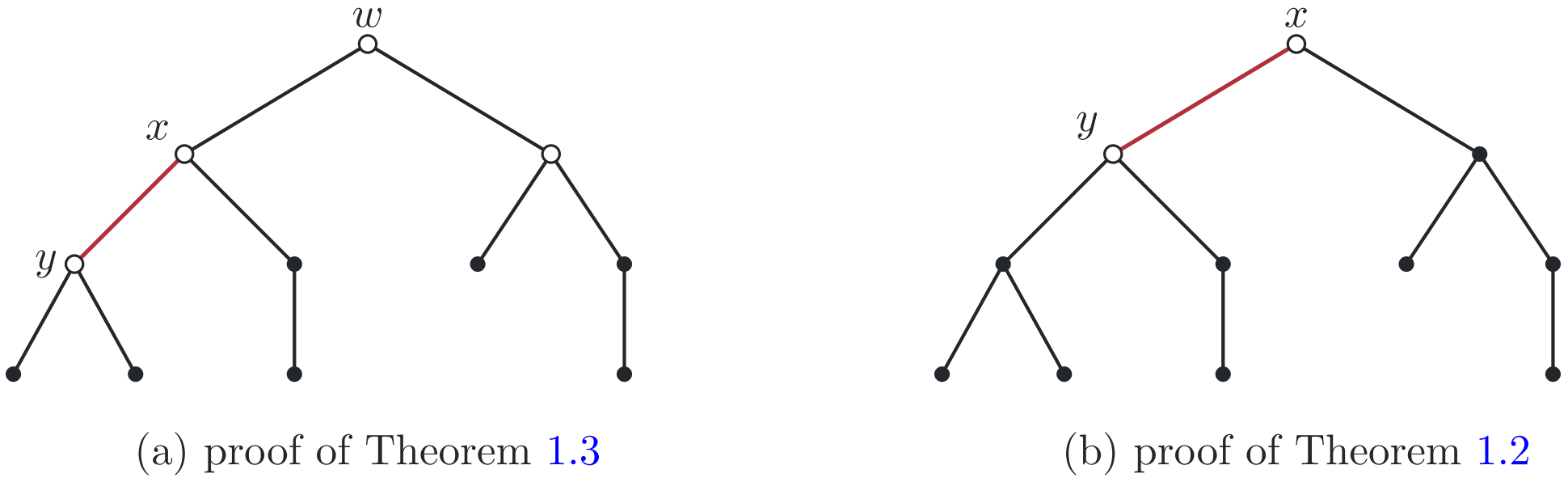
\begin{figure}[!htbp]
\centering
\begin{tikzpicture}[of diagram]
\begin{scope}
\coordinate (r) at (0,2.7); \coordinate (x) at (-1.5,1.8); \coordinate (p) at (1.5,1.8);
\coordinate (y) at (-2.4,.9); \coordinate (a) at (-.6,.9); \coordinate (b) at (.9,.9); \coordinate (c) at (2.1,.9);
\coordinate (d) at (-2.9,0); \coordinate (e) at (-1.9,0); \coordinate (f) at (-.6,0); \coordinate (g) at (2.1,0);
\draw[of edge] (r)--(x)--(a)--(f) (r)--(p)--(b) (p)--(c)--(g) (d)--(y)--(e);
\draw[of red] (x)--(y);
\foreach \n in {a,b,c,d,e,f,g} \node[of vertex] at (\n) {};
\node[of open vertex,label=above:$w$] at (r) {};
\node[of open vertex,label=above left:$x$] at (x) {};
\node[of open vertex,label=left:$y$] at (y) {};
\node[of open vertex] at (p) {};
\node[of panel] at (0,-.65) {(a) proof of Theorem~\ref{thm:root}};
\end{scope}
\begin{scope}[xshift=7.6cm]
\coordinate (r) at (0,2.7); \coordinate (x) at (-1.5,1.8); \coordinate (p) at (1.5,1.8);
\coordinate (y) at (-2.4,.9); \coordinate (a) at (-.6,.9); \coordinate (b) at (.9,.9); \coordinate (c) at (2.1,.9);
\coordinate (d) at (-2.9,0); \coordinate (e) at (-1.9,0); \coordinate (f) at (-.6,0); \coordinate (g) at (2.1,0);
\draw[of edge] (x)--(a)--(f) (r)--(p)--(b) (p)--(c)--(g) (d)--(y)--(e) (x)--(y);
\draw[of red] (r)--(x);
\foreach \n in {a,b,c,d,e,f,g,p,y} \node[of vertex] at (\n) {};
\node[of open vertex,label=above:{$x$}] at (r) {};
\node[of open vertex,label=above left:$y$] at (x) {};
\node[of panel] at (0,-.65) {(b) proof of Theorem~\ref{thm:main}};
\end{scope}
\end{tikzpicture}
\caption{The proofs of Theorems~\ref{thm:root} and~\ref{thm:main}. Only the edges of a spanning tree of one component are drawn. The red edge $xy$ is uncolored, and the filled vertices are distinguished from each other. In~(a), the open vertices have not been distinguished yet, and Lemma~\ref{lem:one} gives a color for $xy$ such that $y$ is distinguished from the filled vertices. In~(b), the root is called $x$, and all other vertices of the component were distinguished before $xy$ was uncolored. Lemma~\ref{lem:equal} or~\ref{lem:unequal} gives a color for $xy$ such that both $x$ and $y$ are distinguished.}
\label{fig:tree}
\end{figure}

We now prove Theorem~\ref{thm:root}.
Lemma~\ref{lem:one} applies only to vertices of degree at least two.
If $G$ has vertices of degree one, we therefore identify all of them into a single vertex and use this vertex as a root.
The vertices of degree one are then distinguished automatically, since the edges at this root have different colors.
After this reduction, we find an edge-$(k(G)+1)$-coloring of the resulting multigraph, order the vertices along rooted spanning trees of the components, and apply Lemma~\ref{lem:one} once for each vertex that is not a root; see Figure~\ref{fig:tree}(a).

\begin{proof}[Proof of Theorem~\ref{thm:root}]
Let $q=k(G)+1$.
If $G$ has no edges, then $|V(G)|\le1$, and the empty coloring has the required property.
Thus we may assume that $G$ has an edge.
If $G$ has an isolated vertex, then this is the only vertex with an empty color-set, and deleting it changes neither $k(G)$ nor $R$.
Thus we may also assume that $\delta(G)\ge1$.

If $\delta(G)\ge2$, let $G'=G$ and $R'=R$.
If $\delta(G)=1$, let $G'$ be the multigraph obtained from $G$ by identifying all vertices of degree one into a single vertex $w$, and let $R'=R+w$.
In both cases, $R'$ contains exactly one vertex of each component of $G'$, since all components of $G$ that have a vertex of degree one become parts of the component of $G'$ containing $w$.
Since $G$ has no isolated edge, $G'$ has no loops. Furthermore, $G'$ is simple if $\delta(G)\ge2$, and $G'-w$ is simple if $\delta(G)=1$.
Since $\binom{q-1}{\Delta(G)}\ge n_{\Delta(G)}(G)\ge1$, we have $\Delta(G)\le q-1$.
If $\delta(G)=1$, then the new vertex $w$ has degree $n_1(G)\le\binom{q-1}1=q-1$ in $G'$.
Thus $\Delta(G')\le q-1$ in both cases.

We first show that $\chi'(G')\le q$.
If $\delta(G)\ge2$, then this follows from Vizing's theorem, since $G'$ is simple.
Suppose that $\delta(G)=1$.
If $|V(G')|=2$, then $G'$ consists of at most $q-1$ parallel edges, which receive distinct colors.
If $|V(G')|\ge3$, then the Goldberg--Seymour conjecture, proved by Chen, Jing, and Zang~\cite{CJZ2025}, states that
\[
 \chi'(G')\le\max\left\{\Delta(G')+1,\;
 \left\lceil\max_Z\frac{2e(G'[Z])}{|Z|-1}\right\rceil\right\},
\]
where the inner maximum is taken over all sets $Z\subseteq V(G')$ such that $|Z|\ge3$ is odd.
Since $\Delta(G')+1\le q$, it suffices to show that $2e(G'[Z])\le q(|Z|-1)$ for every such set $Z$.
If $|Z|\ge q$, then $2e(G'[Z])\le|Z|(q-1)\le q(|Z|-1)$, since $\Delta(G')\le q-1$ and $|Z|\ge q$.
If $|Z|<q$, delete $w$ from $G'[Z]$ when $w\in Z$, and delete an arbitrary vertex of $Z$ otherwise.
The remaining graph is simple and has $|Z|-1$ vertices, and the deleted vertex has degree at most $q-1$. Thus
\[
 2e(G'[Z])\le2(q-1)+(|Z|-1)(|Z|-2)
 =q(|Z|-1)-(|Z|-3)(q-|Z|)\le q(|Z|-1).
\]
This proves that $\chi'(G')\le q$.

Let $\varphi_0$ be an edge-$q$-coloring of $G'$. For each component of $G'$, fix a spanning tree rooted at the vertex of $R'$ in this component.
Order the vertices of $V(G')\setminus R'$ as $y_1,\ldots,y_t$ such that every vertex precedes its parent unless the parent belongs to $R'$.
Then the parent of $y_i$ does not belong to $\{y_1,\ldots,y_i\}$ for $1\le i\le t$.
For $i=1,\ldots,t$, we construct an edge-$q$-coloring $\varphi_i$ of $G'$ that is vd on $\{y_1,\ldots,y_i\}$.

Suppose that $\varphi_{i-1}$ has been constructed.
Let $y=y_i$, let $x$ be the parent of $y$, and uncolor $xy$.
We protect the vertices $y_1,\ldots,y_{i-1}$, where the vertices of the same degree form one class.
This is possible, since neither $x$ nor $y$ is one of these vertices.
Moreover, uncoloring $xy$ does not change the color-sets of these vertices, so the resulting coloring of $G'-xy$ is admissible.
We verify the hypotheses of Lemma~\ref{lem:one}.
The erased color is missing at both $x$ and $y$, so there is a configuration.
Moreover, $|X|=d_{G'}(x)-1\le q-2$.
Since $y\notin R'$, the degree $j=d_{G'}(y)=d_G(y)$ satisfies $2\le j\le q-1$.
Let $V$ be the protected class of degree $j$. Since $y\notin V$, we have
\[
 |V|\le n_j(G)-1\le\binom{q-1}j-1 .
\]
By Lemma~\ref{lem:one}, there is an extension at $y$.
We color $xy$ with the color $\gamma$ of this extension.
The resulting edge-$q$-coloring $\varphi_i$ is vd on $V+y$ and on every other class.
Since vertices of different degrees have color-sets of different sizes, $\varphi_i$ is vd on $\{y_1,\ldots,y_i\}$.

It follows that $\varphi_t$ is vd on $V(G')\setminus R'$.
If $\delta(G)\ge2$, this proves the theorem.
If $\delta(G)=1$, split $w$ back into the vertices of degree one of $G$.
Since the edges incident with $w$ have different colors under $\varphi_t$, the vertices of degree one receive pairwise distinct color-sets of size one.
The color-sets of all other vertices in $V(G)\setminus R$ have size at least two and are pairwise distinct.
Thus the resulting edge-$q$-coloring of $G$ is vd on $V(G)\setminus R$.
The last assertion of the theorem is the case $R=\emptyset$.
\end{proof}

\subsection{Complete graphs and the proof of Theorem~\texorpdfstring{\ref{thm:main}}{1.2}}\label{subsec:main}

It remains to distinguish the vertices of the set $R$ in Theorem~\ref{thm:root}.
Let $x$ be such a vertex, and let $D$ be the component containing $x$.
If $D$ is not regular, then we will choose $x$ such that it has a neighbor of smaller degree, and we will apply Lemma~\ref{lem:unequal} to the edge joining $x$ to this neighbor; see Figure~\ref{fig:tree}(b).
This is not necessary if $x$ has degree $k(G)$, since $x$ is then the only vertex of its degree.
If $D$ is regular, then we will apply Lemma~\ref{lem:equal}, whose hypothesis on the degree fails only if $D$ is a complete graph on $k(G)$ vertices.
In this case, we color $D$ directly by the following lemma.
The lemma follows from a result of \v{C}ern\'y, Hor\v{n}\'ak, and Sot\'ak~\cite{CHS1996}, who proved that $\chi'_{vd}(K_n)$ is $n$ if $n\ge3$ is odd and $n+1$ if $n\ge4$ is even.
For completeness, we give a short direct proof of the bound that we need.

\begin{lemma}\label{lem:complete}
For every integer $n\ge3$, the complete graph $K_n$ has an $(n+1)$-vdec.
\end{lemma}

\begin{proof}
If $n$ is odd, let $V(K_n)=\{v_i:i\in\mathbb Z_n\}$ and color each edge $v_iv_j$ with $i+j$.
Adjacent edges receive different colors, and the only color missing at $v_i$ is $2i$.
Since $i\mapsto2i$ is injective on $\mathbb Z_n$, this is an $n$-vdec, and hence also an $(n+1)$-vdec, of $K_n$.

If $n$ is even, let $V(K_n)=\{v_i:i\in\mathbb Z_{n+1}\setminus\{0\}\}$ and color each edge $v_iv_j$ with $i+j$, where we use the $n+1$ elements of $\mathbb Z_{n+1}$ as colors.
Exactly two colors are missing at $v_i$, namely $i$ and $2i$, since $i+j=i$ only for $j=0$ and $i+j=2i$ only for $j=i$.
If two distinct vertices $v_i$ and $v_j$ satisfy $\{i,2i\}=\{j,2j\}$, then $j=2i$ and $i=2j$, and hence $3i=0$.
If $3$ does not divide $n+1$, then this is impossible and the coloring is an $(n+1)$-vdec of $K_n$.

We may therefore assume that $n+1=3t$.
Since $n+1$ is odd and $n\ge3$, the integer $t\ge3$ is odd.
The only two vertices with the same color-set are $v_t$ and $v_{2t}$, and the colors missing at both of them are $t$ and $2t$.
We distinguish them by interchanging the colors $t$ and $t+1$ along the maximal path that starts at $v_t$ and whose edges are colored alternately with $t+1$ and $t$.
This path visits the vertices
\[
 v_t,\ v_1,\ v_{t-1},\ v_2,\ v_{t-2},\ \ldots,\ v_{(t-1)/2},\ v_{(t+1)/2}
\]
in this order.
Indeed, the edges between consecutive vertices are successively colored $t+1,t,t+1,\ldots,t$.
The path cannot be extended, since $t$ is missing at $v_t$ and $t+1$ is missing at $v_{(t+1)/2}$.
After the interchange, the colors missing at $v_t$ are $t+1$ and $2t$, the colors missing at $v_{(t+1)/2}$ are $(t+1)/2$ and $t$, and nothing changes at the other vertices.
It remains to check that the pairs of missing colors are now pairwise distinct.
\begin{enumerate}
\item The pair $\{t+1,2t\}$ is not of the form $\{i,2i\}$, because $2(t+1)\ne2t$ and $2(2t)=t\ne t+1$ in $\mathbb Z_{3t}$.
\item The pair $\{(t+1)/2,t\}$ is not of the form $\{i,2i\}$, because $t+1\ne t$ and $2t\ne(t+1)/2$ in $\mathbb Z_{3t}$.
\item The pairs $\{t+1,2t\}$ and $\{(t+1)/2,t\}$ are different, because $2t\notin\{(t+1)/2,t\}$.
\end{enumerate}
The pairs $\{i,2i\}$ at the vertices $v_i$ with $i\notin\{t,(t+1)/2\}$ are pairwise distinct, since the only coincidence was between $v_t$ and $v_{2t}$.
Thus the new coloring is an $(n+1)$-vdec of $K_n$.
\end{proof}

\begin{proof}[Proof of Theorem~\ref{thm:main}]
The lower bound was proved when we defined $k(G)$, so it suffices to prove the upper bound.
Let $q=k(G)+1$.
Then $n_d(G)\le\binom{q-1}d$ for every integer $d\ge0$.
In particular, $\Delta(G)\le q-1$, and at most one vertex of $G$ has degree $q-1$.

From each component $D$ of $G$ with $\delta(D)\ge2$, we choose a vertex of degree $\Delta(D)$. If $D$ is not regular, then we choose this vertex such that it has a neighbor of smaller degree, which is possible since $D$ is connected.
Let $R$ be the set of the chosen vertices.
By Theorem~\ref{thm:root}, $G$ has an edge-$q$-coloring that is vd on $V(G)\setminus R$.

We now distinguish the vertices of $R$ one at a time.
Suppose that $\varphi$ is an edge-$q$-coloring of $G$ that is vd on a set $Z$ with $V(G)\setminus R\subseteq Z$, and let $x\in V(G)\setminus Z$.
It suffices to find an edge-$q$-coloring of $G$ that is vd on $Z+x$, since we then obtain a $q$-vdec of $G$ after at most $|R|$ steps.
Let $D$ be the component of $G$ containing $x$, and let $d=d_G(x)$.
Since $x$ is the only vertex of $R$ in $D$, all other vertices of $D$ belong to $Z$.

Suppose first that $D$ is regular.
Then $\binom{q-1}d\ge n_d(G)\ge|V(D)|\ge d+1\ge3$, and hence $d\le q-2$.

If $d=q-2$, then $n_d(G)\le\binom{d+1}d=d+1$.
Thus $D$ is a complete graph on $q-1\ge3$ vertices, and no vertex outside $D$ has degree $d$.
By Lemma~\ref{lem:complete}, $D$ has a $q$-vdec.
We recolor the edges of $D$ according to this $q$-vdec and leave the colors of all other edges unchanged.
The resulting coloring is vd on $V(D)$ and on $Z\setminus V(D)$.
Since vertices of different degrees have color-sets of different sizes, it is vd on $Z+x$.

If $d\le q-3$, then we apply Lemma~\ref{lem:equal}.
The vertex $x$ has at least two neighbors. They belong to $Z$ and have distinct color-sets, so some neighbor $y$ of $x$ satisfies $\varphi(y)\ne\varphi(x)$.
Uncolor $xy$.
This removes the same color from $\varphi(x)$ and from $\varphi(y)$, so $X\ne Y$, and the erased color is missing at both $x$ and $y$.
For each integer $i$, let the vertices of degree $i$ in $Z-y$ form a protected class.
Since uncoloring $xy$ does not change the color-sets of the protected vertices, the resulting coloring of $G-xy$ is admissible.
Let $V$ be the protected class of degree $d$. Since neither $x$ nor $y$ belongs to $V$, we have
\[
 |V|\le n_d(G)-2\le\binom{q-1}d-2.
\]
By Lemma~\ref{lem:equal}, there is a simultaneous extension for $V_x=V_y=V$ with $X\ne Y$.
We color $xy$ with the color $\gamma$ of this extension.
Since $X+\gamma\ne Y+\gamma$, the resulting coloring is vd on $V+x+y$, and it is vd on every other protected class.
Hence it is vd on $Z+x$.

Now suppose that $D$ is not regular.
By the choice of $R$, the vertex $x$ has a neighbor $y$ of degree $\ell<d$.
If $d=q-1$, then $x$ is the only vertex of degree $d$ in $G$, so $\varphi$ is vd on $Z+x$.
Thus we may assume that $d\le q-2$. Since $\delta(D)\ge2$, we have $2\le \ell<d\le q-2$.
Uncolor $xy$, and define the protected classes as above.
Again, the resulting coloring of $G-xy$ is admissible, and the erased color is missing at both $x$ and $y$.
The protected classes $V_x$ and $V_y$ of degrees $d$ and $\ell$, respectively, satisfy
\[
 |V_x|\le n_d(G)-1\le\binom{q-1}d-1
 \quad\text{and}\quad
 |V_y|\le n_\ell(G)-1\le\binom{q-1}\ell-1.
\]
By Lemma~\ref{lem:unequal}, there is a simultaneous extension for $V_x$ and $V_y$.
We color $xy$ with the color $\gamma$ of this extension.
The resulting coloring is vd on $V_x+x$, on $V_y+y$, and on every other protected class.
Hence it is vd on $Z+x$.
\end{proof}

\section{Preliminaries}\label{sec:prelim}

In this section, we collect the tools for the proofs of Lemmas~\ref{lem:one}, \ref{lem:equal}, and~\ref{lem:unequal}.
In each of these proofs, we assume that the lemma is false and derive contradictory bounds on the number of certain unused or represented sets.
The proof of Lemma~\ref{lem:one} in Section~\ref{sec:one} is the simplest example: the graph of unused pairs, introduced in Subsection~\ref{subsec:pairs}, gives an upper bound on the number of certain unused sets, and averaging over configurations as in Subsection~\ref{subsec:avg} gives a larger lower bound.

Let $G$, $xy$, $Q$, and the protected classes be as in Definition~\ref{def:admissible}.
In Subsection~\ref{subsec:fix}, we show that keeping some colors fixed leads to a problem of the same kind with fewer colors and smaller degrees.
In Subsection~\ref{subsec:aux}, we describe how to change the color-set of a free vertex while keeping the coloring vd on each protected class.

In Subsections~\ref{subsec:pairs} and~\ref{subsec:merge}, we consider graphs whose vertices are colors, where two colors are adjacent if adding both of them to a fixed set of colors gives an unused set.
We show that these graphs have few edges if the coloring cannot be extended to $xy$.
On the other hand, Subsection~\ref{subsec:avg} concerns a random configuration and the sets of a given size that contain a given part of $X$ or $Y$.
We show that the average proportion of unused sets among them is close to the proportion of unused sets among all sets of the same size, which is known from the size of the protected class.
A similar statement holds for represented sets.

The next two subsections concern the sets $X+\gamma$ and $Y+\gamma$ with $\gamma\in B$, which are the possible color-sets of $x$ and $y$ after coloring $xy$.
Suppose that, in every configuration and for each $\gamma\in B$, at least one of $X+\gamma$ and $Y+\gamma$ is represented.
We choose a random configuration and, independently of it, a random pair of sets of the same form.
Subsection~\ref{subsec:move} gives an upper bound on the probability that both sets of this pair are unused, and a spectral inequality in Subsection~\ref{subsec:spec} gives a lower bound on the same probability.
Finally, Subsection~\ref{subsec:bal} allows us to choose a configuration in which all colors of a given set occur in nearly the same number of members of a given family of unused or represented sets.

The proof of Lemma~\ref{lem:one} uses only Subsections~\ref{subsec:aux}, \ref{subsec:pairs}, and~\ref{subsec:avg}. The other subsections are needed for both Lemma~\ref{lem:equal} and Lemma~\ref{lem:unequal}.

\subsection{Fixing colors}\label{subsec:fix}

In several proofs, we keep most colors at $x$ and $y$ unchanged, so that only one or two colors of each color-set matter.
We now describe the smaller problem that results.

Let $\varphi$ be an admissible coloring and let $U\subseteq Q$.
Let $E_U=\{e\in E(G-xy):\varphi(e)\in U\}$.
By \defn{fixing the colors outside $U$}, we mean that we recolor only edges of $E_U$ and use only colors from $U$ on these edges.
For $z\in V(G)$, we call $\varphi(z)\setminus U$ the \defn{fixed part} of $\varphi(z)$.
For a class $V$ and a set $S\subseteq Q\setminus U$, the vertices of $V$ whose color-sets have the fixed part $S$ form a \defn{subclass} of $V$.
Each vertex in this subclass is incident with exactly $d_V-|S|$ edges of $E_U$, and we call $d_V-|S|$ the \defn{restricted degree} of the subclass.

Let $\psi$ be an edge coloring of $E_U$ with colors from $U$, and for $z\in V(G)$, let $\psi(z)$ be the set of colors that $\psi$ assigns to the edges of $E_U$ incident with $z$.
If we recolor the edges of $E_U$ according to $\psi$ and leave the colors of all other edges unchanged, then the color-set of a vertex $z$ consists of its fixed part and the set $\psi(z)$.
The color-sets of two vertices in different subclasses of $V$ have different fixed parts and hence remain distinct, whereas the color-sets of two vertices in the same subclass have the same fixed part.
It follows that the resulting coloring is admissible if and only if $\psi$ is vd on each subclass.
Consequently, we may replace $G$ by the multigraph with vertex set $V(G)$ and edge set $E_U+xy$, the set $Q$ by $U$, and the protected classes by their subclasses.
The \defn{restricted degree} of a vertex is its degree in this multigraph. For the vertices of a subclass, this agrees with the restricted degree of the subclass.

For example, let $Q=\{1,\ldots,6\}$ and $U=\{1,2,3,4\}$, and let $V$ be a class of degree three.
If the color-set of a vertex of $V$ is $\{1,3,5\}$, then its fixed part is $\{5\}$. The corresponding subclass consists of all vertices of $V$ whose color-sets contain $5$ but not $6$, and it has restricted degree two.
As long as the colors $5$ and $6$ are fixed, we only need to compare the vertices of this subclass with each other, and only by their colors in $U$.

Suppose now that an edge incident with a free vertex $z$ receives a color from $U$ and that we wish to add $z$ to a class $V$.
The new color-set of $z$ can agree with the color-set of a vertex of $V$ only if this vertex belongs to the subclass of $V$ with the same fixed part.
It therefore suffices to compare the colors of $U$ at $z$ with the colors of $U$ at each vertex of this subclass.
If the subclass is empty, we retain it as an empty class of the required restricted degree.
By \defn{fixing a color $\gamma$}, we mean fixing the colors outside $U=Q-\gamma$.
That is, the edges of color $\gamma$ keep this color, and no other edge receives it.
In this case, the subclass of $V$ with the same fixed part as $\varphi(z)$ consists of the vertices of $V$ incident with $\gamma$ if $\gamma\in\varphi(z)$, and of the vertices of $V$ at which $\gamma$ is missing if $\gamma\notin\varphi(z)$.

\subsection{Auxiliary paths and Kempe changes}\label{subsec:aux}

We now describe how to interchange two colors at a free vertex while keeping the coloring admissible.
For this purpose, we may have to interchange the two colors along several paths at the same time.
Let $\varphi$ be an admissible coloring and let $\tau=(\alpha\,\beta)$ be the transposition of two distinct colors $\alpha,\beta\in Q$.
For $S\subseteq Q$, let $\defq{\tau S}=\{\tau(\gamma):\gamma\in S\}$.
Consider the submultigraph of $G$ formed by the edges colored $\alpha$ or $\beta$.
Each of its components with at least one edge is a path or an even cycle.
We call each such path an \defn{$(\alpha,\beta)$-path}.
A vertex $z$ is \defn{$\tau$-active} if it is incident with exactly one of $\alpha$ and $\beta$, that is, if $z$ is an endvertex of an $(\alpha,\beta)$-path.
We also say that $z$ is \defn{active for $\tau$}, or simply active if $\tau$ is clear from the context.
Thus $\tau\varphi(z)=\varphi(z)$ whenever $z$ is not $\tau$-active.

If we interchange $\alpha$ and $\beta$ on an $(\alpha,\beta)$-path, then adjacent edges still have different colors.
However, if an endvertex of the path is protected, then it may now have the same color-set as another vertex in its class.
In this case, we also interchange $\alpha$ and $\beta$ on the $(\alpha,\beta)$-path that ends at this other vertex, and we continue in the same way.
To describe the $(\alpha,\beta)$-paths involved, we follow Balister, Kostochka, Li, and Schelp~\cite{BKLS2004} and use two matchings on the set of $\tau$-active vertices.
\begin{enumerate}
\item For every $(\alpha,\beta)$-path, join its two endvertices. The resulting edges form a perfect matching $\defq{M_1}$.
\item For each protected class $V$, join two vertices $z,z'\in V$ if $\varphi(z')=\tau\varphi(z)\ne\varphi(z)$.
Since $\varphi$ is vd on $V$, the edges obtained in this way over all classes form a matching $\defq{M_2}$.
\end{enumerate}
We call a protected $\tau$-active vertex $z\in V$ \defn{exposed} if $M_2$ does not cover $z$, or equivalently, if $\tau\varphi(z)\notin\mathcal{R}_V(\varphi)$.

Consider the multigraph on the $\tau$-active vertices with edge set $M_1\cup M_2$, where two vertices joined in both matchings are joined by two parallel edges.
Each of its components is a path or an even cycle whose edges belong alternately to $M_1$ and $M_2$.
We call the components that are paths the \defn{auxiliary paths} of $\tau$.
Since $M_1$ is a perfect matching, their endvertices are the $\tau$-active vertices not covered by $M_2$, that is, the free $\tau$-active vertices and the exposed vertices.
In particular, an auxiliary path has at most two exposed endvertices, and at most one if it contains a free vertex.

\begin{figure}[!htbp]
\centering
\begin{tikzpicture}[of diagram]
\begin{scope}
\draw[of region] (3.2,-.62) rectangle (5.8,.62); \draw[of region] (7.2,-.62) rectangle (9.8,.62); \draw[of region] (12.45,-.62) rectangle (13.55,.62);
\draw[of red] (0,0)--(1.25,0);
\draw[of blue] (1.25,0)--(2.5,0);
\draw[of red] (2.5,0)--(3.75,0);
\draw[of edge,line width=1.6pt] (3.75,0)--(5.25,0);
\draw[of blue] (5.25,0)--(6.5,0);
\draw[of red] (6.5,0)--(7.75,0);
\draw[of edge,line width=1.6pt] (7.75,0)--(9.25,0);
\draw[of blue] (9.25,0)--(10.5,0);
\draw[of red] (10.5,0)--(11.75,0);
\draw[of blue] (11.75,0)--(13.0,0);
\node[of open vertex] at (0,0) {};
\node[of vertex] at (1.25,0) {};
\node[of vertex] at (2.5,0) {};
\node[of vertex] at (3.75,0) {};
\node[of vertex] at (5.25,0) {};
\node[of vertex] at (6.5,0) {};
\node[of vertex] at (7.75,0) {};
\node[of vertex] at (9.25,0) {};
\node[of vertex] at (10.5,0) {};
\node[of vertex] at (11.75,0) {};
\node[of vertex] at (13.0,0) {};
\node[above] at (0,.1) {$x$}; \node[above] at (3.75,.1) {$z_1$}; \node[above] at (5.25,.1) {$z_1'$}; \node[above] at (7.75,.1) {$z_2$}; \node[above] at (9.25,.1) {$z_2'$}; \node[above] at (13,.1) {$w$};
\node[below] at (3.75,-.1) {$S_1$}; \node[below] at (5.25,-.1) {$\tau S_1$}; \node[below] at (7.75,-.1) {$S_2$}; \node[below] at (9.25,-.1) {$\tau S_2$}; \node[below] at (13,-.1) {$S_3$};
\node[of panel] at (6.5,-1.0) {(a) before the exchange, $\tau S_3$ is unused};
\end{scope}
\begin{scope}[yshift=-2.55cm]
\draw[of region] (3.2,-.62) rectangle (5.8,.62); \draw[of region] (7.2,-.62) rectangle (9.8,.62); \draw[of region] (12.45,-.62) rectangle (13.55,.62);
\draw[of blue] (0,0)--(1.25,0);
\draw[of red] (1.25,0)--(2.5,0);
\draw[of blue] (2.5,0)--(3.75,0);
\draw[of edge,line width=1.6pt] (3.75,0)--(5.25,0);
\draw[of red] (5.25,0)--(6.5,0);
\draw[of blue] (6.5,0)--(7.75,0);
\draw[of edge,line width=1.6pt] (7.75,0)--(9.25,0);
\draw[of red] (9.25,0)--(10.5,0);
\draw[of blue] (10.5,0)--(11.75,0);
\draw[of red] (11.75,0)--(13.0,0);
\node[of open vertex] at (0,0) {};
\node[of vertex] at (1.25,0) {};
\node[of vertex] at (2.5,0) {};
\node[of vertex] at (3.75,0) {};
\node[of vertex] at (5.25,0) {};
\node[of vertex] at (6.5,0) {};
\node[of vertex] at (7.75,0) {};
\node[of vertex] at (9.25,0) {};
\node[of vertex] at (10.5,0) {};
\node[of vertex] at (11.75,0) {};
\node[of vertex] at (13.0,0) {};
\node[above] at (0,.1) {$x$}; \node[above] at (3.75,.1) {$z_1$}; \node[above] at (5.25,.1) {$z_1'$}; \node[above] at (7.75,.1) {$z_2$}; \node[above] at (9.25,.1) {$z_2'$}; \node[above] at (13,.1) {$w$};
\node[below] at (3.75,-.1) {$\tau S_1$}; \node[below] at (5.25,-.1) {$S_1$}; \node[below] at (7.75,-.1) {$\tau S_2$}; \node[below] at (9.25,-.1) {$S_2$}; \node[below] at (13,-.1) {$\tau S_3$};
\node[of panel] at (6.5,-1.0) {(b) after the exchange, $S_3$ is unused};
\end{scope}
\end{tikzpicture}
\caption{An auxiliary path of $\tau=(\alpha\,\beta)$ with a free endvertex $x$ and an exposed endvertex $w$. Solid red edges have color $\alpha$, and dashed blue edges have color $\beta$. They form three $(\alpha,\beta)$-paths, whose endvertices are joined in $M_1$. The unlabeled vertices are incident with both $\alpha$ and $\beta$, so they are not $\tau$-active and do not belong to the auxiliary path. The thick dark edges belong to $M_2$ and are not edges of $G$. Each shaded box belongs to one protected class, and the color-sets of the vertices in the boxes are written below them. The exchange applies $\tau$ to the color-set of $x$ and interchanges the color-sets of $z_1$ and $z_1'$ and those of $z_2$ and $z_2'$. The only change in the families of unused sets is that $\tau S_3$ is replaced by $S_3$.}
\label{fig:paths}
\end{figure}
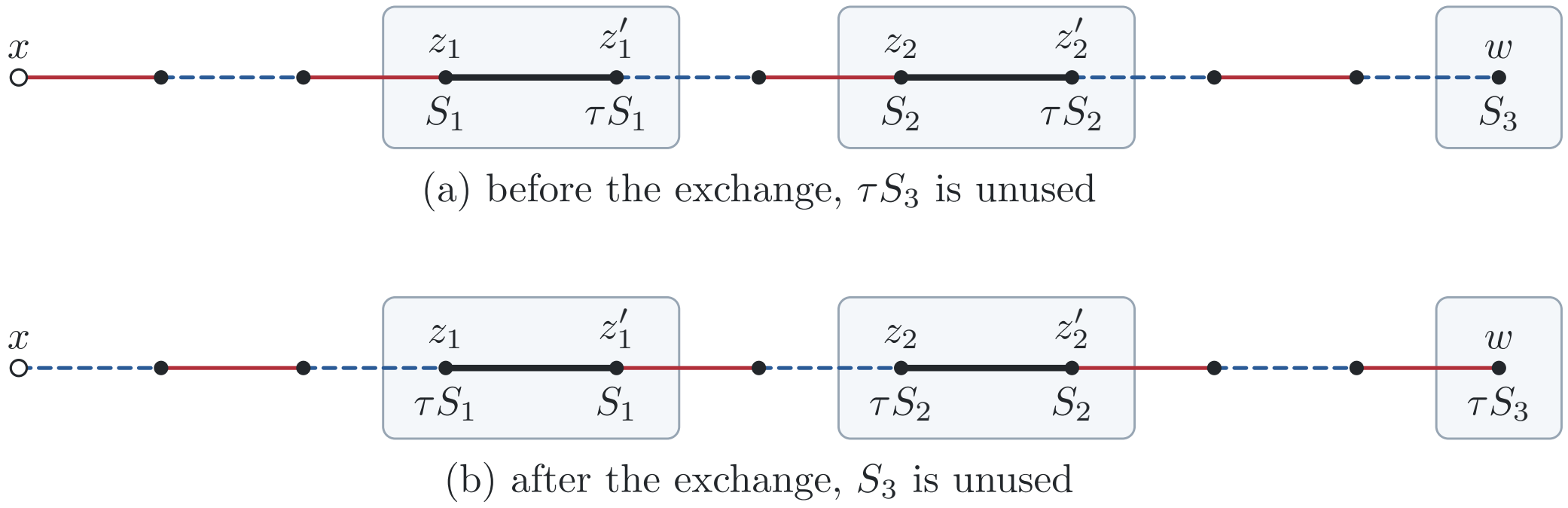

Let $\mathcal{P}$ be a set of auxiliary paths of $\tau$.
For each edge of $M_1$ on a path in $\mathcal{P}$, interchange $\alpha$ and $\beta$ on the corresponding $(\alpha,\beta)$-path of $G$.
We call this operation \defn{exchanging the paths in $\mathcal{P}$} and denote the new coloring by $\defq{\varphi_{\mathcal{P}}}$.
Figure~\ref{fig:paths} shows an auxiliary path before and after the exchange.

\begin{lemma}\label{lem:swap}
Let $\varphi$ be an admissible coloring, let $\tau=(\alpha\,\beta)$, and let $\mathcal{P}$ be a set of auxiliary paths of $\tau$.
Then $\varphi_{\mathcal{P}}$ is admissible and satisfies the following properties.
\begin{enumerate}[label=\textup{(\roman*)}]
\item If $z$ lies on a path in $\mathcal{P}$, then $\varphi_{\mathcal{P}}(z)=\tau\varphi(z)$.
Otherwise, $\varphi_{\mathcal{P}}(z)=\varphi(z)$.
\item For each class $V$, the family $\overline{\mathcal{R}}_V(\varphi_{\mathcal{P}})$ is obtained from $\overline{\mathcal{R}}_V(\varphi)$ by replacing $\tau\varphi(z)$ by $\varphi(z)$ for every exposed endvertex $z\in V$ of a path in $\mathcal{P}$.
\item The $\tau$-active vertices, the matchings $M_1$ and $M_2$, and the auxiliary paths of $\tau$ are the same under $\varphi$ and $\varphi_{\mathcal{P}}$.
In particular, $(\varphi_{\mathcal{P}})_{\mathcal{P}}=\varphi$.
\end{enumerate}
\end{lemma}

\begin{proof}
Interchanging $\alpha$ and $\beta$ on an $(\alpha,\beta)$-path applies $\tau$ to the color-sets of its two endvertices and leaves all other color-sets unchanged.
Since each $\tau$-active vertex is incident with exactly one edge of $M_1$, (i) follows.

Let $V$ be a protected class. Consider the orbits of $\tau$ on $[Q]^{d_V}$.
A vertex of $V$ whose color-set forms an orbit of size one is not $\tau$-active, so its color-set does not change.
If both members of an orbit of size two are represented in $V$, then their representatives are joined by an edge of $M_2$, so either both of them or neither of them lies on a path in $\mathcal{P}$.
Thus either the two vertices interchange their color-sets or both retain their color-sets.
If exactly one member of the orbit is represented, its representative $z$ is exposed.
The two sets interchange their roles precisely when the auxiliary path ending at $z$ belongs to $\mathcal{P}$.
Since no color-set moves from one orbit to another, $\varphi_{\mathcal{P}}$ is vd on $V$ and (ii) follows.

The $(\alpha,\beta)$-paths in $G$ have the same edge sets after the exchange.
Hence the $\tau$-active vertices and $M_1$ are unchanged.
The preceding argument shows that the same two vertices represent each orbit with two represented sets, and that each exposed vertex remains exposed.
It follows that $M_2$ and the auxiliary paths of $\tau$ are unchanged.
Exchanging the same paths again restores $\varphi$.
\end{proof}

We call each change in $\overline{\mathcal{R}}_V$ described in Lemma~\ref{lem:swap}\textup{(ii)} a \defn{replacement} in $V$.
The next lemma lists quantities that are not affected by replacements.
In its second part, we consider the unused sets that contain a given set $S_0$ and exactly two further colors, and we regard the pairs of further colors as the edges of a graph whose vertices are colors.
We will study such graphs in Subsection~\ref{subsec:pairs}.

\begin{lemma}\label{lem:orbit}
Let $\varphi_{\mathcal{P}}$ be obtained from $\varphi$ as in Lemma~\ref{lem:swap}, and let $V$ be a protected class.
\begin{enumerate}[label=\textup{(\roman*)}]
\item The number of represented sets in each orbit $\{S,\tau S\}$ is unchanged.
In particular, if $\mathcal{C}\subseteq[Q]^{d_V}$ and $\tau S\in\mathcal{C}$ for every $S\in\mathcal{C}$, then $|\overline{\mathcal{R}}_V(\varphi_{\mathcal{P}})\cap\mathcal{C}|=|\overline{\mathcal{R}}_V(\varphi)\cap\mathcal{C}|$.
In $\overline{\mathcal{R}}_V\cap\mathcal{C}$, the degree of every color other than $\alpha,\beta$ and the sum of the degrees of $\alpha$ and $\beta$ are unchanged.
\item Let $S_0\subseteq Q$, $W\subseteq Q\setminus S_0$, and $\alpha,\beta\in W$.
Let $F$ be the graph on $W$ with $\gamma\gamma^*\in E(F)$ if and only if $S_0+\gamma+\gamma^*\in\overline{\mathcal{R}}_V$.
Then $e(F)$ is unchanged, and $\alpha\beta$ is an edge of $F$ after the exchange if and only if it was an edge of $F$ before the exchange.
Each replacement affecting $F$ replaces $\alpha\gamma$ by $\beta\gamma$ or $\beta\gamma$ by $\alpha\gamma$ for some $\gamma\in W\setminus\{\alpha,\beta\}$.
In particular, only the degrees of $\alpha$ and $\beta$ in $F$ may change.
\end{enumerate}
\end{lemma}

\begin{proof}
By Lemma~\ref{lem:swap}\textup{(ii)}, each replacement interchanges the represented and unused members of a single orbit, which gives (i).
For (ii), if $|S_0|\ne d_V-2$, then $F$ has no edges.
If $|S_0|=d_V-2$, then we apply (i) to the family $\{S_0+\gamma+\gamma^*:\{\gamma,\gamma^*\}\in[W]^2\}$.
The assertion follows since $\tau$ fixes $S_0+\alpha+\beta$ and interchanges $S_0+\alpha+\gamma$ and $S_0+\beta+\gamma$ for $\gamma\in W\setminus\{\alpha,\beta\}$.
\end{proof}

We can now define the operation that is used throughout the paper.
In contrast to an ordinary Kempe change, which interchanges two colors on one path, it selects at most two auxiliary paths and interchanges $\alpha$ and $\beta$ on all the $(\alpha,\beta)$-paths corresponding to their edges in $M_1$.

\begin{definition}\label{def:kempe}
Let $\varphi$ be an admissible coloring, let $\tau$ be a transposition of two colors, and let $Z$ be a set of at most two free vertices.
Let $\defq{\mathcal{P}(Z)}$ consist of the auxiliary paths of $\tau$ containing a $\tau$-active vertex of $Z$.
We call the exchange of the paths in $\mathcal{P}(Z)$ the \defn{Kempe change of $\tau$ at $Z$}, and we also say that we \defn{apply $\tau$ at $Z$}.
If $Z=\{z\}$, then we also say that we apply $\tau$ at $z$.
Two free vertices are \defn{linked} for $\tau$ if they are the endvertices of the same auxiliary path of $\tau$.
In this case, applying $\tau$ at one of the two vertices, at the other, or at both gives the same coloring.
\end{definition}

Throughout the paper, when we compare a coloring with the coloring obtained from it by a change, we use primes to denote the new sets, graphs, and families. For example, if $\varphi'$ is the new coloring, then $X'=\varphi'(x)$ and $Y'=\varphi'(y)$. In a sequence of changes, we may also omit the primes and let all symbols refer to the current coloring.

The next lemma is our main tool.
It states that a Kempe change of $\tau$ at $Z$ has the intended effect on the color-sets of the vertices in $Z$, that it replaces at most two unused sets in all classes together, and that it can be reversed.

\begin{lemma}\label{lem:kempe}
Let $\varphi$ be an admissible coloring, let $\tau$ be a transposition of two colors, and let $Z$ be a set of at most two free vertices.
Let $\varphi'$ be obtained from $\varphi$ by the Kempe change of $\tau$ at $Z$.
Then $\varphi'(z)=\tau\varphi(z)$ for every $z\in Z$.
The total number of replacements over all classes is at most the number of $\tau$-active vertices in $Z$.
Applying $\tau$ at $Z$ again restores $\varphi$.
Furthermore, if two free vertices are linked for $\tau$, then the Kempe change of $\tau$ at either of them makes no replacement and changes both color-sets to their images under $\tau$.
\end{lemma}

\begin{proof}
The first assertion follows from Lemma~\ref{lem:swap}\textup{(i)}, since $\tau\varphi(z)=\varphi(z)$ for every vertex $z$ that is not $\tau$-active.
Each path in $\mathcal{P}(Z)$ has a free endvertex in $Z$ and hence at most one exposed endvertex.
By Lemma~\ref{lem:swap}\textup{(ii)}, we make at most $|\mathcal{P}(Z)|$ replacements.
This number is at most the number of $\tau$-active vertices in $Z$.
By Lemma~\ref{lem:swap}\textup{(iii)}, $\mathcal{P}(Z)$ is unchanged, so applying $\tau$ at $Z$ again restores $\varphi$.
If both endvertices of an auxiliary path are free, then neither is exposed, so exchanging this path makes no replacement.
This proves the last assertion.
\end{proof}

\subsection{The graph of unused pairs}\label{subsec:pairs}

In this subsection, we consider only the endvertex $y$ of the uncolored edge $xy$ and a protected class $V$ whose vertices have the same degree as $y$.
We fix all but one of the colors at $y$ and consider the graph $F$ whose vertices are all colors that are not fixed and whose edges are the pairs of colors that, together with the fixed colors, form an unused set in $V$.
We show that if there is no extension at $y$, then, in most cases, $F$ is a forest with several components, which bounds the number of its edges from above.
We use this bound directly in the proof of Lemma~\ref{lem:one}, and we use it in the proofs of Lemmas~\ref{lem:equal} and~\ref{lem:unequal} through its consequence in Subsection~\ref{subsec:merge}.

\begin{setting}\label{set:one}
Let $G$, $xy$, $Q$, the protected classes, and $V$ be as in Lemma~\ref{lem:one}, but without the upper bound on $|V|$.
Let $j=d_G(y)$ and $m=q-j+1$.
Thus $2\le j\le q-1$, there is a configuration, and every admissible coloring satisfies $|X|\le q-2$, $|Y|=j-1$, and $|Q\setminus Y|=m$.
\end{setting}

We choose one color $\beta$ of $Y$, keep the set $Y-\beta$ fixed, and vary the coloring.
We want the number of colors missing at both $x$ and $y$ to be the same for all colorings under consideration.
We also want $\beta\notin X$ whenever this is possible.
The reason is that both $x$ and $y$ are then active for each transposition of $\beta$ and a color in $X\setminus Y$.
If $x$ and $y$ are linked for such a transposition, then we can replace $\beta$ by another color without changing the unused sets.
We therefore distinguish two cases.

\begin{enumerate}[label=\textup{Case \arabic*.},ref=\arabic*,leftmargin=*]
\item \emph{Some configuration satisfies $Y\not\subseteq X$.}
In this case, we fix such a configuration, and we let $\Omega$ consist of the pairs $(\varphi,\beta)$, where $\varphi$ is a configuration for which $|X\cap Y|$ has the same value as for the fixed configuration, and $\beta\in Y\setminus X$.
\item \emph{Every configuration satisfies $Y\subseteq X$.}
In this case, let $\Omega$ consist of the pairs $(\varphi,\beta)$, where $\varphi$ is a configuration and $\beta\in Y$.
\end{enumerate}

For $(\varphi,\beta)\in\Omega$, let $W=Q\setminus(Y-\beta)$.
Then $|W|=m+1$, $W\cap Y=\{\beta\}$, and $B\subseteq W-\beta$.
Let $\defq{F}$ be the graph with vertex set $W$ in which two colors $\alpha$ and $\alpha^*$ are adjacent if and only if $Y-\beta+\alpha+\alpha^*\in\overline{\mathcal{R}}_V(\varphi)$.
Thus the vertices of $F$ are colors, whereas $x$ and $y$ are vertices of $G$.
For example, if $j=2$, then $Y=\{\beta\}$ and $W=Q$, and $F$ is the graph of all pairs of colors that are unused in $V$.
The number $|X\cap Y|$ is the same for all members of $\Omega$, by definition in Case~1 and since $X\cap Y=Y$ in Case~2.
Hence $|B|=q-|X|-|Y|+|X\cap Y|$ is also the same for all members of $\Omega$.
In Case~2, we have $|B|=q-|X|\ge2$.

We will apply transpositions of two colors in $W$ at subsets of $\{x,y\}$.
After such a change, the set $Y-\beta=Q\setminus W$ is still contained in $Y'$, and we replace $\beta$ by the unique color in $Y'\cap W$.
Thus the sets $Y-\beta$ and $W$ remain unchanged.
By Lemma~\ref{lem:orbit}\textup{(ii)}, each replacement affecting $F$ in a Kempe change of $(\alpha\,\gamma)$ replaces an edge $\alpha\alpha^*$ by $\gamma\alpha^*$ or vice versa.
In particular, $e(F)$ remains unchanged.

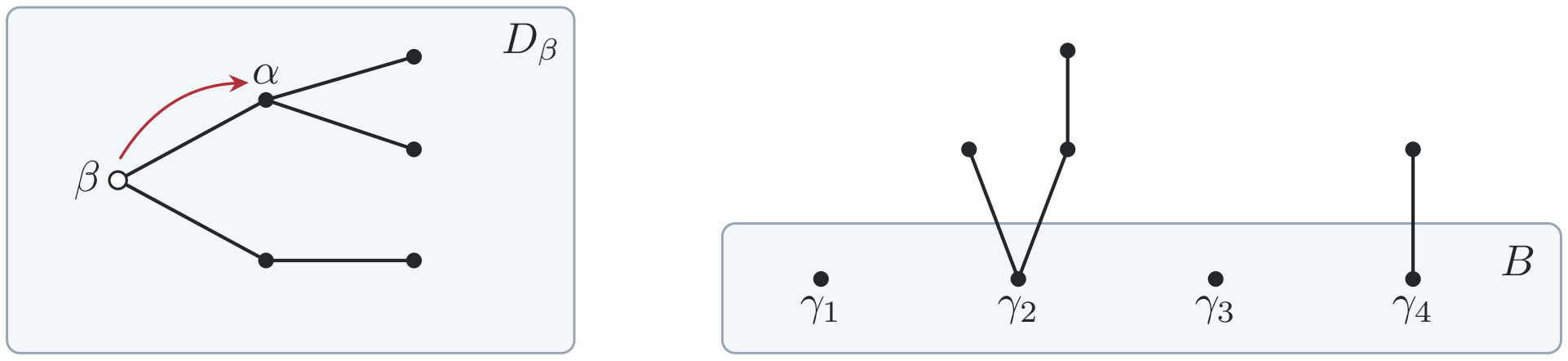
\begin{figure}[!htbp]
\centering
\begin{tikzpicture}[of diagram]
\draw[of region] (-.6,-.45) rectangle (4.0,2.35);
\node at (3.65,2.05) {$D_\beta$};
\coordinate (v) at (.3,.95); \coordinate (c) at (1.5,1.6); \coordinate (c2) at (1.5,.3); \coordinate (g) at (2.7,1.95); \coordinate (h) at (2.7,1.2); \coordinate (k) at (2.7,.3);
\draw[of edge] (v)--(c)--(g) (c)--(h) (v)--(c2)--(k);
\draw[of arrow,draw=ofRed] (.32,1.13) to[bend left=28] (1.36,1.74);
\node[of open vertex,label=left:$\beta$] at (v) {};
\node[of vertex,label=above:$\alpha$] at (c) {};
\foreach \n in {c2,g,h,k} \node[of vertex] at (\n) {};
\draw[of region] (5.2,-.45) rectangle (12.0,.6);
\node at (11.65,.3) {$B$};
\coordinate (m1) at (6,.15); \coordinate (m2) at (7.6,.15); \coordinate (m3) at (9.2,.15); \coordinate (m4) at (10.8,.15);
\coordinate (n1) at (7.2,1.2); \coordinate (n2) at (8.0,1.2); \coordinate (n3) at (8.0,2.0); \coordinate (n4) at (10.8,1.2);
\draw[of edge] (m2)--(n1) (m2)--(n2)--(n3) (m4)--(n4);
\foreach \n in {m1,m2,m3,m4,n1,n2,n3,n4} \node[of vertex] at (\n) {};
\node[below] at (6,.08) {$\gamma_1$}; \node[below] at (7.6,.08) {$\gamma_2$}; \node[below] at (9.2,.08) {$\gamma_3$}; \node[below] at (10.8,.08) {$\gamma_4$};
\end{tikzpicture}
\caption{The graph $F$ in Case~1 when there is no extension at $y$ and $F$ is a forest, where $B=\{\gamma_1,\gamma_2,\gamma_3,\gamma_4\}$ and $D_\beta$ is the component of $F$ containing $\beta$. The vertices of $F$ are colors, and its dark edges are the pairs $\{\gamma,\gamma^*\}$ for which $Y-\beta+\gamma+\gamma^*$ is unused. The red arrow indicates that a Kempe change of $(\beta\,\alpha)$ replaces $\beta$ by its neighbor $\alpha$ without changing $F$. By repeating such changes, we see that no color of $B$ belongs to $D_\beta$. If the colors of $B$ also lie in different components, then $F$ has at least $|B|+1$ components and hence at most $(m+1)-(|B|+1)=m-|B|$ edges.}
\label{fig:forest}
\end{figure}

For every $\alpha\in W-\beta$, the pair $\{\beta,\alpha\}$ is an edge of $F$ if and only if $Y+\alpha$ is unused in $V$.
Thus, if there is no extension at $y$, then every $(\varphi,\beta)\in\Omega$ satisfies
\begin{equation}\label{eq:noext}
 N_F(\beta)\cap B=\emptyset .
\end{equation}
The next lemma turns this local condition into a bound on $e(F)$.
The main idea in Case~1 is the following; see Figure~\ref{fig:forest}.
If $\alpha$ is a neighbor of $\beta$ in $F$, then $\alpha\in X\setminus Y$ by~\eqref{eq:noext}, and we will see that $x$ and $y$ must be linked for $(\beta\,\alpha)$, since otherwise there would be an extension at $y$.
Thus the Kempe change of $(\beta\,\alpha)$ replaces $\beta$ by $\alpha$ without changing $F$ or $B$, and~\eqref{eq:noext} then applies to $\alpha$.
In this way, we can move $\beta$ through its component of $F$, and we see that this component contains no color of $B$.

\begin{lemma}\label{lem:row}
In Setting~\ref{set:one}, if there is no extension at $y$, then every $(\varphi,\beta)\in\Omega$ satisfies $e(F)\le m-\lceil |B|/2\rceil$.
\end{lemma}

\begin{proof}
Fix $(\varphi_0,\beta_0)\in\Omega$ and let $\mathcal{O}$ consist of all the members of $\Omega$ that can be obtained from $(\varphi_0,\beta_0)$ by successively applying transpositions of two colors in $W$ at subsets of $\{x,y\}$, where all intermediate pairs belong to $\Omega$.
Since $e(F)$ and $|B|$ are constant on $\mathcal{O}$, it suffices to prove the desired bound for one member of $\mathcal{O}$.
We choose a member for which the number $\defq{\operatorname{cc}(F)}$ of components of $F$ is as small as possible.
In most cases, we will show that $F$ is then a forest in which $\beta$ and the colors of $B$ belong to different components, so that $F$ has at least $|B|+1$ components and the bound follows.
In the remaining case, we will bound the degrees of the vertices of $F$ instead.

For a given member $(\varphi,\beta)$ and a color $\gamma\in W$, we write $D_\gamma$ for the component of $F$ containing $\gamma$.

\medskip\noindent\emph{Case 1: Some configuration satisfies $Y\not\subseteq X$.}
In this case, $\beta\notin X$ for every $(\varphi,\beta)\in\mathcal{O}$.

\begin{localclaim}\label{cl:c1}
Let $(\varphi,\beta)\in\mathcal{O}$ and $\alpha\in N_F(\beta)$.
Then $\alpha\in X\setminus Y$, and $x$ and $y$ are linked for $(\beta\,\alpha)$.
The Kempe change of $(\beta\,\alpha)$ at $x$ gives a member $(\varphi',\alpha)\in\mathcal{O}$ with $F'=F$ and $B'=B$.
Consequently, $V(D_\beta)\cap B=\emptyset$ for every member of $\mathcal{O}$.
\end{localclaim}

\begin{proof}
Since $\alpha\in W-\beta$, we have $\alpha\notin Y$, and since $\alpha\notin B$ by~\eqref{eq:noext}, we have $\alpha\in X$.
Thus $x$ is active for $(\beta\,\alpha)$.
Let $\varphi'$ be obtained by applying $(\beta\,\alpha)$ at $x$.
If $x$ and $y$ are not linked, then $Y'=Y$ and $\alpha$ is missing at both $x$ and $y$ under $\varphi'$.
Since $Y+\alpha$ contains both $\beta$ and $\alpha$, it is fixed by $(\beta\,\alpha)$ and remains unused in $V$ by Lemma~\ref{lem:orbit}\textup{(i)}.
Thus $\varphi'$ and $\alpha$ form an extension at $y$, a contradiction.

Hence $x$ and $y$ are linked.
By Lemma~\ref{lem:kempe}, no replacement occurs, and we have $X'=X-\alpha+\beta$ and $Y'=Y-\beta+\alpha$.
Thus $F'=F$, $B'=B$, $|X'\cap Y'|=|X\cap Y|$, and $\alpha\in Y'\setminus X'$.
It follows that $(\varphi',\alpha)\in\mathcal{O}$.
If $D_\beta$ contained a vertex of $B$, then we could repeat this operation along a shortest path from $\beta$ to $B$ until $\beta$ is replaced by a color with a neighbor in $B$, contradicting~\eqref{eq:noext}.
\end{proof}

\begin{localclaim}\label{cl:c2}
For every $(\varphi,\beta)\in\mathcal{O}$, the component $D_\beta$ is a tree.
If $d_F(\beta)\ge1$, then for each $\gamma\in B$, the component $D_\gamma$ is a tree and $V(D_\gamma)\cap B=\{\gamma\}$.
\end{localclaim}

\begin{proof}
Suppose to the contrary that $D_\beta$ contains a cycle $C$.
By applying Claim~\ref{cl:c1} repeatedly, we may replace $\beta$ by any vertex of $D_\beta$ while keeping $F$ and $B$ unchanged.
Thus we may assume that $\beta\in V(C)$.
Let $\alpha$ be a neighbor of $\beta$ on $C$, and let $\gamma\in B$.
Then $\alpha\in X\setminus Y$ by Claim~\ref{cl:c1}, so $x$ is active for $(\alpha\,\gamma)$ and $y$ is not.
Applying $(\alpha\,\gamma)$ at $x$, we obtain $(\varphi',\beta)\in\mathcal{O}$ with $X'=X-\alpha+\gamma$ and $B'=B-\gamma+\alpha$.
Since $\alpha\in B'$, by~\eqref{eq:noext} we have $\beta\alpha\notin E(F')$.
By Lemma~\ref{lem:kempe}, at most one replacement occurs, so $\beta\alpha$ is replaced by $\beta\gamma$ and every other edge of $C$ remains in $F'$.
Now the path $C-\beta\alpha$ joins $\beta$ to $\alpha\in B'$ in $F'$, contradicting Claim~\ref{cl:c1}.

For the second assertion, let $\beta\alpha\in E(F)$ and $\gamma\in B$.
As above, applying $(\alpha\,\gamma)$ at $x$ replaces $\beta\alpha$ by $\beta\gamma$ and leaves all other edges of $F$ unchanged.
By Claim~\ref{cl:c1}, $D_\gamma$ and $D_\beta$ are distinct components of $F$.
Hence $D_\gamma$ is a subgraph of the component of $F'$ containing $\beta$.
By the first assertion and Claim~\ref{cl:c1}, this component is a tree disjoint from $B'=B-\gamma+\alpha$.
It follows that $D_\gamma$ is a tree and $V(D_\gamma)\cap B=\{\gamma\}$.
\end{proof}

\begin{figure}[!htbp]
\centering
\begin{tikzpicture}[of diagram]
\begin{scope}
\coordinate (a) at (1.3,0); \coordinate (s) at (1.3,1.1); \coordinate (p) at (0,1.1); \coordinate (u) at (0,0);
\coordinate (g) at (3.0,0); \coordinate (h) at (2.6,1.1); \coordinate (k) at (3.4,1.1);
\draw[of edge] (a)--(s)--(p)--(u)--(a) (g)--(h) (g)--(k);
\foreach \n in {a,s,p,u,g,h,k} \node[of vertex] at (\n) {};
\node[below] at (1.3,-.08) {$\alpha$}; \node[above] at (1.3,1.18) {$\alpha^*$}; \node[below] at (3.0,-.08) {$\gamma$};
\node at (.65,.55) {$C$};
\node[of panel] at (1.7,-.85) {(a) before the change};
\end{scope}
\begin{scope}[xshift=6.6cm]
\coordinate (a) at (1.3,0); \coordinate (s) at (1.3,1.1); \coordinate (p) at (0,1.1); \coordinate (u) at (0,0);
\coordinate (g) at (3.0,0); \coordinate (h) at (2.6,1.1); \coordinate (k) at (3.4,1.1);
\draw[of edge] (s)--(p)--(u)--(a) (g)--(h) (g)--(k);
\draw[of red] (s)--(g);
\foreach \n in {a,s,p,u,g,h,k} \node[of vertex] at (\n) {};
\node[below] at (1.3,-.08) {$\alpha$}; \node[above] at (1.3,1.18) {$\alpha^*$}; \node[below] at (3.0,-.08) {$\gamma$};
\node[of panel] at (1.7,-.85) {(b) after the change};
\end{scope}
\end{tikzpicture}
\caption{The effect on $F$ of a Kempe change of $(\alpha\,\gamma)$ that makes one replacement. The edge $\alpha\alpha^*$ of the cycle $C$ is replaced by the red edge $\gamma\alpha^*$, and all other edges remain unchanged. The cycle is destroyed, and the two components are joined, so the number of components decreases.}
\label{fig:switch}
\end{figure}
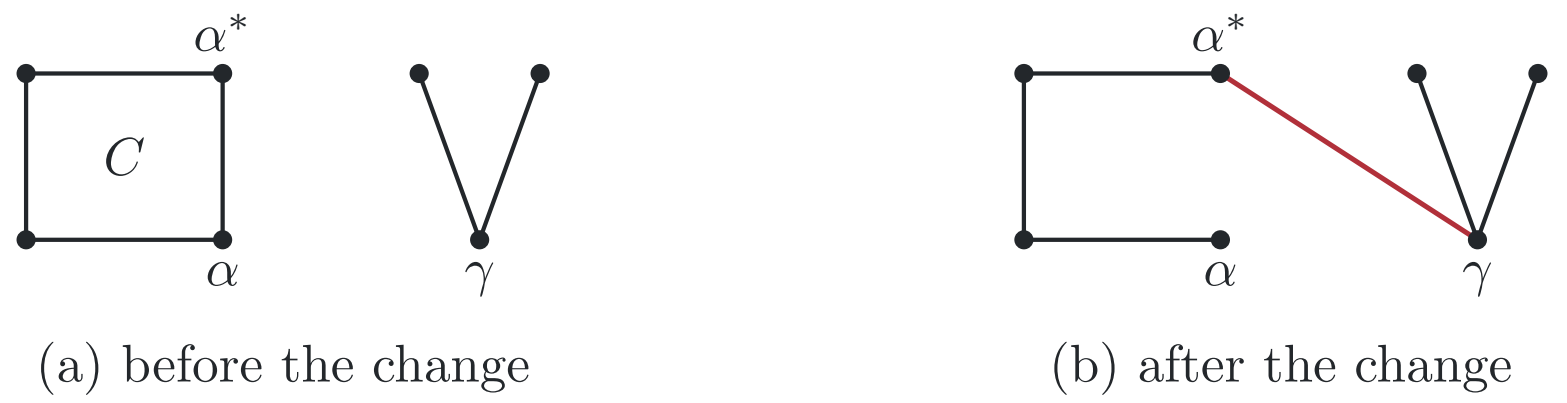

\begin{localclaim}\label{cl:c3}
If some member of $\mathcal{O}$ minimizing $\operatorname{cc}(F)$ satisfies $d_F(\beta)\ge1$, then $e(F)\le m-|B|$.
\end{localclaim}

\begin{proof}
Let $(\varphi,\beta)$ be such a member.
By Claims~\ref{cl:c1} and~\ref{cl:c2}, $D_\beta$ and the components $D_\gamma$, $\gamma\in B$, are pairwise distinct trees.
We show that $F$ is a forest.
Suppose to the contrary that a component $D$ of $F$ contains a cycle $C$.
Then $D$ contains neither $\beta$ nor a color of $B$, and hence $V(D)\subseteq X\setminus Y$.
Choose $\alpha\in V(C)$ and $\gamma\in B$, and apply $(\alpha\,\gamma)$ at $x$.
The resulting member $(\varphi',\beta)$ of $\mathcal{O}$ satisfies $\alpha\in B'$.
Since neither $\alpha$ nor $\gamma$ is adjacent to $\beta$ in $F$, all edges incident with $\beta$ remain unchanged.
Thus $d_{F'}(\beta)\ge1$, and by Claim~\ref{cl:c2} the component of $F'$ containing $\alpha$ is a tree.
Hence $C$ is not contained in $F'$.

Since at most one replacement occurs, an edge $\alpha\alpha^*$ of $C$ has been replaced by $\gamma\alpha^*$, and all other edges of $F$ are unchanged; see Figure~\ref{fig:switch}.
The graph $D-\alpha\alpha^*$ is connected and $\gamma\alpha^*$ joins it to $D_\gamma$, so $\operatorname{cc}(F')<\operatorname{cc}(F)$, contradicting the minimality of $\operatorname{cc}(F)$.
Thus $F$ is a forest with $m+1$ vertices and at least $1+|B|$ components, and hence $e(F)\le(m+1)-(1+|B|)=m-|B|$.
\end{proof}

\begin{localclaim}\label{cl:c4}
If every member of $\mathcal{O}$ minimizing $\operatorname{cc}(F)$ satisfies $d_F(\beta)=0$, then $2e(F)\le2m-|B|$.
\end{localclaim}

\begin{proof}
Let $(\varphi,\beta)\in\mathcal{O}$ minimize $\operatorname{cc}(F)$, and let $\gamma\in W-\beta$.
We show that $d_F(\gamma)\le2$ and that $d_F(\gamma)\le1$ if $\gamma\in B$.
Apply $\tau=(\beta\,\gamma)$ at $\{x,y\}$.
We have $X'=\tau X$ and $Y'=\tau Y$, so the resulting pair $(\varphi',\gamma)$ belongs to $\mathcal{O}$.
Since $\beta$ is isolated in $F$, every replacement affecting $F$ replaces an edge $\gamma\alpha^*$ by $\beta\alpha^*$.
We compare the components of $F$ and $F'$ on the vertex set $V(D_\gamma)+\beta$.
In $F$, this set consists of the two components $D_\gamma$ and $\{\beta\}$.
Each component of $D_\gamma-\gamma$ contains a neighbor of $\gamma$ in $F$, and this neighbor is adjacent to $\gamma$ or $\beta$ in $F'$.
Thus every vertex of $V(D_\gamma)+\beta$ belongs to the component of $F'$ containing $\gamma$ or to the one containing $\beta$.
Since all other components are unchanged, we have $\operatorname{cc}(F')\le\operatorname{cc}(F)$.

By the minimality of $\operatorname{cc}(F)$, equality holds, so $(\varphi',\gamma)$ also minimizes the number of components.
Hence $\gamma$ is isolated in $F'$ by our assumption, and all edges incident with $\gamma$ in $F$ have been replaced.
By Lemma~\ref{lem:kempe}, there are at most two replacements.
If $\gamma\in B$, then $x$ is not $\tau$-active, since $\beta,\gamma\notin X$, so there is at most one replacement.
Consequently, $d_F(\gamma)\le2$ for $\gamma\in W-\beta$ and $d_F(\gamma)\le1$ for $\gamma\in B$.
Since $d_F(\beta)=0$ and $W-\beta$ consists of the $|B|$ colors of $B$ and $m-|B|$ other colors, summing the degrees gives $2e(F)\le2(m-|B|)+|B|=2m-|B|$.
\end{proof}

One of Claims~\ref{cl:c3} and~\ref{cl:c4} applies, and each of them gives $e(F)\le m-|B|/2$.
Since $e(F)$ is an integer, we have $e(F)\le m-\lceil|B|/2\rceil$ in Case~1.

\medskip\noindent\emph{Case 2: Every configuration satisfies $Y\subseteq X$.}
We follow the same strategy as in Case~1, but now all colors in the set $S=B+\beta$ play the same role.
Recall that $|B|\ge2$. Thus $|S|\ge3$, and $W\setminus S=X\setminus Y$.

\begin{localclaim}\label{cl:c5}
Let $(\varphi,\beta)\in\mathcal{O}$ and $\gamma\in B$.
Then $x$ and $y$ are linked for $(\beta\,\gamma)$, and applying $(\beta\,\gamma)$ at $y$ gives $(\varphi',\gamma)\in\mathcal{O}$ with $F'=F$ and $S'=S$.
Consequently, we may replace $\beta$ by any color in $S$ while keeping $F$ and $S$ unchanged, and $S$ is an independent set of $F$.
\end{localclaim}

\begin{proof}
Since $\beta\in X\cap Y$ and $\gamma\in B$, both $x$ and $y$ are active for $(\beta\,\gamma)$.
If they were not linked, then applying $(\beta\,\gamma)$ at $y$ would give $X'=X$, $Y'=Y-\beta+\gamma$, and $B'=B-\gamma$, where $B'\ne\emptyset$ since $|B|\ge2$.
This would give a configuration with $Y'\not\subseteq X'$, contrary to the assumption of Case~2.
Thus $x$ and $y$ are linked, and by Lemma~\ref{lem:kempe} no replacement occurs.
We have $X'=X-\beta+\gamma$, $Y'=Y-\beta+\gamma$, and $S'=S$.
Thus, for each $\gamma^*\in S$, there is a member of $\mathcal{O}$ with $\gamma^*$ in place of $\beta$, the same $F$ and $S$, and $S-\gamma^*$ as the set of colors missing at both $x$ and $y$.
By~\eqref{eq:noext}, we have $N_F(\gamma^*)\cap S=\emptyset$.
\end{proof}

\begin{localclaim}\label{cl:c6}
Let $(\varphi,\beta)\in\mathcal{O}$, $\alpha\in W\setminus S$, and $\gamma\in S$.
There exists a member of $\mathcal{O}$ with $S'=S-\gamma+\alpha$ such that $F'$ is obtained from $F$ by at most one replacement of an edge $\alpha\alpha^*$ by $\gamma\alpha^*$ or vice versa.
If $\alpha$ has a neighbor $\gamma^*\in S-\gamma$, then $\gamma^*\alpha$ is replaced by $\gamma^*\gamma$.
\end{localclaim}

\begin{proof}
By Claim~\ref{cl:c5}, we may assume that $\beta\ne \gamma$, so $\gamma\in B$.
Since $\alpha\in X\setminus Y$ and $\gamma\notin X\cup Y$, the vertex $x$ is active for $(\alpha\,\gamma)$ and $y$ is not.
Applying $(\alpha\,\gamma)$ at $x$ gives $X'=X-\alpha+\gamma\supseteq Y$, $B'=B-\gamma+\alpha$, and $S'=S-\gamma+\alpha$.
By Lemmas~\ref{lem:orbit} and~\ref{lem:kempe}, at most one edge of $F$ is replaced, as described in the claim.
If $\gamma^*\alpha\in E(F)$ for some $\gamma^*\in S-\gamma$, then $\gamma^*,\alpha\in S'$.
By Claim~\ref{cl:c5}, $\gamma^*\alpha\notin E(F')$, and hence $\gamma^*\alpha$ must be replaced by $\gamma^*\gamma$.
\end{proof}

\begin{localclaim}\label{cl:c7}
For every member of $\mathcal{O}$, each component of $F$ contains at most one vertex of $S$, and each component meeting $S$ is a tree.
\end{localclaim}

\begin{proof}
Suppose to the contrary that two vertices of $S$ belong to the same component of $F$.
Over all members of $\mathcal{O}$, choose a shortest path $\alpha_0\alpha_1\cdots \alpha_k$ joining two distinct vertices of $S$.
By Claim~\ref{cl:c5}, $k\ge2$, and by our choice of the path, all its internal vertices lie outside $S$.
Since $|S|\ge3$, we may choose $\gamma\in S\setminus\{\alpha_0,\alpha_k\}$.
By Claim~\ref{cl:c6} with $\alpha=\alpha_1$, we obtain a member with $S'=S-\gamma+\alpha_1$ in which $\alpha_0\alpha_1$ is replaced by $\alpha_0\gamma$ and no other edge changes.
Thus $\alpha_1\alpha_2\cdots \alpha_k$ is a shorter path between two vertices of $S'$, a contradiction.

Suppose next that some component of $F$ contains a vertex $\gamma^*\in S$ and a cycle $C$.
We choose the member of $\mathcal{O}$, the vertex $\gamma^*$, and the cycle $C$ such that the distance from $\gamma^*$ to $C$ in $F$ is minimum.
Let $\alpha_0\alpha_1\cdots \alpha_k$ be a shortest path from $\gamma^*$ to $C$, where $\alpha_0=\gamma^*$.
If $k\ge1$, apply Claim~\ref{cl:c6} with $\alpha=\alpha_1$ and $\gamma\in S-\gamma^*$.
The edge $\gamma^*\alpha_1$ is replaced by $\gamma^*\gamma$, the cycle $C$ remains unchanged, and $\alpha_1\in S'$ is closer to $C$, a contradiction.
Hence $\gamma^*\in V(C)$.
Let $\alpha$ be a neighbor of $\gamma^*$ on $C$ and choose $\gamma\in S-\gamma^*$.
By Claim~\ref{cl:c6}, $\gamma^*\alpha$ is replaced by $\gamma^*\gamma$.
Now the path $C-\gamma^*\alpha$ joins the two vertices $\gamma^*,\alpha\in S'$ in $F'$, contradicting the first assertion.
\end{proof}

Let $(\varphi,\beta)\in\mathcal{O}$ minimize $\operatorname{cc}(F)$.
We show that $F$ is a forest.
Suppose to the contrary that some component $D$ of $F$ contains a cycle $C$.
By Claim~\ref{cl:c7}, $V(D)\cap S=\emptyset$.
Choose $\alpha\in V(C)$ and $\gamma\in S$, and apply Claim~\ref{cl:c6}.
Since $\alpha\in S'$, the component of $F'$ containing $\alpha$ is a tree by Claim~\ref{cl:c7}.
Thus an edge $\alpha\alpha^*$ of $C$ must have been replaced by $\gamma\alpha^*$.
Since $D-\alpha\alpha^*$ is connected and $\gamma\alpha^*$ joins it to the component of $\gamma$, we have $\operatorname{cc}(F')<\operatorname{cc}(F)$, a contradiction.
It follows that $F$ is a forest with $m+1$ vertices and at least $|S|$ components.
Thus $e(F)\le m+1-|S|=m-|B|\le m-\lceil|B|/2\rceil$, which proves the lemma.
\end{proof}

\subsection{Two endvertices of restricted degrees one and two}\label{subsec:merge}

In the proofs of Lemmas~\ref{lem:equal} and~\ref{lem:unequal}, we wish to extend a coloring at both endvertices of the uncolored edge $xy$.
By fixing suitable colors as in Subsection~\ref{subsec:fix}, we will reach the situation in which one of $x$ and $y$ has restricted degree one and the other has restricted degree two. By symmetry, we may assume that $x$ has restricted degree one.
We now use Lemma~\ref{lem:row} to bound the number of unused sets in the class of degree two if there is no simultaneous extension.

\begin{setting}\label{set:merge}
Consider Setting~\ref{set:ext} with a set $U$ of at least three colors in place of $Q$.
Suppose that $x$ has degree one and $y$ has degree two, so that $\varphi(x)=\emptyset$ and $|\varphi(y)|=1$ for every admissible coloring $\varphi$.
Let $V_x$ and $V_y$ be protected classes of degrees one and two, respectively.
Thus a simultaneous extension for $V_x$ and $V_y$ consists of an admissible coloring $\varphi$ and a color $\gamma$ missing at $y$ such that $\{\gamma\}$ is unused in $V_x$ and $\varphi(y)+\gamma$ is unused in $V_y$.
\end{setting}

\begin{lemma}\label{lem:merge}
In Setting~\ref{set:merge}, let $\varphi$ be an admissible coloring.
Let $\Lambda=\{\gamma\in U:\{\gamma\}\in\overline{\mathcal{R}}_{V_x}\}$, and let $H$ be the graph with vertex set $U$ and edge set $\overline{\mathcal{R}}_{V_y}$.
If $|\Lambda|\ge2$ and there is no simultaneous extension, then $e(H)\le|U|-2$.
\end{lemma}

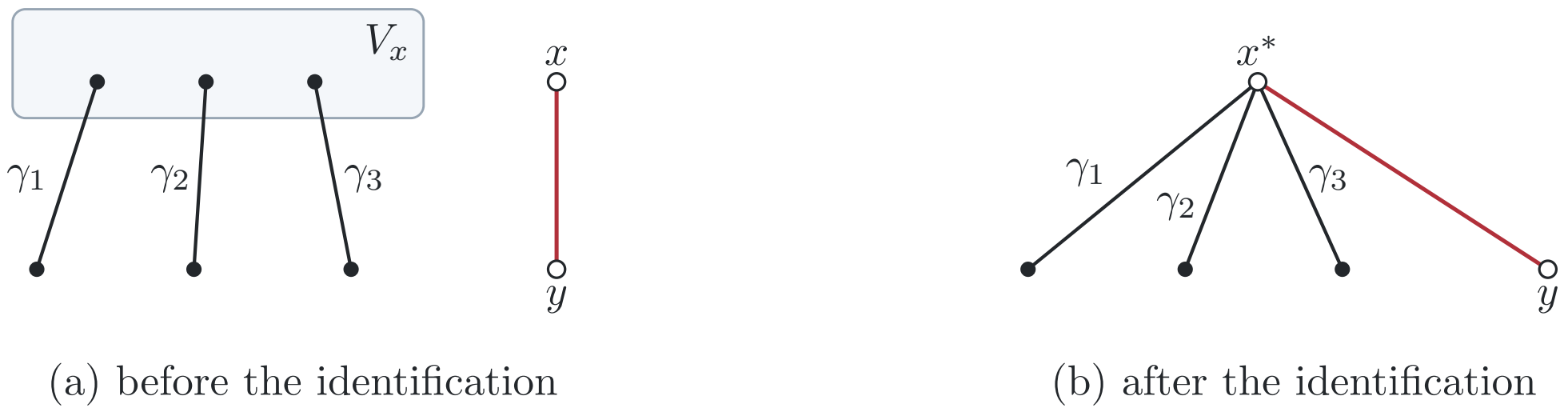
\begin{figure}[!htbp]
\centering
\begin{tikzpicture}[of diagram]
\begin{scope}
\draw[of region] (-.5,1.45) rectangle (2.9,2.35); \node at (2.6,2.08) {$V_x$};
\foreach \t/\u in {0/-.3,1/1.0,2/2.3} {\coordinate (k\t) at (.2+.9*\t,1.75); \coordinate (g\t) at (\u,.2);}
\coordinate (x) at (4.0,1.75); \coordinate (y) at (4.0,.2);
\foreach \t in {0,1,2} \draw[of edge] (k\t)--(g\t);
\draw[of red] (x)--(y);
\foreach \t in {0,1,2} {\node[of vertex] at (k\t) {}; \node[of vertex] at (g\t) {};}
\node[left] at (-.14,.95) {$\gamma_1$}; \node[left] at (1.05,.95) {$\gamma_2$}; \node[right] at (2.17,.95) {$\gamma_3$};
\node[of open vertex,label=above:$x$] at (x) {}; \node[of open vertex,label=below:$y$] at (y) {};
\node[of panel] at (1.9,-.75) {(a) before the identification};
\end{scope}
\begin{scope}[xshift=8.2cm]
\coordinate (s) at (1.6,1.75); \coordinate (y) at (4.0,.2);
\foreach \t/\u in {0/-.3,1/1.0,2/2.3} \coordinate (g\t) at (\u,.2);
\foreach \t in {0,1,2} \draw[of edge] (s)--(g\t);
\draw[of red] (s)--(y);
\foreach \t in {0,1,2} \node[of vertex] at (g\t) {};
\node[left] at (.42,1.0) {$\gamma_1$}; \node[left] at (1.17,.72) {$\gamma_2$}; \node[right] at (1.95,.95) {$\gamma_3$};
\node[of open vertex,label=above:$x^*$] at (s) {}; \node[of open vertex,label=below:$y$] at (y) {};
\node[of panel] at (1.9,-.75) {(b) after the identification};
\end{scope}
\end{tikzpicture}
\caption{The identification in the proof of Lemma~\ref{lem:merge} for $|V_x|=3$. The three vertices of $V_x$ are identified into the vertex $x^*$, and the uncolored edge $xy$ (solid red) is replaced by an uncolored edge $x^*y$. The other edge at $y$ is omitted, and so is the vertex $x$ in~(b), which is then isolated. The vertices of $V_x$ have degree one and distinct color-sets $\{\gamma_1\}$, $\{\gamma_2\}$, and $\{\gamma_3\}$, so the colored edges at $x^*$ have distinct colors. The set $\{\gamma\}$ is unused in $V_x$ if and only if $\gamma$ is missing at $x^*$.}
\label{fig:identify}
\end{figure}

\begin{proof}
As in the proof of Theorem~\ref{thm:root}, we identify the vertices of $V_x$ into a single vertex $x^*$; see Figure~\ref{fig:identify}. The colors that give unused sets in $V_x$ are then precisely the colors missing at $x^*$, so that we can apply Lemma~\ref{lem:row}.

Neither $|\Lambda|=|U|-|V_x|$ nor $e(H)=\binom{|U|}2-|V_y|$ depends on the coloring.
Hence it suffices to prove the bound on $e(H)$ for one admissible coloring.
Delete $xy$, identify all vertices of $V_x$ into the free vertex $x^*$, remove $V_x$ from the family of protected classes, and add an uncolored edge $x^*y$.
If $V_x=\emptyset$, then we add a new vertex $x^*$ instead of identifying vertices.
The identification creates no loops, since two adjacent vertices in $V_x$ would have the same color-set.
The colored edges at $x^*$ have pairwise distinct colors if and only if the vertices in $V_x$ have pairwise distinct color-sets before the identification.
Thus the admissible colorings before and after the identification correspond to each other.
Denoting the coloring after the identification also by $\varphi$, we have $\varphi(x^*)=U\setminus \Lambda$ and $|\varphi(x^*)|=|U|-|\Lambda|\le|U|-2$.

We are now in Setting~\ref{set:one} with $U$, $x^*y$, and $V_y$ in place of $Q$, $xy$, and $V$, where $j=2\le|U|-1$.
Since $|\Lambda|\ge2$ and $|\varphi(y)|=1$, we have $U\setminus(\varphi(x^*)\cup\varphi(y))=\Lambda\setminus\varphi(y)\ne\emptyset$, and hence a configuration exists.
If there were an extension at $y$ with a color $\gamma$, then $\gamma$ would be missing at $x^*$, that is, $\{\gamma\}$ would be unused in $V_x$.
After reversing the identification and restoring $xy$ in place of $x^*y$, we would obtain a simultaneous extension, a contradiction.

Since $j=2$, we have $Y-\beta=\emptyset$, $W=U$, $m=|U|-1$, and $F=H$ for every member of $\Omega$.
Every configuration satisfies $|B|\ge1$, so Lemma~\ref{lem:row} gives $e(H)\le m-\lceil|B|/2\rceil\le m-1=|U|-2$.
\end{proof}

\subsection{Averaging over sets with a common subset}\label{subsec:avg}

In this subsection, we study the average proportion of unused or represented sets for a random configuration.
We compare the proportion among the sets that contain certain colors depending on the configuration, for example all colors of $Y$, with the proportion among all sets of the same size.
Throughout the paper, all random choices are uniform.
We write $\mathbb{P}$ and $\mathbb{E}$ for probability and expectation.
Let $U$ be a finite set of colors.
In the applications of this subsection, $U$ is $Q$ or $Q\setminus(Y\setminus X)$, where the set $Y\setminus X$ is fixed in the latter case.
Let $\Omega$ be a family of colorings, possibly together with additional data, such as a chosen color of $Y$.
For $\omega\in\Omega$ and a permutation $\sigma$ of $U$, let $\defq{\sigma\omega}$ be obtained from $\omega$ by replacing each color $\gamma\in U$ by $\sigma(\gamma)$, both in the coloring and in the additional data. The colors outside $U$ remain unchanged, and for a set $S$ of colors, let $\defq{\sigma S}$ be obtained from $S$ in the same way.
We say that $\Omega$ is \defn{invariant under renaming the colors in $U$} if $\sigma\omega\in\Omega$ for every $\omega\in\Omega$ and every permutation $\sigma$ of $U$.
Renaming the colors preserves admissibility and maps $\overline{\mathcal{R}}_V$ onto $\{\sigma S:S\in\overline{\mathcal{R}}_V\}$ for each class $V$.

Let $S$ be a $k$-subset of $U$ and let $t\ge k$.
The next lemma compares the mean of a function over all $t$-subsets of $U$ containing $S$ with its mean over all $t$-subsets of $U$.

In the applications, both the set $S=S(\omega)$ and the function $f_\omega$ depend on a random configuration $\omega$.
For example, we may have $S(\omega)=Y$.
In most applications, $f_\omega(T)$ is $1$ if $T$ belongs to a certain family of unused sets of $\omega$ and $0$ otherwise.
Then the first mean is the average proportion of unused sets among the $t$-sets containing $S(\omega)$, which we want to bound from below, and the second mean is known from the size of the class.
The lemma states that the two means are close to each other if replacing one element of $S(\omega)$ by another color changes only a few values of $f_\omega$.

In the applications, condition (A1) of the lemma holds because we may rename the colors, the bijection in (A2) is given by a Kempe change, or a variant of it, that replaces one color of $S(\omega)$ by another, and the number $\eta$ in (A3) is an upper bound on the expected number of replacements made by this change; see Remark~\ref{rem:avg}.

The following simple case shows how we use the lemma.
Suppose that $y$ has degree two, let $\Omega$ consist of all admissible colorings, and let $V$ be a protected class of degree two.
The unused sets in $V$ are pairs of colors, so they are the edges of a graph with vertex set $Q$.
If $Y=\{\beta\}$, then the unused sets containing $Y$ are the edges of this graph at $\beta$.
A Kempe change at $y$ that replaces $\beta$ by another color replaces at most one edge.
In this case, we apply the lemma with $U=Q$, $S(\omega)=Y$, $k=1$, $t=2$, and $\eta=1$, where $f_\omega(T)$ is $1$ if $T$ is unused in $V$ and $0$ otherwise.
The lemma states that the mean of the degree of $\beta$ over all colorings in $\Omega$ differs from the average degree of the graph by less than one.

\begin{lemma}\label{lem:avg}
Let $U$ be a finite set, let $1\le k\le t<|U|$, and let $\Omega$ be a finite nonempty set.
For each $\omega\in\Omega$, let $S(\omega)\in[U]^k$ and let $f_\omega:[U]^t\to\mathbb R$.
For $S_0\in[U]^k$, let $\Omega_{S_0}=\{\omega\in\Omega:S(\omega)=S_0\}$.
Suppose that the following conditions hold for a real number $\eta$.
\begin{enumerate}[label=\textup{(A\arabic*)}]
\item For every $S_0\in[U]^k$ with $\Omega_{S_0}\ne\emptyset$ and every $T\in[U]^t$, the mean of $f_\omega(T)$ over $\omega\in\Omega_{S_0}$ depends only on $h=|S_0\setminus T|$.
We denote this mean by $p_h$. In particular, $p_0$ is the mean of $f_\omega(T)$ over all pairs $(\omega,T)$ with $S(\omega)\subseteq T$.
\item For every $S_0\in[U]^k$, $\alpha\in S_0$, and $\beta\in U\setminus S_0$, there is a bijection $\omega\mapsto\omega^{\alpha,\beta}$ from $\Omega_{S_0}$ onto $\Omega_{S_0-\alpha+\beta}$.
\item If we choose $\omega\in\Omega$ at random and then choose $\alpha\in S(\omega)$ and $\beta\in U\setminus S(\omega)$ independently at random, then
\[
 \mathbb{E}\sum_{\substack{T\in[U]^t\\ \alpha\in T,\ \beta\notin T}}
 \bigl|f_{\omega^{\alpha,\beta}}(T)-f_\omega(T)\bigr|\le\eta .
\]
\end{enumerate}
Let $\bar p$ be the mean of $f_\omega(T)$ over all $(\omega,T)\in\Omega\times[U]^t$. Then
\begin{equation}\label{eq:av}
 |p_0-\bar p|\le\frac{\eta}{\binom{|U|-k-1}{t-k}}\left(1-\frac{\binom{|U|-k}{t-k}}{\binom{|U|}t}\right).
\end{equation}
\end{lemma}

To see the size of this error, note that there are $\binom{|U|-k}{t-k}$ sets $T\in[U]^t$ containing $S(\omega)$.
Multiplying~\eqref{eq:av} by this number, we see that the mean of $\sum_{T\supseteq S(\omega)}f_\omega(T)$ over $\omega\in\Omega$ differs from $\binom{|U|-k}{t-k}\bar p$ by at most $\eta(|U|-k)/(|U|-t)$.
In the simple case above, multiplying~\eqref{eq:av} by $q-1$ gives the bound $(q-1)/q$.
In all applications, we have $\eta\le4$.

\begin{proof}
We first bound a weighted sum of the differences $|p_h-p_{h-1}|$ by $\eta$ and then express $\bar p-p_0$ in terms of these differences.

Since any two $k$-subsets of $U$ can be obtained from each other by successively exchanging one element for another, (A2) implies that the sets $\Omega_{S_0}$ are all nonempty and have the same cardinality.
Thus $p_h$ is defined for $0\le h\le r$, where $r=\min\{k,|U|-t\}$.
For a fixed $S_0\in[U]^k$, let $\mu_h$ be the probability that a random $T\in[U]^t$ satisfies $|S_0\setminus T|=h$. Then
\[
 \mu_h=\frac{\binom kh\binom{|U|-k}{t-k+h}}{\binom{|U|}t}\qquad\text{and}\qquad \bar p=\sum_{h=0}^{r}\mu_hp_h .
\]

Let $\alpha\in S_0$ and $\beta\in U\setminus S_0$.
For every $T\in[U]^t$ with $\alpha\in T$ and $\beta\notin T$, we have $|(S_0-\alpha+\beta)\setminus T|=|S_0\setminus T|+1$.
The number of such sets $T$ with $|S_0\setminus T|=h-1$ is
\[
 c_h=\binom{k-1}{h-1}\binom{|U|-k-1}{t-k+h-1}\qquad(1\le h\le r),
\]
since each such $T$ avoids $h-1$ of the $k-1$ elements of $S_0-\alpha$ and contains $t-k+h-1$ of the $|U|-k-1$ elements of $U\setminus(S_0+\beta)$.
If $\omega$ is a random element of $\Omega_{S_0}$, then $\omega^{\alpha,\beta}$ is a random element of $\Omega_{S_0-\alpha+\beta}$ by (A2).
It follows from (A1) and the triangle inequality that
\[
 \mathbb{E}\sum_{\substack{T\in[U]^t\\ \alpha\in T,\ \beta\notin T}}
 \bigl|f_{\omega^{\alpha,\beta}}(T)-f_\omega(T)\bigr|
 \ge \sum_{h=1}^{r}c_h|p_h-p_{h-1}| .
\]
Since the right side does not depend on $S_0$, $\alpha$, or $\beta$, we may average over their choices, and (A3) gives
\begin{equation}\label{eq:avweights}
 \sum_{h=1}^{r}c_h|p_h-p_{h-1}|\le\eta .
\end{equation}

In $\bar p-p_0$, the difference $p_h-p_{h-1}$ has the coefficient $\sum_{i=h}^{r}\mu_i$, as we will see below.
We therefore compare this sum with $c_h$ and show that
\begin{equation}\label{eq:avtail}
 \frac1{c_h}\sum_{i=h}^{r} \mu_i\le\frac{1-\mu_0}{c_1}\qquad\text{for }1\le h\le r.
\end{equation}
By the definitions of $\mu_h$ and $c_h$, we have
\[
 \frac{\mu_h}{c_h}=\frac{k(|U|-k)}{\binom{|U|}t\,h(t-k+h)}
 \quad\text{and}\quad
 \frac{\mu_{h+1}}{\mu_h}=\frac{(k-h)(|U|-t-h)}{(h+1)(t-k+h+1)}
 \quad(h<r).
\]
Both ratios are nonincreasing in $h$.
Thus
\[
 \frac1{\mu_h}\sum_{i=h}^{r}\mu_i
 =1+\sum_{i=h+1}^{r}\ \prod_{j=h}^{i-1}\frac{\mu_{j+1}}{\mu_j}
\]
is also nonincreasing in $h$, because each product is nonincreasing in $h$ for a fixed value of $i-h$ and the number of terms decreases.
Multiplying by $\mu_h/c_h$, we see that the left side of~\eqref{eq:avtail} is nonincreasing in $h$.
For $h=1$, it is equal to $(1-\mu_0)/c_1$, which proves~\eqref{eq:avtail}.

Since $p_i-p_0=\sum_{h=1}^i(p_h-p_{h-1})$, it follows from~\eqref{eq:avtail} and~\eqref{eq:avweights} that
\[
 |\bar p-p_0|
 =\left|\sum_{h=1}^{r}(p_h-p_{h-1})\sum_{i=h}^{r}\mu_i\right|
 \le\frac{1-\mu_0}{c_1}\sum_{h=1}^{r}c_h|p_h-p_{h-1}|
 \le\frac{\eta(1-\mu_0)}{c_1}.
\]
Since $c_1=\binom{|U|-k-1}{t-k}$ and $\mu_0=\binom{|U|-k}{t-k}/\binom{|U|}t$, this proves~\eqref{eq:av}.
\end{proof}

The following remark describes how we verify the conditions of Lemma~\ref{lem:avg} in all applications.

\begin{numremark}\label{rem:avg}
In our applications of Lemma~\ref{lem:avg}, $\Omega$ is a family of admissible colorings, possibly together with additional data, that is invariant under renaming the colors in $U$.
The set $S(\omega)$ is determined by $\omega$ and satisfies $S(\sigma\omega)=\sigma S(\omega)$ for every permutation $\sigma$ of $U$.
In each application, we specify a family of unused or represented sets of $\omega$.
We let $f_\omega(T)=1$ if $T$, or in one case the complement of $T$, belongs to this family, and $f_\omega(T)=0$ otherwise.
This family is renamed together with the colors, so $f_{\sigma\omega}(\sigma T)=f_\omega(T)$.
If $|S_0\setminus T|=|S_1\setminus T_1|$, where $|S_0|=|S_1|=k$ and $|T|=|T_1|=t$, then some permutation $\sigma$ of $U$ satisfies $\sigma S_0=S_1$ and $\sigma T=T_1$.
Since $\omega\mapsto\sigma\omega$ is a bijection from $\Omega_{S_0}$ onto $\Omega_{S_1}$, the means of $f_\omega(T)$ over $\Omega_{S_0}$ and of $f_\omega(T_1)$ over $\Omega_{S_1}$ are equal.
Thus (A1) holds.

For (A2), we apply the transposition $\tau=(\alpha\,\beta)$ at a set of free vertices specified in each application.
In each application, this operation takes $\Omega_{S_0}$ into $\Omega_{S_0-\alpha+\beta}$ and vice versa, and the reverse change is made at the same free vertices. By Lemma~\ref{lem:kempe}, the operation is then an involution and gives the required bijection.
In the proof of Lemma~\ref{lem:unequal}, we use a variant of this operation instead, which is introduced in Definition~\ref{def:mark} and has the same property by Lemma~\ref{lem:mark}.

For (A3), note that each replacement replaces a set $T_0$ of the family by $\tau T_0$, where $\tau T_0\ne T_0$.
Exactly one of $T_0$ and $\tau T_0$ contains $\alpha$ and avoids $\beta$, and the same holds for their complements.
Thus each replacement changes $f_\omega(T)$ for at most one set $T\in[U]^t$ with $\alpha\in T$ and $\beta\notin T$, and this value changes by one.
We may therefore take for $\eta$ any upper bound on the expected number of replacements in the family under consideration.
\end{numremark}

\subsection{Random sequences of transpositions}\label{subsec:move}

We next estimate the probability that both sets of a random pair are unused.
The two sets may be considered in different classes. We therefore regard a set $S$ in a class $V$ as the pair $(V,S)$, and we say that $(V,S)$ is unused in a coloring $\omega$ if $S\in\overline{\mathcal{R}}_V(\omega)$.
If only one class $V$ is considered, we write $S$ instead of $(V,S)$.

The following situation is typical.
Suppose that, in every configuration, we have $X\cap Y=\emptyset$ and, for each $\gamma\in B$, at least one of $X+\gamma$ and $Y+\gamma$ is represented.
For a given configuration, let $A=X+Y$.
We will see that $x$ and $y$ are linked for every transposition of a color in $X$ and a color in $Y$, because $X$ and $Y$ are disjoint in every configuration.
We can therefore distribute the colors of $A$ between $x$ and $y$ as we like, without changing the unused sets.
Hence at least one of $S+\gamma$ and $(A\setminus S)+\gamma$ is represented for every $\gamma\in B$ and every $S\subseteq A$ with $|S|=|X|$.
Thus $A$ determines a family of pairs of sets, none of which consists of two unused sets.
For example, let $X=\{1,2\}$, $Y=\{3\}$, and $4\in B$. Then $A=\{1,2,3\}$, and the pairs with $\gamma=4$ consist of $\{1,2,4\}$ and $\{3,4\}$, of $\{1,3,4\}$ and $\{2,4\}$, and of $\{2,3,4\}$ and $\{1,4\}$.
Now suppose that we change the coloring step by step until $X+Y$ is a random set of the same size chosen independently of $A$.
If the initial coloring is random, then the resulting coloring is independent of $A$.
However, only a few of the pairs determined by $A$ can now consist of two unused sets, since each step makes at most one set unused.

\begin{lemma}\label{lem:move}
Let $U$ be a finite set of colors, let $1\le p<|U|$, and let $\Omega$ be a finite nonempty family of admissible colorings.
For each $\omega\in\Omega$, let $A(\omega)\in[U]^p$.
For $A_0\in[U]^p$, let $\Omega_{A_0}=\{\omega\in\Omega:A(\omega)=A_0\}$, and let $\mathcal{D}(A_0)$ be a nonempty family of unordered pairs of sets, where each set is considered in a protected class.
Suppose that the following conditions hold.
\begin{enumerate}[label=\textup{(D\arabic*)}]
\item The number $|\mathcal{D}(A_0)|$ is the same for all $A_0\in[U]^p$, and each set belongs to at most one pair in $\mathcal{D}(A_0)$.
\item For every $\omega\in\Omega$, no pair in $\mathcal{D}(A(\omega))$ consists of two unused sets of $\omega$.
\item For every $A_0\in[U]^p$, $\alpha\in A_0$, and $\beta\in U\setminus A_0$, there is a bijection from $\Omega_{A_0}$ onto $\Omega_{A_0-\alpha+\beta}$ such that, for every $\omega\in\Omega_{A_0}$, at most one set is unused in the image of $\omega$ but not in $\omega$.
\end{enumerate}
Choose $\omega\in\Omega$ and $A_0\in[U]^p$ independently at random and, given $A_0$, choose a pair in $\mathcal{D}(A_0)$ at random, independently of $\omega$.
Then the probability that both sets of this pair are unused in $\omega$ is at most
\[
 \frac{p(|U|-p)}{|U|\,|\mathcal{D}(A_0)|}.
\]
\end{lemma}

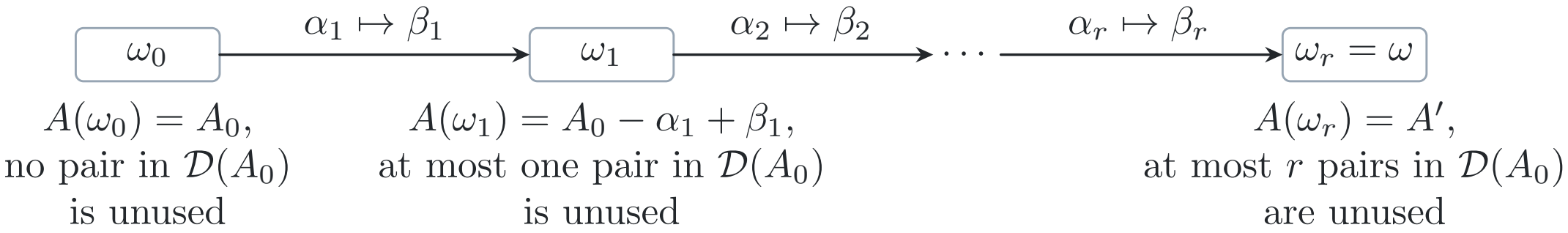
\begin{figure}[!htbp]
\centering
\begin{tikzpicture}[of diagram]
\node[of set,minimum width=1.3cm] (a) at (0,0) {$\omega_0$}; \node[of set,minimum width=1.3cm] (b) at (4.1,0) {$\omega_1$}; \node (d) at (7.4,0) {$\cdots$}; \node[of set,minimum width=1.3cm] (e) at (10.9,0) {$\omega_r=\omega$};
\draw[of arrow] (a)--(b); \draw[of arrow] (b)--(d); \draw[of arrow] (d)--(e);
\node[above] at (2.05,.05) {$\alpha_1\mapsto \beta_1$}; \node[above] at (5.9,.05) {$\alpha_2\mapsto \beta_2$}; \node[above] at (8.95,.05) {$\alpha_r\mapsto \beta_r$};
\node[below,align=center] at (0,-.35) {$A(\omega_0)=A_0$,\\ no pair in $\mathcal{D}(A_0)$\\ is unused};
\node[below,align=center] at (4.1,-.35) {$A(\omega_1)=A_0-\alpha_1+\beta_1$,\\ at most one pair in $\mathcal{D}(A_0)$\\ is unused};
\node[below,align=center] at (10.9,-.35) {$A(\omega_r)=A'$,\\ at most $r$ pairs in $\mathcal{D}(A_0)$\\ are unused};
\end{tikzpicture}
\caption{The proof of Lemma~\ref{lem:move}. We choose $\omega_0\in\Omega$ and $A'\in[U]^p$ independently at random, and let $A_0=A(\omega_0)$ and $r=|A_0\setminus A'|$. In the $i$th step, a bijection from (D3) takes $\omega_{i-1}$ to $\omega_i$ and replaces the element $\alpha_i$ of $A_0\setminus A'$ by the element $\beta_i$ of $A'\setminus A_0$. Below each coloring, a pair is called unused if both of its sets are unused in this coloring. The family $\mathcal{D}(A_0)$ remains fixed, and each step creates at most one unused set.}
\label{fig:coupling}
\end{figure}

\begin{proof}
We construct random $\omega$ and $A_0$ with the required distribution such that $\omega$ is obtained from a coloring in $\Omega_{A_0}$ by a sequence of bijections as in (D3); see Figure~\ref{fig:coupling}.

Choose $\omega_0\in\Omega$ and $A'\in[U]^p$ independently at random.
Let $A_0=A(\omega_0)$ and write $A_0\setminus A'=\{\alpha_1,\ldots,\alpha_r\}$ and $A'\setminus A_0=\{\beta_1,\ldots,\beta_r\}$, where the elements of both sets are listed according to a fixed linear order of $U$.
For $1\le i\le r$, let $\omega_i$ be the image of $\omega_{i-1}$ under the bijection in (D3) for the set $A(\omega_{i-1})$ and the colors $\alpha_i$ and $\beta_i$.
Here $\omega_i$ is well defined, since $\alpha_i\in A(\omega_{i-1})$ and $\beta_i\notin A(\omega_{i-1})$.
Let $\omega=\omega_r$. Then $A(\omega)=A'$.

Since any two $p$-subsets of $U$ can be obtained from each other by successively exchanging one element for another, (D3) implies that the families $\Omega_T$ with $T\in[U]^p$ all have the same cardinality.
Hence $A_0$ is a random element of $[U]^p$.
For fixed $A_0$ and $A'$, the above construction maps $\Omega_{A_0}$ bijectively onto $\Omega_{A'}$, so $\omega$ is a random element of $\Omega_{A'}$.
Since $A'$ is random and independent of $A_0$, it follows that $\omega$ is a random element of $\Omega$ and independent of $A_0$.
Thus $\omega$ and $A_0$ have the distribution required in the lemma.

Consider a pair in $\mathcal{D}(A_0)$ both of whose sets are unused in $\omega$.
By (D2), at least one of the two sets is represented in $\omega_0$, so it becomes unused in one of the $r$ steps.
Each step makes at most one set unused by (D3), and this set belongs to at most one pair in $\mathcal{D}(A_0)$ by (D1).
Hence there are at most $r$ such pairs.
Each element of $A_0$ belongs to $A_0\setminus A'$ with probability $(|U|-p)/|U|$, and hence $\mathbb{E}r=p(|U|-p)/|U|$.
Thus, if we choose a pair in $\mathcal{D}(A_0)$ at random, independently of the colorings, then both of its sets are unused in $\omega$ with probability at most $\mathbb{E}r/|\mathcal{D}(A_0)|$, which proves the lemma.
\end{proof}

\subsection{Pairs of sets meeting in one element}\label{subsec:spec}

The next lemma complements Lemma~\ref{lem:move}: it gives a lower bound on a probability of the kind that Lemma~\ref{lem:move} bounds from above.
If $X\cap Y=\emptyset$ and $\gamma\in B$, then $\gamma$ is the only common color of $X+\gamma$ and $Y+\gamma$.
We therefore consider a random pair of sets of prescribed sizes $d$ and $\ell$ that meet in one element, and we bound from below the probability that the two sets belong to given families $\mathcal{A}_1$ and $\mathcal{A}_2$.
In the applications, $\mathcal{A}_1$ and $\mathcal{A}_2$ are obtained from the families of unused sets containing $X\cap Y$ by deleting the colors of $X\cap Y$ from each set.
Let $m=|Q\setminus(X\cap Y)|$.
In each application, we will know that the proportions of $\mathcal{A}_1$ and $\mathcal{A}_2$ among all $d$-subsets and all $\ell$-subsets of $Q\setminus(X\cap Y)$ are at least $d/m$ and $\ell/m$, respectively, as the lemma requires.
The parameter $b$ in the lemma is the number of colors missing at both $x$ and $y$.
In most cases, we only need the simple bound in part (iii) of the lemma. Parts (i) and (ii) are used to prove it, and they are applied directly only in one small case at the end of Section~\ref{sec:equal}.

For integers $k$ and $j$ with $j\ge0$, let $\defq{(k)_j}=\prod_{i=0}^{j-1}(k-i)$, where $(k)_0=1$.

\begin{lemma}\label{lem:spec}
Let $d\ge \ell\ge2$, $b\ge2$, and $m=d+\ell+b-2$.
Let $U$ be a set of $m$ elements, and let $\mathcal{A}_1\subseteq[U]^d$ and $\mathcal{A}_2\subseteq[U]^\ell$ satisfy $|\mathcal{A}_1|\ge\frac dm\binom md$ and $|\mathcal{A}_2|\ge\frac \ell m\binom m\ell$.
Choose an ordered pair $(T_1,T_2)\in[U]^d\times[U]^\ell$ with $|T_1\cap T_2|=1$ at random, and let $\xi=\mathbb{P}(T_1\in\mathcal{A}_1\text{ and }T_2\in\mathcal{A}_2)$.
For $1\le j\le \ell$, let
\[
 c_j=|d\ell-j(m+1-j)|
 \sqrt{\frac{(d-1)_{j-1}(\ell-1)_{j-1}}{(m-\ell-1)_{j-1}(m-d-1)_{j-1}}}.
\]
Then the following statements hold.
\begin{enumerate}[label=\textup{(\roman*)}]
\item We have $m^2\xi\ge d\ell-\max_{1\le j\le \ell}c_j$.
\item We have $c_1=|d\ell-m|$. If $2\le j\le \ell$ and $d\ell\ge j(m+1-j)$, then $c_j\le d\ell-m$. If $2\le j\le \ell$ and $d\ell<j(m+1-j)$, then
\[
 c_j\le\frac{j(b-1)r}{r+(j-1)(b-2)}\le\max\Bigl\{j,\frac{jr}{j-1}\Bigr\},\qquad\text{where }r=\sqrt{(d-1)(\ell-1)}.
\]
\item We have $m^2\xi\ge\min\{m,\ 2d\ell-m,\ d\ell-(d+\ell-2)\}$.
\end{enumerate}
\end{lemma}

If $T_1$ and $T_2$ were chosen independently, then the probability that $T_1\in\mathcal{A}_1$ and $T_2\in\mathcal{A}_2$ would be at least $d\ell/m^2$.
Part~(i) states that the condition $|T_1\cap T_2|=1$ lowers this bound by at most $\max_jc_j/m^2$.
Only the statement of the lemma is used later, so its proof, which uses linear algebra, may be skipped at first reading.

\begin{proof}
We first prove (i).
We write $\xi$ as an inner product that involves a linear operator, and we bound the norm of this operator on the functions of mean zero.
The means of the indicator functions of $\mathcal{A}_1$ and $\mathcal{A}_2$ give the main term $d\ell/m^2$, and their parts of mean zero give the error term.
For $k\in\{d,\ell\}$, let $\mathcal{L}_k$ be the space of real-valued functions on $[U]^k$, with inner product $\langle f,g\rangle=\mathbb{E}[f(T)g(T)]$ for a random $T\in[U]^k$.
Define $\Phi:\mathcal{L}_\ell\to \mathcal{L}_d$ by $(\Phi g)(T_1)=\mathbb{E}[g(T_2)\mid T_1]$.
Its adjoint $\Phi^*:\mathcal{L}_d\to \mathcal{L}_\ell$ is given by $(\Phi^*f)(T_2)=\mathbb{E}[f(T_1)\mid T_2]$.
Both operators preserve constants and means, and
$\xi=\langle\mathbf{1}_{\mathcal{A}_1},\Phi\mathbf{1}_{\mathcal{A}_2}\rangle$.

To bound the norm of $\Phi$, we use the following subspaces.
For $0\le j\le k$, let $\mathcal{L}_k^{(j)}$ be the subspace of $\mathcal{L}_k$ spanned by the functions $f_S(T)=\mathbf{1}[S\subseteq T]$ with $|S|=j$, where we use the same notation for $k=d$ and $k=\ell$.
Since $\sum_{\gamma\notin S'}f_{S'+\gamma}=(k-j+1)f_{S'}$ for $|S'|=j-1$, we have
$\mathcal{L}_k^{(0)}\subseteq \mathcal{L}_k^{(1)}\subseteq\cdots\subseteq \mathcal{L}_k^{(k)}=\mathcal{L}_k$.

Let $1\le j\le \ell$, $S\in[U]^j$, and $i=|S\cap T_1|$.
Given $T_1$, the set $T_2$ consists of one element of $T_1$ and $\ell-1$ elements of $U\setminus T_1$.
Consequently,
\[
 (\Phi f_S)(T_1)=\mathbb{P}(S\subseteq T_2\mid T_1)
 =\begin{cases}
 (\ell-1)_j/(m-d)_j&\text{if }i=0,\\
 (\ell-1)_{j-1}/[d(m-d)_{j-1}]&\text{if }i=1,\\
 0&\text{if }i\ge2.
 \end{cases}
\]
We expand this function of $i$ in the basis $\binom i0,\binom i1,\ldots,\binom ij$.
Since
$\binom{|S\cap T_1|}h=\sum_{S'\in[S]^h}f_{S'}(T_1)$, we obtain
$\Phi f_S\in\lambda_jf_S+\mathcal{L}_d^{(j-1)}$, where $\lambda_j$ is the coefficient of $\binom ij$.
This coefficient is the $j$th forward difference at $0$, and only the values at $i=0$ and $i=1$ contribute. Hence
\[
 \lambda_j=(-1)^j\left(\frac{(\ell-1)_j}{(m-d)_j}-\frac{j(\ell-1)_{j-1}}{d(m-d)_{j-1}}\right)
 =(-1)^j\frac{(\ell-1)_{j-1}\,[d\ell-j(m+1-j)]}{d\,(m-d)_j}.
\]
Interchanging $d$ and $\ell$ gives the corresponding coefficient $\mu_j$ for $\Phi^*$.
Thus $\Phi^*\Phi$ maps $\mathcal{L}_\ell^{(j)}$ into itself and acts on the quotient $\mathcal{L}_\ell^{(j)}/\mathcal{L}_\ell^{(j-1)}$ as multiplication by $\lambda_j\mu_j$, which is nonnegative, since $(-1)^j\lambda_j$ and $(-1)^j\mu_j$ both have the sign of $d\ell-j(m+1-j)$.
Since $\Phi^*\Phi$ is self-adjoint and maps $\mathcal{L}_\ell^{(j-1)}$ into itself, it also maps the orthogonal complement $\mathcal{W}_j$ of $\mathcal{L}_\ell^{(j-1)}$ in $\mathcal{L}_\ell^{(j)}$ into itself.
For $g\in \mathcal{W}_j$, we therefore have $\Phi^*\Phi g-\lambda_j\mu_j g\in \mathcal{L}_\ell^{(j-1)}\cap \mathcal{W}_j=\{0\}$.
Since the subspaces $\mathcal{W}_1,\ldots,\mathcal{W}_\ell$ are pairwise orthogonal and their sum is the subspace of functions of mean zero, for every such function $g$ we have
\[
 \|\Phi g\|\le\max_{1\le j\le \ell}\sqrt{\lambda_j\mu_j}\,\|g\|.
\]

By the assumptions on $|\mathcal{A}_1|$ and $|\mathcal{A}_2|$, we may multiply $\mathbf{1}_{\mathcal{A}_1}$ and $\mathbf{1}_{\mathcal{A}_2}$ by constants in $(0,1]$ to obtain functions $f$ and $g$ with means $d/m$ and $\ell/m$, respectively.
Since $0\le f\le1$ and $0\le g\le1$, we have $\|f-\frac dm\|^2\le\frac dm(1-\frac dm)$ and $\|g-\frac \ell m\|^2\le\frac \ell m(1-\frac \ell m)$.
Applying the bound above to $g-\ell/m$ and using the Cauchy--Schwarz inequality, we obtain
\[
 \xi\ge\langle f,\Phi g\rangle\ge\frac{d\ell}{m^2}-\max_{1\le j\le \ell}\sqrt{\lambda_j\mu_j}\,\frac{\sqrt{d\ell(m-d)(m-\ell)}}{m^2}.
\]
Since $(m-d)/(m-d)_j=1/(m-d-1)_{j-1}$ and $(m-\ell)/(m-\ell)_j=1/(m-\ell-1)_{j-1}$, we have $\sqrt{\lambda_j\mu_j\,d\ell(m-d)(m-\ell)}=c_j$, which proves (i).

We next prove (ii). Clearly, $c_1=|d\ell-m|$.
Let $2\le j\le \ell$.
Since $m-\ell-1=d+b-3\ge d-1$ and $m-d-1=\ell+b-3\ge \ell-1$, the square root in $c_j$ is at most one.
If $d\ell\ge j(m+1-j)$, then $c_j\le d\ell-j(m+1-j)\le d\ell-m$, because $j(m+1-j)-m=(j-1)(m-j)\ge0$.

Suppose now that $d\ell<j(m+1-j)$.
Then
\[
 j(m+1-j)-d\ell=j(b-1)-(d-j)(\ell-j)\le j(b-1).
\]
Each of the $2(j-1)$ factors under the square root is of the form $i/(i+b-2)$ with $i\le d-1$ or $i\le \ell-1$, and $i/(i+b-2)$ is nondecreasing in $i$.
Moreover, $(d+b-3)(\ell+b-3)\ge(r+b-2)^2$, since $(d-1)(\ell-1)=r^2$ and $d+\ell-2\ge2r$.
It follows that
\[
 c_j\le j(b-1)\Bigl(\frac r{r+b-2}\Bigr)^{j-1}
 \le\frac{j(b-1)r}{r+(j-1)(b-2)}
 \le\max\Bigl\{j,\frac{jr}{j-1}\Bigr\}.
\]
The second inequality follows from Bernoulli's inequality.
For the third inequality, observe that the fraction is a linear fractional function of $b$ without a pole in $[2,\infty)$, so its supremum on $[2,\infty)$ is its value $j$ at $b=2$ or its limit $jr/(j-1)$ as $b\to\infty$.

Finally, we deduce (iii) from (i) by showing that $c_j\le\max\{|d\ell-m|,d+\ell-2\}$ for $1\le j\le \ell$.
By (ii), this is clear if $j=1$ or $d\ell\ge j(m+1-j)$.
Otherwise, it follows from (ii), since $j\le \ell\le d+\ell-2$ and $jr/(j-1)\le2r\le d+\ell-2$.
Thus $m^2\xi\ge d\ell-\max\{|d\ell-m|,d+\ell-2\}$.
Since $d\ell-|d\ell-m|=\min\{m,2d\ell-m\}$, this proves (iii).
\end{proof}

\subsection{Balancing degrees}\label{subsec:bal}

In several proofs, we need a configuration in which the colors of a set $W$ have nearly the same degrees in a given family of unused or represented sets.
For example, if all degrees in such a family are nearly equal, then no color belongs to many more sets than the average, and removing the sets that contain one color changes the proportion of sets in the family only slightly.
We obtain such a configuration by minimizing the sum of the squares of the degrees: if two degrees differ by more than two, then exchanging suitable auxiliary paths decreases this sum.

We say that a real-valued function $g$ on a finite set $W$ is \defn{balanced} if $|g(\gamma)-g(\gamma^*)|\le2$ for all $\gamma,\gamma^*\in W$.
In the general setting below, we balance two families at the same time and allow small corrections of the degrees.
At first reading, one may assume that there is only one family and that there are no corrections. In this case, Lemma~\ref{lem:bal} gives a coloring for which the degrees of any two colors of $W$ in the family differ by at most two.

Let $W\subseteq Q$, and let $\mathcal{C}_1$ and $\mathcal{C}_2$ be disjoint families of pairs $(V,S)$, where $V$ is a protected class and $S\in[Q]^{d_V}$.
Suppose that each $\mathcal{C}_i$ is mapped onto itself by every permutation of $Q$ that fixes all colors outside $W$.
For each $i\in\{1,2\}$, we consider either the unused or the represented sets in $\mathcal{C}_i$. That is, for an admissible coloring $\varphi$, let $\mathcal{F}_i(\varphi)$ be one of the two families
\[
 \{(V,S)\in\mathcal{C}_i:S\in\overline{\mathcal{R}}_V(\varphi)\}
 \quad\text{and}\quad
 \{(V,S)\in\mathcal{C}_i:S\in\mathcal{R}_V(\varphi)\},
\]
where the choice may depend on $i$ but not on $\varphi$.
If only one family is needed, we take $\mathcal{C}_2=\emptyset$.
For example, in the proof of Lemma~\ref{lem:equal}, we consider the unused sets in the two families $\{S_1+T:T\in[W]^2\}$ and $\{S_2+T:T\in[W]^2\}$ for fixed sets $S_1$ and $S_2$, and we need the degrees of the colors in $W$ to be nearly equal in both families at the same time.
In the proof of Lemma~\ref{lem:unequal}, we consider the represented sets in two different classes.

If a free vertex $z$ is incident with exactly one color of $W$, we call this color the \defn{color of $W$ at $z$}. In some applications, we do not want the degree of this color to be much smaller than the other degrees. For example, in the proof of Lemma~\ref{lem:pivot}, we need a color of $W$ at $x$ or $y$ whose degree is at least two.
We therefore allow a correction that subtracts $\frac12$ or $1$ from the degree of this color.
Formally, let $r\in\{\frac12,1\}$, and for $i\in\{1,2\}$, let $Z_i$ be a set of free vertices such that $|\varphi(z)\cap W|=1$ for every $z\in Z_i$ and every coloring $\varphi$ under consideration.
The \defn{corrected degree} of $\gamma\in W$ in the family $\mathcal{F}_i(\varphi)$ is
\[
 \defq{\deg^*_i(\gamma)}=|\{(V,S)\in\mathcal{F}_i(\varphi):\gamma\in S\}|
 -r\,|\{z\in Z_i:\varphi(z)\cap W=\{\gamma\}\}|.
\]
We say that $\mathcal{F}_i(\varphi)$ has a \defn{correction} of $r$ at each vertex of $Z_i$. If no correction is specified for $\mathcal{F}_i(\varphi)$, then $Z_i=\emptyset$, and if no corrections are specified at all, then $r=1$.
We say that $\mathcal{F}_i(\varphi)$ is \defn{balanced on $W$} if $\deg^*_i$ is a balanced function on $W$.

Let $\tau=(\alpha\,\beta)$ with $\alpha,\beta\in W$.
We now write $\deg^*_i(\alpha)-\deg^*_i(\beta)$ as a sum of contributions of endvertices of auxiliary paths in such a way that exchanging an auxiliary path changes the signs of the contributions of its endvertices.
\begin{enumerate}
\item Let $z$ be an exposed vertex in a class $V$ with $(V,\varphi(z))\in\mathcal{C}_i$.
Then $(V,S)\in\mathcal{F}_i(\varphi)$ for exactly one set $S\in\{\varphi(z),\tau\varphi(z)\}$.
The vertex $z$ contributes $+1$ to $\mathcal{F}_i(\varphi)$ if $\alpha\in S$, and $-1$ if $\beta\in S$.
\item Each vertex $z\in Z_i$ contributes $-r$ to $\mathcal{F}_i(\varphi)$ if $\varphi(z)\cap W=\{\alpha\}$, and $+r$ if $\varphi(z)\cap W=\{\beta\}$.
\end{enumerate}
Since $\mathcal{C}_1$ and $\mathcal{C}_2$ are disjoint, an exposed vertex contributes to at most one of the two families.
A set $S$ with $\tau S=S$ contains both or neither of $\alpha$ and $\beta$, so it does not affect $\deg^*_i(\alpha)-\deg^*_i(\beta)$.
Two distinct sets $S$ and $\tau S$ in a class affect $\deg^*_i(\alpha)-\deg^*_i(\beta)$ only if exactly one of them is unused in this class, and in this case the vertex representing the other set is exposed.
Taking the corrections into account, we obtain
\begin{equation}\label{eq:contributions}
 \deg^*_i(\alpha)-\deg^*_i(\beta)=\text{the sum of all contributions to }\mathcal{F}_i(\varphi).
\end{equation}
By Lemmas~\ref{lem:swap} and~\ref{lem:orbit}, exchanging a set of auxiliary paths of $\tau$ changes the signs of the contributions of the vertices on these paths and leaves all other contributions unchanged.
Moreover, $\deg^*_i(\alpha)+\deg^*_i(\beta)$ and $\deg^*_i(\gamma)$ for $\gamma\in W\setminus\{\alpha,\beta\}$ remain unchanged.

In the applications, $x$ and $y$ are as in Setting~\ref{set:ext}, and it is sometimes necessary to exchange simultaneously all auxiliary paths that contain $x$ or $y$, since exchanging only one of them may change $|Y\setminus X|$ and $|B|$.
We therefore divide the auxiliary paths of a transposition $\tau$ into \defn{groups}.
If both $x$ and $y$ are $\tau$-active, then the auxiliary paths containing $x$ or $y$ form one group, and each of the other auxiliary paths forms a group by itself.
Otherwise, each auxiliary path forms a group by itself.
Every group contains at most two exposed vertices, since an auxiliary path has at most two endvertices, and at most one of them is exposed if the path contains $x$ or $y$.
Moreover, exchanging all the paths in any collection of groups of $\tau$ either leaves the ordered pair $(X,Y)$ unchanged or replaces it by $(\tau X,\tau Y)$.
This is clear if both $x$ and $y$ are $\tau$-active, and otherwise it holds since $\tau$ fixes the color-set of each vertex that is not $\tau$-active.
In particular, $|Y\setminus X|$ and $|B|$ remain unchanged.

In the next lemma, part (i) applies to two families, and part (ii) applies to a single family but also allows the correction $\frac12$. Corrections are needed only in Section~\ref{sec:equal}.

\begin{lemma}\label{lem:bal}
Let $W$, $r$, $\mathcal{C}_i$, $\mathcal{F}_i$, and $Z_i$ with $i\in\{1,2\}$ be as above, and let $\mathcal{S}$ be a finite nonempty family of admissible colorings such that $|\varphi(z)\cap W|=1$ for all $\varphi\in\mathcal{S}$ and $z\in Z_1\cup Z_2$.
Suppose that, for every $\varphi\in\mathcal{S}$ and every transposition $\tau$ of two colors in $W$, exchanging all the paths in any collection of groups of $\tau$ gives a coloring in $\mathcal{S}$.
Let $\varphi\in\mathcal{S}$ lexicographically minimize $\bigl(\sum_{\gamma\in W}\deg^*_1(\gamma)^2,\ \sum_{\gamma\in W}\deg^*_2(\gamma)^2\bigr)$.
Then the following statements hold.
\begin{enumerate}[label=\textup{(\roman*)}]
\item If $r=1$ and the vertices in each group make at most two contributions in total, then $\mathcal{F}_1(\varphi)$ and $\mathcal{F}_2(\varphi)$ are both balanced on $W$.
\item If $\mathcal{C}_2=\emptyset$ and the sum of the contributions of the vertices in each group has absolute value at most two, then $\mathcal{F}_1(\varphi)$ is balanced on $W$.
\end{enumerate}
\end{lemma}

\begin{proof}
Suppose to the contrary that $\deg^*_i(\alpha)-\deg^*_i(\beta)>2$ for some $\alpha,\beta\in W$ and $i\in\{1,2\}$, where $i=1$ in (ii).
We show that exchanging the paths in suitable groups of $\tau=(\alpha\,\beta)$ decreases $\sum_{\gamma\in W}\deg^*_i(\gamma)^2$ and does not increase the sum for the other family.
This contradicts the choice of $\varphi$.

Consider an exchange, and for $j\in\{1,2\}$, let $t_j$ be the amount by which it decreases $\deg^*_j(\alpha)$, where $t_j$ may be zero or negative.
Then the exchange increases $\deg^*_j(\beta)$ by $t_j$, and the change of $\sum_{\gamma\in W}\deg^*_j(\gamma)^2$ is
\begin{equation}\label{eq:square}
 \bigl(\deg^*_j(\alpha)-t_j\bigr)^2+\bigl(\deg^*_j(\beta)+t_j\bigr)^2-\deg^*_j(\alpha)^2-\deg^*_j(\beta)^2
 =2t_j\bigl(t_j-\deg^*_j(\alpha)+\deg^*_j(\beta)\bigr).
\end{equation}
By~\eqref{eq:contributions}, $t_j$ is the sum of the contributions to $\mathcal{F}_j(\varphi)$ of the vertices on the exchanged paths.

We first prove (ii).
By~\eqref{eq:contributions}, the sum of all contributions to $\mathcal{F}_1(\varphi)$ is greater than two.
Thus the sum $t_1$ of the contributions of the vertices in some group satisfies $0<t_1\le2$.
By~\eqref{eq:square}, exchanging the paths in this group decreases $\sum_{\gamma\in W}\deg^*_1(\gamma)^2$, since $t_1\le2<\deg^*_1(\alpha)-\deg^*_1(\beta)$.

To prove (i), we pair contributions $+1$ and $-1$ to the same family until no further pair can be formed.
Then there are exactly $|\deg^*_j(\alpha)-\deg^*_j(\beta)|$ unpaired contributions to $\mathcal{F}_j(\varphi)$, all of the same sign as $\deg^*_j(\alpha)-\deg^*_j(\beta)$.
Construct a multigraph whose vertices are the groups and in which each pair of contributions corresponds to an edge joining the groups that contain the two contributing vertices.
This multigraph may have parallel edges and, in contrast to our convention, also loops, where each loop counts twice in the degree of its vertex.
Since the vertices in each group make at most two contributions, this multigraph has maximum degree at most two.

Choose an unpaired contribution to $\mathcal{F}_i(\varphi)$ and let $D$ be the component of the multigraph containing its group.
Since this group has degree at most one, $D$ is a path, possibly with a single vertex.
Hence the vertices in the groups of $D$ make at most two unpaired contributions altogether.
Exchange all the paths in these groups.
The two contributions of each pair in $D$ cancel, so $t_j$ is the sum of the unpaired contributions to $\mathcal{F}_j(\varphi)$ in $D$.
In particular, $1\le t_i\le2$, and it follows from~\eqref{eq:square} that $\sum_{\gamma\in W}\deg^*_i(\gamma)^2$ decreases.
For $j\ne i$, at most one of the unpaired contributions in $D$ is a contribution to $\mathcal{F}_j(\varphi)$, since the chosen one is a contribution to $\mathcal{F}_i(\varphi)$.
Thus $t_j=0$, or $|t_j|=1$ and $t_j$ has the same sign as $\deg^*_j(\alpha)-\deg^*_j(\beta)$, whose absolute value is at least one.
In both cases, it follows from~\eqref{eq:square} that $\sum_{\gamma\in W}\deg^*_j(\gamma)^2$ does not increase.
\end{proof}

\section[Proof of Lemma~\ref*{lem:one}]{Proof of Lemma~\ref{lem:one}}\label{sec:one}

In this section, we prove Lemma~\ref{lem:one}.
Suppose that there is no extension at $y$.
Then Lemma~\ref{lem:row} bounds the number of edges of the graph $F$ of unused pairs from above for every member of the family $\Omega$ defined in Subsection~\ref{subsec:pairs}.
We use Lemma~\ref{lem:avg} to obtain a lower bound on the average of $e(F)$ over $\Omega$, and we show that the two bounds contradict each other.

We use the notation of Subsection~\ref{subsec:pairs}.
Thus $m=q-j+1$, and for $(\varphi,\beta)\in\Omega$, we have $W=Q\setminus(Y-\beta)$, and $F$ is the graph with vertex set $W$ in which $\alpha$ and $\alpha^*$ are adjacent if and only if $Y-\beta+\alpha+\alpha^*$ is unused in $V$.

Roughly speaking, the lower bound states that, on average, at least a proportion $j/q$ of the $\binom{m+1}2$ pairs of colors in $W$ are edges of $F$, up to an error of fewer than four edges, whereas Lemma~\ref{lem:row} allows at most $m-1$ edges.

\begin{proof}[Proof of Lemma~\ref{lem:one}]
Suppose to the contrary that there is no extension at $y$.
By assumption, $|V|\le\binom{q-1}j-1$.
Since $\binom{q-1}j/\binom qj=1-j/q$, the proportion of $j$-subsets of $Q$ that are unused in $V$ is
\[
 \bar p=\frac{|\overline{\mathcal{R}}_V|}{\binom qj}\ge1-\frac{\binom{q-1}j-1}{\binom qj}=\frac jq+\frac1{\binom qj} .
\]
If $m=2$, then $j=q-1$ and $V=\emptyset$, so every $\alpha\in B$ gives an extension at $y$, a contradiction.
If $j=2$, then $Y-\beta=\emptyset$, $W=Q$, and $e(F)=\binom q2-|V|\ge q$.
However, Lemma~\ref{lem:row} gives $e(F)\le m-1=q-2$, a contradiction.
Thus we may assume that $j\ge3$ and $m\ge3$.

The family $\Omega$ is invariant under renaming the colors in $Q$, since renaming preserves the conditions in its definition.
Choose $\omega=(\varphi,\beta)\in\Omega$ at random.
We apply Lemma~\ref{lem:avg} with $U=Q$, $S(\omega)=Y-\beta$, $k=j-2$, $t=j$, and $f_\omega=\mathbf{1}_{\overline{\mathcal{R}}_V(\varphi)}$.
The $j$-sets containing $Y-\beta$ are precisely the $\binom{m+1}2$ sets $Y-\beta+\alpha+\alpha^*$ with $\{\alpha,\alpha^*\}\in[W]^2$.
By the definition of $F$, it follows that $\binom{m+1}2p_0=\mathbb{E}\,e(F)$.

For $\beta^*\in Y-\beta$ and $\alpha\in W$, define $\omega^{\beta^*,\alpha}$ by applying $\tau=(\beta^*\,\alpha)$ at $\{x,y\}$ and replacing $\beta$ by $\tau(\beta)$.
Since $X'=\tau X$ and $Y'=\tau Y$, we have $\omega^{\beta^*,\alpha}\in\Omega$, and the set $Y-\beta$ is replaced by $Y-\beta-\beta^*+\alpha$.
This operation is an involution by Lemma~\ref{lem:kempe}.
Thus, by Remark~\ref{rem:avg}, we may take for $\eta$ an upper bound on the expected number of active vertices among $x$ and $y$.

We now bound this number for fixed $(\varphi,\beta)$ and $\beta^*\in Y-\beta$.
The vertex $y$ is active for the $m$ choices of $\alpha\in W-\beta$.
The vertex $x$ is active for $|X\cap W|$ choices of $\alpha$ if $\beta^*\notin X$, and for $|W\setminus X|$ choices if $\beta^*\in X$.
In Case~1 of the definition of $\Omega$, the set $W\setminus X$ contains $\beta$ and all the colors of $B$, and in Case~2, it contains the colors of $B$, where $|B|\ge2$.
Thus $|W\setminus X|\ge2$ and hence $|X\cap W|\le m-1$ in both cases.
Moreover, $|W\setminus X|\le m$ unless $X\cap W=\emptyset$.
Since there are $m+1$ choices of $\alpha$, the expected number of active vertices is at most $(2m+1)/(m+1)$ if $X\cap W=\emptyset$, and at most $2m/(m+1)$ otherwise.

Either $X\cap W=\emptyset$ for all members of $\Omega$, or $X\cap W\ne\emptyset$ for all members of $\Omega$.
Indeed, in Case~1, we have $\beta\notin X$, so $X\cap W=X\setminus Y$, and $|X\setminus Y|=|X|-|X\cap Y|$ is the same for all members of $\Omega$. In Case~2, we have $\beta\in X\cap W$.

If $X\cap W=\emptyset$ for all members of $\Omega$, then we take $\eta=(2m+1)/(m+1)$.
In this case, Lemma~\ref{lem:row} gives a better bound on $e(F)$, which compensates for the larger value of $\eta$: we are in Case~1 and $B=W-\beta$, so $e(F)\le\lfloor m/2\rfloor\le m-2$.
Otherwise, we take $\eta=2m/(m+1)$, and Lemma~\ref{lem:row} gives $e(F)\le m-1$, since $B\ne\emptyset$.
In~\eqref{eq:av}, we have $\binom{|U|-k-1}{t-k}=\binom m2$ and $\binom{m+1}2/\binom m2=(m+1)/(m-1)$.
Multiplying~\eqref{eq:av} by $\binom{m+1}2$, we obtain
\[
 \binom{m+1}2\bar p\le \mathbb{E}\,e(F)+\frac{(m+1)\eta}{m-1}\left(1-\frac{\binom{m+1}2}{\binom qj}\right)\le m-1+\frac{2m}{m-1}\left(1-\frac{\binom{m+1}2}{\binom qj}\right).
\]
If $X\cap W=\emptyset$ for all members of $\Omega$, then the last inequality holds because $\mathbb{E}\,e(F)\le m-2$ and $(m+1)\eta/(m-1)=2m/(m-1)+1/(m-1)$, where $1/(m-1)\le1$.
Since $\bar p\ge j/q+1/\binom qj$, it follows that
\[
 \binom{m+1}2\left(\frac jq+\frac1{\binom qj}\right)\le m-1+\frac{2m}{m-1}\left(1-\frac{\binom{m+1}2}{\binom qj}\right).
\]
Multiplying by $m-1$ and rearranging yields
\begin{equation}\label{eq:onefinal}
 \frac{(m+1)m(m-1)j}{2q}-(m^2+1)+\frac{(3m-1)\binom{m+1}2}{\binom qj}\le0 .
\end{equation}
We show that the left side of~\eqref{eq:onefinal} is positive for all $m,j\ge3$, a contradiction.
Recall that $q=j+m-1$.
\begin{enumerate}
\item If $m=3$, then $j=q-2$ and the left side equals $2(q^2-13q+60)/(q(q-1))>0$.
\item If $m=4$, then $j=q-3$ and the left side equals $13-90/q+660/(q(q-1)(q-2))$.
This is $7/2$ for $q=6$ and greater than $13-90/7>0$ for $q\ge7$.
\item Suppose that $m=5$.
For $j\ge4$, the first term is $60j/q\ge30$, so the left side is greater than $30-26>0$.
For $j=3$, we have $q=7$ and the left side equals $40/7$.
\item If $m\ge6$, then $j/q\ge3/(m+2)$, and hence the left side is greater than
\[
 \frac{3(m+1)m(m-1)}{2(m+2)}-(m^2+1)
 =\frac{m^3-4m^2-5m-4}{2(m+2)}>0.\qedhere
\]
\end{enumerate}
\end{proof}

\section[Proof of Lemma~\ref*{lem:equal}]{Proof of Lemma~\ref{lem:equal}}\label{sec:equal}

In this section, we prove Lemma~\ref{lem:equal}.
Recall that $xy$ is an uncolored edge with $d_G(x)=d_G(y)=d$, where $2\le d\le q-3$, and that $V$ is a protected class of degree $d$ with $|V|\le\binom{q-1}d-2$.
We write $\mathcal{R}$ for $\mathcal{R}_V$, so $\overline{\mathcal{R}}$ is the family of all $d$-subsets of $Q$ that are unused in $V$.
We need to distinguish $x$ and $y$ from each other and from the vertices of $V$.
If $X\ne Y$, then $X+\gamma\ne Y+\gamma$ for every color $\gamma\in B$.
Thus it suffices to find a simultaneous extension for $V_x=V_y=V$ with $X\ne Y$, that is, a configuration with $X\ne Y$ and a color $\gamma\in B$ such that both $X+\gamma$ and $Y+\gamma$ are unused in $V$.

\medskip\noindent\emph{Proof of Lemma~\ref{lem:equal}.}
Suppose to the contrary that there is no simultaneous extension with $X\ne Y$.
This assumption is in force until the end of Section~\ref{sec:equal}, and all lemmas and claims in this section are proved under it.

In Subsection~\ref{subsec:conf}, we introduce minimum configurations, in which $X\ne Y$ and, subject to this, $|X\cap Y|$ is as large as possible.
In Subsection~\ref{subsec:pivot}, we compare the number of certain unused sets that contain all colors of $X$ except possibly one with the number of the analogous unused sets for $Y$, and we prove an upper bound on the smaller of these two numbers.
In Subsection~\ref{subsec:core}, we prove a lower bound on the number of unused sets containing $X\cap Y$, averaged over all minimum configurations.
In Subsections~\ref{subsec:s1}--\ref{subsec:sge3}, we derive a contradiction in four cases, depending on $|Y\setminus X|$ and $|B|$.
In most cases, we compare these two bounds.
If $|Y\setminus X|=2$ and $|B|\le4$, then we replace the upper bound by other restrictions on the unused sets containing $X\cap Y$.
If $|Y\setminus X|\ge3$ and $|B|\le4|Y\setminus X|$, then we use instead that at most one of $X+\gamma$ and $Y+\gamma$ is unused for each $\gamma\in B$.

\subsection{Minimum configurations}\label{subsec:conf}

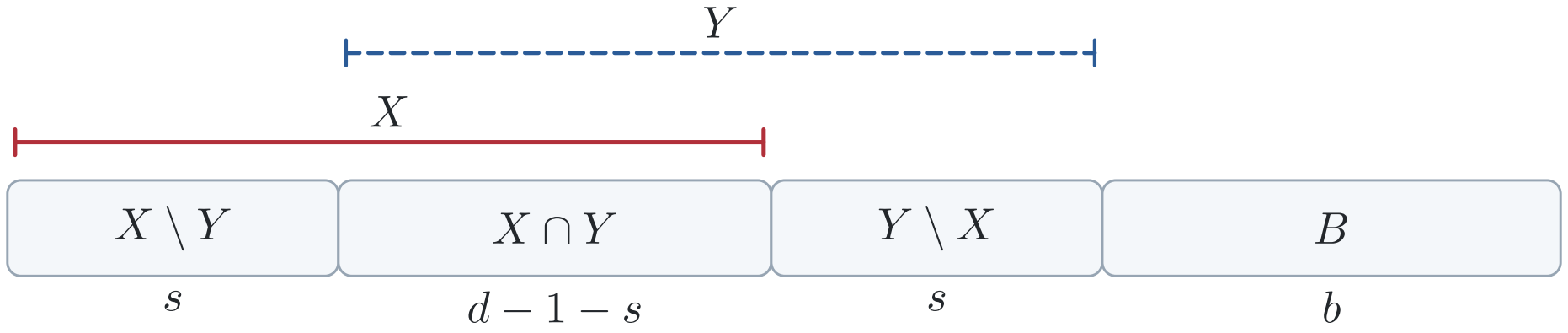
\begin{figure}[!htbp]
\centering
\begin{tikzpicture}[of diagram]
\draw[of region] (0,0) rectangle (2.6,.75); \draw[of region] (2.6,0) rectangle (6.0,.75); \draw[of region] (6.0,0) rectangle (8.6,.75); \draw[of region] (8.6,0) rectangle (12.2,.75);
\node at (1.3,.375) {$X\setminus Y$}; \node at (4.3,.375) {$X\cap Y$}; \node at (7.3,.375) {$Y\setminus X$}; \node at (10.4,.375) {$B$};
\draw[of red] (.06,1.05)--(5.94,1.05) (.06,.95)--(.06,1.15) (5.94,.95)--(5.94,1.15);
\node[above] at (3,1.1) {$X$};
\draw[of blue] (2.66,1.75)--(8.54,1.75); \draw[of edge,draw=ofBlue] (2.66,1.65)--(2.66,1.85) (8.54,1.65)--(8.54,1.85);
\node[above] at (5.6,1.8) {$Y$};
\node[below] at (1.3,-.05) {$s$}; \node[below] at (4.3,-.05) {$d-1-s$}; \node[below] at (7.3,-.05) {$s$}; \node[below] at (10.4,-.05) {$b$};
\end{tikzpicture}
\caption{The partition of the set $Q$ of colors given by a minimum configuration. The numbers below the boxes are the sizes of the four sets. The solid red line spans $X$, the dashed blue line spans $Y$, and $A=(X\setminus Y)+(Y\setminus X)$. If $s\ge2$, then every partition of $A$ into two $s$-sets can be realized as $X\setminus Y$ and $Y\setminus X$ without changing $X\cap Y$, $B$, or the unused sets (Lemma~\ref{lem:conf}\textup{(i)}).}
\label{fig:minimum}
\end{figure}

By the hypotheses of Lemma~\ref{lem:equal}, there is a configuration with $X\ne Y$.
Let $\defq{s}$ be the minimum value of $|Y\setminus X|$ over all configurations with $X\ne Y$.
Since $|X|=|Y|=d-1$, we have $s\ge1$.
We call a configuration with $|Y\setminus X|=s$ a \defn{minimum configuration}.
For a minimum configuration, let
\[
 \defq{A}=X\oplus Y\qquad\text{and}\qquad \defq{b}=|B|.
\]
Thus $|X\cap Y|=d-1-s$, $|X\setminus Y|=|Y\setminus X|=s$, and $b=q-d+1-s\ge1$.
In particular, $b$ is the same for all minimum configurations.
Figure~\ref{fig:minimum} shows these sets.
Since $|V|\le\binom{q-1}d-2$, at least $\binom qd-\binom{q-1}d+2=\frac dq\binom qd+2$ of the $d$-subsets of $Q$ are unused.
Hence the proportion of unused $d$-sets is
\begin{equation}\label{eq:pbar}
 \bar p=\frac{|\overline{\mathcal{R}}|}{\binom qd}\ge\frac dq+\frac2{\binom qd} .
\end{equation}

We will use the following properties of minimum configurations.
Part (i), which is the reason for choosing $|Y\setminus X|$ as small as possible, allows us to distribute the colors of $A$ between $x$ and $y$ as we like, part (ii) restates that there is no simultaneous extension with $X\ne Y$, part (iii) describes the Kempe changes at $\{x,y\}$ and tells us how many of $x$ and $y$ are active, which we need for averaging, and part (iv) shows that exchanging the paths in groups preserves minimum configurations, as required in Lemma~\ref{lem:bal}.

\begin{lemma}\label{lem:conf}
\begin{enumerate}[label=\textup{(\roman*)}]
\item Let $s\ge2$. In every minimum configuration, the vertices $x$ and $y$ are linked for $(\alpha\,\beta)$ for all $\alpha\in X\setminus Y$ and $\beta\in Y\setminus X$.
Consequently, for every $S\subseteq A$ with $|S|=s$, there is a minimum configuration with $X\setminus Y=S$ and $Y\setminus X=A\setminus S$ that has the same sets $X\cap Y$ and $B$ and the same family $\overline{\mathcal{R}}$.
\item In every minimum configuration, at most one of $X+\gamma$ and $Y+\gamma$ is unused for each $\gamma\in B$.
\item The Kempe change of any transposition $\tau$ at $\{x,y\}$ takes a minimum configuration to a minimum configuration.
Exactly one of $x$ and $y$ is $\tau$-active if $\tau$ interchanges a color in $A$ with a color in $(X\cap Y)+B$.
Both $x$ and $y$ are $\tau$-active if $\tau$ interchanges a color in $X\setminus Y$ with a color in $Y\setminus X$, or a color in $X\cap Y$ with a color in $B$.
In all other cases, neither $x$ nor $y$ is $\tau$-active.
\item Let $\tau$ be a transposition of two colors in $A+B$.
Exchanging the paths in any collection of groups of $\tau$ takes a minimum configuration to a minimum configuration with the same set $X\cap Y$.
If $s\ge2$, then every group consists of a single path.
\end{enumerate}
\end{lemma}

\begin{proof}
(i) Let $\alpha\in X\setminus Y$ and $\beta\in Y\setminus X$.
Apply the Kempe change of $(\alpha\,\beta)$ at $x$.
The new color-set of $x$ is $X'=X-\alpha+\beta$.
If the color-set of $y$ were unchanged, then $\alpha$ would be missing at both $x$ and $y$, and we would obtain a configuration with $|Y\setminus X'|=s-1\ge1$, contrary to the minimality of $s$.
Thus the color-set of $y$ also changes, so $y$ lies on the auxiliary path that contains $x$.
Hence $x$ and $y$ are linked for $(\alpha\,\beta)$, and by Lemma~\ref{lem:kempe} the change makes no replacement.
By interchanging one color of $X\setminus Y$ and one color of $Y\setminus X$ at a time, we obtain any desired partition of $A$ into two $s$-sets without changing $X\cap Y$, $B$, or $\overline{\mathcal{R}}$.

(ii) If both $X+\gamma$ and $Y+\gamma$ were unused for some $\gamma\in B$, then we would have a simultaneous extension with $X\ne Y$.

(iii) By Lemma~\ref{lem:kempe}, applying $\tau$ at $\{x,y\}$ replaces $X$ and $Y$ by $\tau X$ and $\tau Y$, respectively.
In particular, neither $|Y\setminus X|$ nor $|B|$ changes.
The assertions on $\tau$-active vertices follow from the definitions of $A$ and $B$.

(iv) As observed before Lemma~\ref{lem:bal}, the exchange either leaves $(X,Y)$ unchanged or replaces it by $(\tau X,\tau Y)$.
Since $|Y\setminus X|$ and $|B|$ remain unchanged, the result is a minimum configuration. The set $X\cap Y$ is unchanged, because $\tau$ fixes each of its colors.
Let $s\ge2$. If both $x$ and $y$ are $\tau$-active, then $\tau=(\alpha\,\beta)$ for some $\alpha\in X\setminus Y$ and $\beta\in Y\setminus X$ by~(iii), so $x$ and $y$ are linked by~(i).
Thus every group consists of a single path, since only the group containing both $x$ and $y$ could contain two paths.
\end{proof}

\subsection{Two graphs of unused pairs}\label{subsec:pivot}

We now prove the upper bounds that we will compare with the lower bound proved in Subsection~\ref{subsec:core}.
As in Subsection~\ref{subsec:pairs}, we remove one color from $X$ and one color from $Y$ and consider the graphs formed by the pairs of colors that complete the remaining sets to unused sets.
Since there is no simultaneous extension with $X\ne Y$, these two graphs cannot both have many edges.

For a minimum configuration and colors $\alpha\in X\setminus Y$ and $\beta\in Y\setminus X$, let $W=B+\alpha+\beta$.
Then $|W|=b+2$. Let $F$ and $H$ be the graphs with vertex set $W$ and edge sets
\[
 E(F)=\Bigl\{T\in[W]^2:X-\alpha+T\in\overline{\mathcal{R}}\Bigr\}
 \quad\text{and}\quad
 E(H)=\Bigl\{T\in[W]^2:Y-\beta+T\in\overline{\mathcal{R}}\Bigr\}.
\]
If $s=1$, then $X-\alpha=Y-\beta=X\cap Y$ and hence $F=H$.
The next lemma is a consequence of Lemma~\ref{lem:merge}. If $\alpha$ has degree at least two in $F$, then the lemma bounds the number of edges of $H$ that are not incident with $\alpha$, and similarly for $\beta$.

\begin{lemma}\label{lem:pv1}
Suppose that $b\ge2$. For every minimum configuration, $\alpha\in X\setminus Y$, and $\beta\in Y\setminus X$, if $d_F(\alpha)\ge2$, then $e(H-\alpha)\le b-1$, and if $d_H(\beta)\ge2$, then $e(F-\beta)\le b-1$.
\end{lemma}

\begin{proof}
By symmetry, it suffices to prove the first assertion.
Fix the colors outside $U=W-\alpha=B+\beta$.
The fixed parts at $x$ and $y$ are $X$ and $Y-\beta$, respectively, and the colors of $U$ at $x$ and $y$ form the sets $\emptyset$ and $\{\beta\}$.
Thus $x$ and $y$ have restricted degrees one and two, and we can apply Lemma~\ref{lem:merge}.
For $\gamma\in U$, the singleton $\{\gamma\}$ is unused in the subclass of $V$ with fixed part $X$ if and only if $X+\gamma$ is unused in $V$, that is, if and only if $\alpha\gamma\in E(F)$.
Thus the colors giving unused singletons are precisely the neighbors of $\alpha$ in $F$.
Similarly, the unused pairs in the subclass with fixed part $Y-\beta$ are precisely the edges of $H-\alpha$.

A simultaneous extension for these two subclasses would yield a simultaneous extension for $V_x=V_y=V$ with $X\ne Y$, because $\alpha$ belongs to the color-set of $x$ but not to that of $y$.
Hence there is no simultaneous extension for the two subclasses.
Since $|U|=b+1\ge3$ and the set $\Lambda$ in Lemma~\ref{lem:merge} has size $d_F(\alpha)\ge2$, Lemma~\ref{lem:merge} gives $e(H-\alpha)\le b-1$.
\end{proof}

We can now bound the numbers of edges of $F$ and $H$.

\begin{lemma}\label{lem:pivot}
For every minimum configuration, $\alpha\in X\setminus Y$, and $\beta\in Y\setminus X$, we have $\min\{e(F),e(H)\}\le b+2$.
Furthermore, if $s\ge2$ and one of $e(F)$ and $e(H)$ is greater than $b+2$, then the other is less than $b+2$.
\end{lemma}

\begin{proof}
If $b=1$, then both graphs have three vertices and hence at most three edges, and the lemma holds.
Thus we may assume that $b\ge2$.
Suppose to the contrary that the lemma fails for some minimum configuration and some choice of $\alpha$ and $\beta$.
Then one of the two graphs has at least $b+3$ edges and the other has at least $b+2$ edges.
By symmetry, we may assume that $e(F)\ge b+3$ and $e(H)\ge b+2$.
In the rest of this proof, we consider only the minimum configurations that can be obtained from the given one by repeatedly applying the exchanges in Lemma~\ref{lem:conf}\textup{(iv)} for transpositions of two colors in $W$.
This family is closed under these exchanges, as required in Lemma~\ref{lem:bal}.
In each of these configurations, we again denote the colors of $W$ at $x$ and $y$ by $\alpha$ and $\beta$, respectively.
These two colors are distinct and may vary with the configuration, whereas the sets $X-\alpha$, $Y-\beta$, and $W$ remain the same.
By Lemma~\ref{lem:orbit}\textup{(ii)}, the numbers $e(F)$ and $e(H)$ are the same for all these configurations.
Since $d_H(\alpha)=e(H)-e(H-\alpha)$ and $d_F(\beta)=e(F)-e(F-\beta)$, Lemma~\ref{lem:pv1} gives
\begin{equation}\label{eq:imp}
 d_F(\alpha)\ge2\ \Longrightarrow\ d_H(\alpha)\ge e(H)-b+1,\qquad
 d_H(\beta)\ge2\ \Longrightarrow\ d_F(\beta)\ge e(F)-b+1 .
\end{equation}
In both cases below, we choose a minimum configuration in which the vertices of $F$ have nearly equal degrees, and we use~\eqref{eq:imp} to deduce that the sum of the degrees in $F$ is greater than $2e(F)$, a contradiction.

\medskip\noindent\emph{Case 1: $s=1$.}
We apply Lemma~\ref{lem:bal}\textup{(ii)} to the unused sets in $\{(X\cap Y)+T:T\in[W]^2\}$ with a correction of $r=\frac12$ at each of $x$ and $y$, that is, with $Z_1=\{x,y\}$.
The correction ensures that the degrees of $\alpha$ and $\beta$ in $F$ are not much smaller than the others. Without it, the colors in $B$ could have degree three even if $\alpha$ and $\beta$ have degree at most one.
We verify the condition on the groups.
A group containing exactly one of $x$ and $y$ consists of one path with at most one exposed endvertex, so the sum of the contributions in this group has absolute value at most $1+\frac12$.
A group containing both $x$ and $y$ has at most two exposed endvertices, and the contributions of $x$ and $y$ have opposite signs and cancel.
Every other group consists of one path with at most two exposed endvertices.
Thus the sum of the contributions in each group has absolute value at most two.
It follows that in some minimum configuration the corrected degree
\begin{equation}\label{eq:corrected}
 \deg^*_1(\gamma)=d_F(\gamma)-\tfrac12\,\mathbf{1}[\gamma\in\{\alpha,\beta\}]
\end{equation}
is a balanced function of $\gamma\in W$.

If $d_F(\alpha)\le1$ and $d_F(\beta)\le1$, then each of the $b$ colors in $B$ has degree at most two, since $\deg^*_1$ is balanced. Hence $2e(F)\le2+2b$, a contradiction.
Thus one of $d_F(\alpha)$ and $d_F(\beta)$ is at least two and hence at least $e(F)-b+1$ by~\eqref{eq:imp}, since $F=H$.
Since the corrected degrees are balanced, the other is at least $e(F)-b-1\ge2$ and hence also at least $e(F)-b+1$ by~\eqref{eq:imp}.
Every color in $B$ has degree at least $e(F)-b+1-\frac12-2=e(F)-b-\frac32$.
Since this degree is an integer, it is at least $e(F)-b-1$.
Consequently,
\begin{equation}\label{eq:pivotsum}
 2e(F)\ge2\bigl(e(F)-b+1\bigr)+b\bigl(e(F)-b-1\bigr)\ge2\bigl(e(F)-b+1\bigr)+2b=2e(F)+2,
\end{equation}
a contradiction.

\medskip\noindent\emph{Case 2: $s\ge2$.}
Since $s\ge2$, the set $X\setminus Y$ contains a color other than $\alpha$.
This color belongs to every set in $\{X-\alpha+T:T\in[W]^2\}$ but to no set in $\{Y-\beta+T:T\in[W]^2\}$, because it is neither in $Y$ nor in $W$.
Hence these two families are disjoint.
We apply Lemma~\ref{lem:bal}\textup{(i)} to the unused sets in these two families, with a correction of $r=1$ at $y$ for the second family, that is, with $Z_1=\emptyset$ and $Z_2=\{y\}$.
The correction will give a lower bound on $d_H(\beta)$.
By Lemma~\ref{lem:conf}\textup{(iv)}, each group consists of a single auxiliary path.
The path containing $y$, if any, has at most one exposed endvertex, so the vertices in each group make at most two contributions.
We obtain a minimum configuration in which $d_F$ is balanced on $W$ and the function obtained from $d_H$ by subtracting $1$ from $d_H(\beta)$ is also balanced on $W$.

If $d_H(\beta)\le1$, then each of the other $b+1$ vertices of $H$ has degree at most two, and hence $2e(H)\le1+2(b+1)$, a contradiction.
Thus $d_H(\beta)\ge2$ and $d_F(\beta)\ge e(F)-b+1$ by~\eqref{eq:imp}.
Since $d_F$ is balanced, it follows that $d_F(\alpha)\ge e(F)-b-1\ge2$, and hence $d_H(\alpha)\ge e(H)-b+1\ge3$ by~\eqref{eq:imp}.

To improve the lower bound on $d_F(\alpha)$, we apply the Kempe change of $(\alpha\,\beta)$ at $x$.
By Lemma~\ref{lem:conf}\textup{(i)}, $x$ and $y$ are linked, so $F$ and $H$ remain unchanged, while $x$ and $y$ are now incident with $\beta$ and $\alpha$, respectively.
Applying the second implication in~\eqref{eq:imp} to this minimum configuration, in which $\alpha$ is the color of $W$ at $y$, we obtain $d_F(\alpha)\ge e(F)-b+1$, since $d_H(\alpha)\ge2$.
Thus $d_F(\alpha),d_F(\beta)\ge e(F)-b+1$, and every other vertex of $F$ has degree at least $e(F)-b-1$, since $d_F$ is balanced.
This gives~\eqref{eq:pivotsum}, again a contradiction.
\end{proof}

\subsection{Unused sets containing the common colors}\label{subsec:core}

For a minimum configuration, we now consider all unused $d$-sets containing $X\cap Y$.
Since $|X\cap Y|=d-1-s$, these are the sets $(X\cap Y)+T$ with $T\in\mathcal{T}$, where
\[
 \defq{\mathcal{T}}=\Bigl\{T\in[Q\setminus(X\cap Y)]^{s+1}:(X\cap Y)+T\in\overline{\mathcal{R}}\Bigr\}.
\]
If $s=1$, then $\mathcal{T}$ is the edge set of the graph $F=H$ in Lemma~\ref{lem:pivot}, so this lemma gives an upper bound on $|\mathcal{T}|$.
For larger $s$, we will also derive restrictions on $\mathcal{T}$ from Lemma~\ref{lem:pivot}.
In this subsection, we prove a lower bound on $|\mathcal{T}|$ by averaging.

We have $|Q\setminus(X\cap Y)|=|A|+|B|=2s+b$. Let $h=\binom{2s+b}{s+1}$, which is the number of $d$-subsets of $Q$ containing $X\cap Y$.
By~\eqref{eq:pbar}, the proportion of unused sets among all $d$-sets is greater than $d/q$.
If the same holds on average for the sets containing $X\cap Y$, then $|\mathcal{T}|$ is at least about $hd/q$ for some minimum configuration.
The lower bound that we prove is
\[
 \rho(d)=\frac{hd}q-\lambda+\frac{(2+\lambda)h}{\binom qd},\qquad\text{where}\qquad
 \lambda=\begin{cases}2(b+1)/b&\text{if }s=1,\\ 2(2s+b)/(s+b-1)&\text{if }s\ge2.\end{cases}
\]
The number $\lambda$ comes from the error term in Lemma~\ref{lem:avg}.
We fix $s$ and $b$. Then $h$, $\lambda$, and $q-d=s+b-1$ are fixed as well, and we regard $q=d+s+b-1$ as a function of $d$.
Since $|X\cap Y|\ge0$, only the values $d\ge s+1$ occur.

If $s=1$, then this lower bound contradicts the upper bound $b+2$ in Lemma~\ref{lem:pivot} unless $b$ is small.
For example, let $d\ge3$. We have $h=\binom{b+2}2$, $q=d+b$, and $\lambda\le4$, so $\rho(d)>hd/q-4$, where $hd/q\ge\frac{3(b+1)(b+2)}{2(b+3)}$ is about $\frac32b$ for large $b$.
Thus only small values of $b$ need additional arguments in this case.

Part~(ii) of the next lemma allows us to treat all values of $d$ together when $s$ and $b$ are fixed.

\begin{lemma}\label{lem:core}
The following statements hold.
\begin{enumerate}[label=\textup{(\roman*)}]
\item Some minimum configuration satisfies $|\mathcal{T}|\ge\rho(d)$.
\item For fixed $s$ and $b$, the minimum of $\rho$ over all integers $d\ge s+1$ is attained at the least integer $d\ge s+1$ with $\binom qd/q\ge2+\lambda$, and $\rho$ is nondecreasing from this value on.
\end{enumerate}
\end{lemma}

\begin{proof}
For (i), let $\Omega$ be the family of all minimum configurations and choose $\omega\in\Omega$ at random.
If $X\cap Y=\emptyset$, then $h=\binom qd$ and $|\mathcal{T}|=|\overline{\mathcal{R}}|\ge hd/q+2=\rho(d)$ by~\eqref{eq:pbar}.
Thus we may assume that $X\cap Y\ne\emptyset$.
We apply Lemma~\ref{lem:avg} with $U=Q$, $S(\omega)=X\cap Y$, $k=d-1-s$, $t=d$, and $f_\omega=\mathbf{1}_{\overline{\mathcal{R}}}$.
For a $(d-1-s)$-set $S_0\subseteq Q$ and colors $\alpha\in S_0$ and $\beta\notin S_0$, the Kempe change of $(\alpha\,\beta)$ at $\{x,y\}$ takes the minimum configurations with $X\cap Y=S_0$ bijectively onto those with $X\cap Y=S_0-\alpha+\beta$ by Lemmas~\ref{lem:kempe} and~\ref{lem:conf}\textup{(iii)}.
The family $\Omega$ is invariant under renaming the colors, so by Remark~\ref{rem:avg} we may take for $\eta$ the expected number of active vertices among $x$ and $y$.

For $s\ge2$, we use the trivial upper bound $\eta=2$ on this number.
For $s=1$, the vertex $x$ is active precisely when $\beta\notin X$, which holds for $b+1$ of the $b+2$ choices of $\beta$.
The same holds for $y$, so we may take $\eta=2(b+1)/(b+2)$.
Since there are $h$ sets of size $d$ containing $X\cap Y$, we have $hp_0=\mathbb{E}|\mathcal{T}|$.
In~\eqref{eq:av}, we have $\binom{|U|-k-1}{t-k}=\binom{2s+b-1}{s+1}$ and $h/\binom{2s+b-1}{s+1}=(2s+b)/(s+b-1)$, so that $h\eta/\binom{2s+b-1}{s+1}=\lambda$.
Multiplying~\eqref{eq:av} by $h$ and using~\eqref{eq:pbar}, we obtain
\[
 \mathbb{E}|\mathcal{T}|\ge h\bar p-\lambda\left(1-\frac h{\binom qd}\right)\ge\rho(d).
\]
This proves (i).

For (ii), we compute the difference of two consecutive values of $\rho$.
Increasing $d$ by one also increases $q$ by one. This increases $d/q$ by $(q-d)/(q(q+1))$ and multiplies $\binom qd$ by $(q+1)/(d+1)$.
Thus
\[
 \rho(d+1)-\rho(d)=\frac{(q-d)h}{q+1}\left(\frac1q-\frac{2+\lambda}{\binom qd}\right),
\]
where $q$ on the right side is the value belonging to $d$.
This difference is nonnegative if and only if $\binom qd/q\ge2+\lambda$.
Since $\binom qd/q=\binom{q-1}{q-d-1}/(q-d)$ and $q-d\ge3$ is fixed, this quotient increases with $d$, and (ii) follows.
\end{proof}

By Lemma~\ref{lem:core}, we can fix a minimum configuration with large $|\mathcal{T}|$.
We will change it without changing $X\cap Y$ or $|\mathcal{T}|$.
For a given minimum configuration, let $\defq{\mathcal{S}}$ be the family of all minimum configurations with the same set $X\cap Y$ and the same number $|\mathcal{T}|$.
We will use the following facts for each of these families.
\begin{enumerate}[label=\textup{(E\arabic*)}]
\item For every transposition of two colors in $Q\setminus(X\cap Y)=A+B$, exchanging the paths in any collection of groups takes members of $\mathcal{S}$ to members of $\mathcal{S}$.
This follows from Lemma~\ref{lem:conf}\textup{(iv)} and Lemma~\ref{lem:orbit}\textup{(i)}, applied to the family of all $d$-sets containing $X\cap Y$.
\item In particular, the Kempe change at $\{x,y\}$ of every transposition of two colors in $Q\setminus(X\cap Y)$ takes members of $\mathcal{S}$ to members of $\mathcal{S}$.
\end{enumerate}

Since $s+b-1=q-d\ge3$, it remains to derive a contradiction in each of the following cases.
\begin{enumerate}
\item $s=1$ and $b\ge3$ (Subsection~\ref{subsec:s1}).
\item $b=1$ and $s\ge3$ (Subsection~\ref{subsec:b1}).
\item $s=2$ and $b\ge2$ (Subsection~\ref{subsec:s2}).
\item $s\ge3$ and $b\ge2$ (Subsection~\ref{subsec:sge3}).
\end{enumerate}

\subsection{The case \texorpdfstring{$s=1$}{s = 1} and \texorpdfstring{$b\ge3$}{b at least 3}}\label{subsec:s1}

Let $s=1$. Then $q=d+b$ and $|Q\setminus(X\cap Y)|=b+2$.
For a minimum configuration, let $X\setminus Y=\{\alpha\}$ and $Y\setminus X=\{\beta\}$, and let $F$ be the graph with vertex set $Q\setminus(X\cap Y)=B+\alpha+\beta$ and edge set $\mathcal{T}$.
In Lemma~\ref{lem:pivot}, we have $W=Q\setminus(X\cap Y)$, $X-\alpha=Y-\beta=X\cap Y$, and $F=H$.
Thus every minimum configuration satisfies
\begin{equation}\label{eq:s1upper}
 |\mathcal{T}|=e(F)\le b+2 .
\end{equation}
We first use Lemma~\ref{lem:core} to exclude most values of $b$ and $d$.
For the remaining pairs $(b,d)$, we have $\rho(d)>b+1$, so that equality holds in~\eqref{eq:s1upper} for some minimum configuration.

If $d=2$, then $X\cap Y=\emptyset$ and $|\mathcal{T}|=|\overline{\mathcal{R}}|\ge\binom q2-\binom{q-1}2+2=q+1=b+3$, contrary to~\eqref{eq:s1upper}.
Thus $d\ge3$.
Recall that $\lambda=2(b+1)/b$. For $d=3$, we have $q=b+3$, $\binom qd/q=(b+1)(b+2)/6$, and
\[
 \rho(3)-(b+2)=\frac{b^2-5b+2}{2(b+3)} .
\]
If $b\ge5$, then $\binom qd/q\ge7>2+\lambda$ for $d=3$. By Lemma~\ref{lem:core}, some minimum configuration satisfies $|\mathcal{T}|\ge\rho(d)\ge\rho(3)>b+2$, contrary to~\eqref{eq:s1upper}.
If $b=4$, then $\binom qd/q=5>2+\lambda$ for $d=3$, so $\rho$ is nondecreasing for $d\ge3$. Since $\rho(5)=535/84>6=b+2$, Lemma~\ref{lem:core} and~\eqref{eq:s1upper} exclude all $d\ge5$. Thus $d\in\{3,4\}$.
Moreover, $\rho(3)=41/7>5=b+1$.
If $b=3$, then $2+\lambda=14/3$, and $\binom qd/q$ equals $2$, $10/3$, and $5$ for $d=2$, $d=3$, and $d=4$, respectively.
By Lemma~\ref{lem:core}, the minimum of $\rho$ is $\rho(4)=92/21>4=b+1$.

It remains to consider the following three cases.
\begin{enumerate}
\item $b=3$, where $d\ge3$ is arbitrary.
\item $b=4$ and $d=3$.
\item $b=4$ and $d=4$.
\end{enumerate}
In the last two cases, and in the first case for small $d$, the two bounds on $|\mathcal{T}|$ do not contradict each other. We therefore have to examine $F$ and the other unused sets more closely.
The rest of this subsection concerns only $b\in\{3,4\}$ and is not used later, so it may be skipped at first reading.

In the first two cases, Lemma~\ref{lem:core} and~\eqref{eq:s1upper} show that some minimum configuration satisfies $|\mathcal{T}|=b+2$, since $|\mathcal{T}|$ is an integer.
We determine the structure of $F$ for such a minimum configuration.
In the third case, we use a different argument that does not need this equality.

\medskip\noindent\emph{Minimum configurations with $|\mathcal{T}|=b+2$.}
Fix a minimum configuration with $|\mathcal{T}|=b+2$ and let $\mathcal{S}$ be the corresponding family.
Recall that $\alpha$ and $\beta$ are the colors of $W=Q\setminus(X\cap Y)$ at $x$ and $y$, respectively, and that $e(F)=b+2=|W|$ for every member of $\mathcal{S}$.

\begin{localclaim}\label{cl:s1a}
For each member of $\mathcal{S}$, neither $\alpha$ nor $\beta$ has degree two in $F$, and they have no common neighbor in $F$.
Suppose in addition that the function $\deg^*_1$ in~\eqref{eq:corrected} is balanced on $W$ and that $d_F(\alpha)\ge d_F(\beta)$.
Then $d_F(\alpha)\ge3$ and $d_F(\beta)\ge1$.
If $d_F(\beta)=1$, then $d_F(\alpha)=3$ and every color in $B$ has degree two in $F$.
\end{localclaim}

\begin{proof}
If $d_F(\alpha)\ge2$, then Lemma~\ref{lem:pv1} gives $e(F-\alpha)\le b-1=e(F)-3$, and hence $d_F(\alpha)\ge3$.
The same holds for $\beta$.
A common neighbor $\gamma$ of $\alpha$ and $\beta$ would belong to $B$, and both $X+\gamma=(X\cap Y)+\alpha+\gamma$ and $Y+\gamma=(X\cap Y)+\beta+\gamma$ would be unused, contrary to Lemma~\ref{lem:conf}\textup{(ii)}.

Suppose that $\deg^*_1$ is balanced on $W$ and that $d_F(\alpha)\ge d_F(\beta)$.
If $d_F(\alpha)\le1$, then every color in $B$ has degree at most two, and hence $2e(F)\le2+2b<2(b+2)$, a contradiction.
Thus $d_F(\alpha)\ge3$ and $\deg^*_1(\alpha)\ge\frac52$.
Since $\deg^*_1$ is balanced, we have $\deg^*_1(\beta)\ge\frac12$ and hence $d_F(\beta)\ge1$.
If $d_F(\beta)=1$, then $\deg^*_1(\beta)=\frac12$, and hence $\deg^*_1(\gamma)\le\frac52$ for every $\gamma\in W$.
Thus $d_F(\alpha)=3$ and every color in $B$ has degree at most two.
Since the sum of the degrees is $2(b+2)=3+1+2b$, every color in $B$ has degree exactly two.
\end{proof}

By Lemma~\ref{lem:bal}\textup{(ii)}, applied as in Case~1 of the proof of Lemma~\ref{lem:pivot}, some member of $\mathcal{S}$ has the property that $\deg^*_1$ is balanced on $W$.
Fix such a member.
By symmetry, we may assume that $d_F(\alpha)\ge d_F(\beta)$, and hence $d_F(\alpha)\ge3$ by Claim~\ref{cl:s1a}.

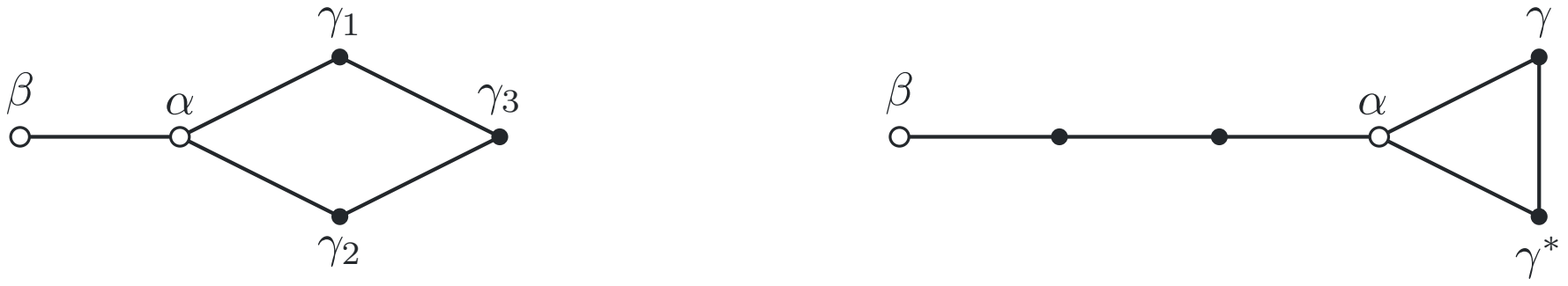
\begin{figure}[!htbp]
\centering
\begin{tikzpicture}[of diagram]
\begin{scope}
\coordinate (b) at (0,.6); \coordinate (a) at (1.2,.6); \coordinate (c) at (2.4,1.2); \coordinate (e) at (2.4,0); \coordinate (f) at (3.6,.6);
\draw[of edge] (b)--(a)--(c)--(f)--(e)--(a);
\foreach \n in {c,e,f} \node[of vertex] at (\n) {};
\foreach \n in {a,b} \node[of open vertex] at (\n) {};
\node[above] at (0,.7) {$\beta$}; \node[above] at (1.2,.7) {$\alpha$}; \node[above] at (2.4,1.28) {$\gamma_1$}; \node[below] at (2.4,-.08) {$\gamma_2$}; \node[above] at (3.6,.7) {$\gamma_3$};
\node[of panel] at (1.8,-.95) {(a) $b=3$};
\end{scope}
\begin{scope}[xshift=6.6cm]
\coordinate (b) at (0,.6); \coordinate (u) at (1.2,.6); \coordinate (v) at (2.4,.6); \coordinate (a) at (3.6,.6); \coordinate (c) at (4.8,1.2); \coordinate (e) at (4.8,0);
\draw[of edge] (b)--(u)--(v)--(a)--(c)--(e)--(a);
\foreach \n in {u,v,c,e} \node[of vertex] at (\n) {};
\foreach \n in {a,b} \node[of open vertex] at (\n) {};
\node[above] at (0,.7) {$\beta$}; \node[above] at (3.55,.7) {$\alpha$}; \node[above] at (4.8,1.28) {$\gamma$}; \node[below] at (4.8,-.08) {$\gamma^*$};
\node[of panel] at (2.4,-.95) {(b) $b=4$, $d=3$, and $\alpha\beta\notin E(F)$};
\end{scope}
\end{tikzpicture}
\caption{The graphs $F$ that remain to be excluded in the cases $b=3$ and $b=4$, $d=3$. The open vertices are the colors $\alpha$ and $\beta$ of $W$ at $x$ and $y$, and the filled vertices are the colors of $B$. Applying the Kempe change of $(\beta\,\gamma_3)$ at $y$ in~(a) or of $(\alpha\,\gamma)$ at $x$ in~(b) leads to a contradiction to Claim~\ref{cl:s1a}.}
\label{fig:small}
\end{figure}

\medskip\noindent\emph{The case $b=3$.}
Here $|B|=3$ and $e(F)=5$.
If $\alpha\beta\notin E(F)$, then $N_F(\alpha)=B$, and a neighbor of $\beta$ would be a common neighbor of $\alpha$ and $\beta$, contrary to Claim~\ref{cl:s1a}.
Hence $\alpha\beta\in E(F)$, and $\alpha$ has at least two neighbors in $B$.
Since $N_F(\alpha)\cap B$ and $N_F(\beta)\cap B$ are disjoint, we have $d_F(\beta)\le2$.
By Claim~\ref{cl:s1a}, it follows that $d_F(\beta)=1$ and $d_F(\alpha)=3$, and every color in $B$ has degree two.
Write $B=\{\gamma_1,\gamma_2,\gamma_3\}$ with $N_F(\alpha)=\{\beta,\gamma_1,\gamma_2\}$.
The color $\gamma_3$ is adjacent neither to $\alpha$ nor to $\beta$, so $N_F(\gamma_3)=\{\gamma_1,\gamma_2\}$; see Figure~\ref{fig:small}(a).

Apply the Kempe change of $(\beta\,\gamma_3)$ at $y$.
Only $y$ is active, so at most one edge of $F$ is replaced.
In the resulting member of $\mathcal{S}$, the colors of $W$ at $x$ and $y$ are $\alpha$ and $\gamma_3$, respectively.
Since at most one of the four edges $\alpha\gamma_1,\alpha\gamma_2,\gamma_3\gamma_1,\gamma_3\gamma_2$ is removed, at least one of $\gamma_1$ and $\gamma_2$ is still a common neighbor of $\alpha$ and $\gamma_3$, contrary to Claim~\ref{cl:s1a}.

\medskip\noindent\emph{The case $b=4$ and $d=3$.}
Here $q=7$, $X\cap Y=\{\alpha^*\}$ for some color $\alpha^*$, and $|\overline{\mathcal{R}}|\ge\binom73-\bigl(\binom63-2\bigr)=17$.
In every member of $\mathcal{S}$, exactly $|\mathcal{T}|=6$ unused triples contain $\alpha^*$, that is, $\deg_{\overline{\mathcal{R}}}(\alpha^*)=6$.
Moreover, $\sum_{\gamma\in Q}\deg_{\overline{\mathcal{R}}}(\gamma)=3|\overline{\mathcal{R}}|\ge51$.
To bound the degrees of the other colors in $\overline{\mathcal{R}}$, we apply~\eqref{eq:s1upper} to minimum configurations in which these colors take the place of $\alpha^*$.

\begin{localclaim}\label{cl:s1b}
For each member of $\mathcal{S}$, we have $\deg_{\overline{\mathcal{R}}}(\alpha),\deg_{\overline{\mathcal{R}}}(\beta)\le7$ and $\deg_{\overline{\mathcal{R}}}(\gamma)\le8$ for all $\gamma\in B$.
Furthermore, at least three colors $\gamma\in B$ satisfy $\deg_{\overline{\mathcal{R}}}(\gamma)=8$.
For each such color $\gamma$, the Kempe change of $(\alpha\,\gamma)$ at $x$ either leaves $F$ unchanged or replaces one edge $\gamma\gamma^*$ of $F$ by $\alpha\gamma^*$.
\end{localclaim}

\begin{proof}
Let $\gamma\in Q-\alpha^*$.
The Kempe change of $(\alpha^*\,\gamma)$ at $\{x,y\}$ yields a minimum configuration with $X\cap Y=\{\gamma\}$, in which at most six unused triples contain $\gamma$ by~\eqref{eq:s1upper}.
Only $y$ is active if $\gamma=\alpha$, only $x$ is active if $\gamma=\beta$, and both are active if $\gamma\in B$.
Each replacement changes the number of unused triples containing $\gamma$ by at most one.
Thus $\deg_{\overline{\mathcal{R}}}(\alpha),\deg_{\overline{\mathcal{R}}}(\beta)\le7$, and $\deg_{\overline{\mathcal{R}}}(\gamma)\le8$ for $\gamma\in B$.
Since $\deg_{\overline{\mathcal{R}}}(\alpha^*)=6$, the sum of all degrees is at most $6+2\cdot7+4\cdot8=52$, whereas we have seen that it is at least $51$.
Hence at most one color $\gamma\in B$ satisfies $\deg_{\overline{\mathcal{R}}}(\gamma)<8$.

Let $\gamma\in B$ with $\deg_{\overline{\mathcal{R}}}(\gamma)=8$.
After the Kempe change of $(\alpha\,\gamma)$ at $x$, the color of $W$ at $x$ is $\gamma$, so the degree of $\gamma$ in the new family of unused triples is at most $7$ by the first part of the claim.
Thus the degree of $\gamma$ decreases, and at least one replacement occurs.
Since only $x$ is active, there is exactly one replacement, and it replaces an unused triple containing $\gamma$ and avoiding $\alpha$ by its image under $(\alpha\,\gamma)$.
If this triple contains $\alpha^*$, then the corresponding edge $\gamma\gamma^*$ of $F$ is replaced by $\alpha\gamma^*$. Otherwise, $F$ does not change.
\end{proof}

We return to the member of $\mathcal{S}$ fixed after Claim~\ref{cl:s1a}, for which $\deg^*_1$ is balanced on $W$ and $d_F(\alpha)\ge3$.
Suppose first that $\alpha\beta\in E(F)$.
Then the color $\alpha$ has at least two neighbors in $B$, and by Claim~\ref{cl:s1b} one of them, say $\gamma$, satisfies $\deg_{\overline{\mathcal{R}}}(\gamma)=8$.
Apply the Kempe change of $(\alpha\,\gamma)$ at $x$.
The edge $\alpha\gamma$ is fixed by $(\alpha\,\gamma)$, and $\alpha\beta$ is still an edge by Claim~\ref{cl:s1b}.
Now $\gamma$ and $\beta$ are the colors of $W$ at $x$ and $y$, respectively, and $\alpha$ is a common neighbor of $\gamma$ and $\beta$, contrary to Claim~\ref{cl:s1a}.

Suppose next that $\alpha\beta\notin E(F)$.
Then $N_F(\alpha)$ and $N_F(\beta)$ are disjoint subsets of $B$, and $|B|=4$.
By Claim~\ref{cl:s1a}, neither set has size two and neither is empty, so $d_F(\alpha)=3$ and $d_F(\beta)=1$, and every color in $B$ has degree two.
Each color in $B$ has exactly one neighbor in $\{\alpha,\beta\}$, so the edges of $F$ inside $B$ form a perfect matching on $B$.
The neighbor of $\beta$ is matched to a neighbor of $\alpha$, so the other two neighbors of $\alpha$ are matched to each other.
By Claim~\ref{cl:s1b}, one of these two colors, say $\gamma$, satisfies $\deg_{\overline{\mathcal{R}}}(\gamma)=8$.
Let $\gamma^*$ be the other one. Thus $N_F(\gamma)=\{\alpha,\gamma^*\}$ and $\alpha\gamma^*\in E(F)$; see Figure~\ref{fig:small}(b).

Apply the Kempe change of $(\alpha\,\gamma)$ at $x$.
The edge $\alpha\gamma$ is fixed.
The edge $\gamma\gamma^*$ is not replaced by $\alpha\gamma^*$, because $\alpha\gamma^*$ is already an edge of $F$, that is, the corresponding triple is already unused.
By Claim~\ref{cl:s1b}, no edge is added at $\gamma$.
Hence $\gamma$, which is now the color of $W$ at $x$, has degree exactly two, contrary to Claim~\ref{cl:s1a}.

\medskip\noindent\emph{The case $b=4$ and $d=4$.}
Here $q=8$, $|X\cap Y|=2$, $|A|=2$, $|B|=4$, and $|\overline{\mathcal{R}}|\ge\binom84-\bigl(\binom74-2\bigr)=37$.
For $r\in\{0,1,2\}$, let $h_r$ be the number of unused $4$-sets that omit exactly $r$ colors of $X\cap Y$.
Thus $h_0=|\mathcal{T}|\le6$ by~\eqref{eq:s1upper}, and $h_0+h_1+h_2=|\overline{\mathcal{R}}|\ge37$.
We compare the numbers $h_0$ and $h_2$. We first show that $h_2$ is always larger than $h_0$, and then that a suitable Kempe change decreases $h_2-h_0$. This is impossible if we start with a minimum configuration for which $h_2-h_0$ is as small as possible.

\begin{localclaim}\label{cl:s1c}
Every minimum configuration satisfies $h_2-h_0\ge3$.
\end{localclaim}

\begin{proof}
We first show that $2h_0+h_1\le34$.
Write $X\cap Y=\{\alpha_1,\alpha_2\}$, and let $t$ be the number of unused sets containing $\alpha_1$ but not $\alpha_2$.
For each of the six colors $\gamma\notin X\cap Y$, apply the Kempe change of $(\alpha_2\,\gamma)$ at $\{x,y\}$ to the given minimum configuration.
The result satisfies $X\cap Y=\{\alpha_1,\gamma\}$, so, by~\eqref{eq:s1upper}, at most six unused sets contain $\{\alpha_1,\gamma\}$ after the change.
We now count the pairs of a color $\gamma\notin X\cap Y$ and a set containing $\{\alpha_1,\gamma\}$ that is unused in the given configuration, that is, before the changes.
An unused set containing $X\cap Y$ is counted twice, and an unused set containing $\alpha_1$ but not $\alpha_2$ is counted three times, so the number of pairs is $2h_0+3t$.
Exactly one of $x$ and $y$ is active for $\gamma\in A$ and both are active for $\gamma\in B$, so the six changes make at most $2\cdot1+4\cdot2=10$ replacements.
Each replacement changes the number of unused sets containing $\{\alpha_1,\gamma\}$ by at most one.
Hence $2h_0+3t\le6\cdot6+10=46$, that is, $t\le(46-2h_0)/3$.
The same bound holds for the number $h_1-t$ of unused sets containing $\alpha_2$ but not $\alpha_1$.

Therefore, $2h_0+h_1\le2h_0+2\lfloor(46-2h_0)/3\rfloor$.
Increasing $h_0$ by one increases $2h_0$ by two and decreases the floor by at most one, so the right side is nondecreasing in $h_0$.
Since $h_0\le6$, it is at most its value $34$ for $h_0=6$.
Finally, $h_2-h_0=(h_0+h_1+h_2)-(2h_0+h_1)\ge37-34=3$.
\end{proof}

Choose a minimum configuration for which $h_2-h_0$ is as small as possible.
For each of the twelve pairs $(\alpha^*,\gamma)$ with $\alpha^*\in X\cap Y$ and $\gamma\notin X\cap Y$, we apply the Kempe change of $(\alpha^*\,\gamma)$ at $\{x,y\}$ separately to this configuration.
We show that the twelve resulting changes of $h_2-h_0$ have a negative sum.
Each of these Kempe changes replaces $X\cap Y$ by $X'\cap Y'=(X\cap Y)-\alpha^*+\gamma$ and makes some replacements in $\overline{\mathcal{R}}$.
We compute the resulting changes of $h_2-h_0$ in two steps.

In the first step, we replace $X\cap Y$ by $X'\cap Y'$ and do not change $\overline{\mathcal{R}}$.
Let $S\in\overline{\mathcal{R}}$, and consider the twelve pairs $(\alpha^*,\gamma)$.
\begin{enumerate}
\item If $X\cap Y\subseteq S$, then $S$ omits exactly one color of $X'\cap Y'$ for the eight pairs with $\gamma\notin S$, and $X'\cap Y'\subseteq S$ for the other four pairs.
\item If $S\cap X\cap Y=\emptyset$, then $S$ omits exactly one color of $X'\cap Y'$ for the eight pairs with $\gamma\in S$, and $S\cap X'\cap Y'=\emptyset$ for the other four pairs.
\item If $S\cap X\cap Y$ consists of a single color $\alpha_1$, then $X'\cap Y'\subseteq S$ for the three pairs with $\alpha^*\ne \alpha_1$ and $\gamma\in S$, and $S\cap X'\cap Y'=\emptyset$ for the three pairs with $\alpha^*=\alpha_1$ and $\gamma\notin S$. For the other six pairs, $S$ omits exactly one color of $X'\cap Y'$.
\end{enumerate}
Thus the twelve changes of $h_0$ in the first step add up to $-8h_0+3h_1$, and those of $h_2$ add up to $-8h_2+3h_1$.
Consequently, the twelve changes of $h_2-h_0$ in this step add up to $-8(h_2-h_0)$, which is at most $-24$ by Claim~\ref{cl:s1c}.

In the second step, we make the replacements.
The two sets in a replacement contain the same colors of $(X'\cap Y')-\gamma$, and exactly one of them contains $\gamma$.
Thus the numbers of colors of $X'\cap Y'$ that they omit differ by exactly one, and the replacement changes $h_2-h_0$ by at most one.
As in the proof of Claim~\ref{cl:s1c}, the six Kempe changes for each $\alpha^*\in X\cap Y$ make at most $2\cdot1+4\cdot2=10$ replacements, so there are at most $20$ replacements in total.

Hence the sum of the twelve total changes of $h_2-h_0$ is at most $-24+20<0$.
Thus one of the twelve resulting minimum configurations has a smaller value of $h_2-h_0$, a contradiction.
This completes the case $s=1$.

\subsection{The case \texorpdfstring{$b=1$}{b = 1} and \texorpdfstring{$s\ge3$}{s at least 3}}\label{subsec:b1}

Let $b=1$ and $B=\{\gamma\}$. Then $q=d+s$.
Instead of using $\mathcal{T}$, we average over the $d$-sets that contain $(X\cap Y)+\gamma$ and show that at least half of these sets are represented in every minimum configuration, whereas on average more than half of them are unused.

Let $\Omega$ be the family of all minimum configurations and choose $\omega\in\Omega$ at random.
We apply Lemma~\ref{lem:avg} with $U=Q$, $S(\omega)=Q\setminus A=(X\cap Y)+\gamma$, $k=d-s$, $t=d$, and $f_\omega=\mathbf{1}_{\overline{\mathcal{R}}}$.
The $d$-sets containing $(X\cap Y)+\gamma$ are the $\binom{2s}s$ sets $(X\cap Y)+\gamma+T$ with $T\in[A]^s$.
By Lemma~\ref{lem:conf}\textup{(i)}, for every $T\in[A]^s$ there is a minimum configuration with $X\setminus Y=T$ and $Y\setminus X=A\setminus T$ and with the same set $X\cap Y$, color $\gamma$, and family $\overline{\mathcal{R}}$.
By Lemma~\ref{lem:conf}\textup{(ii)}, at most one of $(X\cap Y)+\gamma+T$ and $(X\cap Y)+\gamma+(A\setminus T)$ is unused.
Hence at most half of these sets are unused, and $p_0\le\frac12$.

For $\alpha\in Q\setminus A$ and $\beta\in A$, we use the Kempe change of $(\alpha\,\beta)$ at $\{x,y\}$ as the bijection in (A2).
Exactly one of $x$ and $y$ is active by Lemma~\ref{lem:conf}\textup{(iii)}, so we may take $\eta=1$ by Remark~\ref{rem:avg}.
In~\eqref{eq:av}, we have $\binom{|U|-k-1}{t-k}=\binom{2s-1}s=\frac12\binom{2s}s$.
Together with~\eqref{eq:pbar}, this gives
\[
 \frac12\ge p_0\ge\bar p-\frac2{\binom{2s}s}\Biggl(1-\frac{\binom{2s}s}{\binom qd}\Biggr)\ge\frac d{d+s}-\frac2{\binom{2s}s}+\frac4{\binom qd} .
\]
We show that the right side is greater than $\frac12$, which is a contradiction.

Since $d\ge s+1$, we have $d/(d+s)\ge(s+1)/(2s+1)=\frac12+\frac1{4s+2}$.
If $s\ge4$, then $2/\binom{2s}s<1/(4s+2)$, and hence the right side is greater than $\frac12$.
Indeed, the inequality $2/\binom{2s}s<1/(4s+2)$ holds for $s=4$, since $\binom84=70$, and it follows for larger $s$ by induction, since
\[
 \frac{\binom{2s+2}{s+1}}{\binom{2s}s}=\frac{2(2s+1)}{s+1}>\frac{4s+6}{4s+2}.
\]
If $s=3$, then $\binom{2s}s=20$ and the right side exceeds $\frac12$ by
\[
 \frac d{d+3}-\frac35+\frac4{\binom qd}=\frac{2d-9}{5(d+3)}+\frac4{\binom{d+3}d},
\]
which is positive for $d\ge5$ and equals $3/35$ for $d=4$.
This completes the case $b=1$.

\subsection{The case \texorpdfstring{$s=2$}{s = 2} and \texorpdfstring{$b\ge2$}{b at least 2}}\label{subsec:s2}

Let $s=2$. Then $q=d+b+1$, $|A|=4$, and $\mathcal{T}$ is a family of triples in $A+B$.
Lemma~\ref{lem:pivot} concerns only some of these triples. We therefore count the triples in $\mathcal{T}$ according to their numbers of colors in $B$, and we show that there are fewer of them than the lower bound in Lemma~\ref{lem:core} requires.
We first determine the lower bound for $|\mathcal{T}|$.

By Lemma~\ref{lem:core}\textup{(ii)}, the minimum of $\rho$ is attained at the least integer $d\ge3$ with $\binom qd/q\ge2+\lambda$.
For $d=3$, we have $q=b+4$ and $X\cap Y=\emptyset$.
Hence $h=\binom q3$, $\binom qd/q=(b+3)(b+2)/6$, and $\rho(3)=3\binom q3/q+2=\binom{b+3}2+2$.
If $b\ge4$, then $\lambda=2(b+4)/(b+1)\le16/5$, and for $d=3$ we have $\binom qd/q\ge7>2+\lambda$, so $\rho$ attains its minimum at $d=3$.
If $b=3$, then $2+\lambda=\frac{11}2$ and $\binom qd/q$ is $5$ for $d=3$ and $35/4$ for $d=4$, so the minimum of $\rho$ is $\rho(4)=67/4$.
If $b=2$, then $2+\lambda=6$ and $\binom qd/q$ is $10/3$, $5$, and $7$ for $d=3,4,5$, respectively, so the minimum of $\rho$ is $\rho(5)=149/14$.
Since $|\mathcal{T}|$ is an integer, Lemma~\ref{lem:core} gives a minimum configuration with
\begin{equation}\label{eq:s2lower}
 |\mathcal{T}|\ge11\ \text{ if }b=2,\qquad\text{and}\qquad |\mathcal{T}|\ge\binom{b+3}2+2\ \text{ if }b\ge3.
\end{equation}

Fix such a minimum configuration and let $\mathcal{S}$ be the corresponding family.
For a member of $\mathcal{S}$ and $r\in\{0,1,2,3\}$, let $\defq{\theta_r}$ be the number of triples in $\mathcal{T}$ containing exactly $r$ colors of $B$.
Thus $\theta_0+\theta_1+\theta_2+\theta_3=|\mathcal{T}|$, where the right side is the same for all members of $\mathcal{S}$.
We first obtain restrictions on these four numbers from the absence of a simultaneous extension with $X\ne Y$, from Lemma~\ref{lem:pivot}, and from averaging over $\mathcal{S}$.
We then combine them with~\eqref{eq:s2lower} to derive a contradiction, first for $b\ge5$ and then separately for $b=2$, $3$, and $4$.

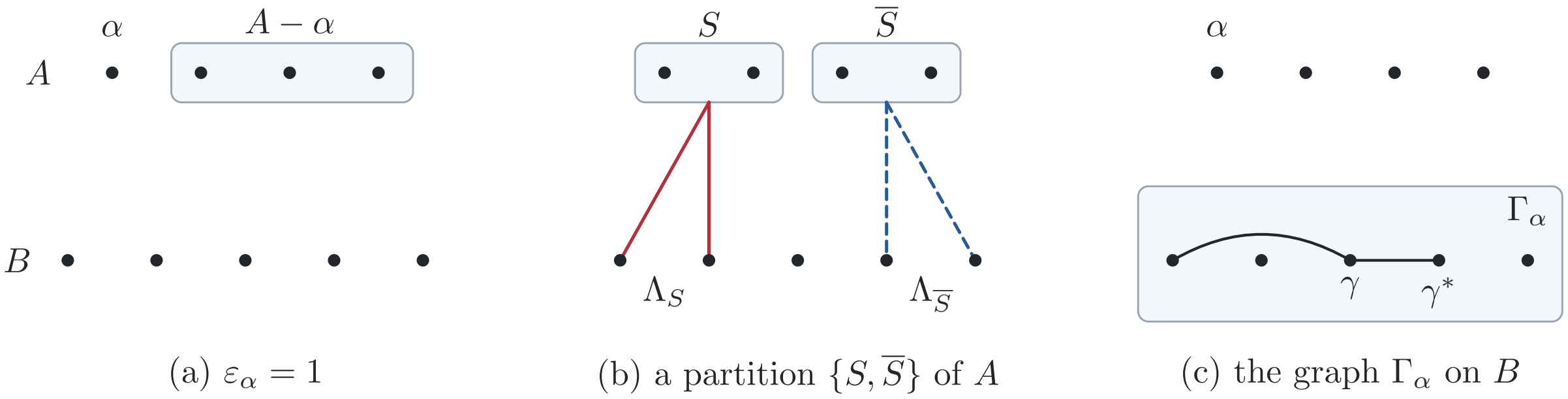
\begin{figure}[!htbp]
\centering
\begin{tikzpicture}[of diagram]
\tikzset{pics/colors/.style={code={
  \foreach \t in {0,1,2,3} \node[of vertex] at (.55+.9*\t,1.9) {};
  \foreach \t in {0,1,2,3,4} \node[of vertex] at (.1+.9*\t,0) {};}}}
\begin{scope}
\draw[of region] (1.15,1.6) rectangle (3.6,2.2);
\pic {colors};
\node[above] at (.55,2.2) {$\alpha$}; \node[above] at (2.35,2.2) {$A-\alpha$};
\node[left] at (0,1.9) {$A$}; \node[left] at (-.2,0) {$B$};
\node[of panel] at (1.9,-1.15) {(a) $\varepsilon_\alpha=1$};
\end{scope}
\begin{scope}[xshift=5.6cm]
\draw[of region] (.25,1.6) rectangle (1.75,2.2); \draw[of region] (2.05,1.6) rectangle (3.55,2.2);
\draw[of red] (1.0,1.6)--(.1,0) (1.0,1.6)--(1.0,0);
\draw[of blue] (2.8,1.6)--(2.8,0) (2.8,1.6)--(3.7,0);
\pic {colors};
\node[above] at (1.0,2.2) {$S$}; \node[above] at (2.8,2.2) {$\overline S$};
\node[below] at (.55,-.1) {$\Lambda_S$}; \node[below] at (3.25,-.1) {$\Lambda_{\overline S}$};
\node[of panel] at (1.9,-1.15) {(b) a partition $\{S,\overline S\}$ of $A$};
\end{scope}
\begin{scope}[xshift=11.2cm]
\draw[of region] (-.25,-.62) rectangle (4.05,.75);
\draw[of edge] (.1,0) to[bend left=30] (1.9,0) (1.9,0)--(2.8,0);
\pic {colors};
\node[above] at (.55,2.2) {$\alpha$};
\node at (3.7,.5) {$\Gamma_\alpha$};
\node[below] at (1.9,-.1) {$\gamma$}; \node[below] at (2.8,-.1) {$\gamma^*$};
\node[of panel] at (1.9,-1.15) {(c) the graph $\Gamma_\alpha$ on $B$};
\end{scope}
\end{tikzpicture}
\caption{The triples in $\mathcal{T}$ that contain at least one color of $A$, for $s=2$ and $b=5$. In each part, the upper row shows the four colors of $A$ and the lower row the colors of $B$. In~(a), the triple $A-\alpha$ belongs to $\mathcal{T}$. In~(b), a solid red line from $S$ to a color $\gamma$ means that $S+\gamma\in\mathcal{T}$, and a dashed blue line from $\overline S$ to $\gamma$ means that $\overline S+\gamma\in\mathcal{T}$. We will show in Claim~\ref{cl:s2a}\textup{(i)} that $\Lambda_S$ and $\Lambda_{\overline S}$ are disjoint. In~(c), each edge $\gamma\gamma^*$ of $\Gamma_\alpha$ stands for a triple $\{\alpha,\gamma,\gamma^*\}\in\mathcal{T}$.}
\label{fig:triples}
\end{figure}

\medskip\noindent\emph{Notation for the triples in $\mathcal{T}$.}
We describe the triples in $\mathcal{T}$ with zero, one, or two colors in $B$ as follows.
\begin{enumerate}
\item The triples without colors in $B$ are of the form $A-\alpha$ with $\alpha\in A$. Let $\varepsilon_\alpha=1$ if $A-\alpha\in\mathcal{T}$, and $\varepsilon_\alpha=0$ otherwise.
\item The triples with one color in $B$ are of the form $S+\gamma$ with $S\in[A]^2$ and $\gamma\in B$.
Let $\Lambda_{S}=\{\gamma\in B:S+\gamma\in\mathcal{T}\}$, and let $\defq{\overline S}=A\setminus S$.
\item The triples with two colors in $B$ are of the form $\{\alpha,\gamma,\gamma^*\}$ with $\alpha\in A$ and $\gamma,\gamma^*\in B$.
Let $\Gamma_\alpha$ be the graph with vertex set $B$ in which $\gamma$ and $\gamma^*$ are adjacent if and only if $\{\alpha,\gamma,\gamma^*\}\in\mathcal{T}$.
\end{enumerate}
Counting these triples, we have
\[
 \sum_{\alpha\in A}\varepsilon_\alpha=\theta_0,\qquad \sum_{S\in[A]^2}|\Lambda_{S}|=\theta_1,\qquad \sum_{\alpha\in A}e(\Gamma_\alpha)=\theta_2.
\]
Figure~\ref{fig:triples} illustrates the notation.

By Lemma~\ref{lem:conf}\textup{(i)}, every partition $\{S,\overline S\}$ of $A$ into two pairs can be realized by a minimum configuration with $X\setminus Y=S$ and $Y\setminus X=\overline S$ without changing $\overline{\mathcal{R}}$.
We therefore consider the sets $\Lambda_{S}$ and $\Lambda_{\overline S}$ together, and we call $|\Lambda_{S}|+|\Lambda_{\overline S}|$ the \defn{total} of the partition.
The next claim shows that these two sets are disjoint, bounds $e(\Gamma_\alpha)$ from above for certain colors $\alpha$, and shows that the colors of the two sets can be redistributed between them.

\begin{localclaim}\label{cl:s2a}
For each member of $\mathcal{S}$ and each partition $\{S,\overline S\}$ of $A$ into two pairs, the following statements hold.
\begin{enumerate}[label=\textup{(\roman*)}]
\item We have $\Lambda_{S}\cap\Lambda_{\overline S}=\emptyset$. Thus the total of the partition is at most $b$, and the sum of the totals of the three partitions of $A$ into two pairs is $\theta_1$.
\item If $\alpha\in S$ and $|\Lambda_{\overline S}|+\varepsilon_\alpha\ge2$, then $e(\Gamma_\alpha)+|\Lambda_{S}|\le b-1$.
\item Let $\Lambda'$ and $\Lambda''$ be any disjoint sets with $\Lambda'+\Lambda''=\Lambda_{S}+\Lambda_{\overline S}$, $|\Lambda'|=|\Lambda_{S}|$, and $|\Lambda''|=|\Lambda_{\overline S}|$.
By exchanging auxiliary paths for transpositions of colors in $B$, we can reach a member of $\mathcal{S}$ in which $\Lambda'$ and $\Lambda''$ take the places of $\Lambda_{S}$ and $\Lambda_{\overline S}$, while all other triples in $\mathcal{T}$ are unchanged.
\end{enumerate}
\end{localclaim}

\begin{proof}
(i) By Lemma~\ref{lem:conf}\textup{(i)}, we may assume that $X\setminus Y=S$ and $Y\setminus X=\overline S$ without changing $\overline{\mathcal{R}}$.
If $\gamma\in\Lambda_{S}\cap\Lambda_{\overline S}$, then $X+\gamma$ and $Y+\gamma$ are both unused, contrary to Lemma~\ref{lem:conf}\textup{(ii)}.

(ii) By Lemma~\ref{lem:conf}\textup{(i)}, we may assume that $X\setminus Y=\overline S$ and $Y\setminus X=S$. Write $S=\{\alpha,\alpha^*\}$ and fix the colors outside $U=B+\alpha^*$.
The colors of $U$ at $x$ and $y$ form the sets $\emptyset$ and $\{\alpha^*\}$, and the fixed parts are $X=(X\cap Y)+\overline S$ and $Y-\alpha^*=(X\cap Y)+\alpha$.
Thus $x$ and $y$ have restricted degrees one and two, and we can apply Lemma~\ref{lem:merge}, since $|U|=b+1\ge3$.
For $\gamma\in U$, the set $\{\gamma\}$ is unused in the subclass of $V$ with fixed part $X$ if and only if $X+\gamma\in\overline{\mathcal{R}}$, that is, if and only if $\gamma\in\Lambda_{\overline S}$, or $\gamma=\alpha^*$ and $\varepsilon_\alpha=1$.
Thus the set $\Lambda$ in Lemma~\ref{lem:merge} has size $|\Lambda_{\overline S}|+\varepsilon_\alpha\ge2$.
The unused pairs in the subclass of $V$ with fixed part $Y-\alpha^*$ are the $e(\Gamma_\alpha)$ edges of $\Gamma_\alpha$ and the pairs $\{\alpha^*,\gamma\}$ with $\gamma\in\Lambda_{S}$.
As in the proof of Lemma~\ref{lem:pv1}, there is no simultaneous extension for these two subclasses, because $\alpha$ belongs to the color-set of $y$ but not to that of $x$.
Hence Lemma~\ref{lem:merge} gives $e(\Gamma_\alpha)+|\Lambda_{S}|\le|U|-2=b-1$.

(iii) It suffices to show that we can interchange any $\gamma\in\Lambda_{S}$ and $\gamma^*\in\Lambda_{\overline S}$, since repeating this gives every partition with the prescribed sizes.
By~(i), $\gamma^*\notin\Lambda_{S}$, so some vertex $z\in V$ represents $(X\cap Y)+S+\gamma^*$.
Let $\tau=(\gamma\,\gamma^*)$. The vertex $z$ is exposed, since $(X\cap Y)+S+\gamma$ is unused.
Moreover, $x$ and $y$ are not $\tau$-active, since $\gamma$ and $\gamma^*$ belong to $B$.
Exchange the auxiliary path that ends at $z$.
Then $(X\cap Y)+S+\gamma^*$ becomes unused and $(X\cap Y)+S+\gamma$ becomes represented.
By property (E1), the result is a member of $\mathcal{S}$, and it has the same sets $A$ and $B$.
By~(i), applied to this member, the set $(X\cap Y)+\overline S+\gamma^*$, which was unused, must now be represented.
Hence the other endvertex of the path is the vertex that represented $(X\cap Y)+\overline S+\gamma$ before the exchange, and the set $(X\cap Y)+\overline S+\gamma$ is now unused.
Thus $\gamma$ and $\gamma^*$ have been interchanged, and no other triple has changed.
\end{proof}

\medskip\noindent\emph{Triples that must be removed.}
Fix $\alpha^*\in A$, and for each $\alpha\in A-\alpha^*$ let $S_\alpha=\{\alpha,\alpha^*\}$, so that $\overline{S_\alpha}=A-\alpha^*-\alpha$.
The three partitions $\{S_\alpha,\overline{S_\alpha}\}$ with $\alpha\in A-\alpha^*$ are all the partitions of $A$ into two pairs.
When we apply the Kempe change of $(\alpha^*\,\gamma)$ with $\gamma\in B$ at $\{x,y\}$, only one of $x$ and $y$ is active, so at most one triple is removed from $\mathcal{T}$.
On the other hand, certain triples must be removed, since there is no simultaneous extension with $X\ne Y$ after the change.
We now define, for each $\alpha\in A-\alpha^*$, a set $B_\alpha$ of colors $\gamma\in B$ with the following property: after a suitable redistribution of the colors of $\Lambda_{S_\alpha}+\Lambda_{\overline{S_\alpha}}$ as in Claim~\ref{cl:s2a}\textup{(iii)}, the Kempe change of $(\alpha^*\,\gamma)$ at $\{x,y\}$ must remove $A-\alpha$ or a triple whose only color in $A$ is $\alpha$.
Since only one triple can be removed, the three sets $B_\alpha$ will turn out to be disjoint.
Let $B_\alpha$ be the union of the following sets.
\begin{enumerate}[label=\textup{(R\arabic*)}]
\item The set $\Lambda_{S_\alpha}+\Lambda_{\overline{S_\alpha}}$, if $\varepsilon_\alpha=1$ and $\Lambda_{S_\alpha}\ne\emptyset$.
\item The set of all colors in $B$ that have a neighbor in $\Lambda_{S_\alpha}+\Lambda_{\overline{S_\alpha}}$ in the graph $\Gamma_\alpha$, if $\Lambda_{\overline{S_\alpha}}\ne\emptyset$.
\end{enumerate}

The reason for these definitions is the following.
After the Kempe change of $(\alpha^*\,\gamma)$ at $\{x,y\}$, the set $A-\alpha^*+\gamma$ takes the place of $A$, and it is partitioned into the pairs $\{\alpha,\gamma\}$ and $\overline{S_\alpha}$.
By Claim~\ref{cl:s2a}\textup{(i)}, no color can then form a triple of $\mathcal{T}$ with both pairs.
In (R1), if $\gamma\in\Lambda_{S_\alpha}$, then the color $\alpha^*$ forms the triple $\{\alpha,\alpha^*,\gamma\}$ with the first pair, and this triple stays in $\mathcal{T}$. Hence the triple $\overline{S_\alpha}+\alpha^*=A-\alpha$ must be removed.
In (R2), if $\gamma$ is adjacent in $\Gamma_\alpha$ to a color $\gamma^*\in\Lambda_{\overline{S_\alpha}}$, then the triple $\overline{S_\alpha}+\gamma^*$ stays in $\mathcal{T}$. Hence the triple $\{\alpha,\gamma,\gamma^*\}$ must be removed.

\begin{localclaim}\label{cl:s2b}
For every member of $\mathcal{S}$ and every $\alpha^*\in A$, the three sets $B_\alpha$ with $\alpha\in A-\alpha^*$ are pairwise disjoint, and hence $\sum_{\alpha\in A-\alpha^*}|B_\alpha|\le b$.
Moreover, if $\alpha\in A-\alpha^*$, $\varepsilon_\alpha=1$, and both $\Lambda_{S_\alpha}$ and $\Lambda_{\overline{S_\alpha}}$ are nonempty, then $\Lambda_{S_\alpha}+\Lambda_{\overline{S_\alpha}}$ is an independent set of $\Gamma_\alpha$.
\end{localclaim}

\begin{proof}
Let $\gamma\in B$, and let $\mathcal{T}'$ be the family of triples obtained from $\mathcal{T}$ by the Kempe change of $(\alpha^*\,\gamma)$ at $\{x,y\}$.
Exactly one of $x$ and $y$ is active, so at most one triple of $\mathcal{T}$ does not belong to $\mathcal{T}'$.
After the change, $A-\alpha^*+\gamma$ and $B-\gamma+\alpha^*$ take the places of $A$ and $B$.
Let $\alpha\in A-\alpha^*$. By Lemma~\ref{lem:conf}\textup{(i)}, we can realize the partition of $A-\alpha^*+\gamma$ into $\{\alpha,\gamma\}$ and $\overline{S_\alpha}$ without changing $\mathcal{T}'$.
Consequently, by Lemma~\ref{lem:conf}\textup{(ii)}, for every $\gamma^*\in B-\gamma+\alpha^*$ at most one of $\{\alpha,\gamma,\gamma^*\}$ and $\overline{S_\alpha}+\gamma^*$ belongs to $\mathcal{T}'$.
We use this observation in two ways, which correspond to (R1) and (R2).
\begin{enumerate}[label=\textup{(\alph*)}]
\item If $\gamma\in\Lambda_{S_\alpha}$ and $\varepsilon_\alpha=1$, then $A-\alpha\notin\mathcal{T}'$.
Indeed, the triples $\{\alpha,\alpha^*,\gamma\}$ and $A-\alpha=\overline{S_\alpha}+\alpha^*$ belong to $\mathcal{T}$.
Since $(\alpha^*\,\gamma)$ fixes $\{\alpha,\alpha^*,\gamma\}$, this triple belongs to $\mathcal{T}'$ by Lemma~\ref{lem:orbit}\textup{(i)}.
Taking $\gamma^*=\alpha^*$ in the observation above, we obtain $A-\alpha\notin\mathcal{T}'$.
\item If $\gamma^*\in\Lambda_{\overline{S_\alpha}}$ and $\gamma\gamma^*\in E(\Gamma_\alpha)$, then $\{\alpha,\gamma,\gamma^*\}\notin\mathcal{T}'$.
Indeed, the triples $\overline{S_\alpha}+\gamma^*$ and $\{\alpha,\gamma,\gamma^*\}$ belong to $\mathcal{T}$, and $\gamma^*\in B-\gamma$.
Since $(\alpha^*\,\gamma)$ fixes $\overline{S_\alpha}+\gamma^*$, this triple belongs to $\mathcal{T}'$, and hence $\{\alpha,\gamma,\gamma^*\}\notin\mathcal{T}'$.
\end{enumerate}

Suppose to the contrary that $\gamma\in B_\alpha\cap B_\beta$ for distinct $\alpha,\beta\in A-\alpha^*$.
Before applying $(\alpha^*\,\gamma)$, we use Claim~\ref{cl:s2a}\textup{(iii)} to redistribute the colors of $\Lambda_{S_\alpha}+\Lambda_{\overline{S_\alpha}}$ between $\Lambda_{S_\alpha}$ and $\Lambda_{\overline{S_\alpha}}$.
If $\gamma$ belongs to $B_\alpha$ by~(R1), we arrange that $\gamma\in\Lambda_{S_\alpha}$, which is possible since $\Lambda_{S_\alpha}\ne\emptyset$.
Otherwise, $\gamma$ belongs to $B_\alpha$ by~(R2), that is, $\gamma$ has a neighbor $\gamma^*\in\Lambda_{S_\alpha}+\Lambda_{\overline{S_\alpha}}$ in $\Gamma_\alpha$.
In this case, we arrange that $\gamma^*\in\Lambda_{\overline{S_\alpha}}$, which is possible since $\Lambda_{\overline{S_\alpha}}\ne\emptyset$.
We make the analogous choice for $\beta$.
Both choices can be made simultaneously, since the partitions $\{S_\alpha,\overline{S_\alpha}\}$ and $\{S_\beta,\overline{S_\beta}\}$ are different and the redistributions change neither the numbers $\varepsilon_\alpha,\varepsilon_\beta$ nor the graphs $\Gamma_\alpha,\Gamma_\beta$.
By (a) and (b), the Kempe change of $(\alpha^*\,\gamma)$ at $\{x,y\}$ now removes from $\mathcal{T}$ either $A-\alpha$ or a triple whose only color in $A$ is $\alpha$, and it also removes either $A-\beta$ or a triple whose only color in $A$ is $\beta$.
These two triples are distinct, but the change removes at most one triple, a contradiction.
Hence the three sets $B_\alpha$ are pairwise disjoint.

Finally, suppose that $\varepsilon_\alpha=1$, that $\Lambda_{S_\alpha}$ and $\Lambda_{\overline{S_\alpha}}$ are nonempty, and that $\gamma\gamma^*$ is an edge of $\Gamma_\alpha$ with $\gamma,\gamma^*\in\Lambda_{S_\alpha}+\Lambda_{\overline{S_\alpha}}$.
By Claim~\ref{cl:s2a}\textup{(iii)}, we may arrange that $\gamma\in\Lambda_{S_\alpha}$ and $\gamma^*\in\Lambda_{\overline{S_\alpha}}$.
By (a) and (b), the Kempe change of $(\alpha^*\,\gamma)$ at $\{x,y\}$ removes both $A-\alpha$ and $\{\alpha,\gamma,\gamma^*\}$, again a contradiction.
\end{proof}

\medskip\noindent\emph{Two inequalities for $\theta_0,\ldots,\theta_3$.}
We next bound a weighted sum of $\theta_0$, $\theta_1$, and $\theta_2$ by applying Lemma~\ref{lem:pivot} to each pair of colors in $A$.

\begin{localclaim}\label{cl:s2c}
Every member of $\mathcal{S}$ satisfies $3\theta_0+4\theta_1+3\theta_2\le12(b+2)$.
\end{localclaim}

\begin{proof}
Fix a member of $\mathcal{S}$. For distinct $\alpha,\beta\in A$, let $m_{\alpha\beta}$ be the number of triples of $\mathcal{T}$ containing $\alpha$ and avoiding $\beta$.
Apply Lemma~\ref{lem:bal}\textup{(i)} with $W=A$ to the unused sets containing $X\cap Y$.
By property (E1), exchanges for transpositions of colors in $A$ take members of $\mathcal{S}$ to members of $\mathcal{S}$. These exchanges preserve each $\theta_r$.
Since $s=2$, each group consists of a single path, and hence its vertices make at most two contributions.
We therefore apply the lemma to the family of all members of $\mathcal{S}$ that can be obtained from the given one by such exchanges.
Thus, without changing any of the numbers $\theta_r$, we may assume that
\[
 |m_{\alpha\beta}-m_{\beta\alpha}|=|\deg_\mathcal{T}(\alpha)-\deg_\mathcal{T}(\beta)|\le2
 \quad\text{for all distinct }\alpha,\beta\in A.
\]

Fix distinct $\alpha,\beta\in A$, and write $A\setminus\{\alpha,\beta\}=\{\alpha^*,\beta^*\}$.
By Lemma~\ref{lem:conf}\textup{(i)}, we can obtain $X\setminus Y=\{\alpha,\alpha^*\}$ and $Y\setminus X=\{\beta,\beta^*\}$ without changing $\mathcal{T}$.
We apply Lemma~\ref{lem:pivot} with $\alpha^*$ and $\beta^*$ in place of $\alpha$ and $\beta$. Since $X-\alpha^*=(X\cap Y)+\alpha$ and $Y-\beta^*=(X\cap Y)+\beta$, we have $e(F)=m_{\alpha\beta}$ and $e(H)=m_{\beta\alpha}$.
If one of $m_{\alpha\beta}$ and $m_{\beta\alpha}$ exceeds $b+2$, then the other is at most $b+1$ by Lemma~\ref{lem:pivot}, and the first is at most $b+3$, since they differ by at most two.
Thus $m_{\alpha\beta}+m_{\beta\alpha}\le2(b+2)$ in all cases.
We sum this inequality over the six unordered pairs $\{\alpha,\beta\}$.
A triple with exactly $k$ colors in $A$ is counted once for each pair consisting of one of these $k$ colors and one of the other $4-k$ colors of $A$, that is, $k(4-k)$ times.
Since the triples counted by $\theta_0$, $\theta_1$, and $\theta_2$ have three, two, and one colors in $A$, respectively, the claim follows.
\end{proof}

To obtain a second estimate, we consider the effect of interchanging a color $\alpha^*\in A$ with a color $\gamma\in B$.
Such a change replaces $A$ by $A-\alpha^*+\gamma$ and $B$ by $B-\gamma+\alpha^*$, and it makes at most one replacement in $\mathcal{T}$.
For $r\in\{0,1,2\}$, let $\theta_{\le r}=\theta_0+\cdots+\theta_r$ be the number of triples in $\mathcal{T}$ with at most $r$ colors in $B$.
We use these three numbers because a replacement changes at most one of them, and only by one.
Since every such change can be reversed, the expected change of $\theta_{\le r}$ is zero for a random member of $\mathcal{S}$ and a random pair $(\alpha^*,\gamma)$. We compute this change in another way and obtain a relation between the numbers $\theta_r$.
Suppose that we only replace $A$ and $B$ and keep $\mathcal{T}$.
Then the sum of the changes of $\theta_{\le r}$ over the $4b$ pairs $(\alpha^*,\gamma)$ is $\zeta_r$, where
\[
 \zeta_0=2\theta_1-3b\theta_0,\qquad \zeta_1=6\theta_2-2(b-1)\theta_1,\qquad \zeta_2=12\theta_3-(b-2)\theta_2,
\]
as we verify in the proof of the next claim.
The coefficients $a_0$, $a_1$, and $a_2$ in this claim will be chosen differently for $b\ge5$ and for $b\in\{3,4\}$.

\begin{localclaim}\label{cl:s2d}
Choose a member of $\mathcal{S}$ at random.
Then $|\mathbb{E}(a_0\zeta_0+a_1\zeta_1+a_2\zeta_2)|\le4b$ for all real numbers $a_0,a_1,a_2$ with $|a_0|,|a_1|,|a_2|\le1$.
\end{localclaim}

\begin{proof}
Let $f=a_0\theta_{\le0}+a_1\theta_{\le1}+a_2\theta_{\le2}$.
For each member of $\mathcal{S}$ and each of the $4b$ pairs $(\alpha^*,\gamma)$ with $\alpha^*\in A$ and $\gamma\in B$, apply the Kempe change of $(\alpha^*\,\gamma)$ at $\{x,y\}$.
By property (E2), the result is a member of $\mathcal{S}$, for which $A-\alpha^*+\gamma$ and $B-\gamma+\alpha^*$ take the places of $A$ and $B$.
Consider the set of all pairs $(\varphi,\{\alpha^*,\gamma\})$ such that $\varphi\in\mathcal{S}$ and, for the sets $A$ and $B$ of $\varphi$, one of $\alpha^*$ and $\gamma$ belongs to $A$ and the other belongs to $B$.
The Kempe changes above define an involution on this set, and the changes of $f$ at a pair and at its image differ only in sign.
Hence the expected change of $f$ is zero if we choose a pair in this set at random.

We compute the change of $f$ in two steps.
In the first step, we keep $\mathcal{T}$ and replace $A$ and $B$ by $A-\alpha^*+\gamma$ and $B-\gamma+\alpha^*$.
Consider a triple $T\in\mathcal{T}$ with $r$ colors in $B$ and $3-r$ colors in $A$.
It has $r+1$ colors in $B-\gamma+\alpha^*$ if $\alpha^*\in T$ and $\gamma\notin T$, which holds for $(3-r)(b-r)$ pairs $(\alpha^*,\gamma)$.
It has $r-1$ colors in $B-\gamma+\alpha^*$ if $\alpha^*\notin T$ and $\gamma\in T$, which holds for $(r+1)r$ pairs $(\alpha^*,\gamma)$.
Otherwise, it still has $r$ colors in $B-\gamma+\alpha^*$.
Thus the number $\theta_{\le r}$ decreases by one for each triple in $\mathcal{T}$ that has $r$ colors in $B$ and $r+1$ colors in $B-\gamma+\alpha^*$, and it increases by one for each triple in $\mathcal{T}$ that has $r+1$ colors in $B$ and $r$ colors in $B-\gamma+\alpha^*$.
Hence the sum of the changes of $\theta_{\le r}$ over all pairs $(\alpha^*,\gamma)$ is $(r+2)(r+1)\theta_{r+1}-(3-r)(b-r)\theta_r=\zeta_r$.

In the second step, we make the replacement, if any.
It replaces a triple by another triple, and the numbers of colors in $B-\gamma+\alpha^*$ in these two triples differ by one.
Therefore, at most one of the three numbers $\theta_{\le r}$ changes, and it changes by one. Hence $f$ changes by at most one in absolute value.

Consequently, for every member of $\mathcal{S}$, the sum of the $4b$ changes of $f$ differs from $a_0\zeta_0+a_1\zeta_1+a_2\zeta_2$ by at most $4b$.
Since the expectation of this sum is zero, the claim follows.
\end{proof}

\medskip\noindent\emph{The case $b\ge5$.}
We apply Claim~\ref{cl:s2d} with
\[
 a_0=\frac{b-5}{3(b+1)},\qquad a_1=\frac{2b-1}{3(b+1)},\qquad a_2=1.
\]
Since $b\ge5$, we have $0\le a_0,a_1,a_2\le1$. The coefficients are chosen such that the weighted sum in Claim~\ref{cl:s2c} appears.
Indeed, substituting $\theta_3=|\mathcal{T}|-\theta_0-\theta_1-\theta_2$, we obtain
\[
 3(b+1)(a_0\zeta_0+a_1\zeta_1+a_2\zeta_2)
 =36(b+1)|\mathcal{T}|-(b+3)(b+4)(3\theta_0+4\theta_1+3\theta_2).
\]
By Claim~\ref{cl:s2d}, the expectation of the left side is at most $3(b+1)\cdot4b=12b(b+1)$.
Using Claim~\ref{cl:s2c} and the bound $|\mathcal{T}|\ge\binom{b+3}2+2$ from~\eqref{eq:s2lower}, we obtain
\[
 36(b+1)\Bigl(\binom{b+3}2+2\Bigr)-12b(b+1)\le12(b+2)(b+3)(b+4),
\]
which simplifies to $b^3-2b^2-9b-18\le0$.
The left side equals $12$ for $b=5$ and is increasing for $b\ge3$, a contradiction.

\medskip\noindent\emph{Balanced members for $b\le4$.}
The rest of this subsection concerns only the small values $b\in\{2,3,4\}$ and is not used later, so it may be skipped at first reading.
For $b\in\{2,3,4\}$, we use the individual numbers $|\Lambda_{S}|$ and $e(\Gamma_\alpha)$ and not only their sums $\theta_1$ and $\theta_2$.
We first show that, without changing $\theta_0,\ldots,\theta_3$, we may assume that the four numbers $e(\Gamma_\alpha)$ are nearly equal and that $|\Lambda_{S}|$ and $|\Lambda_{\overline S}|$ are nearly equal for each partition $\{S,\overline S\}$ of $A$ into two pairs.
As in the proof of Claim~\ref{cl:s2c}, we start from any member of $\mathcal{S}$, consider the members obtained from it by exchanges for transpositions of colors in $A$, and apply Lemma~\ref{lem:bal}\textup{(i)} with $W=A$ to the unused sets in the two disjoint families
\[
 \Bigl\{(X\cap Y)+S+\gamma:S\in[A]^2,\ \gamma\in B\Bigr\}\quad\text{and}\quad\Bigl\{(X\cap Y)+\alpha+\gamma+\gamma^*:\alpha\in A,\ \{\gamma,\gamma^*\}\in[B]^2\Bigr\}.
\]
For $\alpha\in A$, let $\mu_\alpha$ be the sum of $|\Lambda_{S}|$ over the three pairs $S\in[A]^2$ containing $\alpha$. In the two families, the degrees of $\alpha$ are $\mu_\alpha$ and $e(\Gamma_\alpha)$, respectively.
We obtain a member of $\mathcal{S}$ with the same numbers $\theta_0,\ldots,\theta_3$ in which $\mu_\alpha$ and $e(\Gamma_\alpha)$, regarded as functions of $\alpha$, are balanced on $A$.
We call a member of $\mathcal{S}$ in which both functions are balanced on $A$ a \defn{balanced member}.

For a partition $\{S,\overline S\}$ of $A$ into two pairs, we have
\[
 2(|\Lambda_{S}|-|\Lambda_{\overline S}|)=\sum_{\alpha\in S}\mu_\alpha-\sum_{\alpha\in \overline S}\mu_\alpha ,
\]
because every other pair of colors in $A$ contains one color of $S$ and one color of $\overline S$.
Hence, in a balanced member, every partition $\{S,\overline S\}$ of $A$ into two pairs satisfies $\bigl||\Lambda_{S}|-|\Lambda_{\overline S}|\bigr|\le2$.
If $|\Lambda_{S}|-|\Lambda_{\overline S}|=2$, then the two numbers $\mu_\alpha$ with $\alpha\in S$ are equal, the two numbers $\mu_\alpha$ with $\alpha\in \overline S$ are equal, and the former are larger by two.
Then the same identity, applied to each of the other two partitions $\{S',\overline{S'}\}$ of $A$ into two pairs, shows that $|\Lambda_{S'}|=|\Lambda_{\overline{S'}}|$.
We call the two numbers $|\Lambda_{S}|$ and $|\Lambda_{\overline S}|$, written as an ordered pair with the larger number first, the \defn{sizes} of the partition.
We have shown the following.
\begin{enumerate}[label=\textup{(E3)}]
\item In a balanced member, the two sizes of a partition differ by at most two, and if they differ by exactly two, then the two sizes of each other partition are equal.
\end{enumerate}

In the case $b=2$, the existence of a balanced member leads directly to a contradiction.
In the cases $b=3$ and $b=4$, we derive an inequality for the numbers $\theta_0$ and $\theta_1$ of a balanced member.
Since every member of $\mathcal{S}$ has the same numbers as some balanced member, the inequality holds for every member of $\mathcal{S}$.
In all three cases, we use that the total of each partition is at most $b$ by Claim~\ref{cl:s2a}\textup{(i)}, that (E3) restricts the sizes, and that both assertions of Claim~\ref{cl:s2b} hold.
For $b\in\{3,4\}$, we also use the bound on $e(\Gamma_\alpha)$ in Claim~\ref{cl:s2a}\textup{(ii)}.

\medskip\noindent\emph{The case $b=2$.}
Here $\theta_3=0$ and $|\mathcal{T}|\ge11$, so $\theta_0+\theta_1+\theta_2\ge11$, whereas $\theta_0\le4$ and $e(\Gamma_\alpha)\le1$ for each $\alpha\in A$.
Consider a balanced member.
We first show that every partition has total at most one.
A partition with total two has sizes $(1,1)$ or $(2,0)$.

Suppose that some partition $\{S,\overline S\}$ has sizes $(1,1)$.
Then $\Lambda_{S}+\Lambda_{\overline S}=B$.
For each $\alpha\in A$, we apply Claim~\ref{cl:s2b}, where $\alpha^*$ is the other color in the pair containing $\alpha$, and obtain $e(\Gamma_\alpha)=0$ if $\varepsilon_\alpha=1$.
Thus $\varepsilon_\alpha+e(\Gamma_\alpha)\le1$ for each $\alpha\in A$, and hence $\theta_0+\theta_2\le4$.
Since $\theta_1\le3b=6$, this gives $\theta_0+\theta_1+\theta_2\le10$, a contradiction.

Suppose that some partition has sizes $(2,0)$.
By (E3), the other two partitions have sizes $(0,0)$, since sizes $(1,1)$ have just been excluded.
Then $\theta_1=2$ and $\theta_0+\theta_1+\theta_2\le4+2+4=10$, a contradiction.

Hence all totals are at most one, and $\theta_1\le3$.
Since $\theta_0\le4$ and $\theta_2\le4$, it follows that $\theta_0=\theta_2=4$ and $\theta_1=3$.
Thus every graph $\Gamma_\alpha$ consists of a single edge, every $\varepsilon_\alpha$ is $1$, and every total is one.
Choose any $\alpha^*\in A$, and let $\alpha\in A-\alpha^*$.
If $|\Lambda_{S_\alpha}|=1$, then $B_\alpha\ne\emptyset$ by~(R1).
If $|\Lambda_{\overline{S_\alpha}}|=1$, then $B_\alpha$ contains the neighbor in $\Gamma_\alpha$ of the single color in $\Lambda_{S_\alpha}+\Lambda_{\overline{S_\alpha}}$ by~(R2).
Thus the $2$-set $B$ contains three nonempty pairwise disjoint sets $B_\alpha$, a contradiction.

\medskip\noindent\emph{The case $b=3$.}
Here $\theta_3\le1$ and $|\mathcal{T}|\ge17$, so
\begin{equation}\label{eq:b3lower}
 \theta_0+\theta_1+\theta_2\ge16.
\end{equation}
We show that every balanced member satisfies $3\theta_0+5\theta_1<42$ and then apply Claim~\ref{cl:s2d}.
Consider a balanced member.

We first show that no total is three.
By (E3), a partition with total three has sizes $(2,1)$.
Suppose that there is such a partition $\{S,\overline S\}$, where $|\Lambda_{S}|=1$ and $|\Lambda_{\overline S}|=2$.
Then $\Lambda_{S}+\Lambda_{\overline S}=B$, and Claim~\ref{cl:s2b} shows that $e(\Gamma_\alpha)=0$ for every $\alpha\in A$ with $\varepsilon_\alpha=1$.
Hence $\varepsilon_\alpha+e(\Gamma_\alpha)\le3$ for every $\alpha\in A$.
For each $\alpha\in S$, Claim~\ref{cl:s2a}\textup{(ii)} gives $e(\Gamma_\alpha)+1\le b-1=2$, so $e(\Gamma_\alpha)\le1$ and $\varepsilon_\alpha+e(\Gamma_\alpha)\le1$.
If at least two partitions have total three, then the last inequality holds for all $\alpha$ in the union of two distinct pairs, that is, for at least three colors $\alpha\in A$, so $\theta_0+\theta_2\le3\cdot1+3=6$.
Since $\theta_1\le9$, this contradicts~\eqref{eq:b3lower}.
If exactly one partition has total three, then $\theta_1\le3+2+2=7$ and $\theta_0+\theta_2\le2\cdot1+2\cdot3=8$, again contrary to~\eqref{eq:b3lower}.

Hence all totals are at most two, and $\theta_1\le6$.
If $\theta_1\le5$, then $3\theta_0+5\theta_1\le12+25<42$.
Suppose that $\theta_1=6$. Then all totals are two.
By (E3), at most one partition has sizes $(2,0)$, so at least two partitions have sizes $(1,1)$.
If $\theta_0=4$, then for any $\alpha^*\in A$, two of the sets $B_\alpha$ contain the corresponding $2$-sets $\Lambda_{S_\alpha}+\Lambda_{\overline{S_\alpha}}$ by~(R1), which is impossible, since they are disjoint subsets of the $3$-set $B$.
Therefore, $\theta_0\le3$ and $3\theta_0+5\theta_1\le9+30<42$.

Thus $3\theta_0+5\theta_1<42$ holds for every member of $\mathcal{S}$. By~\eqref{eq:b3lower},
\[
 \zeta_1=6\theta_2-4\theta_1\ge6(16-\theta_0-\theta_1)-4\theta_1=96-2(3\theta_0+5\theta_1)>12=4b ,
\]
contrary to Claim~\ref{cl:s2d} with $(a_0,a_1,a_2)=(0,1,0)$.

\medskip\noindent\emph{The case $b=4$.}
Here $\theta_3\le4$ and $|\mathcal{T}|\ge23$, so
\begin{equation}\label{eq:b4lower}
 \theta_0+\theta_1+\theta_2\ge19.
\end{equation}
We show that every balanced member satisfies $\theta_0+2\theta_1\le16$.
Then this inequality holds for every member of $\mathcal{S}$, and by~\eqref{eq:b4lower}
\[
 \zeta_1=6\theta_2-6\theta_1\ge6(19-\theta_0-2\theta_1)\ge18>16=4b ,
\]
contrary to Claim~\ref{cl:s2d} with $(a_0,a_1,a_2)=(0,1,0)$.

Suppose to the contrary that some balanced member satisfies $\theta_0+2\theta_1\ge17$.
Since $\theta_0\le4$, we have $\theta_1\ge7$.

We first exclude partitions with total four.
Such a partition has sizes $(2,2)$ or $(3,1)$ by~(E3), and in both cases Claim~\ref{cl:s2b} shows that $e(\Gamma_\alpha)=0$ for every $\alpha\in A$ with $\varepsilon_\alpha=1$.
If the sizes are $(2,2)$, then Claim~\ref{cl:s2a}\textup{(ii)} gives $e(\Gamma_\alpha)+2\le3$ for every $\alpha\in A$.
Thus $\varepsilon_\alpha+e(\Gamma_\alpha)\le1$ for every $\alpha\in A$, and $\theta_0+\theta_2\le4$. Since $\theta_1\le3b=12$, this contradicts~\eqref{eq:b4lower}.
Hence no partition has sizes $(2,2)$.
If the sizes are $(3,1)$, then each other partition has sizes $(1,1)$ or $(0,0)$ by~(E3), so $\theta_1\le4+2+2=8$ and $\theta_0\ge17-16=1$.
Thus $e(\Gamma_\alpha)=0$ for some $\alpha\in A$.
Since the member is balanced, it follows that $e(\Gamma_\beta)\le2$ for every $\beta\in A$.
Moreover, $e(\Gamma_\beta)=0$ for the $\theta_0$ colors $\beta\in A$ with $\varepsilon_\beta=1$.
Hence $\theta_0+\theta_2\le\theta_0+2(4-\theta_0)\le7$, contrary to~\eqref{eq:b4lower}.

Hence all totals are at most three.
We next exclude partitions with sizes $(2,0)$.
If some partition has sizes $(2,0)$, then each other partition has sizes $(1,1)$ or $(0,0)$ by~(E3), so $\theta_1\le6$, a contradiction.
Therefore, every partition with total two has sizes $(1,1)$, every partition with total three has sizes $(2,1)$, and $\theta_1\in\{7,8,9\}$.
In particular, $\Lambda_{S}$ and $\Lambda_{\overline S}$ are both nonempty if the total is at least two.

Suppose first that $\theta_1=7$.
Then $\theta_0\ge3$, and the three totals are $3,3,1$ or $3,2,2$.
Choose $\alpha^*\in A$ such that $\varepsilon_\alpha=1$ for all $\alpha\in A-\alpha^*$.
By~(R1), $|B_\alpha|\ge|\Lambda_{S_\alpha}+\Lambda_{\overline{S_\alpha}}|$ for each partition $\{S_\alpha,\overline{S_\alpha}\}$ with total at least two.
The two largest totals sum to at least five, contrary to $\sum_{\alpha\in A-\alpha^*}|B_\alpha|\le4$ in Claim~\ref{cl:s2b}.

Thus $\theta_1\in\{8,9\}$, and the totals are $3,3,2$ or $3,3,3$.
We show that one of the numbers $e(\Gamma_\alpha)$ is $4$ and the other three are $2$.
We first bound $\theta_0$ and $\theta_2$.
If two distinct colors $\alpha,\beta\in A$ satisfy $\varepsilon_\alpha=\varepsilon_\beta=1$, choose $\alpha^*\in A\setminus\{\alpha,\beta\}$.
Then $|B_\alpha|+|B_\beta|\ge3+2>4$ by~(R1), contrary to Claim~\ref{cl:s2b}.
Hence $\theta_0\le1$, and $\theta_2\ge18-\theta_1$ by~\eqref{eq:b4lower}.
If a partition has sizes $(2,1)$ and $\alpha$ belongs to the pair $S$ with $|\Lambda_{S}|=1$, then $e(\Gamma_\alpha)+1\le3$ by Claim~\ref{cl:s2a}\textup{(ii)}, so $e(\Gamma_\alpha)\le2$.
Since at least two partitions have sizes $(2,1)$, we have $e(\Gamma_\alpha)\le2$ for at least three colors $\alpha\in A$.
Since the member is balanced, $e(\Gamma_\alpha)\le4$ for the fourth color $\alpha\in A$.
Hence $\theta_2\le3\cdot2+4=10$, and equality holds only if one of the numbers $e(\Gamma_\alpha)$ is $4$ and the other three are $2$.
It therefore suffices to show that $\theta_2\ge10$.

This is clear if $\theta_1=8$.
Let $\theta_1=9$. Then $\theta_2\ge9$ and all totals are three.
If $e(\Gamma_\alpha)=0$ for some $\alpha\in A$, then $e(\Gamma_\beta)\le2$ for all $\beta\in A$, since the member is balanced, and $\theta_2\le6$, a contradiction.
Thus $e(\Gamma_\alpha)\ge1$ for every $\alpha\in A$.
If $\theta_0=1$, let $\alpha_0$ be the color with $\varepsilon_{\alpha_0}=1$ and choose $\alpha^*\in A-\alpha_0$.
Then $|B_{\alpha_0}|\ge3$ by~(R1).
For each of the other two colors $\beta\in A-\alpha^*$, the graph $\Gamma_\beta$ has an edge, and this edge has an endvertex in the $3$-set $\Lambda_{S_\beta}+\Lambda_{\overline{S_\beta}}$, so $B_\beta\ne\emptyset$ by~(R2).
Thus $\sum_{\alpha\in A-\alpha^*}|B_\alpha|\ge5$, contrary to Claim~\ref{cl:s2b}.
Hence $\theta_0=0$, and $\theta_2\ge10$ by~\eqref{eq:b4lower}.

Finally, we derive a contradiction to Claim~\ref{cl:s2b} by showing that the sets $B_\alpha$ are too large.
Let $\alpha\in A$ be the color with $e(\Gamma_\alpha)=4$, and choose $\alpha^*\in A-\alpha$ such that the partition $\{S_\alpha,\overline{S_\alpha}\}$ with $S_\alpha=\{\alpha,\alpha^*\}$ has total three.
We claim that $|B_\alpha|\ge3$.
By~(R2), it suffices to show that at least three vertices of $\Gamma_\alpha$ have a neighbor in the $3$-set $\Lambda_{S_\alpha}+\Lambda_{\overline{S_\alpha}}$.
Otherwise, two vertices of $\Gamma_\alpha$ have no neighbor except possibly the single color $\gamma\in B\setminus(\Lambda_{S_\alpha}+\Lambda_{\overline{S_\alpha}})$.
If $\gamma$ is not one of these two vertices, then every edge of $\Gamma_\alpha$ is incident with $\gamma$, and if $\gamma$ is one of them, then both vertices are isolated in $\Gamma_\alpha$.
In both cases, $\Gamma_\alpha$ has at most three edges, contrary to $e(\Gamma_\alpha)=4$.
For each $\beta\in A\setminus\{\alpha^*,\alpha\}$, we have $e(\Gamma_\beta)=2$ and $|\Lambda_{S_\beta}+\Lambda_{\overline{S_\beta}}|\ge2$.
Two distinct edges of $\Gamma_\beta$ cannot both avoid a $2$-subset of the $4$-set $B$, so $B_\beta\ne\emptyset$ by~(R2).
Thus $\sum_{\beta\in A-\alpha^*}|B_\beta|\ge5>4$, contrary to Claim~\ref{cl:s2b}.
This completes the case $s=2$.

\subsection{The case \texorpdfstring{$s\ge3$}{s at least 3} and \texorpdfstring{$b\ge2$}{b at least 2}}\label{subsec:sge3}

Let $s\ge3$ and $b\ge2$.
As in the case $s=2$, we first determine the lower bound for $|\mathcal{T}|$ given by Lemma~\ref{lem:core}. We then show that $|\mathcal{T}|$ cannot be so large.
We have $2s+b\ge8$ and $\lambda=2(2s+b)/(s+b-1)\le4$.
For $d=s+1$, we have $q=2s+b$ and $X\cap Y=\emptyset$. Since $4\le s+1\le q-4$, we also have $\binom qd/q\ge\binom q4/q>6\ge2+\lambda$.
By Lemma~\ref{lem:core}, $\rho$ attains its minimum at $d=s+1$, where $h=\binom qd$ and $\rho(s+1)=(s+1)h/(2s+b)+2$.
Hence some minimum configuration satisfies $|\mathcal{T}|\ge\rho(s+1)>(s+1)h/(2s+b)$.
Fix such a minimum configuration and let $\mathcal{S}$ be the corresponding family.
Let
\[
 \mu=\frac{|\mathcal{T}|}h>\frac{s+1}{2s+b}
\]
be the proportion of sets in $[Q\setminus(X\cap Y)]^{s+1}$ that belong to $\mathcal{T}$, which is the same for all members of $\mathcal{S}$.

We use two different arguments.
If $b$ is large compared with $s$, we choose the sets $X-\alpha$ and $Y-\beta$ in Lemma~\ref{lem:pivot} such that both graphs have more edges than the lemma allows.
If $b$ is small, we compare an upper bound from Lemma~\ref{lem:move} and a lower bound from Lemma~\ref{lem:spec} on the probability that two random sets are both unused.

\medskip\noindent\emph{The case $b\ge4s+1$.}
We will find two disjoint $(s-1)$-sets $S_1,S_2\subseteq Q\setminus(X\cap Y)$ such that many sets in $\mathcal{T}$ contain $S_1$ and avoid $S_2$, and many sets in $\mathcal{T}$ contain $S_2$ and avoid $S_1$.
After we change the coloring such that $S_1+S_2\subseteq A$, these two families of sets will correspond to the edge sets of the graphs $F$ and $H$ in Lemma~\ref{lem:pivot}.

Starting with $S_1=S_2=\emptyset$, we add one color to $S_1$ and then one color to $S_2$ in each of $s-1$ rounds.
At each stage, let $W=Q\setminus((X\cap Y)+S_1+S_2)$, and for $r\in\{1,2\}$ let
\[
 \mathcal{T}_r=\{T\setminus S_r:T\in\mathcal{T},\ S_r\subseteq T,\ T\cap S_{3-r}=\emptyset\}
 \qquad\text{and}\qquad \mu_r=\frac{|\mathcal{T}_r|}{\binom{|W|}{s+1-|S_r|}}.
\]
Thus $\mu_r$ is the proportion of the $(s+1-|S_r|)$-subsets of $W$ that belong to $\mathcal{T}_r$, and initially $\mu_1=\mu_2=\mu$.
We show that these proportions decrease only slightly.

Consider the round that starts with $|S_1|=|S_2|=s+1-j$, where $3\le j\le s+1$.
Then the members of $\mathcal{T}_1$ and $\mathcal{T}_2$ have size $j$, and $|W|=b+2j-2$.
By property (E1) and Lemma~\ref{lem:orbit}\textup{(i)}, exchanges for transpositions of two colors in $W$ take members of $\mathcal{S}$ to members of $\mathcal{S}$ and do not change $S_1$, $S_2$, $|\mathcal{T}_1|$, or $|\mathcal{T}_2|$.
By Lemma~\ref{lem:bal}\textup{(i)}, applied to the members obtained in this way and to the unused sets in $\{(X\cap Y)+S_2+T:T\in[W]^j\}$, we may therefore assume that the degree function $\deg_{\mathcal{T}_2}$ is balanced on $W$.
Now add to $S_1$ a color $\gamma\in W$ of maximum degree in $\mathcal{T}_1$.
This degree is at least the average degree $j|\mathcal{T}_1|/|W|=\mu_1\binom{|W|-1}{j-1}$.
Since the degree of $\gamma$ is also the size of the new family $\mathcal{T}_1$, which consists of $(j-1)$-subsets of a set of $|W|-1$ colors, the proportion $\mu_1$ does not decrease.
The new family $\mathcal{T}_2$ consists of the members of the old family avoiding $\gamma$.
Since the degree of $\gamma$ in the old family exceeds the average degree by at most two, the number of members of the new family is at least
\[
 |\mathcal{T}_2|-\left(\frac{j|\mathcal{T}_2|}{|W|}+2\right)=\mu_2\binom{|W|-1}j-2=\mu_2\binom{b+2j-3}j-2,
\]
where $W$, $\mathcal{T}_2$, and $\mu_2$ refer to the situation before the addition of $\gamma$.
Thus $\mu_2$ decreases by at most $2/\binom{b+2j-3}j$.

Next we interchange the roles of the two families.
We pass to a member of $\mathcal{S}$ in which $\deg_{\mathcal{T}_1}$ is balanced on the new set $W$, which has $b+2j-3$ colors, and we add to $S_2$ a color of maximum degree in $\mathcal{T}_2$.
Then $\mu_2$ does not decrease. Since the members of $\mathcal{T}_1$ now have size $j-1$, the same calculation shows that $\mu_1$ decreases by at most $2/\binom{b+2j-4}{j-1}$.

After the rounds for $j=s+1,s,\ldots,3$, we have $|S_1|=|S_2|=s-1$, $|W|=b+2$, and
\[
 \mu_1\ge\mu-\sum_{j=3}^{s+1}\frac2{\binom{b+2j-4}{j-1}},\qquad
 \mu_2\ge\mu-\sum_{j=3}^{s+1}\frac2{\binom{b+2j-3}j}.
\]
In both sums, the denominators increase with $j$.
For $j=3$, they are $\binom{b+2}2$ and $\binom{b+3}3\ge\binom{b+2}2$.
For $j=4$, they are at least $\binom{b+4}3\ge2\binom{b+2}2$, since $(b+4)(b+3)\ge6(b+1)$.
Hence, in each sum, the term for $j=3$ is at most $2/\binom{b+2}2$, and each of the other $s-2$ terms is at most $1/\binom{b+2}2$.
Thus each sum is at most $s/\binom{b+2}2$, and
\begin{equation}\label{eq:greedy}
 |\mathcal{T}_r|=\mu_r\binom{b+2}2\ge\mu\binom{b+2}2-s\qquad\text{for }r\in\{1,2\}.
\end{equation}

We next change the coloring so that $S_1+S_2\subseteq A$.
Suppose that some $\gamma\in S_1+S_2$ belongs to $B$.
Since $|A|=2s$ and $|S_1+S_2|=2s-2$, there is a color $\alpha\in A\setminus(S_1+S_2)$.
Apply the Kempe change of $(\alpha\,\gamma)$ at $\{x,y\}$, where exactly one of $x$ and $y$ is active, and keep the sets $S_1$ and $S_2$.
This replaces $A$ by $A-\alpha+\gamma$, preserves $X\cap Y$, and makes at most one replacement, so each of $|\mathcal{T}_1|$ and $|\mathcal{T}_2|$ decreases by at most one.
After at most $2(s-1)$ such changes, we have $S_1+S_2\subseteq A$.

Let $\{\alpha,\beta\}=A\setminus(S_1+S_2)$.
By Lemma~\ref{lem:conf}\textup{(i)}, we may assume that $X\setminus Y=S_1+\alpha$ and $Y\setminus X=S_2+\beta$ without changing $\overline{\mathcal{R}}$.
In Lemma~\ref{lem:pivot}, we then have $W=B+\alpha+\beta=Q\setminus((X\cap Y)+S_1+S_2)$, $X-\alpha=(X\cap Y)+S_1$, and $Y-\beta=(X\cap Y)+S_2$, so $E(F)=\mathcal{T}_1$ and $E(H)=\mathcal{T}_2$.
Thus $\min\{|\mathcal{T}_1|,|\mathcal{T}_2|\}\le b+2$.
Each of the at most $2(s-1)$ changes has decreased $|\mathcal{T}_1|$ and $|\mathcal{T}_2|$ by at most one, so this minimum was at most $b+2+2(s-1)$ before the changes.
Hence~\eqref{eq:greedy} gives
\[
 \mu\binom{b+2}2\le b+2+2(s-1)+s=b+3s.
\]
Since $\mu\ge(s+1)/(2s+b)$, it follows that $(s+1)(b+1)(b+2)\le2(b+2s)(b+3s)$.
To obtain a contradiction, we show that the left side is larger than the right side.
We have
\[
 (s+1)(b+1)(b+2)-2(b+2s)(b+3s)=(s-1)b^2+(3-7s)b+2s+2-12s^2.
\]
For $b\ge4s+1$, this difference is increasing in $b$, since its derivative with respect to $b$ is at least $8s^2-13s+1>0$.
Its value at $b=4s+1$ is $16s^2(s-3)+4>0$.
Hence the difference is positive for all $b\ge4s+1$, a contradiction.

\medskip\noindent\emph{The case $2\le b\le4s$.}
We now estimate the probability that two random $(s+1)$-sets meeting in one color both belong to $\mathcal{T}$.
Lemma~\ref{lem:move} will give an upper bound and Lemma~\ref{lem:spec} a larger lower bound.

We apply Lemma~\ref{lem:move} to $\Omega=\mathcal{S}$ with $U=Q\setminus(X\cap Y)$, $A(\omega)=A$, and $p=2s$, so that $|U|=2s+b$.
For a $2s$-set $A_0\subseteq U$, let $\mathcal{D}(A_0)$ consist of the pairs
\[
 \{(X\cap Y)+S+\gamma,\,(X\cap Y)+(A_0\setminus S)+\gamma\}
 \qquad\text{with }S\in[A_0]^s\text{ and }\gamma\in U\setminus A_0.
\]
There are $\frac12\binom{2s}s$ partitions of $A_0$ into two $s$-sets, so $|\mathcal{D}(A_0)|=\frac b2\binom{2s}s$.
Each set belongs to at most one such pair, since its intersection with $A_0$ determines the partition and its only color in $U\setminus A_0$ is $\gamma$. Thus (D1) holds.
By Lemma~\ref{lem:conf}\textup{(i)} and~(ii), no pair in $\mathcal{D}(A)$ consists of two unused sets, so (D2) holds.
For (D3), let $A_0\in[U]^{2s}$, $\alpha\in A_0$, and $\beta\in U\setminus A_0$.
By Lemma~\ref{lem:kempe} and property (E2), the Kempe change of $(\alpha\,\beta)$ at $\{x,y\}$ is a bijection from the members of $\mathcal{S}$ with $A=A_0$ onto those with $A=A_0-\alpha+\beta$.
Since exactly one of $x$ and $y$ is active, at most one set becomes unused.

Choose a member of $\mathcal{S}$ at random and, independently, choose an ordered pair $(T_1,T_2)$ at random among all pairs of $(s+1)$-subsets of $U$ meeting in one color.
Equivalently, we may choose a random $2s$-set $A_0\subseteq U$, choose a random pair in $\mathcal{D}(A_0)$, delete the colors of $X\cap Y$ from its two sets, and order the two resulting sets at random.
Indeed, the ordered pair $(T_1,T_2)$ determines the set $A_0=T_1\oplus T_2$, the color $\gamma$ with $T_1\cap T_2=\{\gamma\}$, and the set $S=T_1\setminus T_2$.
Let $\xi=\mathbb{P}(T_1,T_2\in\mathcal{T})$. Since $T\in\mathcal{T}$ if and only if $(X\cap Y)+T$ is unused, Lemma~\ref{lem:move} gives
\begin{equation}\label{eq:upperpair}
 \xi\le\frac{2sb/(2s+b)}{\frac b2\binom{2s}s}=\frac{4s}{(2s+b)\binom{2s}s}.
\end{equation}
If the events $T_1\in\mathcal{T}$ and $T_2\in\mathcal{T}$ were independent, then we would have $\xi=\mu^2>(s+1)^2/(2s+b)^2$, which is larger than the right side of~\eqref{eq:upperpair}.
Lemma~\ref{lem:spec} shows that the condition $|T_1\cap T_2|=1$ does not decrease the probability too much.
We apply it to each member of $\mathcal{S}$ with $\mathcal{A}_1=\mathcal{A}_2=\mathcal{T}$, with $s+1$ in place of both $d$ and $\ell$, and with $m=2s+b$.
Its hypotheses hold, since $\mu>(s+1)/(2s+b)$.
Averaging over $\mathcal{S}$, we see that the lower bounds in Lemma~\ref{lem:spec} also hold for the probability $\xi$ defined above.

If $s\ge4$, then $2s+b\le6s\le(s+1)^2$, so $2(s+1)^2-(2s+b)\ge2s+b$, and Lemma~\ref{lem:spec}\textup{(iii)} gives $(2s+b)^2\xi\ge\min\{2s+b,s^2+1\}$.
By~\eqref{eq:upperpair}, we have $(2s+b)^2\xi\le4s(2s+b)/\binom{2s}s$.
Since $\binom{2s}s\ge70$ and $\binom{2s}s>4s$, the right side is less than $2s+b$, and it is at most $24s^2/70<s^2+1$, a contradiction.

If $s=3$, then $b\le12$, $\binom{2s}s=20$, and $(b+6)^2\xi\le3(b+6)/5$ by~\eqref{eq:upperpair}.
By Lemma~\ref{lem:spec}\textup{(i)}, it suffices to show that $16-c_j>3(b+6)/5$ for $1\le j\le4$, where $c_j$ is defined with $4$ in place of both $d$ and $\ell$ and with $m=b+6$.
If $j=1$, or if $j\ge2$ and $16\ge j(b+7-j)$, then $c_j\le|10-b|$ by Lemma~\ref{lem:spec}\textup{(ii)}, and $16-c_j\ge\min\{b+6,26-b\}>3(b+6)/5$, since $b\le12$.
Otherwise, Lemma~\ref{lem:spec}\textup{(ii)} with $r=3$ gives $c_2\le6(b-1)/(b+1)\le66/13$ and $c_j\le\max\{j,3j/(j-1)\}\le9/2$ for $j\in\{3,4\}$.
Since $3(b+6)/5\le54/5$ and $16-66/13-54/5=8/65>0$, we have $16-c_j>3(b+6)/5$ in this case as well, a contradiction.

This completes the case $s\ge3$ and hence the proof of Lemma~\ref{lem:equal}.\hfill\(\square\)

\section[Proof of Lemma~\ref*{lem:unequal}]{Proof of Lemma~\ref{lem:unequal}}\label{sec:unequal}

In this section, we prove Lemma~\ref{lem:unequal}.
We now consider an uncolored edge $xy$ with $d_G(x)>d_G(y)$.
In this case, we need to distinguish $x$ and $y$ from the vertices in two different classes by giving a single color to $xy$.

In Subsection~\ref{subsec:instances}, we describe the setting and choose a counterexample with the least number of colors.
In Subsections~\ref{subsec:common} and~\ref{subsec:symdiff}, we show that if $y$ has degree at least three, then $X$ and $Y$ are disjoint in every configuration and at least nine colors are missing at both $x$ and $y$.
Three cases then remain, which are listed at the end of Subsection~\ref{subsec:symdiff}.
We settle the first two in Subsections~\ref{subsec:marks}--\ref{subsec:disjoint} by considering configurations in which two sets of the form $Y+\gamma$ are unused.
In the last case, $x$ has degree $q-2$ and $y$ has degree two. We treat this case in Subsection~\ref{subsec:extremal}.

\subsection{Instances and a minimum counterexample}\label{subsec:instances}

We will fix colors and thereby pass to partial edge colorings with fewer colors and smaller degrees.
The following setting covers the original coloring and all colorings obtained in this way.

\begin{setting}\label{set:inst}
An \defn{instance} consists of $G$, $xy$, $Q$, and protected classes as in Setting~\ref{set:ext}, where two of these classes, denoted by $V_x$ and $V_y$, have degrees $d=d_G(x)$ and $\ell=d_G(y)$, respectively, and $\ell<d$.
Thus an instance has a configuration, and every admissible coloring satisfies $|X|=d-1$ and $|Y|=\ell-1$.
We write $\defq{\mathcal{R}_x}=\mathcal{R}_{V_x}$ and $\defq{\mathcal{R}_y}=\mathcal{R}_{V_y}$ for the families of represented sets, and $\overline{\mathcal{R}}_y=\overline{\mathcal{R}}_{V_y}$ for the family of unused sets in $V_y$.
A \defn{simultaneous extension of the instance} is a simultaneous extension for $V_x$ and $V_y$.
\end{setting}

In contrast to Section~\ref{sec:equal}, we mostly work with the represented sets instead of the unused sets, because the hypotheses of Lemma~\ref{lem:unequal} bound $|\mathcal{R}_x|=|V_x|$ and $|\mathcal{R}_y|=|V_y|$ from above.

If a color belongs to both $X$ and $Y$, then we can fix it and obtain an instance with fewer colors.

\begin{lemma}\label{lem:fixcommon}
Let $\varphi$ be a configuration of an instance and let $\alpha\in X\cap Y$.
Fixing the color $\alpha$ gives an instance with $q-1$ colors, in which $x$ and $y$ have degrees $d-1$ and $\ell-1$ and the corresponding classes have sizes $\deg_{\mathcal{R}_x}(\alpha)$ and $\deg_{\mathcal{R}_y}(\alpha)$.
If the new instance has a simultaneous extension, then so does the original instance.
\end{lemma}

\begin{proof}
We use Subsection~\ref{subsec:fix} with $U=Q-\alpha$.
The edges of color $\alpha$ at $x$ and $y$ are deleted, so the degrees of $x$ and $y$ decrease by one.
The corresponding classes consist of the vertices of $V_x$ and $V_y$, respectively, whose color-sets contain $\alpha$.
Their sizes are $\deg_{\mathcal{R}_x}(\alpha)$ and $\deg_{\mathcal{R}_y}(\alpha)$.
The set $B$ does not change, so the restriction of $\varphi$ is a configuration of the new instance.
Restoring the edges of color $\alpha$, we obtain a simultaneous extension of the original instance from any simultaneous extension of the new one.
\end{proof}

\medskip\noindent\emph{Proof of Lemma~\ref{lem:unequal}.}
Suppose to the contrary that the lemma is false. Then some instance satisfies the hypotheses of the lemma but has no simultaneous extension. We choose such a counterexample with $q$ minimum.
From now on until the end of Section~\ref{sec:unequal}, all lemmas and claims refer to this counterexample. There are the following exceptions.
Lemma~\ref{lem:freqbound} concerns an arbitrary family of $j$-sets, and Lemma~\ref{lem:mark} concerns an arbitrary admissible coloring.
Lemma~\ref{lem:lower}, the claims in its proof, and Corollary~\ref{cor:easy} concern arbitrary reduced instances as defined in Setting~\ref{set:reduced}.

We have $q\ge d+2\ge5$. For each configuration, let
\[
 \defq{A}=X\oplus Y,\qquad \defq{s}=|Y\setminus X|,\qquad \defq{b}=|B|.
\]
Then $|X\cap Y|=\ell-1-s$ and $b=q-d+1-s$.
In Section~\ref{sec:equal}, the integer $s$ is the same for all minimum configurations, but here it depends on the configuration and may be zero.
For each $s\ge0$, let $\defq{\mathcal{S}_s}$ be the family of all configurations with $|Y\setminus X|=s$.

\subsection{Fixing a common color}\label{subsec:common}

Our first aim is to show that $X$ and $Y$ are disjoint in every configuration if $\ell\ge3$.
To this end, suppose that $X\cap Y\ne\emptyset$ for some configuration, and fix a color $\alpha\in X\cap Y$. If the two classes in Lemma~\ref{lem:fixcommon} satisfy the bounds in Lemma~\ref{lem:unequal}, then the new instance has a simultaneous extension by the minimality of $q$, and so does the original instance, a contradiction.
We therefore look for a configuration and a color $\alpha\in X\cap Y$ whose degrees in $\mathcal{R}_x$ and $\mathcal{R}_y$ are not too large.
The next two lemmas provide such a configuration and such a color in most cases.

\begin{lemma}\label{lem:balfix}
Let $s\ge0$ with $\mathcal{S}_s\ne\emptyset$.
\begin{enumerate}[label=\textup{(\roman*)}]
\item For every transposition $\tau$ of two colors, exchanging the paths in any collection of groups of $\tau$ takes members of $\mathcal{S}_s$ to members of $\mathcal{S}_s$.
\item In every member of $\mathcal{S}_s$ that lexicographically minimizes
\[
 \Bigl(\sum_{\gamma\in Q}\deg_{\mathcal{R}_y}(\gamma)^2,\ \sum_{\gamma\in Q}\deg_{\mathcal{R}_x}(\gamma)^2\Bigr),
\]
the functions $\deg_{\mathcal{R}_y}$ and $\deg_{\mathcal{R}_x}$ are balanced on $Q$.
\end{enumerate}
\end{lemma}

\begin{proof}
As observed before Lemma~\ref{lem:bal}, the exchange leaves $|Y\setminus X|$ and $|B|$ unchanged, which proves (i).

For (ii), we apply Lemma~\ref{lem:bal}\textup{(i)} with $W=Q$, where $\mathcal{C}_1$ and $\mathcal{C}_2$ consist of all pairs $(V_y,S)$ and $(V_x,S)$, respectively, and where we consider the represented sets and make no corrections.
Since each group contains at most two exposed vertices, its vertices make at most two contributions, and (ii) follows.
\end{proof}

The next lemma concerns the two bounds in Lemma~\ref{lem:unequal}, which have the same form.
It states that, for $q\ge7$ and $3\le j\le q-3$, if a family of $j$-sets satisfies such a bound for $q$ colors and its degrees are balanced, then the members containing any given color satisfy the corresponding bound for $q-1$ colors and sets of size $j-1$.

\begin{lemma}\label{lem:freqbound}
Let $q\ge7$ and $3\le j\le q-3$, and let $Q$ be a set of $q$ colors.
Let $\mathcal{A}\subseteq[Q]^j$ with $|\mathcal{A}|\le\binom{q-1}j-1$, and suppose that $\deg_\mathcal{A}$ is balanced on $Q$.
Then $\deg_\mathcal{A}(\gamma)\le\binom{q-2}{j-1}-1$ for every $\gamma\in Q$.
\end{lemma}

\begin{proof}
Let $\gamma\in Q$. Since $\deg_\mathcal{A}$ is balanced, each of the other $q-1$ colors has degree at least $\deg_\mathcal{A}(\gamma)-2$.
Thus
\[
 q\deg_\mathcal{A}(\gamma)-2(q-1)\le\sum_{\alpha\in Q}\deg_\mathcal{A}(\alpha)=j|\mathcal{A}|
 \le j\binom{q-1}j-j=(q-1)\binom{q-2}{j-1}-j.
\]
Since $2\le j-1\le(q-2)-2$, we have
\[
 \binom{q-2}{j-1}+j-2(q-1)
 \ge\binom{q-2}2+3-2(q-1)=\frac{q^2-9q+16}{2}>0.
\]
Combining the two inequalities, we obtain $q\deg_\mathcal{A}(\gamma)<q\binom{q-2}{j-1}$, which proves the lemma.
\end{proof}

\begin{lemma}\label{lem:noI}
If $\ell\ge3$, then every configuration satisfies $X\cap Y=\emptyset$.
\end{lemma}

\begin{proof}
Suppose to the contrary that $X\cap Y\ne\emptyset$ for some configuration, and fix the corresponding value of $s$.
Since $|X\cap Y|=\ell-1-s$, every configuration in $\mathcal{S}_s$ satisfies $X\cap Y\ne\emptyset$.
For each $\alpha\in X\cap Y$, fixing $\alpha$ as in Lemma~\ref{lem:fixcommon} gives an instance with $q-1$ colors and degrees $d-1$ and $\ell-1$, where $2\le \ell-1<d-1\le(q-1)-2$.
It suffices to find a configuration and a color $\alpha\in X\cap Y$ such that
\begin{equation}\label{eq:freeze}
 \deg_{\mathcal{R}_y}(\alpha)\le\binom{q-2}{\ell-1}-1\qquad\text{and}\qquad \deg_{\mathcal{R}_x}(\alpha)\le\binom{q-2}{d-1}-1.
\end{equation}
Indeed, the new instance then satisfies all the hypotheses of Lemma~\ref{lem:unequal}.
By the minimality of $q$, it has a simultaneous extension, and so does the original instance by Lemma~\ref{lem:fixcommon}, a contradiction.

Suppose first that $d\le q-3$.
Then $q\ge d+3\ge7$ and $3\le \ell<d\le q-3$.
By Lemma~\ref{lem:balfix}, there is a configuration in $\mathcal{S}_s$ for which $\deg_{\mathcal{R}_x}$ and $\deg_{\mathcal{R}_y}$ are balanced on $Q$.
By Lemma~\ref{lem:freqbound}, every $\alpha\in X\cap Y$ satisfies~\eqref{eq:freeze}.

It remains to consider the case $d=q-2$, in which Lemma~\ref{lem:freqbound} does not apply to $\mathcal{R}_x$.
We describe $\mathcal{R}_x$ by the graph $\Gamma$ with vertex set $Q$ whose edges are the complements of the members of $\mathcal{R}_x$.
In terms of $\Gamma$, the second inequality in~\eqref{eq:freeze} holds unless $\Gamma$ has the maximum possible number $q-2$ of edges and $\alpha$ is isolated in $\Gamma$.
The first inequality needs an additional argument only if $q=6$; this argument is given in Claim~\ref{cl:q6}.
If every color in $X\cap Y$ is isolated in $\Gamma$, then we obtain a suitable color by exchanging one or two auxiliary paths.

We have $q\ge6$, since $\ell\ge3$, and $b=3-s$.
If $q=6$, then $(d,\ell)=(4,3)$ and $|X\cap Y|=2-s$, so $s\in\{0,1\}$ since $X\cap Y\ne\emptyset$.
In this case, every configuration in $\mathcal{S}_0$ or $\mathcal{S}_1$ satisfies $X\cap Y\ne\emptyset$, so we may choose $s$ anew.
We take $s=1$ if $\mathcal{S}_1\ne\emptyset$ and $s=0$ otherwise.
The reason for this choice is that, if $\mathcal{S}_1=\emptyset$, then $x$ and $y$ are linked for every transposition for which both are active, as we will see in the proof of Claim~\ref{cl:q6}.
For $q\ge7$, we keep the value of $s$ chosen above.

By the definition of $\Gamma$, we have $e(\Gamma)=|\mathcal{R}_x|\le\binom{q-1}{q-2}-1=q-2$, and $d_\Gamma(\alpha)=|\mathcal{R}_x|-\deg_{\mathcal{R}_x}(\alpha)$ for each $\alpha\in Q$.
Choose a member of $\mathcal{S}_s$ that lexicographically minimizes
\begin{equation}\label{eq:twosums}
 \Bigl(\sum_{\gamma\in Q}\deg_{\mathcal{R}_y}(\gamma)^2,\ \sum_{\gamma\in Q}d_\Gamma(\gamma)^2\Bigr).
\end{equation}
Since $|\mathcal{R}_x|$ and $\sum_{\gamma\in Q}\deg_{\mathcal{R}_x}(\gamma)=d|\mathcal{R}_x|$ are fixed, the second sum differs from $\sum_{\gamma\in Q}\deg_{\mathcal{R}_x}(\gamma)^2$ by a constant.
Thus the functions $\deg_{\mathcal{R}_y}$ and $d_\Gamma$ are balanced on $Q$ by Lemma~\ref{lem:balfix}.
Since $\binom{q-2}{d-1}-1=q-3$, the two inequalities in~\eqref{eq:freeze} become
\[
 \deg_{\mathcal{R}_y}(\alpha)\le\binom{q-2}{\ell-1}-1\qquad\text{and}\qquad |\mathcal{R}_x|-d_\Gamma(\alpha)\le q-3 .
\]
If $q\ge7$, then $3\le \ell\le q-3$, and the first inequality holds for every $\alpha\in Q$ by Lemma~\ref{lem:freqbound}.
If $q=6$, then the right side of the first inequality is $5$, and we need the following claim, which we will apply to a color in $X\cap Y$ and a color in $A$.

The proof of this claim concerns only the case $q=6$ and may be skipped at first reading.

\begin{localclaim}\label{cl:q6}
Suppose that $q=6$. Then $\deg_{\mathcal{R}_y}(\alpha)\le5$ for every $\alpha\in Q$ unless the six values of $\deg_{\mathcal{R}_y}$ are $6,5,4,4,4,4$.
In the latter case, for any two prescribed colors, there is a member of $\mathcal{S}_s$ that has the same $X$, $Y$, and $\Gamma$ and the same two sums in~\eqref{eq:twosums} and for which both prescribed colors have degree at most five in $\mathcal{R}_y$.
\end{localclaim}

\begin{proof}
We have $\sum_{\gamma\in Q}\deg_{\mathcal{R}_y}(\gamma)=3|\mathcal{R}_y|\le3\bigl(\binom53-1\bigr)=27$.
If the maximum of $\deg_{\mathcal{R}_y}$ is at least seven, then $\sum_{\gamma\in Q}\deg_{\mathcal{R}_y}(\gamma)\ge7+5\cdot5>27$, since $\deg_{\mathcal{R}_y}$ is balanced.
If the maximum of $\deg_{\mathcal{R}_y}$ is six, then $26=6+5\cdot4\le\sum_{\gamma\in Q}\deg_{\mathcal{R}_y}(\gamma)\le27$.
Since the sum is divisible by three, it equals $27$, and the six values are $6,5,4,4,4,4$.

For the second assertion, we interchange the degrees of a color of degree six and a color of degree four in $\mathcal{R}_y$ by exchanging a single auxiliary path.
By Lemma~\ref{lem:balfix}\textup{(i)}, the resulting coloring belongs to $\mathcal{S}_s$ if this path forms a group by itself.
We therefore consider the graph $J$ with vertex set $Q$ in which two colors $\alpha$ and $\beta$ are adjacent if every group of $(\alpha\,\beta)$ consists of a single auxiliary path.
This condition holds if at most one of $x$ and $y$ is active for $(\alpha\,\beta)$ or if $x$ and $y$ are linked for $(\alpha\,\beta)$.

Let $\alpha\beta\in E(J)$, where $\deg_{\mathcal{R}_y}(\alpha)=6$ and $\deg_{\mathcal{R}_y}(\beta)=4$, and let $\tau=(\alpha\,\beta)$.
We first show that the degrees of $\alpha$ and $\beta$ can be interchanged.
By~\eqref{eq:contributions}, $\deg_{\mathcal{R}_y}(\alpha)-\deg_{\mathcal{R}_y}(\beta)=2$ is the sum of the contributions of the endvertices of all auxiliary paths of $\tau$ to $\mathcal{R}_y$.
Hence the contributions of the endvertices of some path sum to one or two.
Exchanging this path gives a member of $\mathcal{S}_s$, since $\alpha\beta\in E(J)$.
If the sum were one, then this member would satisfy $\deg_{\mathcal{R}_y}(\alpha)=\deg_{\mathcal{R}_y}(\beta)=5$, contrary to the minimality of $\sum_{\gamma\in Q}\deg_{\mathcal{R}_y}(\gamma)^2$.
Thus the sum is two, and both endvertices of this path are exposed vertices of $V_y$.
Exchanging it interchanges $\deg_{\mathcal{R}_y}(\alpha)$ and $\deg_{\mathcal{R}_y}(\beta)$ and leaves $X$, $Y$, $\mathcal{R}_x$, and both sums in~\eqref{eq:twosums} unchanged.

Next we show that $J$ contains a complete bipartite graph with two parts of size three or a complete graph on all six colors.
Each of these graphs remains connected when we delete one color, which will allow us to move the degree six to a suitable color.
If $s=1$, then $|X\cap Y|=1$ and $|A|=|(X\cap Y)+B|=3$.
For each $\alpha\in A$ and $\beta\in (X\cap Y)+B$, exactly one of $x$ and $y$ is active for $(\alpha\,\beta)$, so $J$ contains a complete bipartite graph with parts $A$ and $(X\cap Y)+B$ of size three.
If $s=0$, then $\mathcal{S}_1=\emptyset$ by our choice of $s$.
In this case, $x$ and $y$ are linked for every transposition for which both are active, since otherwise the Kempe change at $x$ alone would give a configuration with $s=1$.
Thus $J$ is a complete graph on six vertices.

In both cases, the complete or complete bipartite graph found in $J$ depends only on $X$ and $Y$, so it does not change when we interchange degrees as above.
If we delete the color of degree five in $\mathcal{R}_y$ from this graph, then the remaining graph is connected, and all of its vertices except the color of degree six in $\mathcal{R}_y$ have degree four in $\mathcal{R}_y$.
Hence, by interchanging degrees successively along a path in this graph, we obtain a member of $\mathcal{S}_s$ in which the color of degree six in $\mathcal{R}_y$ is different from the two prescribed colors.
\end{proof}

We return to the proof of the lemma.
If $|\mathcal{R}_x|\le q-3$, choose any $\alpha\in X\cap Y$.
If $|\mathcal{R}_x|=q-2$ and some $\alpha\in X\cap Y$ has $d_\Gamma(\alpha)\ge1$, choose such an $\alpha$.
In both cases, $|\mathcal{R}_x|-d_\Gamma(\alpha)\le q-3$.
If $q=6$, then by Claim~\ref{cl:q6} we may also assume that $\deg_{\mathcal{R}_y}(\alpha)\le5$, without changing $X$, $Y$, and $\Gamma$.
Thus~\eqref{eq:freeze} holds.

We may therefore assume that $|\mathcal{R}_x|=q-2$ and every color in $X\cap Y$ is isolated in $\Gamma$.
Since $d_\Gamma$ is balanced on $Q$, all degrees in $\Gamma$ are at most two.
We claim that $d_\Gamma(\beta)=2$ for some $\beta\in A$.
Otherwise, the colors in $X\cap Y$, $A$, and $B$ have degrees zero, at most one, and at most two in $\Gamma$, respectively.
Since $|A|=(d-1)+(\ell-1)-2|X\cap Y|=q-\ell-2+2s$ and $2b=6-2s$, we have
\[
 2(q-2)=\sum_{\gamma\in Q}d_\Gamma(\gamma)\le|A|+2b=q+4-\ell,
\]
contrary to $q\ge6$ and $\ell\ge3$.

Choose such a $\beta$ and a color $\alpha\in X\cap Y$.
If $q=6$, then by Claim~\ref{cl:q6} we may assume that $\deg_{\mathcal{R}_y}(\alpha)\le5$ and $\deg_{\mathcal{R}_y}(\beta)\le5$.
We want to replace $\alpha$ by $\beta$ in $X\cap Y$ and then to fix $\beta$.
Let $\tau=(\alpha\,\beta)$. Exactly one of $x$ and $y$ is $\tau$-active.
Let $P_1$ be the auxiliary path containing this vertex.
Exchanging $P_1$ replaces $X\cap Y$ by $(X\cap Y)-\alpha+\beta$, preserves $s$, and makes at most one replacement, at the other endvertex of $P_1$.
\begin{enumerate}
\item If no replacement occurs in $V_y$, then $\deg_{\mathcal{R}_y}(\beta)\le\binom{q-2}{\ell-1}-1$ still holds.
At most one edge of $\Gamma$ changes, so $d_\Gamma(\beta)\ge1$ after the exchange and $\beta$ satisfies~\eqref{eq:freeze}.
\item If a replacement occurs in $V_y$, then $\Gamma$ is unchanged and $d_\Gamma(\beta)=2$.
Thus $\beta$ satisfies~\eqref{eq:freeze} unless $\deg_{\mathcal{R}_y}(\beta)$ now exceeds $\binom{q-2}{\ell-1}-1$.
In this exceptional case, the exchange increases $\deg_{\mathcal{R}_y}(\beta)$ by one and decreases $\deg_{\mathcal{R}_y}(\alpha)$ by one.
\end{enumerate}
In the exceptional case, we look for a second auxiliary path $P_2$. We will see that exchanging $P_2$ alone gives a suitable color or, if not, that exchanging both paths does, because their effects on the degrees of $\alpha$ and $\beta$ in $\mathcal{R}_y$ cancel.
Return to the configuration before exchanging $P_1$ and choose an edge $\beta\gamma$ of $\Gamma$.
The set $Q\setminus\{\beta,\gamma\}$ belongs to $\mathcal{R}_x$, whereas its image $Q\setminus\{\alpha,\gamma\}$ does not, since $\alpha$ is isolated in $\Gamma$.
Thus the vertex of $V_x$ representing $Q\setminus\{\beta,\gamma\}$ is exposed.
Let $P_2$ be its auxiliary path.
Since the endvertices of $P_1$ are a free vertex and a vertex of $V_y$, we have $P_2\ne P_1$.
The path $P_1$ contains the only $\tau$-active vertex among $x$ and $y$, so $P_2$ contains neither $x$ nor $y$.

Exchanging $P_2$ alone leaves $X$ and $Y$ unchanged and changes $\Gamma$.
In particular, it replaces $\beta\gamma$ by $\alpha\gamma$ in $\Gamma$.
Thus $\alpha\in X\cap Y$ and $d_\Gamma(\alpha)\ge1$.
If $\deg_{\mathcal{R}_y}(\alpha)\le\binom{q-2}{\ell-1}-1$ still holds, then $\alpha$ satisfies~\eqref{eq:freeze}.
Otherwise, the other endvertex of $P_2$ belongs to $V_y$, and the exchange increases $\deg_{\mathcal{R}_y}(\alpha)$ by one and decreases $\deg_{\mathcal{R}_y}(\beta)$ by one.
Now exchange both $P_1$ and $P_2$ in the original configuration, which is possible by Lemma~\ref{lem:swap}.
The two changes of the degrees of $\beta$ and $\alpha$ in $\mathcal{R}_y$ cancel, so $\deg_{\mathcal{R}_y}(\beta)\le\binom{q-2}{\ell-1}-1$.
Moreover, $\beta\in X\cap Y$ after the exchange, and $d_\Gamma(\beta)=1$, since only $P_2$ changes $\Gamma$.
Hence $\beta$ satisfies~\eqref{eq:freeze}, which completes the proof.
\end{proof}

\subsection{\texorpdfstring{A lower bound on $|B|$ for $\ell\ge3$}{A lower bound on |B| for l at least 3}}\label{subsec:symdiff}

Suppose that $\ell\ge3$. By Lemma~\ref{lem:noI}, $X\cap Y=\emptyset$ in every configuration.
Thus $s=\ell-1\ge2$, $A=X+Y$, and $|A|=d+\ell-2\ge5$.
In particular, $b=q-|A|$ is independent of the configuration.
We next prove a lower bound on $b$, which will be used in Subsection~\ref{subsec:disjoint}.
We compare an upper and a lower bound on the probability that two random sets meeting in one color are both unused, as in Subsection~\ref{subsec:sge3}.

\begin{lemma}\label{lem:disjoint}
If $\ell\ge3$, then $b\ge9$, and hence $d\le q-3$.
\end{lemma}

\begin{proof}
We first show that $x$ and $y$ are linked for every transposition $(\alpha\,\beta)$ with $\alpha\in X$ and $\beta\in Y$.
Otherwise, the Kempe change at $x$ alone would give a configuration in which $\beta$ belongs to both color-sets, contrary to Lemma~\ref{lem:noI}.
By Lemma~\ref{lem:kempe}, the Kempe change of such a transposition at $x$ makes no replacement and changes the color-sets of $x$ and $y$ to $X-\alpha+\beta$ and $Y-\beta+\alpha$, respectively.
By repeating such changes, we can realize every $S\subseteq A$ with $|S|=d-1$ and its complement $A\setminus S$ as the color-sets of $x$ and $y$, respectively, without changing $\mathcal{R}_x$ or $\mathcal{R}_y$.
Consequently, for each such set $S$ and each $\gamma\in B$, at least one of $S+\gamma\in\mathcal{R}_x$ and $(A\setminus S)+\gamma\in\mathcal{R}_y$ holds, since there is no simultaneous extension.

Choose a configuration at random.
Independently, choose an ordered pair $(T_1,T_2)\in[Q]^d\times[Q]^\ell$ with $|T_1\cap T_2|=1$ at random.
Let $\xi$ be the probability that $T_1$ is unused in $V_x$ and $T_2$ is unused in $V_y$.

To bound $\xi$ from above, we apply Lemma~\ref{lem:move} to the family of all configurations, where $U=Q$, $A(\omega)=A$, and $p=|A|$.
For each set $A_0\subseteq Q$ with $|A_0|=|A|$, let $\mathcal{D}(A_0)$ consist of the pairs
\[
 \bigl\{(V_x,S+\gamma),(V_y,(A_0\setminus S)+\gamma)\bigr\}
 \qquad\text{with }S\in[A_0]^{d-1}\text{ and }\gamma\in Q\setminus A_0.
\]
There are $\binom{|A|}{d-1}b$ such pairs.
Each of the two sets determines $\gamma$ and the partition of $A_0$, so it belongs to only one pair. Thus (D1) holds.
By the first paragraph of the proof, no pair in $\mathcal{D}(A)$ consists of two unused sets, so (D2) holds.
For (D3), let $\alpha\in A_0$ and $\beta\in Q\setminus A_0$, and apply the Kempe change of $(\alpha\,\beta)$ at $\{x,y\}$ to each configuration with $X+Y=A_0$.
By Lemma~\ref{lem:kempe}, this gives a bijection from these configurations onto those with $X+Y=A_0-\alpha+\beta$.
Since exactly one of $x$ and $y$ is active, at most one set becomes unused.

Choosing a random set $A_0\in[Q]^{|A|}$ and then a random pair in $\mathcal{D}(A_0)$ gives the same distribution as the choice of $(T_1,T_2)$ above.
Indeed, the choices are determined by $A_0=T_1\oplus T_2$, $S=T_1\setminus T_2$, and $\{\gamma\}=T_1\cap T_2$.
It follows from Lemma~\ref{lem:move} that
\[
 \xi\le\frac{|A|(q-|A|)/q}{\binom{|A|}{d-1}\,b}=\frac{|A|}{q\,\binom{|A|}{d-1}} .
\]
Since $d-1\ge2$, $|A|-(d-1)=\ell-1\ge2$, and $|A|\ge5$, we have $\binom{|A|}{d-1}\ge\binom{|A|}2>|A|$.

On the other hand, by the bounds on $|V_x|$ and $|V_y|$, the proportion of sets in $[Q]^d$ that are unused in $V_x$ is greater than $d/q$, and the proportion of sets in $[Q]^\ell$ that are unused in $V_y$ is greater than $\ell/q$.
If $b=1$, then $q=|A|+1=d+\ell-1$.
Since $T_1$ is a random $d$-subset and $T_2$ is a random $\ell$-subset of $Q$, we have $\xi>d/q+\ell/q-1=1/q$, contrary to the upper bound on $\xi$.

Suppose that $2\le b\le8$.
For each configuration, we apply Lemma~\ref{lem:spec}\textup{(iii)} to the two families of unused sets, where $m=q$.
Averaging over all configurations and using the upper bound on $\xi$, we obtain
\[
 \frac{|A|q}{\binom{|A|}{d-1}}\ge q^2\xi\ge\min\{q,\ 2d\ell-q,\ d\ell-|A|\}.
\]
Since $(d-3)(\ell-3)\ge0$, we have $d\ell\ge3(|A|-1)$.
Consequently, $2d\ell-q\ge6|A|-6-(|A|+8)=5|A|-14\ge11$, $d\ell-|A|\ge2|A|-3\ge7$, and $q\ge7$.
On the other hand, since $\binom{|A|}{d-1}\ge\binom{|A|}2$, $q\le|A|+8$, and $|A|\ge5$, we have
\[
 \frac{|A|q}{\binom{|A|}{d-1}}\le\frac{2q}{|A|-1}\le\frac{2(|A|+8)}{|A|-1}\le\frac{13}2,
\]
a contradiction. Hence $b\ge9$.
Since $b=q-d+1-s$ and $s\ge2$, it follows that $d=q+1-s-b\le q-10$.
\end{proof}

By Lemmas~\ref{lem:noI} and~\ref{lem:disjoint}, it remains to consider the following three cases.
\begin{enumerate}
\item $\ell=2$ and $d\le q-3$ (Subsection~\ref{subsec:e2}).
\item $3\le \ell<d\le q-3$, $X\cap Y=\emptyset$ in every configuration, and $b\ge9$ (Subsection~\ref{subsec:disjoint}).
\item $\ell=2$ and $d=q-2$ (Subsection~\ref{subsec:extremal}).
\end{enumerate}

\subsection{Marked unused sets}\label{subsec:marks}

In each of the three remaining cases, we consider configurations in which one or two sets of the form $Y+\gamma$ are unused in $V_y$.
For each configuration, let
\[
 \defq{W}=Q\setminus Y,\qquad \defq{m}=|W|=q-\ell+1,\qquad \defq{\Lambda}=\{\gamma\in W:Y+\gamma\notin\mathcal{R}_y\}.
\]
Thus $\Lambda$ consists of the colors missing at $y$ that give an unused color-set in $V_y$.
If $\gamma\in \Lambda\cap B$, then $\gamma$ is missing at both $x$ and $y$, and $Y+\gamma$ is unused.
Since there is no simultaneous extension, the set $X+\gamma$ must be represented in $V_x$.

A single unused set of this kind gives only one represented set.
If two sets $Y+\gamma$ and $Y+\gamma^*$ are unused, then we obtain much more: we can fix all the colors in $Y$ and all but one of the colors in $X\setminus Y$, so that $x$ has restricted degree two and $y$ has restricted degree one, and apply Lemma~\ref{lem:merge} with the roles of $x$ and $y$ interchanged. The two unused sets are needed for the hypothesis $|\Lambda|\ge2$ of this lemma.
In this way, we will see that a large proportion of the $d$-sets $T$ with $T\cap Y=X\cap Y$ are represented in $V_x$.
To find configurations with two such sets and to average over them, we must keep these sets unused while we change the coloring. We therefore mark them and move the marks together with the colors.

When we apply a transposition $\tau$ at a subset of $\{x,y\}$, we want the images of one or two given unused sets under $\tau$ to be unused again.
The Kempe change at $x$ or $y$ alone does not guarantee this, so we exchange some further auxiliary paths.

\begin{definition}\label{def:mark}
Let $\varphi$ be an admissible coloring.
A \defn{mark} is a pair $(V,S)$ consisting of a protected class $V$ and a set $S\in\overline{\mathcal{R}}_V(\varphi)$.
Given a list of distinct marks, we say that $S$ is \defn{marked in $V$} if $(V,S)$ belongs to the list, and \defn{unmarked in $V$} otherwise.

Let $\tau$ be a transposition of two colors and let $Z$ be a set of at most two free vertices.
To \defn{apply $\tau$ at $Z$ and carry the marks}, we exchange the paths in $\mathcal{P}(Z)$ and, for each mark $(V,S)$ with $\tau S\in\mathcal{R}_V(\varphi)$, the auxiliary path containing the vertex that represents $\tau S$ in $V$.
Each of these paths is exchanged once, even if it is selected several times.
We then replace each mark $(V,S)$ by $(V,\tau S)$.
We say that the mark $(V,S)$ \defn{moves} if $\tau S\ne S$, and that it is \defn{fixed} otherwise.
\end{definition}

\begin{figure}[!htbp]
\centering
\begin{tikzpicture}[of diagram]
\tikzset{of slot/.style={of set,minimum width=1.5cm,minimum height=.75cm}}
\begin{scope}
\node[of slot] at (0,0) {}; \node[of slot] at (1.75,0) {}; \node[of slot] at (4.65,0) {}; \node[of slot] at (6.4,0) {};
\node[of mark] at (0,0) {}; \node[of vertex] at (1.62,0) {}; \node[right] at (1.68,0) {$w$};
\node[of vertex] at (4.52,0) {}; \node[right] at (4.58,0) {$w$}; \node[of mark] at (6.4,0) {};
\foreach \u in {0,4.65} {\node[above] at (\u,.4) {$S$}; \node[above] at (\u+1.75,.4) {$\tau S$};}
\draw[of arrow] (2.75,0)--(3.65,0);
\node[of panel] at (3.2,-.85) {(a) $\tau S$ is represented by $w$};
\end{scope}
\begin{scope}[xshift=8.9cm]
\node[of slot] at (0,0) {}; \node[of slot] at (1.75,0) {}; \node[of slot] at (4.65,0) {}; \node[of slot] at (6.4,0) {};
\node[of mark] at (0,0) {}; \node[of mark] at (6.4,0) {};
\foreach \u in {0,4.65} {\node[above] at (\u,.4) {$S$}; \node[above] at (\u+1.75,.4) {$\tau S$};}
\draw[of arrow] (2.75,0)--(3.65,0);
\node[of panel] at (3.2,-.85) {(b) $\tau S$ is unused};
\end{scope}
\end{tikzpicture}
\caption{Carrying a mark $(V,S)$ that moves. A star shows the marked set, a dot shows the vertex of $V$ that represents a set, and a box without a dot stands for an unused set. In~(a), we also exchange the auxiliary path containing $w$. Then $w$ represents $S$, and $\tau S$ becomes unused and is marked. In~(b), no further exchange is needed, and $S$ takes the place of $\tau S$ as an unmarked unused set, provided that $\tau S$ was unmarked.}
\label{fig:marks}
\end{figure}
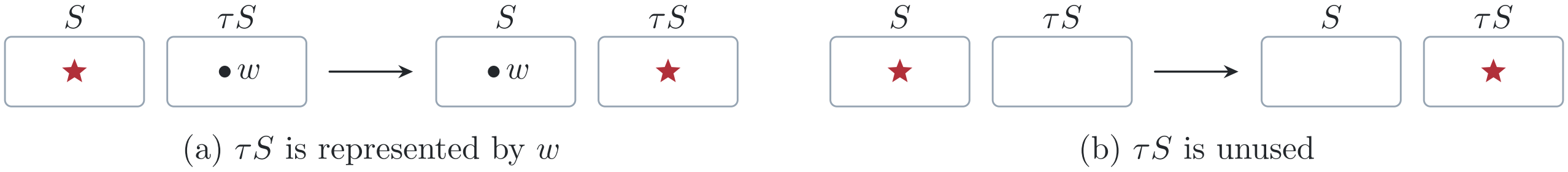

The two possibilities for a mark that moves are shown in Figure~\ref{fig:marks}.

\begin{lemma}\label{lem:mark}
Let $\varphi$ be an admissible coloring with a list of distinct marks, let $\tau$ be a transposition of two colors, and let $Z$ be a set of at most two free vertices.
Let $\varphi'$ be the coloring obtained by applying $\tau$ at $Z$ and carrying the marks.
\begin{enumerate}[label=\textup{(\roman*)}]
\item The coloring $\varphi'$ is admissible, and $\varphi'(z)=\tau\varphi(z)$ for every $z\in Z$.
\item If $(V,S)$ is a mark of $\varphi$, then $\tau S\in\overline{\mathcal{R}}_V(\varphi')$. Thus the new pairs $(V,\tau S)$ are distinct marks of $\varphi'$.
\item Applying $\tau$ at $Z$ to $\varphi'$ and carrying the new marks restores $\varphi$ and its marks.
\item For each class $V$, the family of the unmarked unused sets in $V$ under $\varphi'$ is obtained from the corresponding family under $\varphi$ by replacing some sets by their images under $\tau$.
The total number of these replacements over all classes is at most the number of $\tau$-active vertices in $Z$ plus the number of marks that move.
\end{enumerate}
\end{lemma}

\begin{proof}
Part (i) follows from Lemma~\ref{lem:swap}.
For (ii) and (iii), consider a mark $(V,S)$ of $\varphi$.
If $\tau S$ is represented in $V$ under $\varphi$, then the vertex $w$ representing it is exposed, since $S$ is unused.
After exchanging the auxiliary path of $w$, the vertex $w$ represents $S$ and $\tau S$ is unused.
If $\tau S$ is unused in $V$ under $\varphi$, then both $S$ and $\tau S$ remain unused by Lemma~\ref{lem:orbit}\textup{(i)}.
This proves (ii), since distinct sets have distinct images under $\tau$.
When we apply $\tau$ at $Z$ to $\varphi'$ and carry the new marks, the new mark $(V,\tau S)$ selects the path of the same vertex $w$ in the first case and selects no path in the second.
By Lemma~\ref{lem:swap}\textup{(iii)}, we select precisely the same paths as before, which proves (iii).

For (iv), we count the replacements in the families of unmarked unused sets.
If the path of $w$ is selected because of a mark, then the orbit of $\varphi(w)$ consists of one marked set and one represented set both before and after the exchange.
Thus this path can cause a replacement in an unmarked family only at its other endvertex.
Similarly, a path selected because of a vertex in $Z$ can cause a replacement only at its other endvertex, since the vertex in $Z$ is free.
Consequently, the number of replacements caused by the exchanged paths is at most the number of $\tau$-active vertices in $Z$ plus the number of marks $(V,S)$ for which $\tau S$ is represented in $V$.

Finally, let $(V,S)$ be a mark of $\varphi$ such that $\tau S\ne S$ and $\tau S$ is unused in $V$.
If $\tau S$ is also marked in $V$, then both sets remain unused and marked, and the unmarked family does not change on this orbit.
Otherwise, moving the mark from $S$ to $\tau S$ replaces $\tau S$ by $S$ in the family of unmarked unused sets in $V$.
Thus each such mark causes at most one further replacement, which proves (iv).
\end{proof}

We use marks of the form $(V_y,Y+\gamma)$.
We call a configuration together with a mark $(V_y,Y+\gamma)$, where $\gamma\in \Lambda\cap B$, a \defn{marked configuration}.
We call an ordered pair $(\gamma,\gamma^*)$ of colors a \defn{marked pair} if $\gamma\in \Lambda\cap B$ and $\gamma^*\in \Lambda-\gamma$.
The corresponding marks are $(V_y,Y+\gamma)$ and $(V_y,Y+\gamma^*)$.
Of the two colors, only $\gamma$ is required to be missing at $x$.

In the next five subsections, we settle the cases (1) and (2) listed at the end of Subsection~\ref{subsec:symdiff}.
In Subsection~\ref{subsec:markedpair}, we show that some configuration has a marked pair in these cases.
In Subsection~\ref{subsec:reduced}, we fix all the colors in $Y$ and obtain a lower bound on the size of the resulting subclass of $V_x$ for every configuration with a marked pair.
In Subsection~\ref{subsec:upper}, we prove an upper bound on the average size of this subclass.
We show in Subsections~\ref{subsec:e2} and~\ref{subsec:disjoint} that the two bounds contradict each other.

\subsection{Existence of a marked pair}\label{subsec:markedpair}

Lemma~\ref{lem:one} gives a configuration with a color in $\Lambda\cap B$.
We now use averaging to find a configuration in which $\Lambda$ has a second element.
The assumption $q\ge2\ell+7$ in the next lemma will follow from $b\ge9$ if $\ell\ge3$.

\begin{lemma}\label{lem:two}
If $\ell=2$ or $q\ge2\ell+7$, then some configuration has a marked pair.
\end{lemma}

\begin{proof}
Let $\Omega$ consist of all marked configurations.
Since $|X|=d-1\le q-3$, Lemma~\ref{lem:one}, applied with $j=\ell$ and $V=V_y$, gives $\Omega\ne\emptyset$.
The family $\Omega$ is invariant under renaming the colors.
Since $|\mathcal{R}_y|\le\binom{q-1}\ell-1$ and exactly one unused set is marked, the proportion of $\ell$-subsets of $Q$ that are unused and unmarked in $V_y$ is at least $\ell/q$.

We apply Lemma~\ref{lem:avg} with $U=Q$, $S(\omega)=Y$, $k=\ell-1\ge1$, and $t=\ell$, where $f_\omega$ is the indicator function of the family of unmarked unused sets in $V_y$.
The $\ell$-subsets of $Q$ containing $Y$ are the $m$ sets $Y+\alpha$ with $\alpha\in W$.
Exactly $|\Lambda|-1$ of them are unused and unmarked, so $mp_0=\mathbb{E}(|\Lambda|-1)$.

For $\beta\in Y$ and $\alpha\in W$, we apply $\tau=(\beta\,\alpha)$ at a set $Z$ and carry the mark $(V_y,Y+\gamma)$, where $Z$ is chosen as follows.
\begin{enumerate}
\item If $\alpha\ne \gamma$, let $Z=\{y\}$.
Then $\gamma$ remains missing at both $x$ and $y$, and the new marked set is $\tau Y+\gamma$.
\item If $\alpha=\gamma$, let $Z=\{x,y\}$.
Then the marked set $Y+\gamma$ is fixed by $\tau$, the new color-set of $y$ is $Y'=Y-\beta+\gamma$, and $\beta$ is now missing at both $x$ and $y$.
Thus the new marked set is $Y'+\beta$, with the color $\beta$ in place of $\gamma$.
\end{enumerate}
In both cases, the new mark is $(V_y,Y'+\tau(\gamma))$, and $x\in Z$ if and only if $\tau(\gamma)\ne \gamma$.
Hence the reverse change is made at the same set $Z$, and the operation is an involution by Lemma~\ref{lem:mark}\textup{(iii)}.

In the first case, $Z$ contains one $\tau$-active vertex and the mark moves.
In the second case, $Z$ contains at most two $\tau$-active vertices and the mark is fixed.
Let $\eta$ be the expected number of replacements in the family of unmarked unused sets in $V_y$ if we choose a member of $\Omega$, a color $\beta\in Y$, and a color $\alpha\in W$ at random.
By Lemma~\ref{lem:mark}\textup{(iv)}, $\eta\le2$.
In~\eqref{eq:av}, we have $\binom{|U|-k-1}{t-k}=q-\ell$.
Multiplying~\eqref{eq:av} by $m$, we obtain
\begin{equation}\label{eq:second}
 \mathbb{E}(|\Lambda|-1)\ge m\left(\frac \ell q-\frac\eta{q-\ell}\Bigl(1-\frac m{\binom q\ell}\Bigr)\right).
\end{equation}
If $\ell\ge3$ and $q\ge2\ell+7$, then $(\ell-2)q\ge(\ell-2)(2\ell+7)>\ell^2$.
Thus $\ell/q>2/(q-\ell)$, and~\eqref{eq:second} gives $\mathbb{E}(|\Lambda|-1)>0$.
Hence $|\Lambda|\ge2$ for some member of $\Omega$, which gives a marked pair.

It remains to consider $\ell=2$.
Then $m=q-1$ and $1-m/\binom q2=(q-2)/q$, so the right side of~\eqref{eq:second} is $(q-1)(2-\eta)/q$.
Thus it suffices to show that $\eta<2$, that is, to find a member of $\Omega$ and a color $\alpha\in W$ for which at most one replacement occurs in the family of unmarked unused sets in $V_y$.

Write $Y=\{\beta\}$.
If $\beta\notin X$ for some member of $\Omega$, take this member and $\alpha=\gamma$.
Then $x$ is not $\tau$-active, since $\beta,\gamma\notin X$, and the mark is fixed, so at most one replacement occurs.
We may therefore assume that $\beta\in X$ for every member of $\Omega$.
Take any member of $\Omega$ and a color $\alpha\notin X+\gamma$, which exists since $|X+\gamma|=d\le q-2$.
After the change, $Y'=\{\alpha\}$. Since the new configuration with its mark belongs to $\Omega$, our assumption gives $\alpha\in X'$.
Thus the color-set of $x$ changes although $Z=\{y\}$.

If $x$ lies on the auxiliary path containing $y$, then this path makes no replacement, and the mark causes at most one.
Otherwise, $x$ lies on the path selected because of the mark.
The endvertices of this path are $x$ and the vertex representing the image of the marked set, so this path makes no replacement in the family of unmarked unused sets, and the path containing $y$ makes at most one.
Thus at most one replacement occurs in both cases, which completes the proof.
\end{proof}

\subsection{Reduced instances and a lower bound}\label{subsec:reduced}

In this subsection, we show that many sets are represented in $V_x$ if there is a marked pair.
We now fix all the colors in $Y$.
Then only the colors in $W=Q\setminus Y$ remain, $y$ has restricted degree one, and we obtain an instance of the following form, where $b$ is again the number of colors missing at both $x$ and $y$.

\begin{setting}\label{set:reduced}
A \defn{reduced instance with parameters $(m,b)$}, where $m>b\ge3$, is an instance with a set $W$ of $m$ colors in which $x$ has degree $m-b+1$ and $y$ has degree one.
Thus every admissible coloring satisfies $|X|=m-b$ and $Y=\emptyset$, and exactly $b$ colors are missing at both $x$ and $y$.

The set $\Lambda$ and marked pairs are defined as before. Since $Y=\emptyset$, the set $\Lambda$ consists of the colors $\gamma\in W$ for which $\{\gamma\}$ is unused in $V_y$, and $B=W\setminus X$.
Thus $(\gamma,\gamma^*)$ is a marked pair if $\gamma\in \Lambda\setminus X$ and $\gamma^*\in \Lambda-\gamma$, and a simultaneous extension consists of an admissible coloring and a color $\gamma\in \Lambda\setminus X$ with $X+\gamma\notin\mathcal{R}_x$.
Let $\defq{h}=\binom m{b-1}$, which is the number of $(m-b+1)$-subsets of $W$.
\end{setting}

Consider a configuration in our counterexample with $b=|B|\ge3$.
Fixing the colors of $Y$ gives a reduced instance with $W=Q\setminus Y$ and $m=q-\ell+1$.
Indeed, the colors of $W$ at $x$ form the set $X\setminus Y$, which has size $m-b$, and $m>b$ since $|X|>|Y|$.
The corresponding subclass of $V_x$ consists of the vertices whose color-sets intersect $Y$ in the set $X\cap Y$, and that of $V_y$ consists of the vertices whose color-sets contain $Y$.
Each marked pair remains a marked pair, and any simultaneous extension of the reduced instance would give one of the original instance.
Hence the reduced instance has no simultaneous extension.

It is convenient to describe the represented sets by their complements, which have only $b-1$ elements.
For a configuration of the counterexample, let
\begin{equation}\label{eq:J}
 \defq{\mathcal{J}}=\{W\setminus T:T\in\mathcal{R}_x,\ T\cap Y=X\cap Y\}.
\end{equation}
Thus $|\mathcal{J}|$ is the size of the subclass of $V_x$ in the reduced instance.
In a reduced instance, we likewise write $\mathcal{J}$ for the family of the complements in $W$ of the sets represented in $V_x$, so that $|\mathcal{J}|=|V_x|\le h$.

The next lemma gives a lower bound on $|V_x|$ for every reduced instance with a marked pair but no simultaneous extension.
For $m=b+1$, it follows from Lemma~\ref{lem:merge}, applied with the roles of $x$ and $y$ interchanged.
For larger $m$, we use induction on $m$ for fixed $b$, and the function $\rho(m,b)$ below is the solution of the resulting recursion.
The induction starts at $m=b+1$ if $b\ge5$. For $b\in\{3,4\}$, it starts at $m=b+2$, where a separate argument gives a better bound.

\begin{lemma}\label{lem:lower}
Consider a reduced instance with parameters $(m,b)$ that has a configuration with a marked pair but no simultaneous extension.
If $m=b+1$, then $|V_x|\ge h-b+1$.
Furthermore, $|V_x|\ge\rho(m,b)$ if $b=3$ and $m\ge5$, if $b=4$ and $m\ge6$, or if $b\ge5$ and $m\ge b+1$, where
\begin{equation}\label{eq:beta}
 \rho(m,b)=\frac{b+2}{b-1}+\lambda_bh,\qquad
 \lambda_b=\begin{cases}
 9/20,&b=3,\\
 3/5,&b=4,\\
 1-\dfrac{2(b^2-b+3)}{b(b^2-1)},&b\ge5 .
 \end{cases}
\end{equation}
\end{lemma}

The main term of this bound is $\lambda_bh$. Thus the lemma states that at least a proportion $\lambda_b$ of all $(m-b+1)$-subsets of $W$ are represented in $V_x$, where $\lambda_b>1-2/b$ if $b\ge5$.
The numbers $\lambda_b$ are determined by the values at which the induction starts, and the constant $\frac{b+2}{b-1}$ accounts for the replacements in the induction step.
The function $\rho(m,b)$ is not related to the function $\rho(d)$ in Section~\ref{sec:equal}.

\begin{proof}
We first consider the case $m=b+1$, then the case $m=b+2$ with $b\in\{3,4\}$, and finally we use induction on $m$.
Steps~2--4 only provide the starting values $\rho(5,3)=7$ and $\rho(6,4)=14$ of the induction for $b\in\{3,4\}$, and they may be skipped at first reading.

\medskip\noindent\emph{Step 1: $m=b+1$.}
In this case, $|X|=1$ and $Y=\emptyset$, and $V_x$ and $V_y$ have degrees two and one.
The two colors of a marked pair give two unused sets of size one in $V_y$.
Applying Lemma~\ref{lem:merge} with the roles of $x$ and $y$ interchanged and with $|U|=m$, we obtain
\[
 h-|V_x|=\binom{b+1}2-|V_x|\le m-2=b-1,
\]
since the left side is the number of pairs of colors that are unused in $V_x$.
This proves the first assertion.
For $b\ge5$, substituting $h=\binom{b+1}2$ in~\eqref{eq:beta} gives $h-b+1=\rho(b+1,b)$.

\medskip\noindent\emph{Step 2: preparations for $m=b+2$ and $b\in\{3,4\}$.}
Now $V_x$ has degree three. Let $\mathcal{T}$ be the family of triples of colors that are unused in $V_x$.
Then $|\mathcal{T}|=\binom m3-|V_x|=h-|V_x|$, since $\binom m3=\binom m{b-1}$.
We have $h=10$ and $\rho(5,3)=7$ for $m=5$, and $h=20$ and $\rho(6,4)=14$ for $m=6$.
Thus it suffices to show that $|\mathcal{T}|\le3$ for $m=5$ and $|\mathcal{T}|\le6$ for $m=6$.
Suppose to the contrary that one of these inequalities fails.
After the preparations in this step, we derive a contradiction for $m=5$ in Step~3 and for $m=6$ in Step~4.

Choose a configuration with a marked pair $(\gamma_1,\gamma_2)$.
We may assume that $|\Lambda|=2$ and that $|\mathcal{T}|=4$ if $m=5$ and $|\mathcal{T}|=7$ if $m=6$.
To see this, retain four or seven unused triples, respectively, and make all others represented as follows.
For each remaining unused triple $T$, add a disjoint star with three edges, color its edges with the colors in $T$, and add its center to $V_x$.
For each color in $\Lambda\setminus\{\gamma_1,\gamma_2\}$, add a disjoint edge of this color and add one of its endvertices to $V_y$.
All other new vertices are free.
Since each new color-set was unused in the corresponding class, the coloring is admissible and $(\gamma_1,\gamma_2)$ remains a marked pair.
Deleting the added stars and edges from any simultaneous extension of the enlarged instance would give one of the given instance.
Thus the enlarged instance also has no simultaneous extension.

We now replace $V_y$ by a single free vertex, so that we can change $\Lambda$ by applying transpositions at this vertex.
As in the proof of Lemma~\ref{lem:merge}, no two vertices in $V_y$ are adjacent.
Identify all vertices of $V_y$ into a single free vertex $y^*$, and remove $V_y$ from the family of protected classes.
The edges at $y^*$ have pairwise distinct colors if and only if the vertices of $V_y$ have pairwise distinct color-sets, and the color-set of $y^*$ is $W\setminus \Lambda$.
We have $|X|=m-b=2$ and $|\Lambda|=2$.

We now apply transpositions of two colors in $W$ at subsets of $\{x,y^*\}$.
Each change preserves $|\mathcal{T}|$.
For a transposition $\tau$, the vertex $y^*$ is active precisely when $\tau$ interchanges a color of $\Lambda$ with a color outside $\Lambda$.
Applying $\tau$ at $y^*$ replaces $\Lambda$ by $\tau \Lambda$.
Let $\mathcal{O}$ be the family of all colorings that can be obtained from the present coloring by successive Kempe changes of this kind and satisfy $\Lambda\ne X$, or equivalently, $\Lambda\setminus X\ne\emptyset$.
The present coloring belongs to $\mathcal{O}$, since $\gamma_1\in \Lambda\setminus X$.
The sets $X$ and $\Lambda$ and the family $\mathcal{T}$ always refer to the coloring under consideration.
All changes in Steps~2--4 take members of $\mathcal{O}$ to members of $\mathcal{O}$.
Since there is no simultaneous extension, for every member of $\mathcal{O}$ and every $\gamma\in \Lambda\setminus X$ we have
\begin{equation}\label{eq:T0}
 X+\gamma\notin\mathcal{T}.
\end{equation}
Let $S=W\setminus(X\cup \Lambda)$.
We first bound the degrees of the colors in $\mathcal{T}$ and then describe the members of $\mathcal{O}$ for which some triple in $\mathcal{T}$ contains $X$.
The next claim is stated with a general constant $k$, because we will use it with $k=m-3$ and also, in the proof of Claim~\ref{cl:t6}, with a smaller value.

\begin{localclaim}\label{cl:t2}
For every member of $\mathcal{O}$, we have $\deg_{\mathcal{T}}(\alpha^*)\le m-3$ for each $\alpha^*\in X\setminus \Lambda$.
More generally, if $k$ is an integer such that $\deg_{\mathcal{T}}(\alpha^*)\le k$ for every member of $\mathcal{O}$ and every $\alpha^*\in X\setminus \Lambda$, then for every member of $\mathcal{O}$ we have
\begin{equation}\label{eq:freq}
 \deg_{\mathcal{T}}(\beta)\le k+\mathbf{1}[\beta\notin X]+\mathbf{1}[\beta\in \Lambda]\qquad(\beta\in W).
\end{equation}
In particular, $\deg_{\mathcal{T}}(\beta)\le m-2$ for $\beta\in S\cup(X\cap \Lambda)$.
\end{localclaim}

\begin{proof}
Let $\alpha^*\in X\setminus \Lambda$.
Split $y^*$ back into the vertices of $V_y$ and fix $\alpha^*$.
Since $\alpha^*\in X$, $\alpha^*\notin \Lambda$, and $\alpha^*$ is missing at $y$, we obtain a reduced instance with parameters $(m-1,b)=(b+1,b)$ and with $\Lambda$ unchanged.
A color in $\Lambda\setminus X$ is still missing at both $x$ and $y$, so this instance has a marked pair.
It has no simultaneous extension.
The unused pairs in the subclass of $V_x$ with fixed part $\{\alpha^*\}$ correspond precisely to the triples of $\mathcal{T}$ containing $\alpha^*$.
By Step~1, $\deg_{\mathcal{T}}(\alpha^*)\le b-1=m-3$.

For~\eqref{eq:freq}, we may assume that $\beta\notin X\setminus \Lambda$, since otherwise the bound holds by assumption.
Choose $\alpha^*\in X\setminus \Lambda$ and apply the Kempe change of $(\beta\,\alpha^*)$ at $\{x,y^*\}$.
Since $\alpha^*\in X\setminus \Lambda$, we have $\beta\in X'\setminus \Lambda'$ after the change, and hence $\deg_{\mathcal{T}'}(\beta)\le k$.
The number of active vertices among $x$ and $y^*$ is $\mathbf{1}[\beta\notin X]+\mathbf{1}[\beta\in \Lambda]$.
Since each replacement changes $\deg_{\mathcal{T}}(\beta)$ by at most one, we obtain~\eqref{eq:freq}.
\end{proof}

\begin{localclaim}\label{cl:t4}
If $X\cap \Lambda=\emptyset$, then no triple in $\mathcal{T}$ contains $X$.
\end{localclaim}

\begin{proof}
Suppose to the contrary that $X\cap \Lambda=\emptyset$ and $X+\beta\in\mathcal{T}$ for some color $\beta$, and write $X=\{\alpha,\alpha^*\}$.
By~\eqref{eq:T0}, $\beta\in S$.
For $\gamma\in \Lambda$, apply the Kempe change of $(\gamma\,\beta)$ at $y^*$.
Since $x$ is not active, $X$ remains unchanged and $\beta\in \Lambda'\setminus X$.
By~\eqref{eq:T0}, the change must replace $X+\beta$ by $X+\gamma$ in $\mathcal{T}$.
Hence $\deg_{\mathcal{T}'}(\gamma)=\deg_{\mathcal{T}}(\gamma)+1$.
Since $\gamma\in S'$, Claim~\ref{cl:t2} gives $\deg_{\mathcal{T}'}(\gamma)\le m-2$, and thus $\deg_{\mathcal{T}}(\gamma)\le m-3$ for each $\gamma\in \Lambda$.
By Claim~\ref{cl:t2}, the colors $\alpha$ and $\alpha^*$ also have degree at most $m-3$ in $\mathcal{T}$, and each of the $m-4$ colors in $S$ has degree at most $m-2$.
Since the degrees of all $m$ colors in $\mathcal{T}$ sum to $3|\mathcal{T}|$, we obtain
\[
 3|\mathcal{T}|\le4(m-3)+(m-4)(m-2),
\]
which gives $12\le11$ for $m=5$ and $21\le20$ for $m=6$, a contradiction.
\end{proof}

\begin{localclaim}\label{cl:t5}
Consider a member of $\mathcal{O}$ with $X=\{\alpha,\alpha^*\}$, $\Lambda=\{\alpha,\gamma\}$, and $X+\beta\in\mathcal{T}$, where $\beta\in S$ by~\eqref{eq:T0}.
Then the following hold.
\begin{enumerate}[label=\textup{(\roman*)}]
\item The vertices $x$ and $y^*$ are linked for $(\alpha\,\beta)$.
The Kempe change of $(\alpha\,\beta)$ at $y^*$ gives $X'=\{\beta,\alpha^*\}$ and $\Lambda'=\{\beta,\gamma\}$ and leaves $\mathcal{T}$ unchanged.
In particular, $\{\alpha^*,\gamma,\beta\}\notin\mathcal{T}$.
\item The Kempe change of $(\gamma\,\beta)$ at $y^*$ gives $X'=X$ and $\Lambda'=\{\alpha,\beta\}$.
It replaces $X+\beta$ by $X+\gamma$ in $\mathcal{T}$ and leaves all other members of $\mathcal{T}$ unchanged.
\item Let $(\alpha_1,\alpha_2,\alpha_3)$ be any ordering of the three colors $\alpha$, $\gamma$, and $\beta$. Some member of $\mathcal{O}$ satisfies $X=\{\alpha_1,\alpha^*\}$ and $\Lambda=\{\alpha_1,\alpha_2\}$, and its family $\mathcal{T}$ is obtained from the original family by replacing $\{\alpha,\alpha^*,\beta\}$ by $\{\alpha_1,\alpha^*,\alpha_3\}$.
\end{enumerate}
\end{localclaim}

\begin{proof}
For (i), both $x$ and $y^*$ are active.
If they were not linked, then after the Kempe change at $y^*$ alone we would have $\beta\in \Lambda'\setminus X$.
Since $X+\beta$ is fixed by $(\alpha\,\beta)$, it would remain in $\mathcal{T}$ by Lemma~\ref{lem:orbit}\textup{(i)}, contrary to~\eqref{eq:T0}.
Thus $x$ and $y^*$ are linked and the change makes no replacement.
Now $\gamma\in \Lambda'\setminus X'$, and~\eqref{eq:T0} gives $\{\beta,\alpha^*,\gamma\}\notin\mathcal{T}$.

For (ii), only $y^*$ is active.
Hence at most one replacement occurs. Since $\beta\in \Lambda'\setminus X$, we have $X+\beta\notin\mathcal{T}'$ by~\eqref{eq:T0}, so exactly one replacement occurs, namely that of $X+\beta$ by $X+\gamma$.
For (iii), the given coloring has the stated properties for the ordering $(\alpha,\gamma,\beta)$.
The changes in (i) and (ii) take a coloring with these properties for $(\alpha_1,\alpha_2,\alpha_3)$ to colorings with these properties for $(\alpha_3,\alpha_2,\alpha_1)$ and $(\alpha_1,\alpha_3,\alpha_2)$, respectively.
Since these two operations generate all permutations of three entries, (iii) follows.
\end{proof}

By Claim~\ref{cl:t4}, Claim~\ref{cl:t5} describes all members of $\mathcal{O}$ for which some triple in $\mathcal{T}$ contains $X$.
We next show that such members exist.

\begin{localclaim}\label{cl:t6}
For some member of $\mathcal{O}$, some triple in $\mathcal{T}$ contains $X$.
\end{localclaim}

\begin{proof}
Suppose to the contrary that, for every member of $\mathcal{O}$, no triple in $\mathcal{T}$ contains $X$.
Consider any member of $\mathcal{O}$ and write $X=\{\alpha,\alpha^*\}$, where $\alpha^*\in X\setminus \Lambda$.
For each $\beta\in W\setminus X$, the Kempe change of $(\alpha\,\beta)$ at $x$ gives $X'=\{\alpha^*,\beta\}$ and $\alpha^*\in X'\setminus \Lambda'$, so the new coloring belongs to $\mathcal{O}$.
By our assumption, every member of $\mathcal{T}$ containing $\{\alpha^*,\beta\}$ must leave $\mathcal{T}$.
Since at most one replacement occurs, at most one member of $\mathcal{T}$ contains $\{\alpha^*,\beta\}$ before the change.
Moreover, no member of $\mathcal{T}$ contains $X=\{\alpha,\alpha^*\}$.

Thus, if we delete $\alpha^*$ from the members of $\mathcal{T}$ containing it, we obtain pairwise disjoint pairs of colors in $W\setminus X$.
Consequently, $\deg_{\mathcal{T}}(\alpha^*)\le\lfloor(m-2)/2\rfloor$ for every member of $\mathcal{O}$ and every $\alpha^*\in X\setminus \Lambda$.
Since $|W\setminus X|=m-2$ and $|\Lambda|=2$, summing~\eqref{eq:freq} with $k=\lfloor(m-2)/2\rfloor$ over $\beta\in W$ gives $3|\mathcal{T}|\le m\lfloor(m-2)/2\rfloor+m$.
This is $12\le10$ if $m=5$ and $21\le18$ if $m=6$, a contradiction.
\end{proof}

\medskip\noindent\emph{Step 3: $m=5$ and $b=3$.}
Here $|\mathcal{T}|=4$.
We first show that, for every member of $\mathcal{O}$, at most one triple in $\mathcal{T}$ contains $X$, and we then use this fact to determine $\mathcal{T}$ and to derive a contradiction.
By Claim~\ref{cl:t6}, there is a member of $\mathcal{O}$ for which some triple in $\mathcal{T}$ contains $X$.
Consider any such member. Then $|X\cap \Lambda|=1$ by Claim~\ref{cl:t4}, and we may write $X=\{\alpha,\alpha^*\}$, $\Lambda=\{\alpha,\gamma\}$, and $S=\{\beta,\beta^*\}$, where $X+\beta\in\mathcal{T}$.
For brevity, we write $\alpha\alpha^*\beta$ for the triple $\{\alpha,\alpha^*,\beta\}$, and similarly for other triples.

Suppose first that $X+\beta^*\in\mathcal{T}$ as well.
Since $\deg_{\mathcal{T}}(\alpha^*)\le2$ by Claim~\ref{cl:t2}, the only members of $\mathcal{T}$ containing $\alpha^*$ are $\alpha\alpha^*\beta$ and $\alpha\alpha^*\beta^*$.
The other two members belong to $\{\alpha\gamma\beta,\alpha\gamma\beta^*,\alpha\beta\beta^*,\gamma\beta\beta^*\}$.
By Claim~\ref{cl:t2}, $\deg_{\mathcal{T}}(\alpha)\le3$, so at most one of them contains $\alpha$. Thus they are $\gamma\beta\beta^*$ and one of $\alpha\gamma\beta$, $\alpha\gamma\beta^*$, and $\alpha\beta\beta^*$.
Since the roles of $\beta$ and $\beta^*$ are symmetric, we may assume that the latter is $\alpha\gamma\beta$ or $\alpha\beta\beta^*$.
If it is $\alpha\beta\beta^*$, then we apply the change in Claim~\ref{cl:t5}\textup{(ii)}, which gives $X=\{\alpha,\alpha^*\}$, $\Lambda=\{\alpha,\beta\}$, and $\mathcal{T}=\{\alpha\alpha^*\gamma,\alpha\alpha^*\beta^*,\alpha\beta\beta^*,\gamma\beta\beta^*\}$.
Renaming the colors $\beta$, $\beta^*$, and $\gamma$ as $\gamma$, $\beta$, and $\beta^*$, respectively, we obtain $X=\{\alpha,\alpha^*\}$, $\Lambda=\{\alpha,\gamma\}$, and $\mathcal{T}=\{\alpha\alpha^*\beta^*,\alpha\alpha^*\beta,\alpha\gamma\beta,\gamma\beta\beta^*\}$, which is the first possibility.
We may therefore assume that
\[
 \mathcal{T}=\{\alpha\alpha^*\beta,\alpha\alpha^*\beta^*,\alpha\gamma\beta,\gamma\beta\beta^*\}.
\]

We now make three Kempe changes one after another. The following table lists them together with $X$, $\Lambda$, and $\mathcal{T}$ after each change.
\begin{center}
\begin{tabular}{llll}
\toprule
Kempe change&$X$&$\Lambda$&$\mathcal{T}$\\
\midrule
none&$\{\alpha,\alpha^*\}$&$\{\alpha,\gamma\}$&$\alpha\alpha^*\beta,\ \alpha\alpha^*\beta^*,\ \alpha\gamma\beta,\ \gamma\beta\beta^*$\\
$(\alpha\,\beta^*)$ at $y^*$&$\{\beta^*,\alpha^*\}$&$\{\beta^*,\gamma\}$&unchanged\\
$(\alpha^*\,\beta)$ at $x$&$\{\beta^*,\beta\}$&$\{\beta^*,\gamma\}$&$\gamma\beta\beta^*$ is replaced by $\gamma\alpha^*\beta^*$\\
$(\beta^*\,\alpha)$ at $x$&$\{\alpha,\beta\}$&$\{\alpha,\gamma\}$ or $\{\beta^*,\gamma\}$&contradiction\\
\bottomrule
\end{tabular}
\end{center}
By Claim~\ref{cl:t5}\textup{(i)} with $\beta^*$ in place of $\beta$, the Kempe change of $(\alpha\,\beta^*)$ at $y^*$ gives $X=\{\beta^*,\alpha^*\}$ and $\Lambda=\{\beta^*,\gamma\}$ without changing $\mathcal{T}$.
Next apply the Kempe change of $(\alpha^*\,\beta)$ at $x$.
Then $y^*$ is not active, since $\alpha^*,\beta\notin \Lambda$, and hence at most one replacement occurs.
Now $X=\{\beta^*,\beta\}$ and $\gamma\in \Lambda\setminus X$.
By~\eqref{eq:T0}, the triple $\gamma\beta\beta^*$ must have been replaced by $\gamma\alpha^*\beta^*$.
Thus $\alpha\alpha^*\beta$ and $\alpha\gamma\beta$ still belong to $\mathcal{T}$.
Finally, apply the Kempe change of $(\beta^*\,\alpha)$ at $x$.
If $x$ and $y^*$ are linked, then $X=\{\alpha,\beta\}$, $\Lambda=\{\alpha,\gamma\}$, and $\alpha\gamma\beta\in\mathcal{T}$, contrary to~\eqref{eq:T0}.
Otherwise, $X=\{\alpha,\beta\}$ and $\Lambda=\{\beta^*,\gamma\}$ are disjoint.
By Claim~\ref{cl:t4}, both $\alpha\gamma\beta$ and $\alpha\alpha^*\beta$ must leave $\mathcal{T}$, although the change makes at most one replacement.
This is a contradiction.

Thus, for every member of $\mathcal{O}$, at most one triple in $\mathcal{T}$ contains $X$.
We return to the member of $\mathcal{O}$ chosen at the beginning of this step, for which $\alpha\alpha^*\beta$ is the only triple in $\mathcal{T}$ containing $X$.
By~\eqref{eq:T0} and Claim~\ref{cl:t5}\textup{(i)}, neither $\alpha\alpha^*\gamma$ nor $\alpha^*\gamma\beta$ belongs to $\mathcal{T}$.
Thus any member of $\mathcal{T}$ other than $\alpha\alpha^*\beta$ that contains $\alpha^*$ has the form $\{\alpha^*,\beta^*,\alpha_1\}$ with $\alpha_1\in\{\alpha,\gamma,\beta\}$.
Suppose that there is such a triple, and let $(\alpha_1,\alpha_2,\alpha_3)$ be an ordering of $\alpha$, $\gamma$, and $\beta$ that starts with this color $\alpha_1$.
By Claim~\ref{cl:t5}\textup{(iii)}, there is a member of $\mathcal{O}$ with $X=\{\alpha_1,\alpha^*\}$ for which $\mathcal{T}$ contains both $\{\alpha^*,\beta^*,\alpha_1\}$ and $\{\alpha_1,\alpha^*,\alpha_3\}$.
Both triples contain $X$, a contradiction.
Hence $\deg_{\mathcal{T}}(\alpha^*)=1$.

The other three members of $\mathcal{T}$ are distinct $3$-subsets of the $4$-set $\{\alpha,\gamma,\beta,\beta^*\}$, so they have exactly one common color.
If this were a color $\alpha_1\in\{\alpha,\gamma,\beta\}$, then for a member of $\mathcal{O}$ given by Claim~\ref{cl:t5}\textup{(iii)} for an ordering that starts with $\alpha_1$, all four sets in $\mathcal{T}$ would contain $\alpha_1$. This would give $\deg_{\mathcal{T}}(\alpha_1)=4>m-2$, contrary to Claim~\ref{cl:t2}, since $\alpha_1\in X\cap \Lambda$.
Thus the common color is $\beta^*$, and the three triples are $\beta^*\alpha\beta$, $\beta^*\alpha\gamma$, and $\beta^*\gamma\beta$.
Apply the Kempe change of $(\alpha^*\,\beta^*)$ at $x$.
Then $y^*$ is not active, since $\alpha^*,\beta^*\notin \Lambda$, and hence at most one replacement occurs.
Now $X=\{\alpha,\beta^*\}$ and $\gamma\in \Lambda\setminus X$.
By~\eqref{eq:T0}, the triple $\beta^*\alpha\gamma$ must have been replaced by $\alpha^*\alpha\gamma$.
Thus the triples $\beta^*\alpha\beta$, $\beta^*\gamma\beta$, and $\alpha\alpha^*\beta$ remain in $\mathcal{T}$.
Now $\alpha\beta^*\beta$ is a member of $\mathcal{T}$ containing $X$, and Claim~\ref{cl:t5}\textup{(i)} with $\beta^*$ in place of $\alpha^*$ gives $\beta^*\gamma\beta\notin\mathcal{T}$, a contradiction.
This proves that $|\mathcal{T}|\le3$ if $m=5$, that is, $|V_x|\ge7=\rho(5,3)$.

\medskip\noindent\emph{Step 4: $m=6$ and $b=4$.}
Here $|\mathcal{T}|=7$.
By Claims~\ref{cl:t4} and~\ref{cl:t6}, there is a member of $\mathcal{O}$ with $X=\{\alpha,\alpha^*\}$, $\Lambda=\{\alpha,\gamma\}$, and $X+\beta\in\mathcal{T}$.
For this coloring, $|S|=3$.
We derive a contradiction by computing the degree of $\alpha$ in $\mathcal{T}$ in two ways.

We first show that $\deg_{\mathcal{T}}(\beta^*)=4$ for every member of $\mathcal{O}$ and every $\beta^*\in S$.
Split $y^*$ back into the vertices of $V_y$ and fix $\beta^*$.
Since $\beta^*$ is missing at both $x$ and $y$ and $\beta^*\notin \Lambda$, this gives a reduced instance with parameters $(5,3)$ and the same set $\Lambda$, which has a marked pair but no simultaneous extension.
By Step~3, at most three members of $\mathcal{T}$ avoid $\beta^*$.
Hence $\deg_{\mathcal{T}}(\beta^*)\ge7-3=4$, and equality follows from Claim~\ref{cl:t2}.

Return to the chosen coloring and let $\beta^*\in S$.
After the Kempe change of $(\gamma\,\beta^*)$ at $y^*$, we have $\gamma\in S'$, and at most one replacement occurs, since $x$ is not active.
It follows that $\deg_{\mathcal{T}}(\gamma)\ge3$.
Similarly, after the Kempe change of $(\alpha^*\,\beta^*)$ at $x$, we have $\alpha^*\in S'$, and $y^*$ is not active, so $\deg_{\mathcal{T}}(\alpha^*)\ge3$.
Since the degrees of the six colors in $\mathcal{T}$ sum to $3\cdot7=21$, we obtain $\deg_{\mathcal{T}}(\alpha)\le21-3\cdot4-2\cdot3=3$.
However, after the change in Claim~\ref{cl:t5}\textup{(i)}, we have $\alpha\in S'$ and $\mathcal{T}'=\mathcal{T}$, and thus $\deg_{\mathcal{T}}(\alpha)=4$, a contradiction.
This proves that $|\mathcal{T}|\le6$ if $m=6$, that is, $|V_x|\ge14=\rho(6,4)$.

\medskip\noindent\emph{Step 5: induction on $m$.}
We have proved that $|V_x|\ge\rho(m,b)$ for $(m,b)=(5,3)$, for $(m,b)=(6,4)$, and for $m=b+1$ and $b\ge5$.
Fix $b$, let $m$ be larger than the corresponding initial value, and assume that the bound holds for $m-1$.
For each $\beta\in W$, we will fix the color $\beta$, apply the induction hypothesis, and then sum over $\beta$.

Choose a configuration with a marked pair $(\gamma_1,\gamma_2)$.
Since $|X|=m-b\ge2$ and $\gamma_1\notin X$, we may choose $\alpha\in X\setminus\{\gamma_1,\gamma_2\}$.

For each $\beta\in W$, we start with this same configuration.
If $\beta\in B\cup\{\gamma_1,\gamma_2\}$, we apply $\tau=(\beta\,\alpha)$ at $x$ and carry both marks.
Otherwise, we leave the coloring unchanged.
In both cases, $x$ is now incident with $\beta$, both marked sets avoid $\beta$, and the color in the image of the marked set $\{\gamma_1\}$ is missing at both $x$ and $y$.
Fixing $\beta$ gives a reduced instance with parameters $(m-1,b)$, a marked pair, and no simultaneous extension.
The corresponding subclass of $V_x$ consists of the vertices whose current color-sets contain $\beta$.
Its size is the number of members of the current family $\mathcal{J}$ avoiding $\beta$, which is at least $\rho(m-1,b)$ by the induction hypothesis.

The vertex $x$ is $\tau$-active only if $\beta\in B$, and a mark moves only if $\beta\in\{\gamma_1,\gamma_2\}$.
Since the marks concern $V_y$ and not $V_x$, Lemma~\ref{lem:mark}\textup{(iv)} gives at most $\mathbf{1}[\beta\in B]+\mathbf{1}[\beta\in\{\gamma_1,\gamma_2\}]$ replacements in $V_x$.
Each changes the number of members of $\mathcal{J}$ avoiding $\beta$ by at most one.
Consequently, at least
\[
 \rho(m-1,b)-\mathbf{1}[\beta\in B]-\mathbf{1}[\beta\in\{\gamma_1,\gamma_2\}]
\]
members of the original family $\mathcal{J}$ avoid $\beta$.
Each member of $\mathcal{J}$ avoids $m-b+1$ colors.
Since $|B|=b$, summing over $\beta\in W$ gives
\[
 (m-b+1)|V_x|\ge m\,\rho(m-1,b)-(b+2)=(m-b+1)\,\rho(m,b),
\]
where the equality follows from $m\binom{m-1}{b-1}=(m-b+1)\binom m{b-1}$ and $m\cdot\frac{b+2}{b-1}-(b+2)=(m-b+1)\cdot\frac{b+2}{b-1}$.
Dividing by $m-b+1$ completes the induction.
\end{proof}

For the comparison with an upper bound, we state three simpler consequences of Lemma~\ref{lem:lower}.
Part (i) is used in Subsection~\ref{subsec:extremal}.
Part (ii) is used in Subsections~\ref{subsec:e2} and~\ref{subsec:disjoint} for $b\ge5$ and $m\ge b+3$, and part (iii) is used in Subsection~\ref{subsec:e2} for $b\ge5$ and $m=b+2$.

\begin{corollary}\label{cor:easy}
Under the hypotheses of Lemma~\ref{lem:lower}, the following hold.
\begin{enumerate}[label=\textup{(\roman*)}]
\item If $b=3$ and $m\ge5$, then $|V_x|>m-1$.
\item If $b\ge5$ and $m\ge b+1$, then $|V_x|>(1-2/b)h+1$.
\item If $b\ge5$ and $m=b+2$, then $|V_x|\ge h-b(b+2)/3$.
\end{enumerate}
\end{corollary}

\begin{proof}
For (i), the difference $\rho(m,3)-(m-1)$ equals $3$ for $m=5$, and it increases with $m$, since $\rho(m+1,3)-\rho(m,3)-1=9m/20-1>0$ for $m\ge5$.
For (ii), since $b\ge5$, we have $b^2-b+3<b^2-1$ and hence $\lambda_b>1-2/b$.
Also, $(b+2)/(b-1)>1$.
For (iii), substitute $h=\binom{b+2}3$ into~\eqref{eq:beta}.
\end{proof}

\subsection{An upper bound on the average of \texorpdfstring{$|\mathcal{J}|$}{|J|}}\label{subsec:upper}

We return to the counterexample chosen in Subsection~\ref{subsec:instances}.
For each configuration with a marked pair, Lemma~\ref{lem:lower} and Corollary~\ref{cor:easy} give lower bounds on $|\mathcal{J}|$ in the ranges of $m$ and $b$ stated there.
To contradict these bounds, we now prove an upper bound on the average of $|\mathcal{J}|$ over the configurations with a marked pair and a given value of $s$.
The main terms of the lower and the upper bound are $\lambda_bh$ and $\bigl(1-\frac dq\bigr)h$, respectively. The contradiction will come from the inequality $\lambda_b>1-\frac dq$, which holds except for a few small values of the parameters.
By~\eqref{eq:J}, a member $T$ of $\mathcal{R}_x$ contributes to $|\mathcal{J}|$ if and only if $T$ avoids $Y\setminus X$ and contains $X\cap Y$.
Among the $d$-sets with these two properties, we compare the proportion of represented sets with the corresponding proportion among all $d$-sets, which is at most $1-\frac dq-1/\binom qd$ by the hypothesis on $|V_x|$.
Each of the two properties leads to one error term in the following bound.

\begin{lemma}\label{lem:up}
Let $s\ge0$, and let $\Omega_s$ consist of all members of $\mathcal{S}_s$ that have a marked pair, each together with a choice of such a pair.
Suppose that $\Omega_s\ne\emptyset$ and $b\ge3$, and recall that $h=\binom m{b-1}$.
For a random member of $\Omega_s$, we have
\begin{equation}\label{eq:double}
 \mathbb{E}|\mathcal{J}|\le h\Biggl(1-\frac dq-\frac1{\binom qd}\Biggr)+\frac{3m+d-3}{q-s}\cdot\frac h{\binom{q-s-1}{b-1}}\Biggl(1-\frac{\binom{q-s}d}{\binom qd}\Biggr)
 +\frac{3m+b-2}{b-1}\Biggl(1-\frac h{\binom{q-s}d}\Biggr).
\end{equation}
\end{lemma}

\begin{proof}
We apply Lemma~\ref{lem:avg} twice.
The first application bounds the average number of members of $\mathcal{R}_x$ that avoid $Y\setminus X$, and the second bounds the average number of those that also contain $X\cap Y$, which is the average of $|\mathcal{J}|$.

The family $\Omega_s$ is invariant under renaming the colors.
For each transposition $\tau$ that we use, we apply $\tau$ at $\{x,y\}$ and carry both marks.
This operation replaces $(X,Y)$ by $(\tau X,\tau Y)$ and carries the marked pair to its image under $\tau$.
Thus it is an involution on $\Omega_s$ by Lemma~\ref{lem:mark}\textup{(iii)}.
Both marks concern $V_y$ and not $V_x$, so every unused set in $V_x$ is unmarked.
By Lemma~\ref{lem:mark}\textup{(iv)}, the number of replacements in $V_x$ is at most the number of active vertices among $x$ and $y$ plus the number of marks that move.

First suppose that $s\ge1$, and apply Lemma~\ref{lem:avg} with $U=Q$, $S(\omega)=Y\setminus X$, $k=s$, $t=q-d$, and $f_\omega(T)=\mathbf{1}[Q\setminus T\in\mathcal{R}_x]$.
Since $|\mathcal{R}_x|\le\binom{q-1}d-1$, we have $\bar p\le1-\frac dq-1/\binom qd$.
The complements of the $d$-sets avoiding $Y\setminus X$ are precisely the $(q-d)$-sets containing $Y\setminus X$, and there are $\binom{q-s}d$ of them.

For each color $\alpha\in Y\setminus X$, there are $q-s$ choices of a color $\beta\notin Y\setminus X$.
For $d-1$ of them, namely those with $\beta\in X$, the vertex $x$ is active for $(\alpha\,\beta)$, since $\alpha\notin X$.
For $m$ of them, namely those with $\beta\notin Y$, the vertex $y$ is active.
Each of the two marks moves for the $m-1$ choices of $\beta$ outside the marked set.
Thus we may take $\eta=(d-1+m+2(m-1))/(q-s)=(3m+d-3)/(q-s)$.
In~\eqref{eq:av}, we have $\binom{|U|-k-1}{t-k}=\binom{q-s-1}{b-1}$, since $q-d-s=b-1$.
It follows that
\begin{equation}\label{eq:upfirst}
 \frac{\mathbb{E}\bigl[|\{T\in\mathcal{R}_x:T\cap(Y\setminus X)=\emptyset\}|\,\big|\,Y\setminus X\bigr]}{\binom{q-s}d}
 \le1-\frac dq-\frac1{\binom qd}+\frac{3m+d-3}{(q-s)\binom{q-s-1}{b-1}}\Biggl(1-\frac{\binom{q-s}d}{\binom qd}\Biggr).
\end{equation}
Since $\Omega_s$ is invariant under renaming the colors, the left side does not depend on the set $Y\setminus X$.
If $s=0$, then $Y\setminus X=\emptyset$, and~\eqref{eq:upfirst} follows directly from $|\mathcal{R}_x|\le\binom{q-1}d-1$.

Next fix the set $Y\setminus X$ and suppose that $X\cap Y\ne\emptyset$.
We apply Lemma~\ref{lem:avg} to the members of $\Omega_s$ with this set $Y\setminus X$, where $U=Q\setminus(Y\setminus X)$, $S(\omega)=X\cap Y$, $k=\ell-1-s$, $t=d$, and $f_\omega=\mathbf{1}_{\mathcal{R}_x}$.
If $\tau$ interchanges a color in $X\cap Y$ with a color in $W=Q\setminus Y$, then $\tau$ fixes every color in $Y\setminus X$.
Thus applying $\tau$ at $\{x,y\}$ and carrying both marks gives the bijections required in (A2).
The mean $\bar p$ in Lemma~\ref{lem:avg} is now the left side of~\eqref{eq:upfirst}.
A $d$-set $T\subseteq U$ contains $X\cap Y$ if and only if $T\cap Y=X\cap Y$, and there are $\binom m{d-|X\cap Y|}=\binom m{m-b+1}=h$ such sets.
Thus $p_0=\mathbb{E}\bigl[|\mathcal{J}|\,\big|\,Y\setminus X\bigr]/h$.

For each color $\alpha\in X\cap Y$, there are $m$ choices of a color $\beta\in W$.
The vertex $y$ is active for all of them, the vertex $x$ is active for the $b$ choices with $\beta\in B$, and each of the two marks moves for $m-1$ choices.
Thus we may take $\eta=(m+b+2(m-1))/m=(3m+b-2)/m$.
In~\eqref{eq:av}, we have $\binom{|U|-k-1}{t-k}=\binom{m-1}{b-2}$ and $h/\binom{m-1}{b-2}=m/(b-1)$.
Multiplying~\eqref{eq:av} by $h$, we obtain
\begin{equation}\label{eq:upsecond}
 \mathbb{E}\bigl[|\mathcal{J}|\,\big|\,Y\setminus X\bigr]\le \frac h{\binom{q-s}d}\,\mathbb{E}\bigl[|\{T\in\mathcal{R}_x:T\cap(Y\setminus X)=\emptyset\}|\,\big|\,Y\setminus X\bigr]+\frac{3m+b-2}{b-1}\Biggl(1-\frac h{\binom{q-s}d}\Biggr).
\end{equation}
If $X\cap Y=\emptyset$, then every member of $\mathcal{R}_x$ avoiding $Y\setminus X$ contributes to $|\mathcal{J}|$ and $h=\binom{q-s}d$, so~\eqref{eq:upsecond} holds with equality.
Substituting~\eqref{eq:upfirst} and averaging over $Y\setminus X$ gives~\eqref{eq:double}.
\end{proof}

\subsection{The case \texorpdfstring{$\ell=2$}{l = 2} and \texorpdfstring{$d\le q-3$}{d at most q-3}}\label{subsec:e2}

Let $\ell=2$ and $d\le q-3$. Then $|Y|=1$, $q\ge6$, $m=q-1$, $s\in\{0,1\}$, and $b=q-d+1-s\ge3$.
By Lemma~\ref{lem:two}, at least one of the families $\Omega_0$ and $\Omega_1$ in Lemma~\ref{lem:up} is nonempty.
For each $s$ with $\Omega_s\ne\emptyset$, we derive a contradiction by comparing the lower bounds on $|\mathcal{J}|$ from Subsection~\ref{subsec:reduced} with the upper bound on its average in Lemma~\ref{lem:up}.
This comparison suffices except for $d=3$ and $(q,s)\in\{(6,0),(6,1),(7,0)\}$, and these three cases need additional arguments.

We first simplify~\eqref{eq:double}.
If $s=0$, then the second term vanishes, and $h/\binom qd=\binom{q-1}{d-1}/\binom qd=d/q=1-(b-1)/q$.
If $s=1$, then the third term vanishes, since $h=\binom{q-1}d$, and we have $h/\binom qd=(q-d)/q=b/q=1-d/q$ and $h/\binom{q-2}{b-1}=(q-1)/d$.
Substituting these values and $m=d+b+s-2$, we obtain
\begin{equation}\label{eq:small}
 \mathbb{E}|\mathcal{J}|\le h\Bigl(1-\frac dq\Bigr)+
 \begin{cases}(2d+4b-8)/q,&s=0,\\(4d+2b-6)/q,&s=1.\end{cases}
\end{equation}
On the other hand, each member of $\Omega_s$ gives a reduced instance with a marked pair and no simultaneous extension.
Thus the lower bounds in Lemma~\ref{lem:lower} and Corollary~\ref{cor:easy} hold for $|\mathcal{J}|$ for every member of $\Omega_s$.

\medskip\noindent\emph{The case $q=6$, $d=3$, and $s=1$.}
We treat this case first, because here the two bounds are equal and an additional argument is needed.
Suppose that $\Omega_1\ne\emptyset$.
Since $m=5$ and $b=3$, Lemma~\ref{lem:lower} gives $|\mathcal{J}|\ge\rho(5,3)=7$, while~\eqref{eq:small} gives $\mathbb{E}|\mathcal{J}|\le7$.
It follows that $|\mathcal{J}|=7$ for every member of $\Omega_1$.
Fix a member of $\Omega_1$, write $Y=\{\beta\}$, and let $H$ be the graph on $Q$ whose edges are the pairs unused in $V_y$.
Then $e(H)\ge\binom62-\bigl(\binom52-1\bigr)=6$.
Since $X\cap Y=\emptyset$, exactly seven members of $\mathcal{R}_x$ avoid $\beta$.

For each of the five colors $\alpha\ne \beta$, we start with this member of $\Omega_1$, apply $\tau=(\beta\,\alpha)$ at $\{x,y\}$, and carry both marks.
The resulting member of $\Omega_1$ has $Y'=\{\alpha\}$.
Thus exactly seven members of the new family $\mathcal{R}_x$ avoid $\alpha$.
Before these operations, each of the $|\mathcal{R}_x|\le\binom53-1=9$ triples in $\mathcal{R}_x$ avoids three colors, and exactly seven of these triples avoid $\beta$.
Thus the numbers of triples in $\mathcal{R}_x$ avoiding $\alpha$, summed over the five colors $\alpha\ne \beta$, add up to $3|\mathcal{R}_x|-7\le20$.
Since the operation for $\alpha$ changes the number for $\alpha$ to seven, the total increase of these five numbers is at least $5\cdot7-20=15$.

Each replacement in $V_x$ contributes at most one to this increase.
The vertex $y$ is active for all five choices, $x$ is active for two choices since $\beta\notin X$, and each mark moves for four choices.
By Lemma~\ref{lem:mark}\textup{(iv)}, there are at most $5+2+2\cdot4=15$ replacements in the unmarked families.
Consequently, each of the five operations attains its upper bound in Lemma~\ref{lem:mark}\textup{(iv)}, and all these replacements occur in $V_x$.

Let $(\gamma,\gamma^*)$ be the marked pair, and let $\gamma_0\in\{\gamma,\gamma^*\}$.
If $\gamma_0$ had a neighbor $\alpha\ne \beta$ in $H$, then the operation for $\alpha$ would move the mark from $\{\beta,\gamma_0\}$ to the unused set $\{\alpha,\gamma_0\}$.
No auxiliary path would be selected because of this mark, so the mark would cause no replacement in $V_x$, a contradiction.
Thus both $\gamma$ and $\gamma^*$ have degree one in $H$.
Since we can choose any neighbor of $\beta$ in $H$ other than $\gamma$ as $\gamma^*$, all neighbors of $\beta$ have degree one in $H$.
Thus every edge of $H$ that is not incident with $\beta$ joins two of the $5-d_H(\beta)$ colors other than $\beta$ and its neighbors.
Since $d_H(\beta)\ge2$, we obtain $e(H)\le d_H(\beta)+\binom{5-d_H(\beta)}2\le5$, contrary to $e(H)\ge6$.

\medskip\noindent\emph{Comparison of the bounds.}
Suppose first that $m=b+1$.
Then $q=b+2$ and $d=q+1-s-b=3-s$.
Since $d\ge3$, it follows that $s=0$, $d=3$, and $b=q-2\ge4$.
By Lemma~\ref{lem:lower}, $|\mathcal{J}|\ge h-b+1$ with $h=\binom{b+1}2$.
Subtracting the right side of~\eqref{eq:small} from this lower bound gives $(b^2-7b+8)/(2(b+2))$, which is positive for $b\ge6$.
Thus only the cases $q=6$ and $q=7$ remain here, and we treat them at the end of this subsection.

Suppose next that $m\ge b+2$.
For fixed $m$ and $b$, we have $q=m+1$ and $d=m+2-b-s$.
Subtracting the upper bound in~\eqref{eq:small} for $s=1$ from that for $s=0$ gives
\[
 \frac{2b-2(m+1-b)-h}{m+1}<0,
\]
since $h\ge\binom{b+2}3>2b$.
Thus it suffices to show that the lower bound on $|\mathcal{J}|$ exceeds the upper bound for $s=1$, which is
\[
 \rho^+(m,b)=\frac{hb+4(m+1-b)+2b-6}{m+1}=\frac{hb}{m+1}+4-\frac{2b+6}{m+1}.
\]
We distinguish four cases according to the values of $b$ and $m$.
\begin{enumerate}
\item Suppose that $b=3$.
If $m=5$, then $q=6$. In this case, $s=0$ gives $d=q-2$, which is not considered here, and $s=1$ was excluded above.
For $m=6$, we have $\rho(6,3)=37/4>61/7=\rho^+(6,3)$.
For $m\ge7$, we have $h\ge\binom72=21$ and hence
\[
 \rho(m,3)-\rho^+(m,3)>\frac52+h\Bigl(\frac9{20}-\frac3{m+1}\Bigr)-4
 \ge\frac52+\frac{63}{40}-4>0.
\]
\item Suppose that $b=4$.
For $m=6$, we have $\rho(6,4)=14>94/7=\rho^+(6,4)$.
For $m\ge7$, we have $h\ge\binom73=35$ and hence
\[
 \rho(m,4)-\rho^+(m,4)>2+h\Bigl(\frac35-\frac4{m+1}\Bigr)-4
 \ge2+\frac72-4>0.
\]
\item Suppose that $b\ge5$ and $m=b+2$.
By Corollary~\ref{cor:easy}\textup{(iii)}, we have $|\mathcal{J}|-\rho^+(m,b)\ge b(b+2)(b-3)/(6(b+3))-2$.
This lower bound equals $2/3$ at $b=6$ and increases with $b$, so it is positive for $b\ge6$.
If $b=5$, then $|\mathcal{J}|\ge70/3$ by the same corollary.
Since $|\mathcal{J}|$ is an integer, we have $|\mathcal{J}|\ge24>191/8=\rho^+(7,5)$.
\item Suppose that $b\ge5$ and $m\ge b+3$.
By Corollary~\ref{cor:easy}\textup{(ii)}, $|\mathcal{J}|>(1-2/b)h+1$.
On the other hand, $\rho^+(m,b)<hb/(m+1)+4$.
Since $h\ge\binom{b+3}4$ and $m+1\ge b+4$, we have
\[
 h\Bigl(1-\frac b{m+1}-\frac2b\Bigr)\ge\binom{b+3}4\Bigl(\frac4{b+4}-\frac2b\Bigr)=\frac{(b+1)(b+2)(b+3)(b-4)}{12(b+4)}\ge\frac{28}9>3 .
\]
Here the fraction after the equality sign increases with $b$, since $(b-4)/(b+4)$ and the other factors do, and it equals $28/9$ at $b=5$.
Hence $|\mathcal{J}|>hb/(m+1)+4>\rho^+(m,b)$.
\end{enumerate}
In each case, the lower bound on every value of $|\mathcal{J}|$ exceeds the upper bound on $\mathbb{E}|\mathcal{J}|$, a contradiction.

\medskip\noindent\emph{The remaining cases $d=3$, $s=0$, and $q\in\{6,7\}$.}
For $d=3$ and both of these values of $q$, we have already proved that $\Omega_1=\emptyset$.
Indeed, for $s=1$, we excluded the case $q=6$ first and the case $q=7$, in which $m=6$ and $b=4$, in the preceding comparison.
For $s=0$, the lower bounds on $|\mathcal{J}|$ are $7$ and $11$, respectively, while~\eqref{eq:small} gives the upper bounds $22/3$ and $78/7$ on $\mathbb{E}|\mathcal{J}|$.
We improve the bound~\eqref{eq:upsecond} by using $\Omega_1=\emptyset$.

Consider any member of $\Omega_0$, write $Y=\{\beta\}$, where $\beta\in X$, and let $(\gamma,\gamma^*)$ be its marked pair.
For each $\alpha\in B-\gamma$, both $x$ and $y$ are active for $\tau=(\beta\,\alpha)$, and the mark $(V_y,Y+\gamma)$ moves.
We show that two of the possible replacements counted in the proof of~\eqref{eq:upsecond} do not occur for such an $\alpha$.

If $x$ and $y$ are linked, then their common path makes no replacement.
Suppose that $x$ and $y$ are not linked, and consider the Kempe change of $\tau$ at $x$ alone.
It gives a configuration with $s=1$ in which $\gamma$ is still missing at both $x$ and $y$.
Since $\Omega_1=\emptyset$, the pair $(\gamma,\gamma^*)$ is not a marked pair of this configuration, so one of the two marked sets, say $S$, has become represented.
Since $S$ was unused before the change, the auxiliary path containing $x$ ends at the vertex $w\in V_y$ that represented $\tau S$.
By Definition~\ref{def:mark}, this path is also the path selected because of the mark $(V_y,S)$ when we carry the marks.
Its endvertices are $x$ and $w$, so neither $x$ nor the mark $(V_y,S)$ contributes a replacement in $V_x$.

Thus, whether or not $x$ and $y$ are linked, the upper bound on the number of replacements in $V_x$ decreases by two.
There are $b-1$ such colors $\alpha$ among the $m$ colors in $W$, so in the proof of~\eqref{eq:upsecond} we may decrease $\eta$ by $2(b-1)/m$.
Since $h/\binom{m-1}{b-2}=m/(b-1)$, this decreases the upper bound on $\mathbb{E}|\mathcal{J}|$ by $2(1-h/\binom qd)=2(1-d/q)$.
We obtain $\mathbb{E}|\mathcal{J}|\le19/3<7$ for $q=6$ and $\mathbb{E}|\mathcal{J}|\le10<11$ for $q=7$, a contradiction.

\subsection{The case \texorpdfstring{$3\le \ell<d\le q-3$}{3 <= l < d <= q-3}}\label{subsec:disjoint}

Suppose that $3\le \ell<d\le q-3$.
We again compare the upper bound on $\mathbb{E}|\mathcal{J}|$ in Lemma~\ref{lem:up} with a lower bound on $|\mathcal{J}|$, which is now given by Corollary~\ref{cor:easy}\textup{(ii)}.
By Lemmas~\ref{lem:noI} and~\ref{lem:disjoint}, we have $X\cap Y=\emptyset$ in every configuration and $b\ge9$.
Thus $s=\ell-1$ and $q=d+\ell+b-2\ge2\ell+8$.
By Lemma~\ref{lem:two}, some configuration has a marked pair, and hence $\Omega_s\ne\emptyset$.
Since $m=q-s=d+b-1$ and $h=\binom{q-s}d=\binom md$, the last term in~\eqref{eq:double} vanishes.
Using $h/\binom{m-1}{b-1}=m/d$ and omitting negative terms, we obtain
\begin{align*}
 \mathbb{E}|\mathcal{J}|&\le h\Bigl(1-\frac dq\Bigr)+\frac{3m+d-3}{d}\\
 &=h\Bigl(1-\frac dq\Bigr)+4+\frac{3(b-2)}d
 \le h\Bigl(1-\frac dq\Bigr)+4+\frac{3(b-2)}4.
\end{align*}
Since $d\ge4$ and $q\le2d+b-3$, we have $d/q\ge4/(b+5)$ and $h\ge\binom{b+3}4$.
We also have $(b-5)/(b+5)\ge2/7$ and $(b+1)(b+2)\ge110$, since $b\ge9$.
It follows that
\[
 h\Bigl(\frac dq-\frac2b\Bigr)\ge\frac{(b+1)(b+2)(b+3)(b-5)}{12(b+5)}\ge\frac{110(b+3)}{42}>4+\frac{3(b-2)}4 .
\]
Thus $\mathbb{E}|\mathcal{J}|<(1-2/b)h$, contrary to Corollary~\ref{cor:easy}\textup{(ii)}, by which $|\mathcal{J}|>(1-2/b)h+1$ for every member of $\Omega_s$.
This leaves only the case $\ell=2$ and $d=q-2$.

\subsection{The case \texorpdfstring{$\ell=2$}{l = 2} and \texorpdfstring{$d=q-2$}{d = q-2}}\label{subsec:extremal}

In this subsection, we complete the proof of Lemma~\ref{lem:unequal} by considering the last case listed at the end of Subsection~\ref{subsec:symdiff}. Throughout this subsection, we assume that $\ell=2$ and $d=q-2$.
Recall that our counterexample has no simultaneous extension and that $q\ge5$. For each configuration, write $Y=\{\beta\}$.
Since $|X|=q-3$, exactly three colors are missing at $x$, and $B=(Q\setminus X)-\beta$.
We treat this case separately, because $b=|B|=3-s$ is small. In particular, if $s=1$, then $b=2$, and the results of Subsections~\ref{subsec:reduced} and~\ref{subsec:upper}, which require $b\ge3$, do not apply.
Let $\defq{H}$ and $\defq{\Gamma}$ be the graphs with vertex set $Q$ and edge sets
\[
 E(H)=\overline{\mathcal{R}}_y,\qquad E(\Gamma)=\{Q\setminus T:T\in\mathcal{R}_x\}.
\]
Thus the edges of $H$ are the pairs unused in $V_y$, whereas the edges of $\Gamma$ are the complements of the sets represented in $V_x$, as in Subsection~\ref{subsec:common}.
By the hypotheses of Lemma~\ref{lem:unequal},
\[
 e(H)\ge\binom q2-\Bigl(\binom{q-1}2-1\Bigr)=q
 \qquad\text{and}\qquad e(\Gamma)\le q-2.
\]
If $\gamma\in B$ and $\beta\gamma\in E(H)$, then $Y+\gamma$ is unused in $V_y$.
Since there is no simultaneous extension, $X+\gamma$ must be represented in $V_x$. The complement of $X+\gamma$ consists of the two colors other than $\gamma$ that are missing at $x$.
Consequently, every configuration has the following property.
\begin{equation}\label{eq:force}
 \text{If }\gamma\in B\text{ and }\beta\gamma\in E(H),\text{ then the pair }Q\setminus(X+\gamma)\text{ is an edge of }\Gamma.
\end{equation}
Figure~\ref{fig:force} shows this property in the two cases $\beta\in X$, where $s=|Y\setminus X|=0$, and $\beta\notin X$, where $s=1$.

\begin{figure}[!htbp]
\centering
\begin{tikzpicture}[of diagram]
\begin{scope}
\draw[of region] (1.35,-.55) rectangle (4.15,2.05); \node at (3.6,1.75) {$Q\setminus X$};
\coordinate (v) at (0,.6); \coordinate (c) at (1.8,.6); \coordinate (j) at (3.4,1.2); \coordinate (l) at (3.4,0);
\draw[of red] (v)--(c); \draw[of blue] (j)--(l);
\node[of open vertex,label=left:$\beta$] at (v) {}; \node[of vertex,label=below:$\gamma$] at (c) {}; \node[of vertex,label=left:$\gamma_1$] at (j) {}; \node[of vertex,label=left:$\gamma_2$] at (l) {};
\node[of panel] at (2,-1.0) {(a) $s=0$ and $Q\setminus X=\{\gamma,\gamma_1,\gamma_2\}$};
\end{scope}
\begin{scope}[xshift=7.2cm]
\draw[of region] (-.75,-.55) rectangle (3.0,2.05); \node at (2.45,1.75) {$Q\setminus X$};
\coordinate (v) at (0,.6); \coordinate (c) at (1.8,1.2); \coordinate (j) at (1.8,0);
\draw[of red] (v)--(c); \draw[of blue] (v)--(j);
\node[of open vertex,label=left:$\beta$] at (v) {}; \node[of vertex,label=right:$\gamma$] at (c) {}; \node[of vertex,label=right:$\gamma^*$] at (j) {};
\node[of panel] at (1.15,-1.0) {(b) $s=1$ and $Q\setminus X=\{\beta,\gamma,\gamma^*\}$};
\end{scope}
\end{tikzpicture}
\caption{Property~\eqref{eq:force} for a color $\gamma\in B$ with $\beta\gamma\in E(H)$. The solid red edge $\beta\gamma$ belongs to $H$ and forces the dashed blue edge, which joins the two colors of $Q\setminus(X+\gamma)$, to belong to $\Gamma$. All other colors and edges are omitted.}
\label{fig:force}
\end{figure}

In the rest of the proof, we use~\eqref{eq:force} to show that $\Gamma$ has more than $q-2$ edges or $H$ has fewer than $q$ edges, which contradicts the two bounds above.

Recall from Subsection~\ref{subsec:marks} that a marked configuration is a configuration together with a mark $(V_y,Y+\gamma)$, where $\gamma\in B$ and $Y+\gamma$ is unused in $V_y$, that is, $\beta\gamma\in E(H)$.
We also denote this mark by $\beta\gamma$. The edges of $H$ other than $\beta\gamma$ are unmarked. For a given marked configuration, $\beta$ and $\gamma$ denote the colors such that $Y=\{\beta\}$ and the mark is $\beta\gamma$. After a change, $\beta$ and $\gamma$ still denote the same two colors as before, and we state $Y'$ and the new mark.
By Lemma~\ref{lem:one}, a marked configuration exists.
We show in Lemmas~\ref{lem:s0} and~\ref{lem:s1} that neither value of $s$ is possible for a marked configuration.

When we apply a transposition $\tau$ at a set $Z\subseteq\{x,y\}$ and carry the mark $\beta\gamma$, each replacement in $V_x$ or $V_y$ corresponds to replacing an edge of $\Gamma$ or an unmarked edge of $H$, respectively, by its image under $\tau$.
By Lemma~\ref{lem:mark}\textup{(iv)}, the total number of these replacements is at most the number of $\tau$-active vertices in $Z$, plus one if the mark moves.
In particular, if the number of unmarked edges of $H$ that must be replaced equals this upper bound, then $\Gamma$ remains unchanged.
Also, in each of $\Gamma$ and $H$, only the degrees of the two colors interchanged by $\tau$ can change.
We use these observations throughout this subsection.
In this subsection, applying a transposition to a marked configuration always means that we also carry the mark. If we do not carry it, we speak of the Kempe change of the transposition or of exchanging certain auxiliary paths.

\subsubsection{Marked configurations with \texorpdfstring{$s=0$}{s = 0}}\label{subsec:s0}

We first consider the marked configurations with $\beta\in X$.

\begin{lemma}\label{lem:s0}
No marked configuration has $s=0$.
\end{lemma}

\begin{proof}
Suppose to the contrary that there is a marked configuration with $s=0$.
We first show that $d_H(\beta)=1$, and in Claims~\ref{cl:e1} and~\ref{cl:e3}, we bound the other degrees in $H$ from above. The sum of these bounds is $2q\le2e(H)$, so all degrees in $H$ are determined.
Claims~\ref{cl:e2} and~\ref{cl:e4} give edges of $\Gamma$ and are used in the proof of Claim~\ref{cl:e3}, and Claim~\ref{cl:e2} is also used at the end of the proof.
We can then replace $\beta$ by any other color of $X$ without changing $\Gamma$, and by Claim~\ref{cl:e2}, each color of $X$ gives a further edge of $\Gamma$. In this way, we obtain more than $q-2$ edges in $\Gamma$.

We begin by proving that $d_H(\beta)=1$ in every marked configuration with $s=0$.
Suppose to the contrary that $\beta$ has a neighbor $\alpha\ne \gamma$ in $H$ for some such configuration.
Then $(\gamma,\alpha)$ is a marked pair.
Since $\beta\in X$, we have $B=Q\setminus X$ and hence $b=3$, and $m=|Q\setminus Y|=q-1$.
If $m\ge5$, then the family $\mathcal{J}$ defined in~\eqref{eq:J} satisfies $|\mathcal{J}|>m-1=q-2$ by Corollary~\ref{cor:easy}\textup{(i)}.
If $m=4$, then $|\mathcal{J}|\ge\binom42-2=4>q-2$ by Lemma~\ref{lem:lower}.
Both conclusions contradict $|\mathcal{J}|\le|\mathcal{R}_x|\le q-2$.

For each marked configuration with $s=0$, we have $\beta\in X$, and we write $Q\setminus X=B=\{\gamma,\gamma_1,\gamma_2\}$.
Then $|X-\beta|=q-4$, and $\gamma_1\gamma_2\in E(\Gamma)$ by~\eqref{eq:force}.

\begin{localclaim}\label{cl:e1}
In every marked configuration with $s=0$, we have $d_H(\alpha)\le2$ for each $\alpha\in X-\beta$, and $d_H(\gamma),d_H(\gamma_1),d_H(\gamma_2)\le3$.
\end{localclaim}

\begin{proof}
Let $\alpha\in X-\beta$. Apply $(\beta\,\alpha)$ at $y$, which moves the mark to $\alpha\gamma$.
Since $\beta,\alpha\in X$, the vertex $x$ is not active and $X$ remains unchanged.
In the resulting marked configuration, we have $s=0$ and $Y'=\{\alpha\}$.
Hence $d_{H'}(\alpha)=1$ by the property proved above, and the marked edge $\alpha\gamma$ is the only edge of $H'$ incident with $\alpha$.
Since all edges of $H$ incident with $\alpha$ are unmarked, each of them must be replaced.
At most two replacements occur, one for $y$ and one for the mark, and hence $d_H(\alpha)\le2$.

Next apply $(\beta\,\gamma)$ at $\{x,y\}$ in the original configuration.
The mark is fixed, $Y'=\{\gamma\}$, and $X'=X-\beta+\gamma$, so we again have $s=0$.
Thus $\gamma\beta$ is the only edge of $H'$ incident with $\gamma$, and every other edge of $H$ incident with $\gamma$ must be replaced.
At most two replacements occur, one for each of $x$ and $y$, and hence $d_H(\gamma)\le3$.

Finally, apply $(\beta\,\gamma_1)$ at $\{x,y\}$ in the original configuration, which moves the mark to $\gamma_1\gamma$.
Now $Y'=\{\gamma_1\}$ and $X'=X-\beta+\gamma_1$, so $s=0$ and the marked edge $\gamma_1\gamma$ is the only edge of $H'$ incident with $\gamma_1$. Since all edges of $H$ incident with $\gamma_1$ are unmarked, each of them must be replaced.
At most three replacements occur, one for each of $x$, $y$, and the mark, and hence $d_H(\gamma_1)\le3$.
Similarly, $d_H(\gamma_2)\le3$.
\end{proof}

\begin{localclaim}\label{cl:e2}
In every marked configuration with $s=0$ and $\gamma\gamma_1,\gamma\gamma_2\in E(H)$, one of $\gamma_1$ and $\gamma_2$ is adjacent in $\Gamma$ to both $\beta$ and $\gamma$.
\end{localclaim}

\begin{proof}
Apply $(\beta\,\gamma)$ at $\{x,y\}$.
As in the proof of Claim~\ref{cl:e1}, the only neighbor of $\gamma$ in the resulting graph $H'$ is $\beta$.
Hence $\gamma\gamma_1$ and $\gamma\gamma_2$ must be replaced by $\beta\gamma_1$ and $\beta\gamma_2$, respectively.
The mark is fixed, so these are the only two replacements.
In particular, $x$ and $y$ are not linked.
Exchanging the auxiliary path $P_x$ containing $x$ makes one of these replacements, exchanging the auxiliary path $P_y$ containing $y$ makes the other, and neither exchange changes $\Gamma$.
By symmetry, we may assume that exchanging $P_x$ replaces $\gamma\gamma_1$ by $\beta\gamma_1$.

Exchanging $P_x$ alone gives $Y'=\{\beta\}$, $Q\setminus X'=\{\beta,\gamma_1,\gamma_2\}$, and $\beta\gamma_1\in E(H')$.
Hence $\beta\gamma_2\in E(\Gamma)$ by~\eqref{eq:force}.
On the other hand, exchanging $P_y$ alone gives $Y'=\{\gamma\}$, $Q\setminus X'=\{\gamma,\gamma_1,\gamma_2\}$, and $\gamma\gamma_1\in E(H')$.
Thus $\gamma\gamma_2\in E(\Gamma)$ by~\eqref{eq:force}, and $\gamma_2$ is adjacent in $\Gamma$ to both $\beta$ and $\gamma$.
\end{proof}

The next claim describes $\Gamma$ when one of the bounds on $d_H(\gamma_1)$ and $d_H(\gamma_2)$ in Claim~\ref{cl:e1} is attained.

\begin{localclaim}\label{cl:e4}
Consider a marked configuration with $s=0$ and $d_H(\gamma_1)=3$. Then the following statements hold.
\begin{enumerate}[label=\textup{(\roman*)}]
\item We have $\alpha\gamma_2\in E(\Gamma)$ for every $\alpha\in X-\beta$.
\item If $d_H(\alpha)=2$ for some $\alpha\in X-\beta$, then $E(\Gamma)$ consists of the $q-2$ edges joining $\gamma_2$ to the colors in $X+\gamma_1$.
\end{enumerate}
\end{localclaim}

\begin{proof}
(i) Suppose to the contrary that $\alpha\gamma_2\notin E(\Gamma)$ for some $\alpha\in X-\beta$, and apply $(\gamma_1\,\alpha)$ at $x$.
The vertex $y$ is not active and the mark is fixed, so at most one replacement occurs.
Since $Q\setminus X'=\{\gamma,\alpha,\gamma_2\}$, we have $\alpha\gamma_2\in E(\Gamma')$ by~\eqref{eq:force}.
Thus the only replacement is that of $\gamma_1\gamma_2$ by $\alpha\gamma_2$ in $\Gamma$, and $H$ is unchanged.
Now $\gamma_1\in X'-\beta$, but $d_{H'}(\gamma_1)=3$, contrary to Claim~\ref{cl:e1}.

(ii) Apply $(\beta\,\alpha)$ at $y$, which moves the mark to $\alpha\gamma$.
As in the proof of Claim~\ref{cl:e1}, both edges of $H$ incident with $\alpha$ must be replaced, and at most two replacements occur.
Hence $\Gamma$ remains unchanged. Moreover, $d_{H'}(\gamma_1)=3$, since only the degrees of $\alpha$ and $\beta$ can change.
In the new configuration, $Y'=\{\alpha\}$ and $X'=X$, so $\beta\in X'-\alpha$.
By (i), applied to the new configuration with $\beta$ in place of $\alpha$, we have $\beta\gamma_2\in E(\Gamma)$.
Together with $\gamma_1\gamma_2\in E(\Gamma)$ and the edges given by (i) for the original configuration, we obtain $(q-4)+2=q-2$ edges of $\Gamma$ incident with $\gamma_2$.
Since $e(\Gamma)\le q-2$, there are no other edges.
\end{proof}

\begin{localclaim}\label{cl:e3}
In every marked configuration with $s=0$, we have $d_H(\gamma_1)\le2$ and $d_H(\gamma_2)\le2$.
\end{localclaim}

\begin{proof}
By symmetry and Claim~\ref{cl:e1}, it suffices to show that $d_H(\gamma_1)\ne3$.
Suppose to the contrary that $d_H(\gamma_1)=3$. We distinguish the cases $q\ge6$ and $q=5$.

\smallskip\noindent\emph{Case 1: $q\ge6$.}
We first show that $d_H(\alpha)\le1$ for every $\alpha\in X-\beta$.
By Claim~\ref{cl:e1}, it suffices to show that $d_H(\alpha)\ne2$.
Suppose that $d_H(\alpha)=2$ for some $\alpha\in X-\beta$. Then $E(\Gamma)$ is given by Claim~\ref{cl:e4}\textup{(ii)}.
Apply $(\gamma_2\,\alpha)$ at $x$.
Then $Q\setminus X'=\{\gamma,\gamma_1,\alpha\}$, so $\gamma_1\alpha\in E(\Gamma')$ by~\eqref{eq:force}.
Since $\gamma_1\alpha\notin E(\Gamma)$, the only replacement is that of $\gamma_1\gamma_2$ by $\gamma_1\alpha$ in $\Gamma$, and $H$ is unchanged.
Thus $\alpha$ has exactly two neighbors in $\Gamma'$, namely $\gamma_2$ and $\gamma_1$.
On the other hand, $d_{H'}(\gamma_1)=3$, and Claim~\ref{cl:e4}\textup{(i)}, applied to the new configuration with $\alpha$ in place of $\gamma_2$, shows that $\alpha$ is adjacent in $\Gamma'$ to all $q-4$ colors in $X'-\beta$.
Since $\gamma_1\notin X'$, this gives $d_{\Gamma'}(\alpha)\ge q-3\ge3$, a contradiction.

If $d_H(\gamma_2)=3$, then Claim~\ref{cl:e4}\textup{(i)} and its analogue with $\gamma_1$ and $\gamma_2$ interchanged show that $\Gamma$ contains $\gamma_1\gamma_2$ and all $2(q-4)$ edges between $\{\gamma_1,\gamma_2\}$ and $X-\beta$.
This gives $e(\Gamma)\ge1+2(q-4)>q-2$, a contradiction.
Thus $d_H(\gamma_2)\le2$. Since $d_H(\beta)=1$, $d_H(\gamma)\le3$, and $d_H(\gamma_1)=3$, we obtain
\[
 2e(H)\le1+3+3+2+(q-4)=q+5<2q,
\]
contrary to $e(H)\ge q$.

\smallskip\noindent\emph{Case 2: $q=5$.}
Then $X=\{\beta,\alpha\}$ for some color $\alpha$.
Since $\beta$ is adjacent only to $\gamma$ in $H$ and $d_H(\gamma_1)=3$, we have $N_H(\gamma_1)=\{\gamma,\gamma_2,\alpha\}$.
By~\eqref{eq:force} and Claim~\ref{cl:e4}\textup{(i)}, $\gamma_1\gamma_2,\alpha\gamma_2\in E(\Gamma)$.
If $\gamma\gamma_2\in E(H)$, then Claim~\ref{cl:e2} gives two further edges of $\Gamma$, namely edges joining $\beta$ and $\gamma$ to the same color in $\{\gamma_1,\gamma_2\}$, contrary to $e(\Gamma)\le3$.
Thus $H$ contains the four edges $\beta\gamma,\gamma_1\gamma,\gamma_1\gamma_2,\gamma_1\alpha$, and it contains at least one of $\gamma\alpha$ and $\gamma_2 \alpha$, since $e(H)\ge5$.
Since $d_H(\alpha)\le2$ by Claim~\ref{cl:e1}, exactly one of $\gamma\alpha$ and $\gamma_2 \alpha$ belongs to $E(H)$, and $d_H(\alpha)=2$.
By Claim~\ref{cl:e4}\textup{(ii)}, $E(\Gamma)=\{\gamma_1\gamma_2,\alpha\gamma_2,\beta\gamma_2\}$.

As in Case~1, applying $(\gamma_2\,\alpha)$ at $x$ replaces $\gamma_1\gamma_2$ by $\gamma_1\alpha$ in $\Gamma$ and leaves $H$ unchanged.
Now $Q\setminus X'=\{\gamma,\gamma_1,\alpha\}$, $X'=\{\beta,\gamma_2\}$, and $E(\Gamma')=\{\gamma_1\alpha,\alpha\gamma_2,\beta\gamma_2\}$.
If $\gamma\alpha\in E(H)$, then $\gamma\gamma_1,\gamma\alpha\in E(H')$, and Claim~\ref{cl:e2} gives an edge of $\Gamma'$ incident with $\gamma$, a contradiction.
If $\gamma_2 \alpha\in E(H)$, then $N_{H'}(\gamma_2)=\{\gamma_1,\alpha\}$, so $d_{H'}(\gamma_2)=2$ and $d_{H'}(\gamma_1)=3$.
By Claim~\ref{cl:e4}\textup{(ii)}, applied to the new configuration with the roles of $\gamma_2$ and $\alpha$ interchanged, $E(\Gamma')$ consists of the three edges joining $\alpha$ to $\gamma_2$, $\beta$, and $\gamma_1$.
This contradicts $\beta\gamma_2\in E(\Gamma')$.
\end{proof}

Since $d_H(\beta)=1$, it follows from Claims~\ref{cl:e1} and~\ref{cl:e3} that the sum of the degrees in $H$ is at most $1+3+2(q-2)=2q$.
Since $e(H)\ge q$, all these bounds are attained.
Consequently, in every marked configuration with $s=0$, we have
\begin{equation}\label{eq:degree}
 d_H(\beta)=1,\qquad d_H(\gamma)=3,\qquad\text{and}\qquad d_H(\alpha)=2\quad\text{for every }\alpha\in Q\setminus\{\beta,\gamma\}.
\end{equation}

Fix a marked configuration with $s=0$, and let $\alpha_1$ and $\alpha_2$ be the neighbors of $\gamma$ in $H$ other than $\beta$.
We first show that we may assume that $Q\setminus X=\{\gamma,\alpha_1,\alpha_2\}$.
If $\alpha_i\in X$ for some $i\in\{1,2\}$, choose $\alpha^*\in Q\setminus(X\cup\{\gamma,\alpha_1,\alpha_2\})$ and apply $(\alpha^*\,\alpha_i)$ at $x$.
Then $X'=X-\alpha_i+\alpha^*$, and $\beta$, $\gamma$, and the mark are unchanged.
At most one replacement occurs.
A replacement in $H$ would change the degrees of $\alpha^*$ and $\alpha_i$, which are different from $\beta$ and $\gamma$, contrary to~\eqref{eq:degree}.
Thus $H$ is unchanged, and after at most two such operations we have $Q\setminus X=\{\gamma,\alpha_1,\alpha_2\}$.
By~\eqref{eq:force}, $\alpha_1\alpha_2\in E(\Gamma)$.

We next show that for each $\alpha\in X$, there is a marked configuration with $s=0$, the same $\Gamma$ and $X$, $Y=\{\alpha\}$, the mark $\alpha\gamma$, and $N_H(\gamma)=\{\alpha,\alpha_1,\alpha_2\}$.
This holds for $\alpha=\beta$.
For $\alpha\ne \beta$, apply $(\beta\,\alpha)$ at $y$, which moves the mark to $\alpha\gamma$.
Since $\beta,\alpha\in X$, the vertex $x$ is not active and $X$ is unchanged.
Before the change, the set $\{\alpha,\gamma\}$ is represented, since $\alpha\gamma\notin E(H)$. After the change, it is unused, and $\{\beta,\gamma\}$ is represented.
By~\eqref{eq:degree}, applied to the new configuration, $\gamma$ is the only neighbor of $\alpha$ in $H'$.
Thus both edges of $H$ incident with $\alpha$ must be replaced.
Since at most two replacements occur, $\Gamma$ is unchanged.
The edges $\gamma\alpha_1$ and $\gamma\alpha_2$ are fixed by $(\beta\,\alpha)$, which proves the assertion.

In each of these configurations, Claim~\ref{cl:e2} gives a color in $\{\alpha_1,\alpha_2\}$ adjacent in $\Gamma$ to both $\alpha$ and $\gamma$.
Hence $\Gamma$ contains an edge from each of the $q-3$ colors in $X$ to $\{\alpha_1,\alpha_2\}$, an edge from $\gamma$ to $\{\alpha_1,\alpha_2\}$, and the edge $\alpha_1\alpha_2$.
Thus $e(\Gamma)\ge q-1$, contrary to $e(\Gamma)\le q-2$.
\end{proof}

\subsubsection{Marked configurations with \texorpdfstring{$s=1$}{s = 1}}\label{subsec:s1last}

It remains to consider the marked configurations with $\beta\notin X$.

\begin{lemma}\label{lem:s1}
No marked configuration has $s=1$.
\end{lemma}

\begin{proof}
Suppose to the contrary that there is a marked configuration with $s=1$.
For each such configuration, write $Q\setminus X=\{\beta,\gamma,\gamma^*\}$.
Then $\beta\gamma^*\in E(\Gamma)$ by~\eqref{eq:force}. Recall that $|X|=q-3\ge2$.
We show in Claims~\ref{cl:f1}--\ref{cl:f4} that the sum of the degrees in $H$ is at most $2q-1$, which contradicts $e(H)\ge q$.

\begin{localclaim}\label{cl:f1}
Consider a marked configuration with $s=1$ and let $\alpha\in X$.
Applying $(\beta\,\alpha)$ at $\{x,y\}$, which moves the mark to $\alpha\gamma$, makes at most one replacement.
If $\alpha\gamma\in E(H)$, then $x$ and $y$ are linked for $(\beta\,\alpha)$ and both $\Gamma$ and $H$ remain unchanged.
\end{localclaim}

\begin{proof}
If $x$ and $y$ are linked, then their common path makes no replacement, and the mark causes at most one.
Suppose that $x$ and $y$ are not linked.
Consider first the Kempe change at $x$ alone.
It gives $X'=X-\alpha+\beta$ and $Y'=Y$, so $\beta\in X'$ and $\gamma$ is still missing at both $x$ and $y$.
If $\{\beta,\gamma\}$ remained unused in $V_y$, we could mark it and obtain a marked configuration with $s=0$, contrary to Lemma~\ref{lem:s0}.

Thus exchanging the auxiliary path containing $x$ makes $\{\beta,\gamma\}$ represented.
The other endvertex of this path is the vertex representing $\{\alpha,\gamma\}$ before the change, so this path is also the one selected because of the mark.
When we apply the operation in the claim, the path containing $x$ therefore makes no replacement in $\Gamma$ or among the unmarked edges of $H$, and the path containing $y$ makes at most one.

For the second assertion, suppose that $\alpha\gamma\in E(H)$.
Then both $\{\beta,\gamma\}$ and $\{\alpha,\gamma\}$ are unused in $V_y$.
By Lemma~\ref{lem:orbit}\textup{(i)}, $\{\beta,\gamma\}$ cannot become represented.
We have seen that it would become represented if $x$ and $y$ were not linked.
Hence $x$ and $y$ are linked.
The mark moves between two edges of $H$, and neither $\Gamma$ nor $H$ changes.
\end{proof}

\begin{localclaim}\label{cl:f2}
In every marked configuration with $s=1$, we have $N_H(\gamma)\subseteq\{\beta,\gamma^*\}$.
\end{localclaim}

\begin{proof}
Suppose to the contrary that $\alpha\gamma\in E(H)$ for some $\alpha\in X$.
By Claim~\ref{cl:f1}, applying $(\beta\,\alpha)$ at $\{x,y\}$ gives a marked configuration with $Y'=\{\alpha\}$, $Q\setminus X'=\{\alpha,\gamma,\gamma^*\}$, and the same graphs $\Gamma$ and $H$.
It follows from~\eqref{eq:force} that $\alpha\gamma^*\in E(\Gamma)$.

We show that for every $\alpha^*\in X-\alpha$, at least one of $\beta\alpha^*$ and $\alpha\alpha^*$ belongs to $E(\Gamma)$.
Suppose that $\beta\alpha^*\notin E(\Gamma)$ and apply $(\gamma^*\,\alpha^*)$ at $x$ in the original configuration.
Then $Q\setminus X'=\{\beta,\gamma,\alpha^*\}$.
By~\eqref{eq:force}, the only replacement must be that of $\beta\gamma^*$ by $\beta\alpha^*$ in $\Gamma$, so $H$ remains unchanged.
We have $\alpha\gamma\in E(H)$ and $\alpha\in X'$, so the argument of the preceding paragraph, with $\alpha^*$ in place of $\gamma^*$, gives $\alpha\alpha^*\in E(\Gamma')$.
Since $\alpha\alpha^*\notin\{\beta\gamma^*,\beta\alpha^*\}$, we also have $\alpha\alpha^*\in E(\Gamma)$.

Thus $\Gamma$ contains $\beta\gamma^*$, $\alpha\gamma^*$, and at least one of $\beta\alpha^*$ and $\alpha\alpha^*$ for every $\alpha^*\in X-\alpha$.
These account for at least $2+(q-4)=q-2$ edges.
Since $e(\Gamma)\le q-2$, there are no other edges, and exactly one of $\beta\alpha^*$ and $\alpha\alpha^*$ belongs to $E(\Gamma)$ for each $\alpha^*\in X-\alpha$.

Choose $\alpha^*\in X-\alpha$, which is possible since $|X|\ge2$.
We may assume that $\alpha\alpha^*\in E(\Gamma)$ and $\beta\alpha^*\notin E(\Gamma)$.
Indeed, if $\beta\alpha^*\in E(\Gamma)$, first apply $(\beta\,\alpha)$ at $\{x,y\}$ and interchange the names of $\alpha$ and $\beta$.

Now apply $(\beta\,\alpha^*)$ at $\{x,y\}$, which moves the mark to $\alpha^*\gamma$.
The edge $\alpha\gamma$ of $H$ is fixed by $(\beta\,\alpha^*)$, and $\alpha\in X'$, since $Q\setminus X'=\{\alpha^*,\gamma,\gamma^*\}$.
Thus the description of $\Gamma$ just proved also holds for the new configuration with $\alpha^*$ in place of $\beta$. That is, $\Gamma'$ consists of $\alpha^*\gamma^*$, $\alpha\gamma^*$, and exactly one of $\alpha^*\alpha_1$ and $\alpha\alpha_1$ for every color $\alpha_1\in X'-\alpha$.
In particular, $\alpha^*\gamma^*\in E(\Gamma')$ and $\alpha\alpha^*\notin E(\Gamma')$, whereas $\alpha^*\gamma^*\notin E(\Gamma)$ and $\alpha\alpha^*\in E(\Gamma)$.
By Claim~\ref{cl:f1}, at most one replacement occurs.
The only replacement removing $\alpha\alpha^*$ replaces it by $\alpha\beta$, so it cannot also introduce $\alpha^*\gamma^*$.
This gives a contradiction.
\end{proof}

\begin{localclaim}\label{cl:f3}
In every marked configuration with $s=1$, we have $d_H(\beta)+d_H(\gamma)\le3$, and hence $d_H(\beta)\le2$.
\end{localclaim}

\begin{proof}
We first prove a property that we use at the end of the proof: if $\gamma\gamma^*\in E(H)$, then $\beta\alpha^*\in E(\Gamma)$ for every $\alpha^*\in X$.
Suppose to the contrary that $\gamma\gamma^*\in E(H)$ and $\beta\alpha^*\notin E(\Gamma)$ for some $\alpha^*\in X$.
If we apply $(\gamma^*\,\alpha^*)$ at $x$, then by~\eqref{eq:force} the edge $\beta\gamma^*$ must be replaced by $\beta\alpha^*$ in $\Gamma$.
Thus $H$ remains unchanged, and $\gamma^*\in X'$ is now a neighbor of $\gamma$ in $H$, contrary to Claim~\ref{cl:f2}.

By Claim~\ref{cl:f2}, $d_H(\gamma)\le2$.
If $d_H(\beta)=1$, then the claim follows.
Thus we may assume that $\beta\alpha\in E(H)$ for some $\alpha\ne \gamma$.
In this case, we find $q-2$ edges of $\Gamma$ and use them to show that $d_H(\beta)=2$ and $d_H(\gamma)=1$.

We next show that for every $\alpha^*\in X-\alpha$, at least one of $\beta\alpha^*$ and $\gamma\alpha^*$ belongs to $E(\Gamma)$.
Suppose otherwise.
Apply $(\gamma^*\,\alpha^*)$ at $x$ and then $(\beta\,\gamma)$ at $y$.
By~\eqref{eq:force}, the first change replaces $\beta\gamma^*$ by $\beta\alpha^*$ in $\Gamma$.
In the second change, the mark is fixed and $x$ is not active.
Now $Y'=\{\gamma\}$ and $Q\setminus X'=\{\beta,\gamma,\alpha^*\}$, so $\beta$ and $\gamma$ have interchanged their roles.
Thus by~\eqref{eq:force} the edge $\beta\alpha^*$ must be replaced by $\gamma\alpha^*$ in $\Gamma$.
Neither change affects $H$.
Consequently, $\beta$ has the neighbor $\alpha\notin\{\gamma,\alpha^*\}$ in $H$, contrary to Claim~\ref{cl:f2} with $\beta$ and $\gamma$ interchanged.

If $\alpha=\gamma^*$, then we may choose either of $\beta\gamma^*$ and $\beta\gamma$ as the mark.
Applying~\eqref{eq:force} to each choice gives $\beta\gamma,\beta\gamma^*\in E(\Gamma)$.
Together with the preceding paragraph, this yields $e(\Gamma)\ge2+|X|=q-1$, a contradiction.
Hence $\alpha\in X$.

We next show that $\gamma\gamma^*\in E(\Gamma)$.
Suppose to the contrary that $\gamma\gamma^*\notin E(\Gamma)$, and apply $(\beta\,\gamma)$ at $y$.
By~\eqref{eq:force}, the edge $\beta\gamma^*$ must be replaced by $\gamma\gamma^*$ in $\Gamma$, and $H$ does not change.
Now $Y'=\{\gamma\}$, and $\beta$ has the neighbor $\alpha\notin\{\gamma,\gamma^*\}$ in $H$, again contrary to Claim~\ref{cl:f2} with $\beta$ and $\gamma$ interchanged.

The edges $\beta\gamma^*$, $\gamma\gamma^*$, and one of $\beta\alpha^*$ and $\gamma\alpha^*$ for each $\alpha^*\in X-\alpha$ account for $q-2$ edges of $\Gamma$.
Thus there are no others, and in particular $\beta\alpha,\gamma\alpha\notin E(\Gamma)$.
If $\beta$ had a neighbor $\alpha_1\in X-\alpha$ in $H$, then the preceding argument, applied to $\alpha_1$ and $\alpha$ in place of $\alpha$ and $\alpha^*$, would give $\beta\alpha\in E(\Gamma)$ or $\gamma\alpha\in E(\Gamma)$, a contradiction.
Moreover, $\beta\gamma^*\notin E(H)$, since we have excluded the case $\alpha=\gamma^*$.
Hence $N_H(\beta)=\{\gamma,\alpha\}$ and $d_H(\beta)=2$.
Also, $\gamma\gamma^*\notin E(H)$ by the first paragraph of the proof, since $\beta\alpha\notin E(\Gamma)$.
It follows from Claim~\ref{cl:f2} that $d_H(\gamma)=1$, which proves the claim.
\end{proof}

\begin{localclaim}\label{cl:f4}
In every marked configuration with $s=1$, we have $d_H(\alpha)\le2$ for each $\alpha\in X$ and $d_H(\gamma^*)\le2$.
\end{localclaim}

\begin{proof}
Let $\alpha\in X$.
Apply $(\beta\,\alpha)$ at $\{x,y\}$, which moves the mark to $\alpha\gamma$.
Since $\alpha\gamma\notin E(H)$ by Claim~\ref{cl:f2}, all edges of $H$ incident with $\alpha$ are unmarked and different from $\alpha\gamma$.
By Claim~\ref{cl:f1}, at most one of them is replaced.
Since $Y'=\{\alpha\}$, Claim~\ref{cl:f3} shows that $\alpha$ has at most one neighbor other than $\gamma$ in $H'$.
Thus $d_H(\alpha)\le2$.

It remains to show that $d_H(\gamma^*)\le2$.
Suppose first that $\beta\alpha^*\notin E(\Gamma)$ for some $\alpha^*\in X$.
If we apply $(\gamma^*\,\alpha^*)$ at $x$, then by~\eqref{eq:force} the edge $\beta\gamma^*$ must be replaced by $\beta\alpha^*$ in $\Gamma$, and $H$ remains unchanged.
Since $\gamma^*\in X'$, the first part of the proof, applied to the new configuration with $\gamma^*$ in place of $\alpha$, gives $d_H(\gamma^*)\le2$.

We may therefore assume that $\beta\alpha^*\in E(\Gamma)$ for every $\alpha^*\in X$.
Together with $\beta\gamma^*$, these are $q-2$ edges, so $\Gamma$ has no other edges.
Choose $\alpha\in X$ and apply $(\beta\,\alpha)$ at $\{x,y\}$, which moves the mark to $\alpha\gamma$.
The degree of $\gamma^*$ in $H$ remains unchanged, and $Q\setminus X'=\{\alpha,\gamma,\gamma^*\}$.
Since $d_\Gamma(\alpha)=1$ before the change, Claim~\ref{cl:f1} gives $d_{\Gamma'}(\alpha)\le2$.
By~\eqref{eq:force}, $\alpha\gamma^*\in E(\Gamma')$.
Thus at most one of the $q-3\ge2$ colors in $X'$ is adjacent to $\alpha$ in $\Gamma'$, so at least one of them is not.
The preceding case applies to the new configuration, in which $Y'=\{\alpha\}$, and gives $d_H(\gamma^*)\le2$.
\end{proof}

By Claims~\ref{cl:f3} and~\ref{cl:f4}, we have
\[
 2e(H)=d_H(\beta)+d_H(\gamma)+d_H(\gamma^*)+\sum_{\alpha\in X}d_H(\alpha)
 \le3+2+2(q-3)=2q-1,
\]
contrary to $e(H)\ge q$.
\end{proof}

We have seen that a marked configuration exists and that every marked configuration has $s\in\{0,1\}$.
This contradicts Lemmas~\ref{lem:s0} and~\ref{lem:s1} and completes the proof of Lemma~\ref{lem:unequal}.\hfill\(\square\)

\section*{AI statement}

With constant input and direction from the authors, ChatGPT 6.3 Astra was used to assist in
developing the proofs and polishing the manuscript, and Claude Opus 5.6 was used to assist in
checking and revising the proofs and the exposition and in preparing the figures.
The authors take full responsibility for the content of the manuscript.

\end{document}